\documentclass[11pt,reqno]{amsart}
\usepackage[margin=1in]{geometry}
\usepackage{amsmath,amssymb}
\usepackage{old-arrows}
\ifdefined\pdfglyphtounicode
  \pdfglyphtounicode{shortleftarrow}{2190}
  \pdfglyphtounicode{shortrightarrow}{2192}
  \pdfglyphtounicode{shortuparrow}{2191}
  \pdfglyphtounicode{shortdownarrow}{2193}
\fi
\usepackage{mathrsfs,booktabs,array}
\usepackage{xcolor}
\newcommand{\revisedTerm}[1]{#1}
\usepackage[normalem]{ulem}
\usepackage[outline]{contour}
\usepackage{accsupp}
\usepackage{etoolbox}
\usepackage{needspace}
\definecolor{graphblue}{HTML}{0072B2}
\definecolor{graphvermilion}{HTML}{D55E00}
\definecolor{graphgreen}{HTML}{009E73}
\usepackage{float}
\usepackage{capt-of}
\usepackage{tikz-cd}
\tikzcdset{arrow style=math font}
\usetikzlibrary{arrows.meta,shapes.geometric,calc,backgrounds,patterns}
\tikzset{
  graph nonedge/.style={dash pattern=on 0pt off 2.8pt,line cap=round},
  primary graph line/.style={densely dashdotted,line cap=butt},
  secondary graph line/.style={dashed},
  class edge/.style={draw=black,line width=.4pt},
  class label/.style={font=\scriptsize,inner sep=1pt},
  pics/false twin ring/.style={code={
    \draw[graphblue,line width=.5pt] (0,0) circle[radius=3.4pt];}},
  graph vertex/.style={circle,fill,inner sep=1.4pt,outer sep=0pt},
  marked vertex/.style={graph vertex,
    label={[inner sep=0pt,label distance=0pt,font=\Huge]center:$\ast$}}
}
\newcommand{\OnePointPicture}[1]{\left[\,\vcenter{\hbox{#1}}\,\right]}
\tikzset{
  fig vertex/.style={circle,fill=black!80,inner sep=1.25pt,outer sep=0pt},
  fig link vertex/.style={circle,fill=graphblue,inner sep=1.45pt,outer sep=0pt},
  fig chosen/.style={circle,fill=graphvermilion,inner sep=1.75pt,outer sep=0pt},
  fig edge/.style={draw=black!55,line width=.6pt},
  fig link edge/.style={draw=graphblue,line width=1.2pt},
  fig spoke/.style={draw=graphvermilion,line width=.75pt},
  fig box/.style={draw=black!30,rounded corners=2.5pt,fill=white,align=flush center,
    font=\small,inner xsep=5pt,inner ysep=3.5pt},
  fig arrow/.style={-{Stealth[length=4.6pt,width=3.8pt]},draw=black!55,line width=.65pt},
  fig note/.style={font=\scriptsize,text=black!62,align=center,inner sep=1pt},
}
\tikzset{
  prism edge/.style={draw=black,line width=.65pt,line cap=round,line join=round},
  prism link/.style={fig link edge,line cap=round,line join=round},
  prism spoke/.style={fig spoke,line cap=round,line join=round},
  prism nonedge/.style={draw=graphblue,graph nonedge,line width=1.05pt},
  prism vertex/.style={circle,fill=#1,inner sep=1.85pt,outer sep=0pt},
  prism root/.style={diamond,aspect=1,fill=graphvermilion,inner sep=1.8pt,outer sep=0pt}}
\newcommand{\ClassFrame}[5]{%
  \begin{scope}[draw=black,line width=.65pt,line cap=rect]
    \draw ({#1+7},#4)--(#1,#4)--(#1,#3)--({#1+7},#3)
          ({#2-7},#4)--(#2,#4)--(#2,#3)--({#2-7},#3);
    \ifnum#5=2\relax
      \draw ({#1+3},#4)--({#1+3},#3) ({#2-3},#4)--({#2-3},#3);
    \fi
  \end{scope}}
\colorlet{twinBlue}{graphblue}
\tikzset{twin example diagram/.style={
  x=1pt,y=1pt,line width=.65pt,line cap=round,line join=round},
  twin example vertex/.style={circle,fill=#1,inner sep=1.85pt,outer sep=0pt}}
\newcommand{\TwinPath}{%
  \coordinate (top) at (0,16);
  \coordinate (mid) at (0,0);
  \coordinate (bot) at (0,-16);
  \coordinate (outertop) at (23,16);
  \coordinate (outermid) at (23,0);
  \draw (top)--(mid)--(bot);
  \foreach \v in {top,mid,bot}{\node[twin example vertex=black] at (\v) {};}}
\newcommand{\TwinOuterPair}[2]{%
  \draw (top)--(outertop)--(outermid);
  \node[twin example vertex=#1] at (outertop) {};
  \node[twin example vertex=#2] at (outermid) {};}
\newcommand{\TwinMarkedClass}[3]{%
  \vcenter{\hbox{\begin{tikzpicture}[twin example diagram]
    \ClassFrame{-34}{33}{-22}{22}{1}
    \TwinPath
    \TwinOuterPair{#2}{#3}
    \coordinate (root) at (-23,0);
    \draw (root)--(top) (root)--(mid) (root)--(bot);
    \node[marked vertex] at (root) {};
    \ifnum#1=1\relax
      \coordinate (twin) at (23,-16);
      \draw[twinBlue,line width=1.2pt] (twin)--(top) (twin)--(mid) (twin)--(bot);
      \node[twin example vertex=twinBlue] at (twin) {};
    \fi
    \foreach \v in {top,mid,bot}{\node[twin example vertex=black] at (\v) {};}
  \end{tikzpicture}}}}
\newcommand{\TwinConicClass}[2]{%
  \vcenter{\hbox{\begin{tikzpicture}[twin example diagram]
    \ClassFrame{-12}{#1}{-22}{22}{2}
    #2%
  \end{tikzpicture}}}}
\colorlet{figpartone}{graphblue!7}
\colorlet{figpartthree}{black!5}
\usepackage{hyperref}
\hypersetup{
  pdftitle={Measures on Classes of Graphs I: Henson Graphs and Their Complements},
  pdfauthor={Aaron Burnham-Schmidt and Ilia Nekrasov},
  colorlinks=true,
  urlcolor=graphblue,
  linkcolor=graphblue,
  citecolor=graphblue,
  filecolor=graphblue
}
\usepackage{bookmark}
\usepackage{thm-restate}

\allowdisplaybreaks[2]
\def\graphs{\mathcal{G}}
\newcommand{\Z}{\mathbb{Z}}
\newcommand{\Q}{\mathbb{Q}}
\newcommand{\pt}{\mathrm{pt}}
\newcommand{\Pri}{\mathrm{Pri}}
\DeclareMathOperator{\Th}{Th}
\DeclareMathOperator{\tw}{tw}
\colorlet{twinbarbackground}{white}
\DeclareMathOperator{\bartw}{\text{\normalfont
  \setlength{\ULdepth}{-1.22ex}%
  \renewcommand{\ULthickness}{.075ex}%
  \contourlength{.09ex}%
  \BeginAccSupp{ActualText=barred tw}%
  \uline{\phantom{tw}}\llap{\contour{twinbarbackground}{tw}}%
  \EndAccSupp{}}}
\newcommand{\notationchange}[1]{#1}
\newcommand{\notationop}[1]{#1}
\newcommand{\types}{\mathcal R}
\newcommand{\indcopies}{\mathcal C}
\newcommand{\embcomplex}{\widetilde{\mathcal C}}
\newcommand{\Ftwo}{\mathbf F_2}
\DeclareMathOperator{\Aut}{Aut}
\DeclareMathOperator{\Ind}{Ind}
\DeclareMathOperator{\Hom}{Hom}
\DeclareMathOperator{\uRep}{\text{\normalfont
  \renewcommand{\ULdepth}{1.8pt}\contourlength{0.8pt}%
  \BeginAccSupp{ActualText=Rep}%
  \uline{\phantom{Rep}}\llap{\contour{white}{Rep}}%
  \EndAccSupp{}}}

\newtheorem*{introthetan}{Theorem \(\Theta_n\)}
\newtheorem*{introtheta}{Theorem \(\Theta\)}
\newtheorem*{introthetaH}{Theorem \(\mathcal H\)}
\DeclareRobustCommand{\introCname}{\notationchange{\mathcal C}}
\newtheorem*{introthetaC}{Theorem \(\introCname\)}
\newcommand{\reviewtext}[1]{#1}
\newcommand{\reviewref}[1]{#1}
\newtheorem{theorem}{Theorem}[section]
\newtheorem{lemma}[theorem]{Lemma}
\newtheorem{proposition}[theorem]{Proposition}
\newtheorem{corollary}[theorem]{Corollary}
\theoremstyle{definition}
\newtheorem{definition}[theorem]{Definition}
\newtheorem{example}[theorem]{Example}
\theoremstyle{remark}
\newtheorem{remark}[theorem]{Remark}
\expandafter\def\csname theHtheorem\endcsname{\theHsection.\arabic{theorem}}
\expandafter\def\csname theHlemma\endcsname{\theHsection.\arabic{theorem}}
\expandafter\def\csname theHproposition\endcsname{\theHsection.\arabic{theorem}}
\expandafter\def\csname theHcorollary\endcsname{\theHsection.\arabic{theorem}}
\expandafter\def\csname theHdefinition\endcsname{\theHsection.\arabic{theorem}}
\expandafter\def\csname theHexample\endcsname{\theHsection.\arabic{theorem}}
\expandafter\def\csname theHremark\endcsname{\theHsection.\arabic{theorem}}

\makeatletter
\def\part{\@startsection{part}{0}%
  \z@{1.5\linespacing\@plus\linespacing}{.75\linespacing}%
  {\normalfont\bfseries\large\centering}}
\makeatother

\title[Measures on Classes of Graphs I]{Measures on Classes of Graphs
\texorpdfstring{{I:}}{I:}\\
\texorpdfstring{{Henson Graphs and Their Complements}}{Henson Graphs and Their Complements}}
\author{Aaron Burnham-Schmidt}
\address{Department of Mathematics, University of Illinois Urbana-Champaign, Urbana, IL, USA}
\email{\mbox{\href{mailto:aaronfb2@illinois.edu}{aaronfb2@illinois.edu}}}
\author{Ilia Nekrasov}
\address{Department of Mathematics, Rice University, Houston, TX, USA}
\email{\href{mailto:ilia.nekrasov@rice.edu}{ilia.nekrasov@rice.edu}}
\date{}

\begin{document}

\begin{abstract}
We compute the Harman--Snowden theta rings $\Theta(\graphs_n)$ of the classes of
$K_n$-free graphs and $\Theta(\overline{\graphs}_m)$ of their complements.
In either family, when the forbidden graph has at least four vertices, the
rationalized theta ring is not finitely generated as a $\Q$-algebra. To our knowledge these are the first examples of this phenomenon in a finite relational language. Taking $n\to\infty$ for $K_n$-free
graphs and $m\to\infty$ for $\overline{K}_m$-free graphs, we obtain two families
of measures on the class of all finite graphs. Consequently, the complete theta
ring of the Rado graph is nonzero, which answers a question of Harman and
Snowden.
We interpret the coefficients of these measures as signed Euler characteristics
of complexes of induced subgraphs.
\end{abstract}

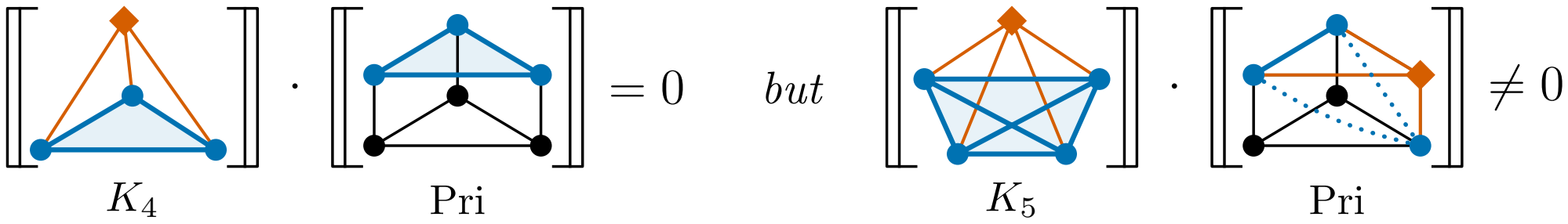
\makeatletter
\patchcmd{\@maketitle}{\global\topskip42\p@}{\global\topskip18\p@}{}{}
\makeatother
\maketitle
\vspace{-13pt}
\begingroup

\setlength{\parskip}{0pt}
\noindent\makebox[\linewidth][c]{%
\begin{tikzpicture}[x=1pt,y=1pt,line cap=round,line join=round,
  operator/.style={font=\large,inner sep=0pt}]
  \newcommand{\factorframe}[1]{%
    \ClassFrame{-30}{30}{-17}{21}{2}
    \node[font=\small,inner sep=0pt] at (0,-25){$#1$};}
  \newcommand{\prismcoords}{%
    \coordinate (a) at (-20,5);   \coordinate (b) at (0,17); \coordinate (c) at (20,5);
    \coordinate (d) at (-20,-12); \coordinate (e) at (0,0);  \coordinate (f) at (20,-12);}
  \newcommand{\prismedges}{%
    \draw[prism edge] (a)--(b)--(c)--cycle (d)--(e)--(f)--cycle
      (a)--(d) (b)--(e) (c)--(f);}
  \begin{scope}
    \factorframe{K_4}
    \coordinate (x) at (-2,18);
    \coordinate (a) at (-22,-13); \coordinate (b) at (0,0); \coordinate (c) at (20,-13);
    \fill[graphblue!10] (a)--(b)--(c)--cycle;
    \draw[prism spoke] (a)--(x)--(b) (x)--(c);
    \draw[prism link] (a)--(b)--(c)--cycle;
    \foreach \i in {a,b,c}{\node[prism vertex=graphblue] at (\i) {};}
    \node[prism root] at (x) {};
  \end{scope}
  \node[operator] at (39,2){$\cdot$};
  \begin{scope}[xshift=78pt]
    \factorframe{\Pri}
    \prismcoords
    \fill[graphblue!10] (a)--(b)--(c)--cycle;
    \prismedges
    \draw[prism link] (a)--(b)--(c)--cycle;
    \foreach \i in {a,b,c}{\node[prism vertex=graphblue] at (\i) {};}
    \foreach \i in {d,e,f}{\node[prism vertex=black] at (\i) {};}
  \end{scope}
  \node[operator,anchor=west] at (114,2){$=0$};
  \node[font=\normalsize\itshape,inner sep=0pt] at (158,2){but};
  \begin{scope}[xshift=211pt]
    \factorframe{K_5}
    \coordinate (x) at (0,18);
    \coordinate (a) at (-21,4); \coordinate (b) at (-13,-14);
    \coordinate (c) at (13,-14); \coordinate (d) at (21,4);
    \fill[graphblue!9] (a)--(b)--(c)--(d)--cycle;
    \foreach \i in {a,b,c,d}{\draw[prism spoke] (x)--(\i);}
    \draw[prism link] (a)--(b)--(c)--(d)--cycle (a)--(c) (b)--(d);
    \foreach \i in {a,b,c,d}{\node[prism vertex=graphblue] at (\i) {};}
    \node[prism root] at (x) {};
  \end{scope}
  \node[operator] at (250,2){$\cdot$};
  \begin{scope}[xshift=289pt]
    \factorframe{\Pri}
    \prismcoords
    \prismedges
    \draw[prism spoke] (a)--(c)--(b) (c)--(f);
    \draw[prism nonedge]
      (a) to[bend right=10] (f)
      (b)--(f);
    \draw[prism link] (a)--(b);
    \foreach \i in {a,b,f}{\node[prism vertex=graphblue] at (\i) {};}
    \foreach \i in {d,e}{\node[prism vertex=black] at (\i) {};}
    \node[prism root] at (c) {};
  \end{scope}
  \node[operator,anchor=west] at (325,2){$\ne 0$};
\end{tikzpicture}}\par
\endgroup

\setcounter{tocdepth}{1}
\hypersetup{bookmarksdepth=3}

An \emph{HS-measure}~\cite{HarSnoOligomorphic} on a Fra\"iss\'e class of finite
structures assigns to each embedding a value in a commutative ring $k$,
multiplicatively under composition and additively under amalgamation. Such
measures are the key input \reviewtext{to} the Harman--Snowden construction of tensor
categories from oligomorphic groups. HS-measures are instances of rigid Euler
characteristics~\reviewref{\cite[Definition~84]{NeTh}}, which make sense
beyond Fra\"iss\'e classes and strengthen the weak and strong Euler characteristics of Kraj\'i\v cek and Scanlon~\cite{KraSca}. The measures on a class $\mathfrak F$ with values in $k$ are the ring homomorphisms
to $k$ from its \emph{theta ring} $\Theta(\mathfrak F)$.


Let $\graphs_n$ be the class of finite $K_n$-free graphs with induced
embeddings; for $n\geqslant3$ its Fra\"iss\'e limit is the Henson graph
$R_n$~\cite{HensonGraphs}. The \emph{conic class} $a_F\in\Theta(\graphs_n)$ of a
$K_{n-1}$-free graph $F$ is the class of the embedding of $F$ into its cone; it
counts the common neighbors of $F$ in $R_n$. Vertices with the same
neighbors are \emph{false twins}, and the \emph{false-twin core} $\rho(G)$
keeps one vertex from each class.

\begin{introthetan}
Let $n\geqslant2$. Then $a_F=a_{\rho(F)}$ for every $K_{n-1}$-free graph $F$,
and the conic classes of the false-twin-free $K_{n-1}$-free graphs
$F\in\mathscr F_n^-$, including $\varnothing$, induce an isomorphism
\[
 \Theta(\graphs_n)\cong
 \frac{\Z[a_F:F\in\mathscr F_n^-]}
      {\langle a_Fa_L:F,L\in\mathscr F_n^-,\ F\sim_- L\rangle},
\]
where $F\sim_-L$ means that $F$ and $L$ are \emph{linked}: the false-twin core
of the neighborhood of some vertex of one of them embeds in the other.
\end{introthetan}

The figure above shows \reviewtext{two different behaviors of products of} $a$-\reviewtext{variables:} one is zero and \reviewtext{the other is nonzero} in $\Theta(\graphs_n)$ with $n \geqslant 7$. Indeed, the neighborhood $K_3$ of a vertex of $K_4$ embeds in the \reviewtext{triangular} prism $\Pri$, but the neighborhoods $K_4$ in $K_5$ and $K_2\sqcup K_1$ in $\Pri$ do not embed in $\Pri$ and $K_5$, respectively:
$$a_{K_4}a_{\Pri}=0 \text{ but } a_{K_5}a_{\Pri}\neq 0 \text{ for } n\geqslant7. $$

The following features stand out to us:
\begin{itemize}
\item \emph{Generators:} For $n\geqslant4$ the $\Q$-algebra $\Q\otimes\Theta(\graphs_n)$
is not finitely generated (Theorem~\ref{thm:structure}). To our knowledge these are the first such examples in a finite relational language.
\item \emph{Structure:} Every $a_F$ with $F\neq\varnothing$ squares to zero, so over a
field all measures form one family, parametrized by \reviewtext{the value of} $a_\varnothing$, and for $n\geqslant3$ none is quasi-regular (Corollaries~\ref{cor:reduced}
and~\ref{cor:nonregular}). Yet for $n\geqslant5$ the nilradical has nonzero
powers of all orders in every fiber over $\Z[a_\varnothing]$
(Theorem~\ref{thm:spec-threshold}).
\end{itemize}

Many theta rings have been computed \cite{HarSnoOligomorphic,SnoCircle,SnoPerm,HarNekSnoArboreal,CanRud,SnoCantor}.
\reviewtext{For many distal classes, the theta ring becomes a finite power of} $\Z[1/m]$ \reviewtext{after inverting a suitable integer} $\notationchange{m}$~\cite[Theorem~1.1]{NekSnoDistal}. Classes with free amalgamation, such as the class $\graphs$ of all finite graphs and its subclasses $\graphs_n$, lie at the opposite extreme. \reviewtext{Our} result supports the expected behavior of theta rings for \reviewtext{such classes of structures}. We show that every such class has a nonzero theta ring (Theorem~\ref{thm:twin-measure}).

The formulas for arbitrary graph embeddings in the conic basis stabilize \reviewtext{as} $n$ \reviewtext{grows}.
The conic and anticonic limits give two measures on the class
$\graphs$ of all finite graphs.

\begin{introthetaH}[Theorem~\ref{thm:allgraphs}]
Let $\mathcal H$ be the ring 
\[
 \mathcal H :=
 \frac{\Z[\notationchange{\alpha_F}:F\in\mathscr F^-]}
      {\langle \notationchange{\alpha_F\alpha_L}:F,L\in\mathscr F^-,\ F\sim_- L\rangle},
\]
where $\mathscr F^-$ is \reviewtext{the set of isomorphism classes of finite} false-twin-free graphs. \reviewtext{Extending the} conic formula of the universal $\graphs_n$-measure, we get \reviewtext{a} $\graphs$-measure $\tau$ \reviewtext{whose value on the} class $t[G;A]$ of adjoining a vertex with neighborhood $A\subseteq V(G)$ to a graph $G$ \reviewtext{is}
\[
 \tau\bigl(t[G;A]\bigr)=\sum_{F\in\mathscr F^-}\notationchange{c_F}(G,A)\,\alpha_F-\notationop{\tw}(G;A),
\]
\reviewtext{with coefficients given by}~\reviewref{\eqref{eq:minus-coefficient}}.
Complementation gives $\notationchange{\bar\tau}$ valued in $\overline{\mathcal H}$, the complemented ring.
\end{introthetaH}

Hence the complete theta ring $\Theta(\Aut(R))$ of the Rado graph $R$ is nonzero, answering a question of Harman and Snowden~\cite[\S1.9]{HarSnoOligomorphic} (Corollary~\ref{cor:rado-complete}). We describe the theta \reviewtext{ring} $\Theta(\graphs)$ in \cite{GraphsII} (\reviewtext{see also} Theorem~$\Theta$ in Section~\ref{ss:rado}). \reviewtext{Corollary}~\reviewref{\ref{cor:rado-complete}} \reviewtext{identifies its rationalization with that of} $\notationchange{\Theta(\Aut(R))}$.

Though the nature of HS-measures \reviewtext{is} not wholly understood, \reviewtext{several examples connect them with} \textit{topological} Euler characteristics (see \reviewref{\cite[Example~2.2(c) and Remark~16.8]{HarSnoOligomorphic}} for $\notationchange{\Aut(\Q,<)}$ and \reviewref{\cite[Construction~6.7]{SnowdenKnop}}, \reviewtext{where Snowden expresses the measures arising from Knop's degree functions as Möbius sums}). We interpret \reviewtext{the} coefficients $\notationchange{c_F}(G,H)$ and $\notationchange{\overline{c}_F}(G,H)$ of the universal measures as topological Euler \reviewtext{characteristics} of simplicial complexes associated to graphs and their embeddings:

\begin{introthetaC}
Let $G$ be a \reviewtext{finite} graph and let $\notationchange{F\in\mathscr F^-}$ \reviewtext{be nonempty}. Let $\indcopies_F(G)$ be \reviewtext{the} simplicial complex \reviewtext{of} induced copies of $F$ in $G$ (\reviewtext{Definition}~\reviewref{\ref{isc:def:copies}}). Then 
\[
\notationchange{c_F}(G,\varnothing)=(-1)^{|V(F)|}\chi(\indcopies_F(G)).
\]
More generally, the coefficients $\notationchange{c_F}(G,H)$ \reviewtext{are negatives of} relative \reviewtext{augmented} Euler \reviewtext{characteristics} (Proposition~\ref{isc:prop:euler}).
\end{introthetaC}


For $F=K_1$\reviewtext{,} our complex $\indcopies_F(G)$ is the classic independence complex $\Ind(G)$ of $G$, whose augmented Euler characteristic is minus \reviewtext{the independence polynomial of} $G$ at $-1$ (\reviewtext{see the discussion after Proposition}~\reviewref{\ref{isc:prop:euler}}). 

In general\reviewtext{,} $\indcopies_F(G)$ is, up to homotopy, the quotient by $\Aut(F)$ of a subcomplex of the Babson--Kozlov Hom-complex $\Hom(F,G)$~\reviewref{\cite{BK}} (Proposition~\ref{isc:prop:hom}). Bipartite graphs realize every finite simplicial complex \reviewtext{with a vertex} as $\indcopies_{K_2}(G)$ up to homotopy, so every integer occurs as a coefficient (Corollary~\ref{isc:cor:bip}). Curiously, the \reviewtext{complexes} $\indcopies_F$ for \reviewtext{the} Rado graph and \reviewtext{the Henson graphs containing} $F$ \reviewtext{are all homotopy equivalent to the} classifying space $B\Aut(F)$: for an edge it is $\mathbb{RP}^\infty$ (Theorem~\ref{isc:thm:limit}).


\newpage

\begingroup
\setlength{\parskip}{1.5pt}
\hypersetup{linktoc=all,linkcolor=black}
\appto\contentsnamefont{\color{graphblue}}
\makeatletter
\let\fullwidthtocline\@tocline
\def\@tocline#1#2#3#4#5{%
  \fullwidthtocline{#1}{#2}{#3}{#4}{%
    \parshape 1 .07\linewidth .86\linewidth\relax#5}}
\let\originalpartentry\l@part
\renewcommand{\l@part}[2]{%
  \begingroup
  \hypersetup{linkcolor=graphblue}%
  \originalpartentry{#1}{#2}%
  \endgroup}
\renewcommand{\l@section}{\@tocline{1}{0pt}{1pc}{2.1em}{}}
\renewcommand{\tocsection}[3]{\@ifnotempty{#2}{\makebox[2.1em][l]{#2.}}#3}
\makeatother
\tableofcontents
\endgroup

\section{Introduction}
\subsection{Measures and theta rings}\label{ss:measures}
Let $\mathfrak F$ be a class of finite structures, such as $\graphs_n$. A
\emph{measure} on $\mathfrak F$ with values in a commutative ring $k$ assigns to
each embedding $f\colon X\to Y$ in $\mathfrak F$ an element $\mu(f)\in k$,
depending only on the isomorphism class of~$f$, such that
\begin{enumerate}
\item[(a)] $\mu(f)=1$ if $f$ is an isomorphism;
\item[(b)] $\mu(g\circ f)=\mu(g)\,\mu(f)$ for composable embeddings $f$, $g$;
\item[(c)] for embeddings $Y\leftarrow X\to Z$ one has
$\mu(X\to Y)=\sum_W\mu(Z\to W)$, where $W$ runs over the isomorphism classes of
amalgamation diagrams $Y\to W\leftarrow Z$ over $X$ in which the images of $Y$
and $Z$ cover~$W$ (they may meet in more than the image of~$X$).
\end{enumerate}
The \emph{theta ring} $\Theta(\mathfrak F)$ is the commutative ring generated by
symbols $[f]$, one for each embedding, subject to these relations; see
\cite[Definition~4.8 and Section~4.6]{NekSnoDistal}. Thus $k$-valued measures on
$\mathfrak F$ are the same as ring homomorphisms $\Theta(\mathfrak F)\to k$.
The universal measure sends each embedding $f$ to its class
$[f]\in\Theta(\mathfrak F)$. We write $\tau^{(n)}$ for the universal measure on the
class $\graphs_n$ of $K_n$-free graphs and $\overline\tau^{(n)}$ for the universal
measure on the class $\overline{\graphs}_n$ of their complements.

The value on an embedding plays the role of the number of extensions of a fixed embedding of its source in the homogeneous limit. For example, fix $t\in k$ and consider the measure
$\mu_t$ on finite sets for which adjoining a point to a set of size $m$ has weight
$t-m$ \cite[Example~6.6]{HarSnoOligomorphic}.
Every $k$-valued measure on finite sets is $\mu_t$ for a unique $t$, so this
family is universal and $\Theta(\mathrm{Sets})\cong\Z[t]$
\cite[Proposition~14.16]{HarSnoOligomorphic}.
To see axiom (c), start with $\{x\}\hookrightarrow\{x,y\}$, of weight $t-1$
since $y\ne x$, and adjoin $z\ne x$ to the base. If $z=y$, the resulting map is
an isomorphism of weight $1$. If $z\ne y$, adjoining $y$ to $\{x,z\}$ has weight
$t-2$. Thus $t-1=1+(t-2)$.

\subsection{Theta rings: theories versus oligomorphic groups}
Harman and Snowden attach a theta ring
$\Theta(\Gamma,\mathscr E)$ to an oligomorphic group $\Gamma$ together with a
stabilizer class $\mathscr E$ of open subgroups; when all open subgroups are
allowed they write $\Theta(\Gamma)$, and we call this the \emph{complete} theta
ring. In this paper $\Theta(\graphs_n)$ is the theta ring of the class $\graphs_n$
with induced embeddings, as defined above, and $\Theta(\graphs_n^{\mathrm{eq}})$ denotes
the theta ring of the theory of $R_n$ with its imaginary sorts
(Section~\ref{sec:imaginaries}). In the notation of~\cite{HarSnoOligomorphic} these rings are
\[
\Theta(\graphs_n)=\Theta\bigl(\operatorname{Aut}(R_n),\,\mathscr E_{\min}(R_n)\bigr),
\qquad
\Theta(\graphs_n^{\mathrm{eq}})=\Theta\bigl(\operatorname{Aut}(R_n)\bigr),
\]
where $\mathscr E_{\min}(R_n)$ is the stabilizer class generated by  the pointwise stabilizers of finite sets of
vertices \cite[\S2.6]{HarSnoOligomorphic}. The first identity is \cite[Proposition~4.9]{NekSnoDistal}. The ring $\Theta(\graphs_n^{\mathrm{eq}})$ is the complete theta
ring of the oligomorphic group $\operatorname{Aut}(R_n)$ acting on $R_n$:
by the correspondence between open subgroups and imaginary elements for
$\omega$-categorical theories~\cite{HodgesMT}, the open subgroups of
$\operatorname{Aut}(R_n)$ are the stabilizers of imaginary elements. There is
a natural homomorphism $\Theta(\graphs_n)\to\Theta(\graphs_n^{\mathrm{eq}})$; we determine
the second ring in Theorem~\ref{thm:eq} below.

\begingroup
\subsection{One-point classes and cones}\label{ss:cones}
Our graphs are finite and simple, and all embeddings are induced. We write
$K_m$ for the complete graph on $m$ vertices, $\varnothing$ for the empty
graph, $\pt=K_1$ for the one-vertex graph, $V(G)$ for the vertex set of $G$,
$N_G(v)$ for the set of neighbors of a vertex $v$, $G[S]$ for the subgraph
induced on $S\subseteq V(G)$, $G\setminus S$ for $G[V(G)\setminus S]$, $\sqcup$ for
disjoint union, and $\overline G$ for the complement of~$G$.

For a graph $G$ and $H\subseteq V(G)$, let $G\cup_H\{x\}$ be obtained from $G$
by adding a new vertex $x$ with neighborhood~$H$. The \emph{one-point class}
with \emph{base} $G$ is
\[
t[G;H]:=\bigl[\,G\to G\cup_H\{x\}\,\bigr],
\]
with the convention that $t[G;H]=0$ if $G\cup_H\{x\}$ does not belong to the
class under consideration. Figure~\ref{fig:intro-one-point} shows the embedding in~(a) and its theta-class, with $x$ starred, in~(b).
Thus $t[G;H]$ measures the set of vertices
outside a copy of $G$ in the limit graph whose neighborhood in $G$ is
exactly~$H$. Every embedding is a composite of one-point extensions, so the
one-point classes generate the theta ring.

\smallskip
\noindent\begin{minipage}{\linewidth}
\centering
\begingroup
\tikzset{
  pics/one-point base/.style={code={
    \draw[line width=.5pt] (0,0) ellipse (.72 and .29);
    \draw[line width=.4pt] (-.18,0) ellipse (.31 and .17);
    \node[inner sep=0pt] at (-.18,0) {$H$};
    \node[inner sep=0pt] at (.44,0) {$G$};}},
  pics/one-point cone/.style={code={
    \pic {one-point base};
    \draw[line width=.42pt] (-.48,.035)--(-.18,.90)--(.12,.035);}},
  point label/.style={anchor=west,inner sep=1pt}}
\newcommand{\ConicTriangle}[1]{%
  \vcenter{\hbox{\begin{tikzpicture}[x=1pt,y=1pt,line width=.65pt,line join=round]
    \ifnum#1=1\relax
      \ClassFrame{-23}{23}{-18}{39}{1}
    \else
      \ClassFrame{-23}{23}{-18}{19}{2}
    \fi
    \coordinate (u) at (0,13);
    \coordinate (v) at (-13,-10);
    \coordinate (w) at (13,-10);
    \draw (u)--(v)--(w)--cycle;
    \ifnum#1=1\relax
      \coordinate (x) at (0,31);
      \draw (x)--(u) (x)--(v) (x)--(w);
      \node[marked vertex] at (x) {};
    \fi
    \foreach \p in {u,v,w}{\node[graph vertex] at (\p) {};}
  \end{tikzpicture}}}}
\begin{tabular}{@{}c@{\hspace{1.8em}}c@{\hspace{1.8em}}c@{}}
\begin{tikzpicture}[x=1cm,y=1cm,font=\footnotesize,
  baseline={([yshift=-.5ex]current bounding box.center)}]
  \pic at (-1.23,0) {one-point base};
  \node[inner sep=0pt,font=\normalsize] at (0,0)
    {$\longhookrightarrow$};
  \begin{scope}[xshift=1.23cm]
    \pic {one-point cone};
    \node[graph vertex] at (-.18,.90) {};
    \node[point label] at (-.10,.98) {$x$};
  \end{scope}
\end{tikzpicture}
&
\(\displaystyle
 t[G;H]=\OnePointPicture{%
 \begin{tikzpicture}[x=1cm,y=1cm,font=\footnotesize,
   baseline={([yshift=-.5ex]current bounding box.center)}]
   \pic {one-point cone};
   \node[marked vertex] at (-.18,.90) {};
   \node[point label] at (.03,1.01) {$x$};
 \end{tikzpicture}}
\)
&
\(\displaystyle a_{K_3}=\ConicTriangle{1}=\ConicTriangle{2}\)\\[3pt]
{\small (a) Embedding of graphs} & {\small (b) Corresponding theta-class} &
{\small (c) Conic class of $K_3$}
\end{tabular}\par
\setlength{\captionindent}{0pt}
\setlength{\abovecaptionskip}{4pt}

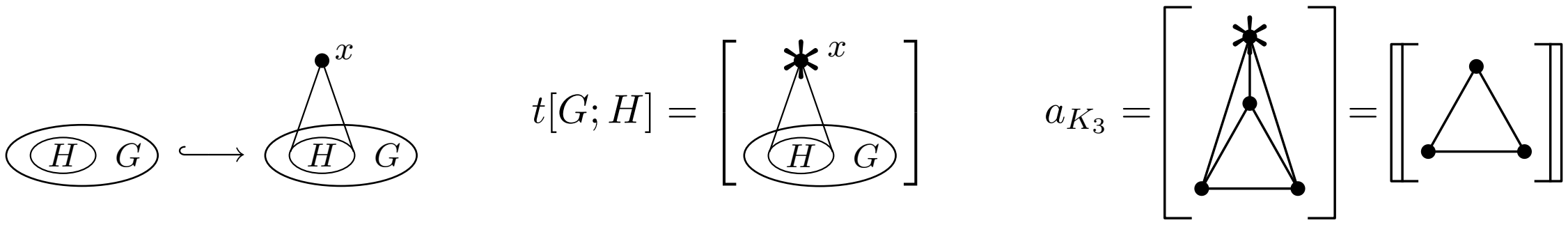
\captionof{figure}{A one-point extension. In (c), double brackets enclose the base of the cone.}
\label{fig:intro-one-point}
\endgroup
\end{minipage}\par

Two basic one-point classes are the \emph{conic class}
$a_G:=t[G;V(G)]$, which measures the set of common neighbors of $G$ (the graph
$G\cup_{V(G)}\{x\}$ is the \emph{cone} over $G$), and the
\emph{anticonic class} $b_G:=t[G;\varnothing]$. In $\Theta(\graphs_n)$ the class
$a_G$ is zero by convention unless $G$ is $K_{n-1}$-free. The class
$a_\varnothing=b_\varnothing=[\varnothing\to\pt]$ measures the whole vertex set.

The amalgamation relations express every one-point class through conic classes
(Proposition~\ref{prop:inclusion-exclusion}):
\begin{equation}\label{eq:incl-excl}
t[G;H]=\sum_{H\subseteq S\subseteq V(G)}(-1)^{|S\setminus H|}\,a_{G[S]}\;-\;\notationop{\tw}(G;H),
\end{equation}
where $\notationop{\tw}(G;H):=\#\{v\in V(G):N_G(v)=H\}$ is the number of vertices of $G$
with the same neighbors as the new vertex. For instance,
\[
[\varnothing\to\pt]=a_\varnothing=b_\varnothing,\qquad
[\pt\to K_2]=a_\pt,\qquad
[\pt\to\overline{K}_2]=b_\pt=a_\varnothing-a_\pt-1.
\]
The last identity is relation~(c) for two points over~$\varnothing$. In the
notation of Figure~\ref{fig:intro-one-point}(b) it reads
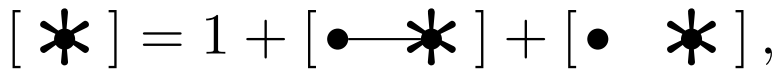
\[
\OnePointPicture{\tikz{\node[marked vertex]{};}}
=1+
\OnePointPicture{\tikz{\node[graph vertex](v) at (0,0){};
  \node[marked vertex](x) at (.62,0){};\draw[class edge] (v)--(x);}}
+\OnePointPicture{\tikz{\node[graph vertex](v) at (0,0){};
  \node[marked vertex](x) at (.62,0){};}},
\]
where the term $1$ comes from the amalgam in which the two points coincide.
By~\eqref{eq:incl-excl}, the conic classes generate $\Theta(\graphs_n)$. Moreover, the linear
relations among one-point classes that come from~(c) impose no relation among
the conic classes of $K_{n-1}$-free graphs (Corollary~\ref{Lm:Linear_basis}):
the remaining relations come from multiplicativity.
\par\endgroup

\subsection{The main theorem}\label{ss:main}
Two distinct vertices of a graph are \emph{false twins} if they have the same
open neighborhood. Such vertices are nonadjacent. Keeping one vertex from each class of
false twins gives the \emph{false-twin core} $\rho(G)$, which is well
defined up to isomorphism, and $G$ is \emph{false-twin-free} if
$\rho(G)\cong G$.

Conversely, we recover $G$ from $\rho(G)$ by inflating each vertex of the
core to an independent set and each edge to the complete bipartite graph
between the corresponding sets. This \emph{independent blowup} preserves
the clique number, since a clique meets each set in at most one vertex.
In the false-twin completion of Lemma~\mbox{\ref{linked-completion}}, we use such
blowups on both sides of a common induced subgraph before joining the two sides.

For the cores on at most five vertices that are admissible bases for $n=3,4,5$, see
Table~\ref{tab:small-conic-bases}. False-twin-free graphs are also called
point-determining~\cite{Sumner}.

\begin{definition}\label{intro:def-linked}
The \emph{reduced link} of a vertex $v$ of a graph $F$ is
$\lambda_F(v):=\rho\bigl(F[N_F(v)]\bigr)$. Two graphs $F$ and $L$ are
\emph{linked}, written $F\sim_- L$, if $\lambda_F(v)$ is isomorphic to an induced
subgraph of $L$ for some $v\in V(F)$, or $\lambda_L(w)$ is isomorphic to an
induced subgraph of $F$ for some $w\in V(L)$.
\end{definition}

Remark~\ref{isc:rem:linked} gives a topological interpretation of the linked relation.

\begin{example}\label{ex:linked}
(a) The reduced link of an isolated vertex is $\varnothing$, which embeds in
every graph. So a graph with an isolated vertex is linked to every graph, and
$F\sim_-\varnothing$ if and only if $F$ has an isolated vertex. The empty graph
has no vertices, so it is not linked to itself.

(b) Every nonempty graph is linked to itself.

(c) In a triangle-free graph every reduced link is $\varnothing$ or $\pt$.
Hence a nonempty triangle-free graph is linked to every nonempty graph.

(d) The reduced links of $K_m$ are $K_{m-1}$, and those of the triangular prism
$\Pri$ are $K_2\sqcup K_1$. Thus $K_4\sim_- \Pri$, because $\Pri$ contains a triangle,
whereas $K_5$ and $\Pri$ are not linked (the title-page figure).
\end{example}

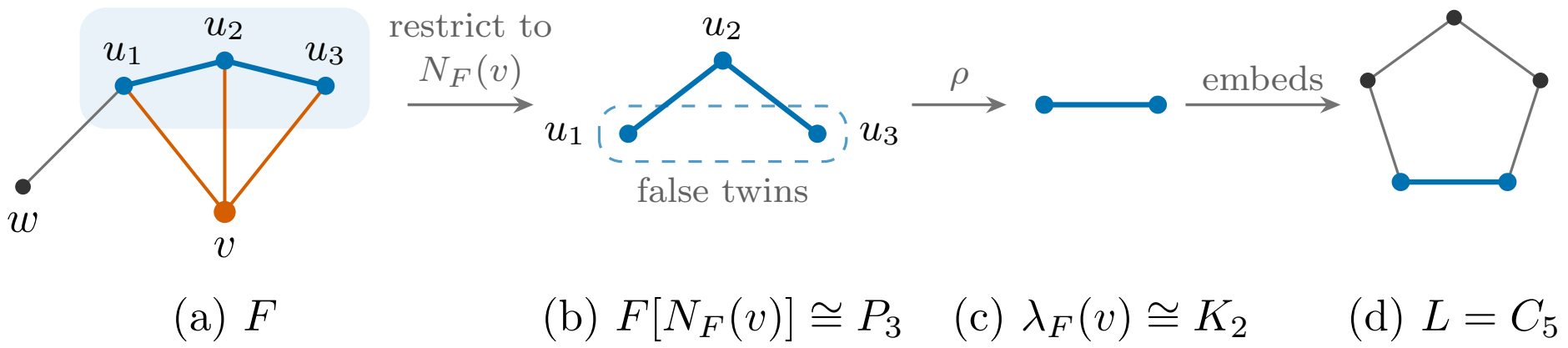
\begin{figure}[!htbp]
\centering
\begin{tikzpicture}[x=1cm,y=1cm,font=\small]
  \fill[graphblue!9,rounded corners=6pt] (-1.15,0.66) rectangle (1.15,1.62);
  \coordinate (v) at (0,0); \coordinate (u1) at (-0.8,1.0);
  \coordinate (u2) at (0,1.2); \coordinate (u3) at (0.8,1.0);
  \coordinate (w) at (-1.6,0.2);
  \draw[fig spoke] (v)--(u1) (v)--(u2) (v)--(u3);
  \draw[fig edge] (u1)--(w);
  \draw[fig link edge] (u1)--(u2)--(u3);
  \foreach \p in {u1,u2,u3}{\node[fig link vertex] at (\p){};}
  \node[fig vertex] at (w){};
  \node[fig chosen] at (v){};
  \node[below=2pt] at (v){$v$};
  \node[below=2pt] at (w){$w$};
  \node[above=1pt,font=\footnotesize] at (u1){$u_1$};
  \node[above=1pt,font=\footnotesize] at (u2){$u_2$};
  \node[above=1pt,font=\footnotesize] at (u3){$u_3$};
  \node at (0,-0.85){(a) $F$};
  \draw[fig arrow] (1.45,0.85)--node[above=2pt,fig note]{restrict to\\ $N_F(v)$}(2.45,0.85);
  \begin{scope}[shift={(3.95,0)}]
    \coordinate (u1) at (-0.75,0.62); \coordinate (u2) at (0,1.2); \coordinate (u3) at (0.75,0.62);
    \draw[graphblue!70,dashed,line width=.6pt,rounded corners=5pt] (-0.98,0.40) rectangle (0.98,0.84);
    \draw[fig link edge] (u1)--(u2)--(u3);
    \foreach \p in {u1,u2,u3}{\node[fig link vertex] at (\p){};}
    \node[anchor=east,inner sep=1pt,font=\footnotesize] at (-1.04,0.62){$u_1$};
    \node[above=1pt,font=\footnotesize] at (u2){$u_2$};
    \node[anchor=west,inner sep=1pt,font=\footnotesize] at (1.04,0.62){$u_3$};
    \node[fig note] at (0,0.18){false twins};
    \node at (0,-0.85){(b) $F[N_F(v)]\cong P_3$};
  \end{scope}
  \draw[fig arrow] (5.45,0.85)--node[above=2pt,fig note]{$\rho$}(6.2,0.85);
  \begin{scope}[shift={(6.95,0)}]
    \coordinate (p) at (-0.45,0.85); \coordinate (q) at (0.45,0.85);
    \draw[fig link edge] (p)--(q);
    \node[fig link vertex] at (p){}; \node[fig link vertex] at (q){};
    \node at (0,-0.85){(c) $\lambda_F(v)\cong K_2$};
  \end{scope}
  \draw[fig arrow] (7.62,0.85)--node[above=2pt,fig note]{embeds}(8.85,0.85);
  \begin{scope}[shift={(9.75,0.82)}]
    \foreach \i in {0,...,4}{\coordinate (c\i) at ({90+72*\i}:0.72);}
    \draw[fig edge] (c0)--(c1)--(c2)--(c3)--(c4)--cycle;
    \draw[fig link edge] (c2)--(c3);
    \foreach \i in {0,1,4}{\node[fig vertex] at (c\i){};}
    \foreach \i in {2,3}{\node[fig link vertex] at (c\i){};}
    \node at (0,-1.67){(d) $L=C_5$};
  \end{scope}
\end{tikzpicture}
\caption{Computing a reduced link. (a) A graph $F$, a vertex $v$ and its
neighborhood $\{u_1,u_2,u_3\}$. Only $u_1$ is adjacent to $w$, so $u_1$ and
$u_3$ are not false twins in $F$. (b) In the induced graph
$F[N_F(v)]\cong P_3$ they become false twins. (c) Hence
$\lambda_F(v)=\rho(P_3)\cong K_2$. (d) Since $K_2$ embeds in $C_5$, the
graphs $F$ and $C_5$ are linked.}
\label{fig:reduced-link}
\end{figure}

Figure~\ref{fig:reduced-link} computes a reduced link; two neighbors of $v$
that are not false twins in $F$ become false twins in $F[N_F(v)]$.

Let $\mathscr F_n^-$ be the set of isomorphism classes of false-twin-free
$K_{n-1}$-free graphs, including~$\varnothing$. The shift occurs because the cone over
$F$ is $K_n$-free exactly when $F$ is $K_{n-1}$-free.

\Needspace{3\baselineskip}
\begin{restatable}{theorem}{MainTheorem}\label{thm:main}
Let $n\geqslant 3$.
\begin{enumerate}
\item[(a)] For every $K_{n-1}$-free graph $G$, one has $a_G=a_{\rho(G)}$ in
$\Theta(\graphs_n)$.
\item[(b)] The conic classes induce an isomorphism
\[
\Theta(\graphs_n)\;\cong\;\frac{\Z[a_F:F\in\mathscr F_n^-]}{\langle a_Fa_L:F,L\in\mathscr F_n^-,\ F\sim_- L\rangle} .
\]
\item[(c)] For every $G\in\graphs_n$ and $H\subseteq V(G)$,
\[
t[G;H]=\sum_{H\subseteq S\subseteq V(G)}(-1)^{|S\setminus H|}\,a_{\rho(G[S])}
\;-\;\notationop{\tw}(G;H),
\]
where $a_F$ is read as $0$ if $F$ contains $K_{n-1}$.
\end{enumerate}
\end{restatable}

\begin{figure}[!htbp]
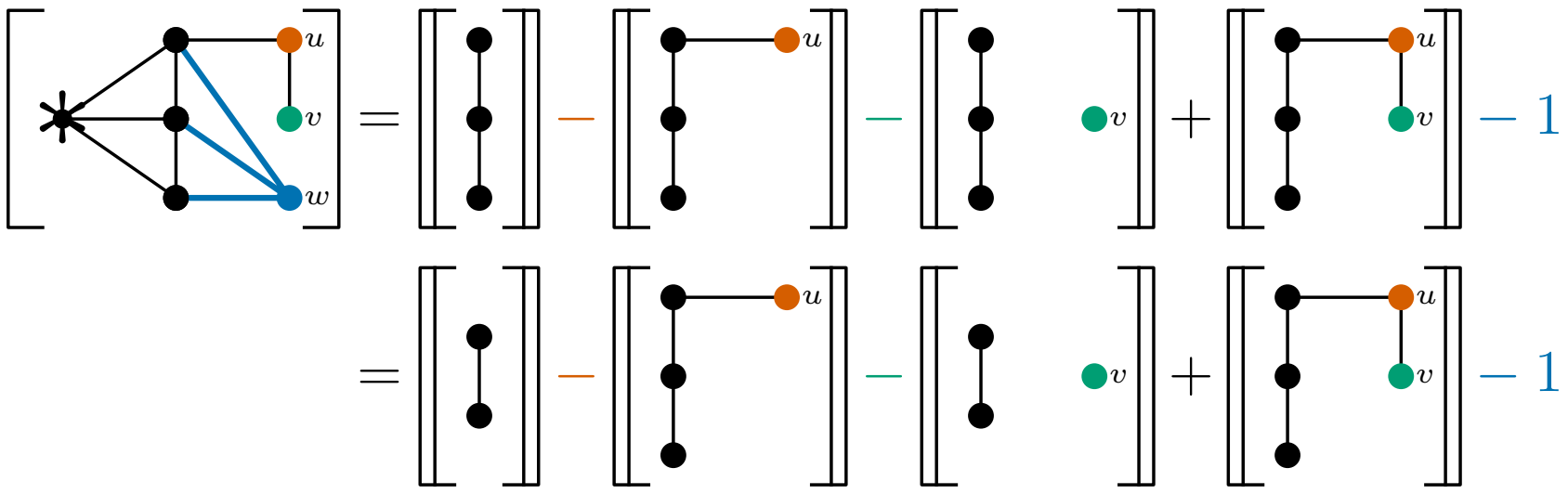

\centering
\tikzset{
  twin example vertex/.append style={twin name #1/.try},
  twin letter/.style={inner sep=0pt,label distance=0pt,text=black},
  twin name graphvermilion/.style={label={[twin letter]right:$\scriptscriptstyle u$}},
  twin name graphgreen/.style={label={[twin letter]right:$\scriptscriptstyle v$}},
  twin name twinBlue/.style={label={[twin letter]right:$\scriptscriptstyle w$}}}
\newcommand{\TwinReducedPath}{%
  \coordinate (outermid) at (23,0);
  \draw (0,8)--(0,-8);
  \foreach \y in {8,-8}{\node[twin example vertex=black] at (0,\y) {};}}
\newcommand{\TwinExpansionRow}[1]{%
  \TwinConicClass{12}{#1}
  \mathbin{\textcolor{graphvermilion}{-}} \TwinConicClass{35}{\TwinPath
    \draw (top)--(outertop);
    \node[twin example vertex=graphvermilion] at (outertop) {};}
  \mathbin{\textcolor{graphgreen}{-}} \TwinConicClass{35}{#1
    \node[twin example vertex=graphgreen] at (outermid) {};}
  + \TwinConicClass{35}{\TwinPath\TwinOuterPair{graphvermilion}{graphgreen}}
  \mathbin{\textcolor{twinBlue}{-}}\textcolor{twinBlue}{1}}
{\large\(\begin{aligned}
  \TwinMarkedClass{1}{graphvermilion}{graphgreen}
    &= \TwinExpansionRow{\TwinPath}\\[3pt]
    &= \TwinExpansionRow{\TwinReducedPath}
\end{aligned}\)}
\caption{Inclusion--exclusion in $\Theta(\graphs_4)$. The blue vertex $w$ is a false
twin of the starred vertex and its only $4$-sibling. The second row replaces
each conic base $F$ by its false-twin core $\rho(F)$.}
\label{fig:twin-expansion}
\end{figure}

Figure~\ref{fig:twin-expansion} illustrates formula~\eqref{eq:incl-excl}
and Theorem~\ref{thm:main}(c) for a marked graph in $\graphs_4$.

For $n=2$ the class $\graphs_2$ consists of finite edgeless graphs.
Its limit $R_2$ is a countably infinite set with no structure, and
$\Theta(\graphs_2)=\Z[a_\varnothing]$. Theorem~\ref{thm:main} holds verbatim
for $n=2$ as well, because $\mathscr F_2^-=\{\varnothing\}$. Since the theta ring is
universal, Theorem~\ref{thm:main} describes all measures:

\begin{restatable}{corollary}{FamiliesCorollary}\label{cor:families}
Let $n\geqslant 3$ and let $k$ be a commutative ring. The $k$-valued measures on
$\graphs_n$ correspond bijectively to the families $(z_F)_{F\in\mathscr F_n^-}$ of
elements of $k$ such that $z_Fz_L=0$ whenever $F\sim_- L$. The measure attached to
$(z_F)$ is given on one-point extensions by the formula of
Theorem~\ref{thm:main}(c), with $z$ in place of~$a$.
\end{restatable}

Grouping the subsets in part (c) by their false-twin cores gives the
coefficients $\notationchange{c_F}(G,H)$ of~\eqref{eq:tn-evaluation}. Part~\ref{part:complexes}
expresses them as Euler characteristics. For a nonempty false-twin-free graph $F$, the vertices of
$\indcopies_F(G)$ are the induced copies of $F$ in $G$. A nonempty family of
these copies spans a simplex exactly when the union of their vertex sets
induces a graph with false-twin core isomorphic to $F$. Then
$\notationchange{c_F}(G,\varnothing)=(-1)^{|V(F)|}\chi(\indcopies_F(G))$, and
Proposition~\ref{isc:prop:euler} gives a relative version for every marked
set $H$. In particular, every integer occurs
as the coefficient of $a_{K_2}$ for a finite bipartite base when $n\geqslant4$
(Corollary~\ref{isc:cor:bip}). If $U$ is the Rado graph or a Henson graph
and $F$ lies in its age, then $|\indcopies_F(U)|\simeq B\Aut(F)$
(Theorem~\ref{isc:thm:limit}).

By Example~\ref{ex:linked}, the relations of Theorem~\ref{thm:main}(b) say in particular that $a_F^2=0$ for
every $F\neq\varnothing$, that $a_\varnothing a_F=0$ exactly when $F$ has an
isolated vertex, and that no relation involves $a_\varnothing$ alone.

\begingroup
\setlength{\parskip}{1.8pt plus 1pt minus 1pt}
\Needspace{7\baselineskip}
\subsection{Structure of the ring}\label{ss:shape}
Write $s:=a_\varnothing$, and let $\mathfrak n_n\subseteq\Theta(\graphs_n)$ be the ideal
generated by the $a_F$ with $F\in\mathscr F_n^-\setminus\{\varnothing\}$.

\begin{restatable}{theorem}{StructureTheorem}\label{thm:structure}
Let $n\geqslant 3$.
\begin{enumerate}
\item[(a)] \emph{Basis.} The monomials $s^j\prod_{F\in\sigma}a_F$ form a
$\Z$-basis of $\Theta(\graphs_n)$. Here $\sigma$ runs over the finite sets of
pairwise unlinked elements of $\mathscr F_n^-\setminus\{\varnothing\}$ and $j\geqslant 0$, with
$j=0$ whenever some member of $\sigma$ has an isolated vertex. In particular
$\Theta(\graphs_n)$ is torsion-free.
\item[(b)] \emph{Reduction.} The ideal $\mathfrak n_n$ is the nilradical of
$\Theta(\graphs_n)$, and $\frac{\Theta(\graphs_n)}{\mathfrak n_n}=\Z[s]$. The inclusion
$\Z[s]\subseteq\Theta(\graphs_n)$ splits this quotient map, and the induced
projection $\operatorname{Spec}\Theta(\graphs_n)\to\mathbb A^1_{\Z}$ is a
universal homeomorphism.
\item[(c)] \emph{Finite generation.} The ring $\Theta(\graphs_3)$ is generated by
two elements. For $n\geqslant 4$ the $\Q$-algebra $\Q\otimes\Theta(\graphs_n)$ is not
finitely generated.
\end{enumerate}
\end{restatable}

Theorem~\ref{thm:structure} is proved in Section~\ref{sec:shape}.
For $n\geqslant4$ the rationalized ring is not finitely generated as a $\Q$-algebra. To our knowledge these are the first examples of this phenomenon in a finite relational language. The theta rings computed in
\cite{HarSnoOligomorphic,SnoCircle,SnoCantor,SnoPerm,HarNekSnoArboreal,CanRud}
become finitely generated after tensoring with $\Q$, and those of the distal
classes covered by \cite[Theorem~1.1]{NekSnoDistal} become finite products of
copies of~$\Q$. For finite partial orders, nine elements generate the theta ring
modulo its nilradical~\cite{SnoPartialOrders}, but finite generation of the ring
itself is open.

We next describe measures with values in a reduced ring and consider their regularity.
Sophie Kriz observed that finite graphs admit no regular
measure, by exhibiting a vanishing class~\cite{KrizPC}.

\begin{restatable}[Twin measure]{theorem}{TwinMeasureTheorem}\label{thm:twin-measure}
Let $\mathfrak F$ be a Fra\"iss\'e class of finite relational structures with free
amalgamation. For every commutative ring $k$ and $t\in k$, we define a
$k$-valued measure $\mu_t^{\mathfrak F}$ by its value on every one-point extension
$B=A\cup\{x\}$:
\[
 \mu_t^{\mathfrak F}(A\hookrightarrow B)
 =t\,\mathbf1_{\{x\text{ is isolated in }B\}}
   -\#\{a\in A:a\text{ is a twin of }x\text{ in }B\}.
\]
Here $x$ is \emph{isolated} if no relation tuple contains both $x$ and another
point. Two distinct points are \emph{twins} if no relation tuple contains both
and their transposition is an automorphism.

In particular, $\Theta(\mathfrak F)\ne0$, and it maps onto $\Z[t]$ whenever $\mathfrak F$ contains a singleton.
If a relation tuple in some member of $\mathfrak F$ contains two distinct points,
then $\mu_t^{\mathfrak F}$ is not regular for any $t$ over any nonzero $k$.
\end{restatable}

This generalizes the graph case of Corollary~\ref{cor:reduced}, where these are all the measures over a reduced ring.

An embedding of zero measure over every base obstructs quasi-regularity.

\begin{restatable}{corollary}{NonregularCorollary}\label{cor:nonregular}
Let $n\geqslant 3$. For every $G\in\graphs_n$ the class of the embedding
$G\to G\sqcup K_2$ is zero in $\Theta(\graphs_n)$. Consequently no measure on
$\graphs_n$, with values in a nonzero ring, is regular or quasi-regular in the
sense of~\cite{HarSnoOligomorphic}; the same is true of the measures on $\graphs_n^{\mathrm{eq}}$, that
is, of the ring homomorphisms out of $\Theta(\graphs_n^{\mathrm{eq}})$.
\end{restatable}

Corollary~\ref{cor:nonregular} is proved in Section~\ref{sec:nonregular}.

Thus the Henson graphs fall outside the quasi-regularity hypothesis in the tensor-category construction of \cite[\S13.2]{HarSnoOligomorphic}.

Passing to imaginary sorts changes the ring only by denominators.

\begin{restatable}{theorem}{EqTheorem}\label{thm:eq}
For every $n\geqslant 2$, the natural map
$\Theta(\graphs_n)\to\Theta(\graphs_n^{\mathrm{eq}})$ identifies $\Theta(\graphs_n^{\mathrm{eq}})$
with the binomial closure of $\Theta(\graphs_n)$: the smallest subring of
$\Q\otimes\Theta(\graphs_n)$ that contains $\Theta(\graphs_n)$ and is stable under
$x\mapsto\binom{x}{m}$ for all $m\geqslant 0$. For $n\geqslant 3$,
\[
\Theta(\graphs_n^{\mathrm{eq}})=\Z\langle s\rangle\oplus(\Q\otimes\mathfrak n_n)
\;\subseteq\;\Q\otimes\Theta(\graphs_n),
\]
where $\Z\langle s\rangle\subseteq\Q[s]$ is the ring of integer-valued
polynomials.
\end{restatable}
\par\endgroup

In particular $\Q\otimes\Theta(\graphs_n^{\mathrm{eq}})=\Q\otimes\Theta(\graphs_n)$, so
this $\Q$-algebra is finitely generated exactly when $n\leqslant 3$, as in
Theorem~\ref{thm:structure}(c). The ring $\Theta(\graphs_n^{\mathrm{eq}})$ itself is
not finitely generated for any $n$, because its reduced quotient $\Z\langle s\rangle$,
which is the ring $\Theta(\graphs_2^{\mathrm{eq}})=\Theta(S_{\infty})=\Theta(\mathrm{Sets}^{\mathrm{eq}})$ of an infinite
set, is not.
Theorem~\ref{thm:eq} is proved in Section~\ref{sec:imaginaries}.

\subsection{Small values of \texorpdfstring{$n$}{n}}\label{ss:small}
Table~\ref{tab:n} records the two changes in the nilradical, at $n=4$ and at $n=5$.
A distinction between $n=3$ and $n\geqslant4$ also occurs in the work of Petrov and
Vershik: a topologically universal triangle-free graph on the real line can
be shift-invariant, whereas this is impossible for $K_n$-free universal graphs
when $n\geqslant4$ \cite[Theorem~5]{PetrovVershik}. It would be interesting to have
a graph-theoretic explanation of the second threshold.

\subsubsection{The triangle-free case}
The only false-twin-free edgeless graphs are
$\varnothing$ and $\pt$, so $\Theta(\graphs_3)$ has two generators,
$s=a_\varnothing$ and $p:=a_\pt$.

\begin{restatable}{theorem}{TriangleFreeTheorem}\label{thm:n3}
One has $\Theta(\graphs_3)\cong\frac{\Z[s,p]}{(p^2,\,sp)}$. For a triangle-free graph $G$
and an independent set $H\subseteq V(G)$,
\[
t^{(3)}[G;H]=(s-p)\,\delta_{H,\varnothing}\;+\;I_{G\setminus N_G[H]}(-1)\,p\;-\;\notationop{\tw}(G;H),
\]
where $N_G[H]$ is the set of vertices that lie in $H$ or are adjacent to a
vertex of $H$, and $I_G(z)=\sum_{X} z^{|X|}$, summed over the independent sets
$X$ of $G$ (the empty set included), is the independence
polynomial~\cite{GutHarIndependence}.
\end{restatable}

For example $t^{(3)}[\pt;\varnothing]=s-p-1$, since $I_\pt(-1)=0$ and the twin
count is~$1$. If $H$ is not independent, the extension contains a triangle and
$t^{(3)}[G;H]=0$. Theorem~\ref{thm:n3} was announced in~\cite[\S4.2]{NeTh} and is proved in Section~\ref{sec:triangle-free}.

\subsubsection{\texorpdfstring{The case $n=4$}{The case n=4}}
Conic bases are now triangle-free. Let
$\mathscr T:=\mathscr F_4^-\setminus\{\varnothing\}$ be the set of nonempty false-twin-free
triangle-free graphs; it is infinite. By
Example~\ref{ex:linked}(c) any two graphs in $\mathscr T$ are linked, and by
Example~\ref{ex:linked}(a) a graph in $\mathscr T$ is linked to $\varnothing$
exactly when it has an isolated vertex. Hence (Theorem~\ref{thm:theta-four})
\[
\Theta(\graphs_4)\;\cong\;\frac{\Z[s,a_F:F\in\mathscr T]}
 {\langle a_Fa_L:F,L\in\mathscr T\rangle+
  \langle s a_F:F\in\mathscr T,\ F\text{ has an isolated vertex}\rangle}.
\]
This is the largest value of $n$ for which all products of two generators with
nonempty bases vanish.

\subsubsection{\texorpdfstring{The case $n\geqslant5$}{The case n ≥ 5}}
Let $\mathrm{Ico}$ be the icosahedral graph, and let
$\mathrm{Bd}$ be the graph whose vertices are the squares of a $3\times 5$
board, two squares being adjacent when they differ in both row and column
(Figure~\ref{fig:five-bases}). Both
graphs are $K_4$-free and false-twin-free, and therefore admissible conic bases for $n\geqslant5$. Every reduced link of $\mathrm{Ico}$
is the pentagon $C_5$, and every reduced link of $\mathrm{Bd}$ is the cube,
that is, $K_{4,4}$ minus a perfect matching (Figure~\ref{fig:five-links}). The pentagon is not an induced
subgraph of $\mathrm{Bd}$, and the cube is not an induced subgraph
of~$\mathrm{Ico}$. So the two graphs are not linked, and
$a_{\mathrm{Ico}}\,a_{\mathrm{Bd}}\neq 0$ in $\Theta(\graphs_n)$ for every
$n\geqslant 5$ (Propositions~\ref{prop:five-unlinked} and~\ref{prop:conic-ideal-square}).
Generally, finite quotients of hyperbolic triangulations provide $K_4$-free graphs all of
whose links are long cycles, and with them pairwise unlinked families of any
size; hence $\mathfrak n_n^r\neq 0$ for all~$r$ (Proposition~\ref{prop:spec-extension}).
Section~\ref{sec:shape} describes the spectrum, the local rings and the fibers of
$\Theta(\graphs_n)$ over $\Z[s]$; for $n\geqslant 4$ these local rings and fibers are
not Noetherian (Theorem~\ref{thm:spec-threshold}).

\begingroup
\setlength{\intextsep}{4pt}
\begin{table}[H]
\setlength{\belowcaptionskip}{0pt}
\centering\small
\renewcommand{\arraystretch}{1.22}
\begin{tabular}{@{}c@{\quad}>{\raggedright\arraybackslash}p{.18\linewidth}@{\quad}>{\raggedright\arraybackslash}p{.34\linewidth}@{\quad}>{\raggedright\arraybackslash}p{.24\linewidth}@{}}
\toprule
$n$ & Generators & Quadratic relations & Nilradical $\mathfrak n_n$\\
\midrule
$2$ & $s$ & none & zero\\
$3$ & $s,p$ & $p^2=sp=0$ & $\Z p$, supported at $s=0$\\
$4$ & $s$, $a_F$ for $F\in\mathscr T$ & $a_Fa_L=0$ for $F,L\in\mathscr T$.
Also $s a_F=0$ exactly when $F$ has an isolated vertex. &
square zero, nonzero in every fiber\\
$\geqslant5$ & $a_F$ for $F\in\mathscr F_n^-$ &
$a_Fa_L=0$ exactly when $F\sim_- L$ &
all powers nonzero in every fiber\\
\bottomrule
\end{tabular}\par
\caption{Comparison of the theta rings $\Theta(\graphs_n)$ for $n=2,3,4$ and $n\geqslant5$.}\label{tab:n}
\end{table}
\endgroup

\subsection{Complements of Henson graphs}\label{ss:all}
Write $\overline{\graphs}_n$ for the class of finite graphs with no independent
set of size $n$. Its homogeneous limit is the complement of $R_n$.
Complementation $G\mapsto\overline G$ interchanges $\graphs_n$ and $\overline{\graphs}_n$ and
preserves embeddings; for the theories it is a definitional equivalence. It
induces a ring isomorphism $\Theta(\graphs_n)\cong\Theta(\overline{\graphs}_n)$ that sends $a_F$
to $b_{\overline F}$ and turns false twins into \emph{true twins}, that is,
vertices with the same closed neighborhood.

\begin{restatable}{theorem}{ComplementTheorem}\label{thm:complement}
Let $n\geqslant 3$. The anticonic classes induce an isomorphism
\[
\Theta(\overline{\graphs}_n)\;\cong\;\frac{\Z[b_F:F\in\mathscr F_n^+]}{\langle b_Fb_L:F,L\in\mathscr F_n^+,\ F\sim_+L\rangle} ,
\]
where $\mathscr F_n^+$ is the set of isomorphism classes of true-twin-free graphs
with no independent set of size $n-1$, and $F\sim_+L$ means
$\overline F\sim_-\overline L$.
\end{restatable}

All results of Sections~\ref{ss:main}--\ref{ss:small} have counterparts for
$\overline{\graphs}_n$, with anticonic classes in the role of conic classes and true twins in
the role of false twins. Theorem~\ref{thm:complement} is proved in
Section~\ref{sec:complements} by applying complementation to Theorem~\ref{thm:main}.
Lemma~\ref{lem:complementation} and its proof give the counterparts in general.

\subsection{The Rado graph}\label{ss:rado}
Now let $n$ vary. Whether two graphs are linked does not depend on $n$, and a
false-twin-free graph $F$ belongs to $\mathscr F_n^-$ as soon as $n$ exceeds its
clique number by at least two. The natural tautological map on conic elements
induces an injection $\Theta(\graphs_n)\hookrightarrow\Theta(\graphs_{n+1})$.
We define the \emph{Henson theta ring} as
\[
\mathcal H:=\varinjlim_{n\geqslant 3}\Theta(\graphs_n)\;\cong\;
\frac{\Z[\alpha_F:F\in\mathscr F^-]}{\langle\alpha_F\alpha_L:F,L\in\mathscr F^-,\ F\sim_- L\rangle},
\]
where $\mathscr F^-=\bigcup_{n\geqslant3}\mathscr F_n^-$ consists of the
isomorphism classes of finite false-twin-free graphs. The \emph{complement-Henson ring}
$\overline{\mathcal H}:=\varinjlim_{n\geqslant3}\Theta(\overline{\graphs}_n)$
has generators $\beta_F$ indexed by the isomorphism classes of finite true-twin-free graphs.
For a fixed one-point extension of $G$, the expansions in the conic and anticonic bases both stabilize for
$n>|V(G)|+1$. Applying this observation to each finite amalgamation gives
the following measures (Section~\ref{sec:stable-rings}).

\begin{restatable}{theorem}{AllGraphsTheorem}\label{thm:allgraphs}
There are measures $\tau$ and $\overline\tau$ on the class $\graphs$
of all finite graphs, with values in $\mathcal H$ and $\overline{\mathcal H}$ respectively, such that
\[
\tau\bigl(t[G;H]\bigr)=\sum_{H\subseteq S\subseteq V(G)}
(-1)^{|S\setminus H|}\,\alpha_{\rho(G[S])}\;-\;\notationop{\tw}(G;H),
\]
and $\overline\tau$ is obtained from $\tau$ by complementation.
The ring homomorphisms $\Theta(\graphs)\to\mathcal H$ and $\Theta(\graphs)\to\overline{\mathcal H}$ are
surjective, and neither is injective. Consequently $\Theta(\graphs)$ has infinite
rank, and $\Q\otimes\Theta(\graphs)$ is not a finitely generated $\Q$-algebra.
\end{restatable}

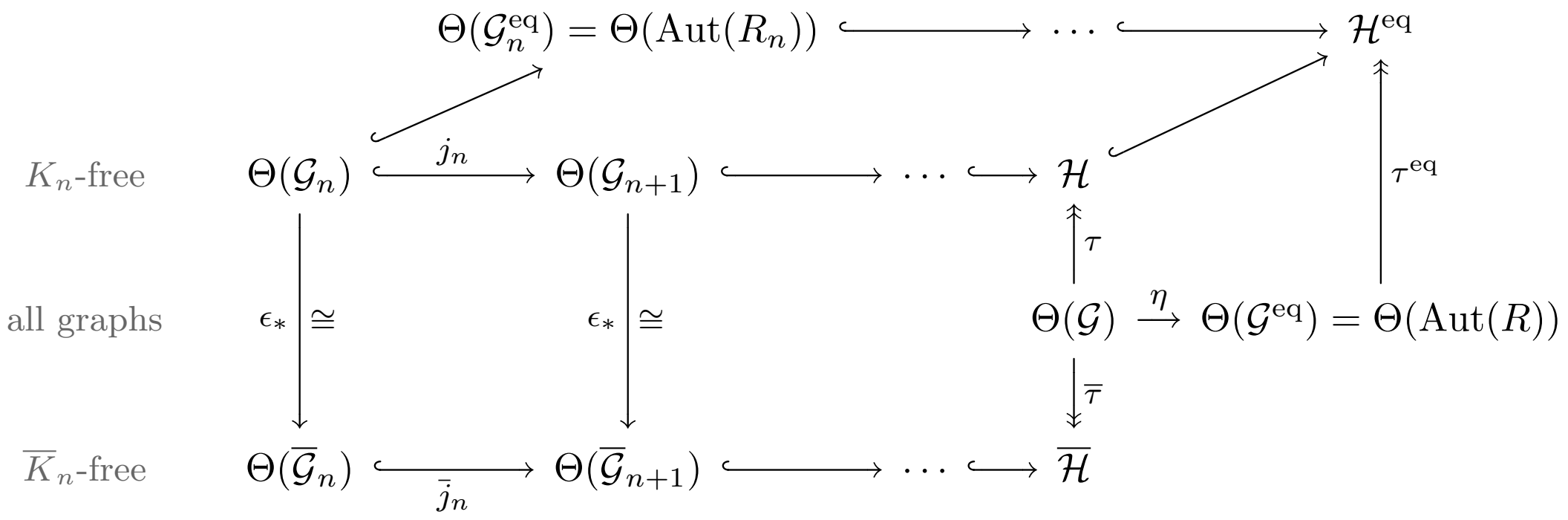
\begin{figure}[!htbp]
\centering
\begin{tikzcd}[column sep=1.05em,row sep=1.7em,cells={font=\small}]
& & \Theta(\graphs_n^{\mathrm{eq}})=\Theta(\Aut(R_n)) \arrow[rr,hook]
& & \cdots \arrow[r,hook] & \mathcal H^{\mathrm{eq}} \\
\text{\footnotesize\color{black!60}$K_n$-free} &
\Theta(\graphs_n) \arrow[ur,hook] \arrow[r,hook,"{j_n}"] \arrow[dd,"\epsilon_*"',"\cong"] &
\Theta(\graphs_{n+1}) \arrow[r,hook] \arrow[dd,"\epsilon_*"',"\cong"] &
\cdots \arrow[r,hook] & \mathcal H \arrow[ur,hook] & \\
\text{\footnotesize\color{black!60}all graphs} & & & &
\Theta(\graphs) \arrow[u,two heads,"\tau"'] \arrow[d,two heads,"\overline\tau"]
\arrow[r,"{\eta}"] &
\Theta(\graphs^{\mathrm{eq}})=\Theta(\Aut(R))
  \arrow[uu,two heads,"\tau^{\mathrm{eq}}"'] \\
\text{\footnotesize\color{black!60}$\overline{K}_n$-free} &
\Theta(\overline{\graphs}_n) \arrow[r,hook,"{\bar j_n}"'] &
\Theta(\overline{\graphs}_{n+1}) \arrow[r,hook] &
\cdots \arrow[r,hook] & \overline{\mathcal H} &
\end{tikzcd}
\caption{In the $K_n$-free row, each stage inclusion sends
every admissible reduced conic generator $a_F$ to the generator with the same
base at the next stage. In the complementary row, the same rule applies to
the anticonic generators $b_F$. The $K_n$-free and
$\overline{K}_n$-free rows have unions $\mathcal H$, the Henson theta ring,
and $\overline{\mathcal H}$, the complement-Henson ring, respectively.
The stage inclusions $j_n$ and $\bar j_n$ commute with
complementation $\epsilon_*$ (Lemma~\ref{lem:complementation}).
The top row has union $\mathcal H^{\mathrm{eq}}:=
\varinjlim_{n\geqslant3}\Theta(\graphs_n^{\mathrm{eq}})$, the binomial closure
of $\mathcal H$ (Theorem~\ref{thm:eq}). The stable measures $\tau$ and
$\overline\tau$ are those of Theorem~\ref{thm:allgraphs}. The
comparison map $\eta$ from
$\Theta(\graphs)$ to $\Theta(\graphs^{\mathrm{eq}})$ becomes an isomorphism
over $\Q$ (Corollary~\ref{cor:rado-complete}).
The stable measure $\tau$ extends to a surjection
$\tau^{\mathrm{eq}}\colon\Theta(\Aut(R))\twoheadrightarrow\mathcal H^{\mathrm{eq}}$
(Section~\ref{sec:complete-rado-ring}).
The two paths from $\Theta(\graphs)$ to $\mathcal H^{\mathrm{eq}}$
therefore agree.}
\label{fig:rings}
\end{figure}

For example $a_{\pt}^2$ lies in the kernel of $\tau$, but its image
under $\overline\tau$ specializes to $1$ when all $\beta_F$ are set
to zero. The complete theta ring of $\operatorname{Aut}(R)$ is nonzero,
and its rationalization is infinitely generated (Section~\ref{sec:complete-rado-ring}).
This answers the question in \cite[\S1.9]{HarSnoOligomorphic}.
Figure~\ref{fig:rings} shows the main rings of the paper and the maps between them.

To state the result of \cite[Theorem~1.1]{GraphsII}, define two ideals of $\Theta(\graphs)$ by
\[
 \mathscr{P}=\bigl\langle a_G-a_{\rho(G)}:G\in\graphs\bigr\rangle,
 \qquad
 \overline{\mathscr{P}}=\bigl\langle b_G-b_{\overline{\rho}(G)}:G\in\graphs\bigr\rangle.
\]
Put $B=\frac{\Theta(\graphs)}{\mathscr{P}+\overline{\mathscr{P}}}$.

\begin{introtheta}
One has $\mathscr{P}\overline{\mathscr{P}}=\mathscr{P}\cap \overline{\mathscr{P}}=0$. The quotient maps induce a canonical
isomorphism
\[
 \Theta(\graphs)\xrightarrow{\ \sim\ }
 \frac{\Theta(\graphs)}{\mathscr{P}}\times_B\frac{\Theta(\graphs)}{\overline{\mathscr{P}}},
 \qquad x\longmapsto(x\bmod \mathscr{P},x\bmod \overline{\mathscr{P}}).
\]
The common quotient is $B\cong D_0\times D_0$, where
\[
 D_0=\frac{\Z[s,d]}{\bigl((s-d)(d-1)\bigr)},\qquad
 s=a_\varnothing,\quad d=1+b_\pt.
\]
\end{introtheta}
The two projections from $B$ to $D_0$ are given by the
normalized component measure $m_0$ and its complementary model
\mbox{\cite{GraphsII}}. They agree on $s$ and $d$.
On the five-cycle the two values of $b_{C_5}$ are $d$ and $d-1$,
respectively, so $b_{C_5}-b_{\pt}$ corresponds to $(1,0)$.

The stable measures $\tau$ and $\overline\tau$ induce surjections with nonzero kernels
\[
 \frac{\Theta(\graphs)}{\mathscr{P}}\twoheadrightarrow\mathcal H,\qquad
 \frac{\Theta(\graphs)}{\overline{\mathscr{P}}}\twoheadrightarrow\overline{\mathcal H} .
\]
The class of $a_{\pt}^2$ in $\Theta(\graphs)/\mathscr P$
maps to $s^2\ne0$ in $\Z[s]$ under the specialization in
\mbox{Section~\ref{sec:stable-measures}}. Its image under $\tau$ is
$\alpha_{\pt}^2=0$.
By complementation, the class of $b_{\pt}^2$ gives a nonzero element
of the kernel of the second surjection.

\subsection{Strategy of the Proof}\label{ss:proof}
Theorem~\ref{thm:main} is proved in Part~\ref{part:proof}. We outline the four
steps here. Figure~\ref{fig:proof-structure} shows how they fit together.

\emph{Step 0. The adjacent quadratic relations.}
Inclusion--exclusion solves the linear relations on the conic generators
(Corollary~\ref{Lm:Linear_basis}). By Lemma~\ref{lm:basis-quadratic-n}
it remains to compare the two orders of adjoining adjacent vertices $x,y$.
Write $A,B$ for their respective neighborhoods in $G$, and put
$G_x=G\cup_A\{x\}$ and $G_y=G\cup_B\{y\}$. The relation is
\begin{equation}\label{eq:comp}
 t[G;A]\,t[G_x;B\cup\{x\}]=t[G;B]\,t[G_y;A\cup\{y\}].
\end{equation}
The remaining steps derive the presentation of $\Theta(\graphs_n)$ from these quadratic relations.

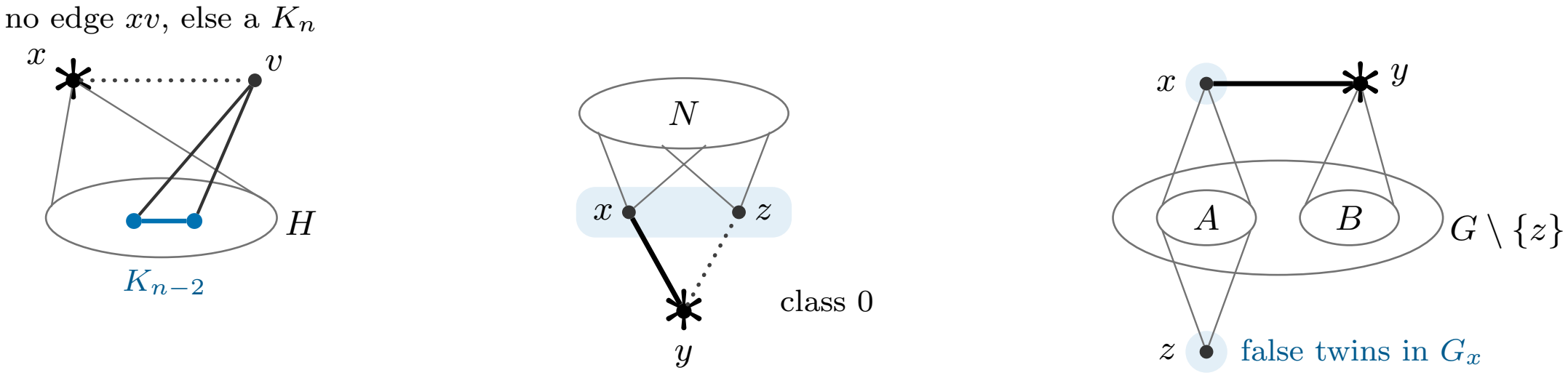
\begin{figure}[!htbp]
\centering
\begin{tikzpicture}[x=1cm,y=1cm,
  oval/.style={draw=black!55,line width=.5pt},
  cone/.style={draw=black!55,line width=.45pt},
  sep/.style={draw=black,line width=1.3pt},
  non/.style={graph nonedge,draw=black!75,line width=1.05pt},
  twins/.style={fill=graphblue!11,rounded corners=5pt},
  lab/.style={font=\footnotesize,inner sep=1pt},
  small/.style={font=\scriptsize,inner sep=1pt,align=center},
  ptitle/.style={font=\small,inner sep=1pt}]
  \begin{scope}
    \draw[oval] (0,0) ellipse (1.05 and .36);
    \node[lab,anchor=west] at (1.08,-.05) {$H$};
    \node[fig link vertex] (h1) at (-.25,-.03) {};
    \node[fig link vertex] (h2) at (.3,-.03) {};
    \draw[fig link edge] (h1)--(h2);
    \node[small,text=graphblue!80!black] at (.03,-.6) {$K_{n-2}$};
    \node[marked vertex] (x) at (-.8,1.25) {};
    \node[lab,anchor=south east] at (-1.0,1.36) {$x$};
    \draw[cone] (x)--(-1.0,.1) (x)--(.95,.15);
    \node[fig vertex] (v) at (.85,1.25) {};
    \node[lab,anchor=south west] at (.9,1.3) {$v$};
    \draw[draw=black!80,line width=.8pt] (v)--(h1) (v)--(h2);
    \draw[non] (x)--(v);
    \node[small] at (0,1.8) {no edge $xv$, else a $K_n$};
    \node[ptitle] at (0,-1.85) {(a) an $n$-sibling};
  \end{scope}
  \begin{scope}[xshift=4.75cm]
    \draw[oval] (0,.95) ellipse (.95 and .32);
    \node[lab] at (0,.95) {$N$};
    \fill[twins] (-.98,-.18) rectangle (.98,.28);
    \node[fig vertex] (y) at (-.5,.05) {};
    \node[fig vertex] (z) at (.5,.05) {};
    \node[lab,anchor=east] at (-.6,.05) {$x$};
    \node[lab,anchor=west] at (.6,.05) {$z$};
    \draw[cone] (y)--(-.78,.78) (y)--(.2,.66) (z)--(-.2,.66) (z)--(.78,.78);
    \node[marked vertex] (x) at (0,-.85) {};
    \node[lab,anchor=north] at (0,-1.12) {$y$};
    \draw[sep] (x)--(y);
    \draw[non] (x)--(z);
    \node[small] at (1.3,-.75) {class $0$};
    \node[ptitle] at (0,-1.85) {(b) $y$ splits two false twins};
  \end{scope}
  \begin{scope}[xshift=10.15cm]
    \draw[oval] (0,0) ellipse (1.5 and .52);
    \node[lab,anchor=west] at (1.52,-.12) {$G\setminus\{z\}$};
    \draw[oval] (-.65,0) ellipse (.45 and .25); \node[lab] at (-.65,0) {$A$};
    \draw[oval] (.65,0) ellipse (.45 and .25); \node[lab] at (.65,0) {$B$};
    \fill[graphblue!11] (-.65,1.22) circle (.19) (-.65,-1.22) circle (.19);
    \node[fig vertex] (x) at (-.65,1.22) {};
    \node[fig vertex] (z) at (-.65,-1.22) {};
    \node[lab,anchor=east] at (-.88,1.22) {$x$};
    \node[lab,anchor=east] at (-.88,-1.22) {$z$};
    \draw[cone] (x)--(-1.05,.12) (x)--(-.25,.12) (z)--(-1.05,-.12) (z)--(-.25,-.12);
    \node[marked vertex] (y) at (.75,1.22) {};
    \node[lab,anchor=west] at (.98,1.3) {$y$};
    \draw[cone] (y)--(.25,.12) (y)--(1.05,.12);
    \draw[sep] (y)--(x);
    \node[small,text=graphblue!80!black,anchor=west] at (-.38,-1.22) {false twins in $G_x$};
    \node[ptitle] at (0,-1.85) {(c) twin splitting};
  \end{scope}
\end{tikzpicture}
\caption{Local pictures behind Steps~1 and~2. Starred vertices are new, two
thin gray lines from a vertex to an oval mean adjacency to every vertex of the
oval, other solid lines are edges, and dotted lines are nonedges. (a) If
$v\notin H$ is adjacent to a clique $K_{n-2}$ in $H$ (here $n=4$), a vertex
adjacent to all of $H$ cannot be adjacent to $v$, so deleting $v$ from the
base changes $t[G;H]$ only by a constant (Lemma~\ref{lm:n-siblings}). (b) The
new vertex $y$ is adjacent to exactly one of the false twins $x,z$, so the
one-point class vanishes (Proposition~\ref{prop:01-false-twin-pairs}). (c) If
$A=N_G(z)$ and $z\notin B$ ($A$ and $B$ may overlap), then $x$ and $z$ are
false twins in $G_x$, and adjoining $y$ to $G_x$ is an instance of~(b). So
$t[G_x;B\cup\{x\}]=0$, and~\eqref{eq:comp} gives
$t[G;B]\,t[G_y;A\cup\{y\}]=0$ (proof of Lemma~\ref{linked-twin-splitting}).}
\label{fig:local-steps}
\end{figure}

\emph{Step 1. False twins.}
If $v$ shares a clique of $n-2$ neighbors with a new vertex $x$, the
edge $vx$ is forbidden (Figure~\ref{fig:local-steps}(a)). Lemma~\ref{lm:n-siblings} uses this observation
to delete $v$ from the base at the cost of a constant. Comparing adjacent
quadratic relations before and after duplicating a vertex in the base gives
Proposition~\ref{prop:01-false-twin-pairs}: a one-point class vanishes if
the new vertex is adjacent to exactly one of two false twins
(Figure~\ref{fig:local-steps}(b)). Consequently
$a_G=a_{\rho(G)}$ for every admissible conic base $G$
(Corollary~\ref{linked-twin-reduction}).

\emph{Step 2. Linked products.}
Suppose $A=N_G(z)$ and $z\notin B$. Then $x$ and $z$ are false twins
in $G_x$, and $y$ is adjacent to $x$ alone among them. Thus
$t[G_x;B\cup\{x\}]=0$ by Step~1, so the left-hand side of~\eqref{eq:comp}
vanishes, and hence so does the right-hand side. The same holds with the twin
counts $\notationop{\tw}$ removed from both factors; this is the twin-splitting relation
of Lemma~\ref{linked-twin-splitting} (Figure~\ref{fig:local-steps}(c)).

The case $n=3$ follows from a single calculation with the five-vertex path $P_5$,
which gives both $sp=0$ and $p^2=0$ (Figure~\ref{fig:path-independent} and
Section~\ref{sec:path-three}). For general $n$, we prove $a_Fa_L=0$ by descending induction on the height
of the linked pair $F,L$. Its height is the maximum, over all witnesses for
the pair, of the sum of three clique numbers (Section~\ref{sec:height-matrix}).

Curiously, we use false-twin reduction in reverse: since removing false twins
preserves a conic class, we can add false twins without changing the product.
The \emph{false-twin completion} of Lemma~\ref{linked-completion} adds such
copies on each side and joins the two sides using point--line incidence in
a finite biaffine plane, a classical construction in extremal graph theory.

We then attach a five-vertex path and apply twin splitting at its middle
vertex. The resulting relation expresses $a_Fa_L$ as a linear combination
of linked products of strictly greater height, all of which vanish by the
induction hypothesis (Theorem~\ref{linked-vanishing}).

\emph{Step 3. Construction of the universal measure.}
Give each conic generator its value in the proposed quotient and define
the remaining one-point values by inclusion--exclusion. In the adjacent
quadratic relation the constant and linear terms cancel by false-twin
invariance. In each remaining product a vertex of one base has its reduced
link embedded in the other base. These products vanish in the proposed
quotient, and the resulting measure gives the inverse to the presentation
map (Proposition~\ref{prop:linked-survival}). Section~\ref{sec:linked-survival}
first works out the two title-page pairs. An unlinked mixed term such
as the clique--prism term occurs on neither side of the adjacent relation
(Proposition~\ref{prop:clique-prism}), whereas a linked mixed term can
occur on just one side.

\subsection{Organization of the paper}\label{ss:outline}
Section~\ref{sec:onepoints} collects the preliminaries used throughout:
one-point classes, the inclusion--exclusion formula, the coefficients
$\notationchange{c_F}$ and $\notationchange{\overline{c}_F}$, the reduction of the defining relations to linear and adjacent
quadratic relations, and complementation.

Part~\ref{part:rings} derives the consequences of
Theorem~\ref{thm:main}, and its sections correspond to
Sections~\ref{ss:main}--\ref{ss:rado}. Section~\ref{sec:ring-statements}
restates the main theorem and treats its first consequences and the
complementary classes. Section~\ref{sec:shape} describes the additive
structure, the reduced measures and the spectrum. Section~\ref{sec:small-n}
treats small values of~$n$ and the powers of the nilradical.
Section~\ref{sec:consequences} treats regularity and imaginary sorts, and
Section~\ref{sec:stable-rings} passes to the class of all graphs and the
Rado graph.

Theorem~\ref{thm:main} is proved in Part~\ref{part:proof} following the steps of
Section~\ref{ss:proof}. Section~\ref{sec:proof-outline} gives the plan, and
Sections~\ref{sec:main-proofs}, \ref{sec:zero-products}
and~\ref{sec:linked-survival} carry out Steps~1, 2 and~3.
Section~\ref{sec:linked-survival} begins with a warm-up measure in which
$a_{K_5}a_{\Pri}$ survives, and with a linked pair for which the warm-up
argument fails.

Part~\ref{part:complexes} interprets the conic coefficients of the universal
measure as Euler characteristics using complexes of induced subgraphs
(Section~\ref{sec:induced-complexes}). Section~\ref{sec:hom-complexes}
compares these complexes with graph homomorphism complexes and shows that
every finite simplicial complex with a vertex is homotopy equivalent to the
complex of induced copies of $K_2$ in some finite bipartite graph.

\subsection{Evolution of the Proof}\label{ss:history}
The second author announced the triangle-free case in his thesis. Around the
same time, the construction of twin measures on free amalgamation classes
(Theorem~\ref{thm:twin-measure}) took shape. Both developments are described
in~\cite[Chapter~4]{NeTh}. The original proof of the triangle-free case,
an elaborate direct computation with the quadratic relations, was not published.
Then came the proof of $T$-vanishing (Lemma~\ref{lm:T-zero}), the crucial
part of Step~1, in the first author's Honors thesis~\cite{BSThesis}.

We next found the presentation for $n=4$. The pair $K_5$, $\Pri$ in the
title-page figure gave us our first example of a nonzero product of two
conic classes with nonempty bases. For $n\geqslant5$ we checked the
products repeatedly in Python. A remark of Petrov and Vershik on shift
invariance~\cite[Theorem~5]{PetrovVershik} convinced us that the pattern of
vanishing and surviving products could be this complicated for large $n$.

Further Python experiments suggested the descending induction on the height
of a linked pair. We later found a simpler description of the graph needed
for the induction step in~\cite{AABL}, where it appears as the incidence
graph of a biaffine plane. Over prime fields this construction goes back to E.~Klein,
as Erd\H{o}s records in~\cite[\S2]{Erd38}.

Both authors acknowledge using AI systems to help write the Python code for
the experiments, review the manuscript, and conduct a deep literature
search.

\subsection*{Acknowledgements}

Both authors thank the University of California, Berkeley, for its
hospitality during the initial stages of this work. The second author
thanks Andrew Snowden.

\section{Preliminaries on one-point classes}\label{sec:onepoints}

In this section we collect the basic facts about one-point classes and their immediate consequences.
The inclusion--exclusion formula~\eqref{eq:incl-excl} is proved in
Section~\ref{sec:twins}, and Section~\ref{sec:twin-cores} introduces
the coefficients $\notationchange{c_F}$ and $\notationchange{\overline{c}_F}$. Sections~\ref{sec:weak-measures}
and~\ref{sec:quadratic} reduce the defining relations of the theta ring to
the linear relations, which we solve, and the adjacent quadratic relations.
Section~\ref{sec:complementation} explains the complemented case.

\subsection{Graph classes and their theories}

We keep the notation of Section~\ref{ss:cones}. All finite graphs
considered below are simple and loopless, and all embeddings are induced
graph embeddings. Write $\omega(G)$ for the clique number of $G$, with
$\omega(\varnothing)=0$. The clique number of a vertex subset means that of
its induced graph.

The Fra\"iss\'e limit of $\graphs$ is the Rado graph $R$
\cite{RadoUniversal}. For $n\geqslant3$, the limit of $\graphs_n$ is the
countable universal homogeneous $K_n$-free graph $R_n$ constructed
by Henson \cite{HensonGraphs}, {often called the} \emph{{Henson graph}}{.}
For the more general existence problem for countable universal
graphs with forbidden subgraphs, see Cherlin, Shelah, and Shi \mbox{\cite{CheSheShi}}.
The class $\graphs_2$ consists of
finite edgeless graphs, and we write $R_2$ for their countably infinite edgeless limit. We distinguish the universal axioms defining
these classes from the complete theories
\[
  T_{\graphs}=\Th(R),\qquad
  T_{\graphs_n}=\Th(R_n).
\]
For a class $\mathfrak F$ under consideration, $\Theta(\mathfrak F)$
denotes its universal measure ring, equivalently the theta ring of
the complete theory of its homogeneous limit in this relational
presentation.

The class $\overline{\graphs}_n$ consists of the finite graphs with
no induced copy of the edgeless graph $\overline{K}_n$. Equivalently,
\[
  \overline{\graphs}_n
  =\{\overline G:G\in\graphs_n\}.
\]
The word ``induced'' is essential here: forbidding an independent
set is not the same as forbidding an edgeless subgraph in the
non-induced sense. We use $\graphs_*$ to refer collectively to
$\graphs$, $\graphs_n$, or $\overline{\graphs}_n$, with the ambient
class fixed in each statement.

\subsection{Marked graphs}

Measures and the theta ring $\Theta(\mathfrak F)$ are as in
Section~\ref{ss:measures}; see
\cite[Definition~4.8 and Section~4.6]{NekSnoDistal}. We use the one-point
classes $t[G;H]=\bigl[G\rightarrow G\cup_H\{x\}\bigr]$ of
Section~\ref{ss:cones}, and we write $t_x[G;H]$ when the marked vertex needs
to be specified. If $G$ belongs to the ambient class but the extension does
not, then $t[G;H]=0$. This convention permits uniform formulas in the
restricted graph classes. We call $t[G;H]$, and the extension
$G\to G\cup_H\{x\}$, \emph{admissible} if $G\cup_H\{x\}$ belongs to the ambient
class, and \emph{inadmissible} otherwise. Similarly, a graph is admissible if it
belongs to the ambient class, and $G$ is an admissible base if $a_G$, or $b_G$
in the anticonic case, is admissible.

\begin{example}
For $V(K_m)=[m]=\{1,\ldots,m\}$, the class in $\Theta(\graphs)$ is
\[
  t[K_m;[m]]=\bigl[K_m\rightarrow K_{m+1}\bigr].
\]
\end{example}

A marked class is \emph{conic} if the marked vertex is adjacent to
every vertex of the base graph, and \emph{anticonic} if it is
adjacent to none of them. These are the classes $a_G=t[G;V(G)]$ and
$b_G=t[G;\varnothing]$ of Section~\ref{ss:cones}.

For a graph class $\mathfrak F$, define its sets of \emph{conic bases}
and \emph{anticonic bases}, taken up to isomorphism, by
\begin{equation}\label{eq:cone-base-sets}
\begin{split}
  a(\mathfrak F)
    &:=\{G\in\mathfrak F:G\cup_{V(G)}\{x\}\in\mathfrak F\},\\
  b(\mathfrak F)
    &:=\{G\in\mathfrak F:G\cup_{\varnothing}\{x\}\in\mathfrak F\}.
\end{split}
\end{equation}
For the classes considered here, these sets are
\begin{equation}\label{eq:cone-base-classes}
\begin{aligned}
  a(\graphs)&=\graphs,&
  b(\graphs)&=\graphs,\\
  a(\graphs_n)&=\graphs_{n-1},&
  b(\graphs_n)&=\graphs_n,\\
  a(\overline{\graphs}_n)&=\overline{\graphs}_n,&
  b(\overline{\graphs}_n)&=\overline{\graphs}_{n-1}.
\end{aligned}
\end{equation}
These identities hold for $n\geqslant2$, with
$\graphs_1=\overline{\graphs}_1=\{\varnothing\}$.
Indeed, adjoining a cone creates a $K_n$ precisely when its base
contains $K_{n-1}$, while adjoining an isolated vertex cannot create
a $K_n$. The complementary statements follow by interchanging
edges and nonedges.

We use $t$, $t^{(n)}$, and $\overline t^{(n)}$ for one-point classes in
$\Theta(\graphs)$, $\Theta(\graphs_n)$, and
$\Theta(\overline{\graphs}_n)$, respectively, and $t^*$ when treating
these uniformly. The same superscripts may be attached to $a_G$
and $b_G$; they are omitted when the ambient ring is clear.
In particular, $a_G^{(n)}=0$ if $G$ contains $K_{n-1}$, while
$b_G^{(n)}$ is always admissible for $G\in\graphs_n$. Dually, in
$\Theta(\overline{\graphs}_n)$ an anticonic class is zero if its
base has an independent set of size $n-1$.

\subsection{Twins and amalgamation}\label{sec:twins}

{For a vertex $v$, its open neighborhood $N_G(v)$ is the set of
vertices adjacent to $v$. Its closed neighborhood is $N_G[v]=N_G(v)\cup\{v\}$.} Two distinct vertices are \emph{false
twins} if their open neighborhoods agree, and \emph{true twins} if
their closed neighborhoods agree. For $H\subseteq V(G)$, define
\begin{equation}\label{eq:twin-counts}
\begin{split}
  \notationop{\tw}(G;H)&:=\#\{v\in V(G):N_G(v)=H\},\\
  \notationop{\bartw}(G;H)&:=\#\{v\in V(G):N_G[v]=H\}.
\end{split}
\end{equation}
These count the false and true twins, respectively, of the new
vertex in $G\cup_H\{x\}$. In particular,
\[
  \notationop{\bartw}(G;H)=\notationop{\tw}(\overline G;V(G)\setminus H).
\]
\par\begingroup
\begin{example}
In the graph below, $\alpha$ and $\delta$ are false twins, and $\beta$
and $\gamma$ are true twins.
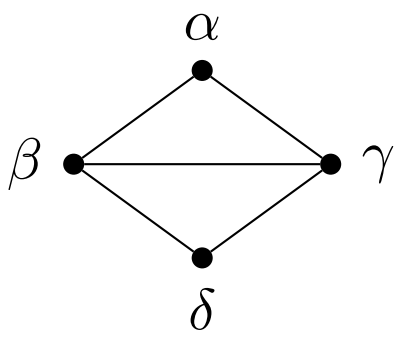
\[
\begin{tikzpicture}[baseline=(current bounding box.center)]
  \node[graph vertex,label=above:$\alpha$] (a) at (0,.62) {};
  \node[graph vertex,label=left:$\beta$] (b) at (-.85,0) {};
  \node[graph vertex,label=right:$\gamma$] (c) at (.85,0) {};
  \node[graph vertex,label=below:$\delta$] (d) at (0,-.62) {};
  \draw (a)--(b)--(d)--(c)--(a) (b)--(c);
\end{tikzpicture}
\qquad
\begin{aligned}
 N_G(\alpha)=N_G(\delta)&=\{\beta,\gamma\},\\
 N_G[\beta]=N_G[\gamma]&=V(G).
\end{aligned}
\]
Thus $\notationop{\tw}(G;\{\beta,\gamma\})=2$ and $\notationop{\bartw}(G;V(G))=2$.
\end{example}
\par\endgroup

Write $\delta(P)=1$ if the statement $P$ holds and $\delta(P)=0$
otherwise.

\begin{lemma}\label{lem:one-point}
Suppose that both $t_x^*[G;H]$ and $t_y^*[G;K]$ are admissible.
Then
\begin{equation}\label{eq:one-point}
  t^*[G;H]=t^*[G\cup_K\{y\};H]+t^*[G\cup_K\{y\};H\cup\{y\}]+\delta(H=K).
\end{equation}
\end{lemma}

\begin{proof}
The relevant amalgamation diagrams have the form
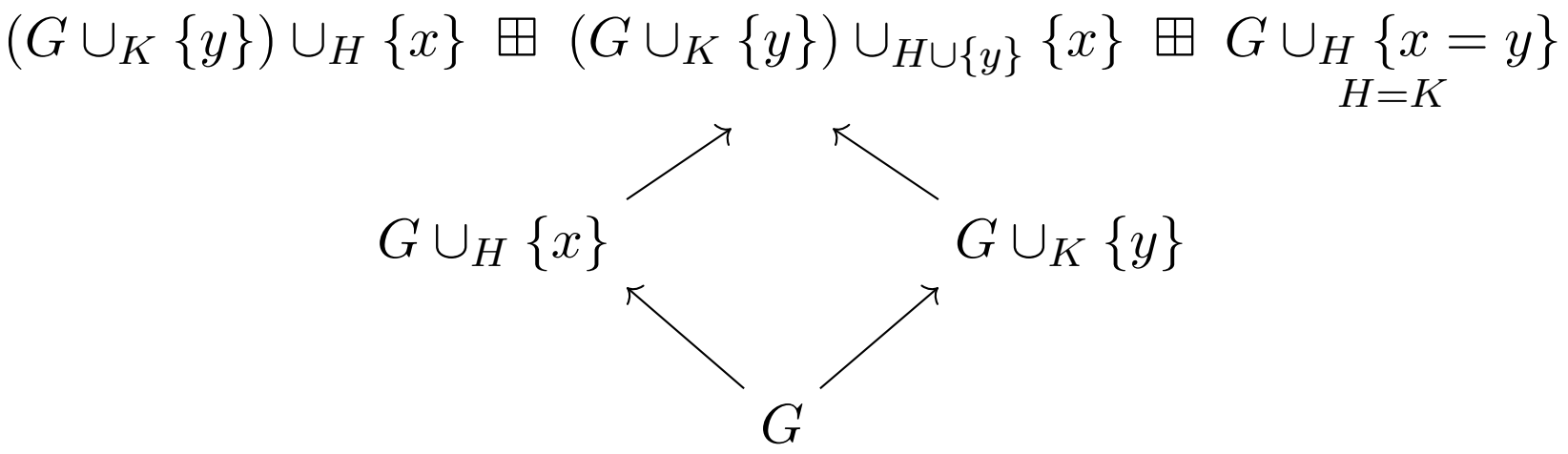
\[
\begin{tikzpicture}[every node/.style={inner sep=3pt}]
  \node (amalgams) at (0,1.25) {$\displaystyle
    (G\cup_K\{y\})\cup_H\{x\}
    \;\boxplus\;
    (G\cup_K\{y\})\cup_{H\cup\{y\}}\{x\}
    \;\boxplus\;
    \underset{H=K}{G\cup_H\{x=y\}}
  $};
  \node (left) at (-2,0) {$G\cup_H\{x\}$};
  \node (right) at (2,0) {$G\cup_K\{y\}$};
  \node (base) at (0,-1.25) {$G$};
  \draw[->] (base.north west) -- (left.south east);
  \draw[->] (base.north east) -- (right.south west);
  \draw[->] (left.north east) -- ([xshift=-10pt]amalgams.south);
  \draw[->] (right.north west) -- ([xshift=10pt]amalgams.south);
\end{tikzpicture}
\]
Here $\boxplus$ separates the possible amalgamations.
In the first two amalgamations the vertices $x$ and $y$ are distinct.
There is no edge $xy$ in the first amalgam, and there is an edge $xy$ in the second.
The third amalgamation occurs only when $H=K$, with $\{x=y\}$
denoting the single vertex obtained by identifying $x$ and $y$.
In this case the embedding of $G\cup_K\{y\}$ is an isomorphism,
giving the final term. Inadmissible amalgamations contribute zero.
\end{proof}

\begin{proposition}\label{prop:inclusion-exclusion}
For $G\in\graphs_*$ and $H\subseteq V(G)$,
\begin{align}
  t^*[G;H]
    &=\sum_{H\subseteq S\subseteq V(G)}
        (-1)^{|S\setminus H|}a^*_{G[S]}-\notationop{\tw}(G;H),
       \label{eq:conic-expansion}\\
  t^*[G;H]
    &=\sum_{V(G)\setminus H\subseteq S\subseteq V(G)}
        (-1)^{|S\setminus(V(G)\setminus H)|}b^*_{G[S]}
        -\notationop{\bartw}(G;H).
       \label{eq:anticonic-expansion}
\end{align}
\end{proposition}

\begin{proof}
Amalgamating the conic extension of $G[H]$ with $G$ gives
\[
  a^*_{G[H]}
    =\sum_{H\subseteq J\subseteq V(G)}t^*[G;J]
      +\#\{v\in V(G):H\subseteq N_G(v)\}.
\]
The last term counts amalgamations in which the marked vertex is
identified with a vertex already in $G$. M\"obius inversion on the
Boolean lattice of subsets of $V(G)$ gives
\eqref{eq:conic-expansion}: the correction term becomes
\[
  \sum_{H\subseteq S\subseteq V(G)}(-1)^{|S\setminus H|}
      \#\{v:S\subseteq N_G(v)\}
    =\#\{v:N_G(v)=H\}.
\]
If the conic extension is inadmissible, every term in the
corresponding amalgamation sum is zero, so the same identity holds
with our convention. Applying the conic formula after graph
complementation gives~\eqref{eq:anticonic-expansion}.
\end{proof}

\subsection[Twin cores and c-coefficients]{Twin cores and \texorpdfstring{$c$-coefficients}{c-coefficients}}\label{sec:twin-cores}

Recall the false-twin core $\rho(G)$ of Section~\ref{ss:main}. Define
$\overline{\rho}(G)$ similarly using closed neighborhoods. These
induced graphs are well defined up to isomorphism and are
false-twin-free and true-twin-free, respectively.

We set
$\rho(\varnothing)=\overline{\rho}(\varnothing)=\varnothing$. Complementation interchanges
the two cores:
\[
  \overline{\rho}(G)\cong\overline{\rho(\overline G)}.
\]

Recall that $\mathscr F_n^-$ is the set of isomorphism classes of
false-twin-free graphs in $\graphs_{n-1}$, and that $\mathscr F_n^+$ is the
set of isomorphism classes of true-twin-free graphs in
$\overline{\graphs}_{n-1}$. Both sets include the empty
graph. Table~\mbox{\ref{tab:small-conic-bases}} lists the members
of $\mathscr F_n^-$ on at most five vertices for $n=3,4,5$.

\begingroup
\setlength{\intextsep}{4pt}
\begin{table}[H]
\setlength{\captionindent}{4pt}
\setlength{\abovecaptionskip}{3pt}
\centering\small
\newcommand{\corecell}[1]{\(\vcenter{\hbox{\shortstack[c]{#1}}}\)}
\newcommand{\coretile}[2][10]{\tikz[x=1pt,y=1pt,scale=1.04,baseline=-.55ex]{%
  \path[draw=black!22,fill=white,rounded corners=1.2pt,line width=.28pt]
    (-13.1,-#1) rectangle (13.1,#1);
  \pic {#2};}}
\newcommand{\coredrawing}[2]{%
  \foreach \v/\x/\y in {#1} {\coordinate (v\v) at (\x,\y);}
  \ifstrempty{#2}{}{\foreach \u/\v in {#2} {\draw[line width=.65pt] (v\u)--(v\v);}}
  \foreach \v/\x/\y in {#1} {\fill[graphblue] (v\v) circle[radius=1.35pt];}}
\tikzset{
  pics/point/.style={code={\coredrawing{0/0/0}{}}},
  pics/edge/.style={code={\coredrawing{0/-7/0,1/7/0}{0/1}}},
  pics/edge and point/.style={code={\coredrawing{0/0/6,1/-7/-4,2/7/-4}{1/2}}},
  pics/triangle/.style={code={\coredrawing{0/-8/-5,1/8/-5,2/0/7}{0/1,0/2,1/2}}},
  pics/two edges/.style={code={\coredrawing{0/-8/5,1/8/5,2/-8/-5,3/8/-5}{0/1,2/3}}},
  pics/triangle and point/.style={code={\coredrawing{0/-9/5,1/-2/-6,2/9/-6,3/4/5}{1/2,1/3,2/3}}},
  pics/four path/.style={code={\coredrawing{0/-4/3,1/4/-3,2/10/3,3/-10/-3}{0/1,0/3,1/2}}},
  pics/paw/.style={code={\coredrawing{0/-10/2,1/4/7,2/9/-5,3/-2/-3}{0/3,1/2,1/3,2/3}}},
  pics/two edges and point/.style={code={\coredrawing{0/-8/5,1/9/0,2/3/5,3/-8/-5,4/3/-5}{0/2,3/4}}},
  pics/four path and point/.style={code={\coredrawing{0/-10/-4,1/0/7,2/10/0,3/3/-5,4/-4/0}{0/4,2/3,3/4}}},
  pics/paw and point/.style={code={\coredrawing{0/-9/-6,1/1/-5,2/9/5,3/-1/6,4/-10/2}{1/2,1/3,2/3,3/4}}},
  pics/five path/.style={code={\coredrawing{0/-5/3,1/0/-3,2/5/3,3/10/-3,4/-10/-3}{0/1,0/4,1/2,2/3}}},
  pics/triangle and edge/.style={code={\coredrawing{0/-9/-6,1/0/-6,2/-4.5/5,3/8/-6,4/8/5}{0/1,0/2,1/2,3/4}}},
  pics/bull/.style={code={\coredrawing{0/-4/1,1/0/7,2/4/1,3/10/-5,4/-10/-5}{0/1,0/2,0/4,1/2,2/3}}},
  pics/triangle with tail/.style={code={\coredrawing{0/-10/2,1/4/7,2/9/-5,3/-1/-4,4/-5/1}{0/4,1/2,1/3,2/3,3/4}}},
  pics/five cycle/.style={code={\coredrawing{0/0/8,1/9/2,2/6/-7,3/-6/-7,4/-9/2}{0/1,0/4,1/2,2/3,3/4}}},
  pics/diamond with leaf/.style={code={\coredrawing{0/-11/0,1/-5/0,2/9/0,3/1/7,4/1/-7}{0/1,1/3,1/4,2/3,2/4,3/4}}},
  pics/bow tie/.style={code={\coredrawing{0/-9/6,1/-9/-6,2/9/6,3/9/-6,4/0/0}{0/1,0/4,1/4,2/3,2/4,3/4}}},
  pics/house/.style={code={\coredrawing{0/-7/1,1/-7/-7,2/7/-7,3/7/1,4/0/8}{0/1,0/3,0/4,1/2,2/3,3/4}}},
  pics/fan/.style={code={\coredrawing{0/-10/-5,1/0/7,2/10/-5,3/3/-5,4/-3/-5}{0/1,0/4,1/2,1/3,1/4,2/3,3/4}}}
}
\setlength{\tabcolsep}{2pt}
\setlength{\aboverulesep}{1.2pt}
\setlength{\belowrulesep}{1.2pt}
\setlength{\belowcaptionskip}{2pt}






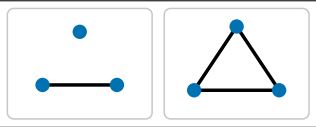
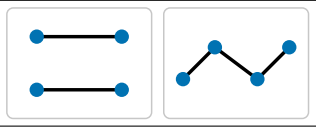
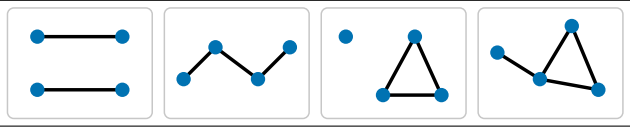
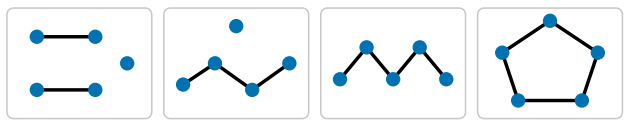
\begin{tabular*}{.97\linewidth}{@{\extracolsep{\fill}}cccc@{}}
\toprule
$|V(F)|$ & $\mathscr F_3^-$ & $\mathscr F_4^-$ & $\mathscr F_5^-$\\
\midrule
0 & $\varnothing$ & $\varnothing$ & $\varnothing$\\
\midrule[.2pt]
1 & \coretile[5]{point} & \coretile[5]{point} & \coretile[5]{point}\\
\midrule[.2pt]
2 & \textemdash & \coretile[5]{edge} & \coretile[5]{edge}\\
\midrule[.2pt]
3 & \textemdash & \coretile{edge and point} & \corecell{\coretile{edge and point}\hspace{2pt}\coretile{triangle}}\\
\midrule[.2pt]
4 & \textemdash & \corecell{\coretile{two edges}\hspace{2pt}\coretile{four path}} & \corecell{\coretile{two edges}\hspace{2pt}\coretile{four path}\hspace{2pt}\coretile{triangle and point}\hspace{2pt}\coretile{paw}}\\
\midrule[.2pt]
5 & \textemdash & \corecell{\coretile{two edges and point}\hspace{2pt}\coretile{four path and point}\hspace{2pt}\coretile{five path}\hspace{2pt}\coretile{five cycle}} & \corecell{\coretile{two edges and point}\hspace{2pt}\coretile{four path and point}\hspace{2pt}\coretile{five path}\hspace{2pt}\coretile{five cycle}\hspace{2pt}\coretile{paw and point}\hspace{2pt}\coretile{triangle and edge}\\[2pt]
\coretile{bull}\hspace{2pt}\coretile{triangle with tail}\hspace{2pt}\coretile{diamond with leaf}\hspace{2pt}\coretile{bow tie}\hspace{2pt}\coretile{house}\hspace{2pt}\coretile{fan}}\\
\bottomrule
\end{tabular*}\par\smallskip
\caption{False-twin-free conic bases on at most five vertices, up to isomorphism.
Each column lists the bases of clique number at most $n-2$. A dash means none.}
\label{tab:small-conic-bases}
\end{table}
\endgroup

For a graph $F$ of the appropriate type, define the integers
\begin{align}
  \notationchange{c_F}(G,H)
    &:=\sum_{\substack{H\subseteq S\subseteq V(G)\\
                      \rho(G[S])\cong F}}
          (-1)^{|S\setminus H|},\label{eq:minus-coefficient}\\
  \notationchange{\overline{c}_F}(G,H)
    &:=\sum_{\substack{V(G)\setminus H\subseteq S\subseteq V(G)\\
                      \overline{\rho}(G[S])\cong F}}
          (-1)^{|S\setminus(V(G)\setminus H)|}.
          \label{eq:plus-coefficient}
\end{align}
All sums are over vertex subsets, not isomorphism classes of
embeddings. Only finitely many coefficients are nonzero for fixed
$(G,H)$. In particular,
\[
  \notationchange{c_{\varnothing}}(G,H)=\delta(H=\varnothing),\qquad
  \notationchange{\overline{c}_{\varnothing}}(G,H)=\delta(H=V(G)).
\]

We use the reduced links $\lambda_F(v)$ and the linked relation $\sim_-$ of
Definition~\ref{intro:def-linked}. For a witness $v\in V(F)$ in
Definition~\ref{intro:def-linked}, the core is
taken inside the induced graph $F[N_F(v)]$. Vertices of $N_F(v)$ with distinct neighborhoods in $F$ may become false twins upon restriction.
It is this core that must embed in $L$. The relation is symmetric.
It need not be transitive. For example $K_5$ and the triangular prism are
each linked to $\pt$, while they are unlinked to each other. As in
Theorem~\ref{thm:complement}, we write
$F\sim_+L$ if $\overline F\sim_-\overline L$.

\subsection{Weak measures}\label{sec:weak-measures}

Following Snowden \cite[Definition~2.4 and Section~2.4]{SnoPartialOrders},
a \emph{weak measure} on $\graphs_*$ with values in an abelian group
$M$ consists of isomorphism-invariant values $\nu(G;H)\in M$ for
admissible one-point extensions, together with a value $\nu(e)\in M$
for a formal symbol $e$, satisfying
\begin{equation}\label{eq:weak-amalgamation}
  \nu(G;H)=\nu(B;H)+\nu(B;H\cup\{y\})+\delta(H=K)\nu(e).
\end{equation}
Here $B=G\cup_K\{y\}$, both original one-point extensions are
admissible, and inadmissible terms on the right are zero.

The universal group $\Theta^{\mathrm w}(\graphs_*)$ is generated by $e$ and
one-point symbols $t^{\mathrm w}[G;H]$, subject to these linear relations
and isomorphism invariance. Weak measures with values in $M$
correspond to homomorphisms $\Theta^{\mathrm w}(\graphs_*)\to M$.
We also write $a_G$ and $b_G$ for the conic and anticonic classes
in this group. The natural homomorphism
\[
  \Theta^{\mathrm w}(\graphs_*)\longrightarrow\Theta(\graphs_*)
\]
sends $e$ to $1$ and one-point symbols to their measure classes.
In particular, $\Theta^{\mathrm w}$ is an abelian group, not a polynomial ring.

The proof of Proposition~\ref{prop:inclusion-exclusion} uses only
the linear amalgamation relations, so its formulas also hold in
$\Theta^{\mathrm w}$, with each constant replaced by the corresponding
multiple of $e$. The amalgamation relation used in that proof is not itself one of
the relations~\eqref{eq:weak-amalgamation}, but it follows from them by
adjoining the vertices of $V(G)\setminus H$ to $G[H]$ one at a time. For example,
\begin{equation}\label{eq:weak-conic-expansion}
  t^{\mathrm w}[G;H]
    =\sum_{H\subseteq S\subseteq V(G)}
        (-1)^{|S\setminus H|}a_{G[S]}-\notationop{\tw}(G;H)e.
\end{equation}
As before, inadmissible conic classes are interpreted as zero.

\begin{corollary}\label{Lm:Linear_basis}
For each $\graphs_*$, the group $\Theta^{\mathrm w}(\graphs_*)$ is generated
by $e$ and the conic classes indexed by $a(\graphs_*)$, and also
by $e$ and the anticonic classes indexed by $b(\graphs_*)$.
For the class of all graphs, both generating sets are bases:
\begin{equation}\label{eq:weak-graph-bases}
  \Theta^{\mathrm w}(\graphs)
    \cong\Z e\oplus\bigoplus_{G\in a(\graphs)}\Z a_G
    \cong\Z e\oplus\bigoplus_{G\in b(\graphs)}\Z b_G.
\end{equation}
For $n\geqslant2$, the corresponding basis statements are
\begin{equation}\label{eq:weak-restricted-bases}
\begin{aligned}
  \Theta^{\mathrm w}(\graphs_n)
    &\cong\Z e\oplus\bigoplus_{G\in a(\graphs_n)}\Z a_G,\\
  \Theta^{\mathrm w}(\overline{\graphs}_n)
    &\cong\Z e\oplus\bigoplus_{G\in b(\overline{\graphs}_n)}\Z b_G.
\end{aligned}
\end{equation}
All direct sums are indexed by graph isomorphism classes and include
the empty graph. In every case, the conic classes generate the
$\Z$-algebra $\Theta(\graphs_*)$, as do the anticonic classes.
\end{corollary}

\begin{proof}
Generation follows from the homogenized versions of
\eqref{eq:conic-expansion} and~\eqref{eq:anticonic-expansion}.
To prove independence, let $\mathfrak F$ be either $\graphs$ or
$\graphs_n$. Fix an abelian group $M$, an arbitrary $c\in M$, and
arbitrary values $w_F\in M$ indexed by $F\in a(\mathfrak F)$.
Set $w_F=0$ for $F\in\mathfrak F\setminus a(\mathfrak F)$, and put
\[
  A_w(G,H):=\sum_{H\subseteq S\subseteq V(G)}
               (-1)^{|S\setminus H|}w_{G[S]}.
\]
Define
\begin{equation}\label{eq:weak-measure-extension}
  \nu(e)=c,\qquad \nu(G;H)=A_w(G,H)-\notationop{\tw}(G;H)c.
\end{equation}
This assignment is invariant under isomorphisms.

In $\graphs_n$, an inadmissible extension has a copy of $K_{n-1}$
in $G[H]$. Every summand of $A_w(G,H)$ is then zero. Moreover,
$\notationop{\tw}(G;H)=0$: a vertex of $G$ with neighborhood $H$ would complete
that clique to a $K_n$ in $G$. Thus~\eqref{eq:weak-measure-extension}
vanishes on inadmissible extensions, as required.

Now let $B=G\cup_K\{y\}$. In the sum
$A_w(B,H)+A_w(B,H\cup\{y\})$, terms indexed by subsets containing
$y$ cancel in pairs, leaving
\[
  A_w(B,H)+A_w(B,H\cup\{y\})=A_w(G,H).
\]
The twin counts satisfy
\[
  \notationop{\tw}(B;H)+\notationop{\tw}(B;H\cup\{y\})
      =\notationop{\tw}(G;H)+\delta(H=K).
\]
Indeed, each old vertex with neighborhood $H$ in $G$ contributes to
exactly one term on the left, according to its adjacency to $y$;
the new vertex $y$ contributes precisely when $H=K$.
Subtracting $c$ times the latter identity from the former gives
\eqref{eq:weak-amalgamation}. Hence $\nu$ is a weak measure.

For $F\in a(\mathfrak F)$, the conic case has just one summand and
$\notationop{\tw}(F;V(F))=0$, so
\[
  \nu(F;V(F))=w_F.
\]
Thus every assignment to $e$ and the admissible conic classes
extends to a weak measure. The extension is unique by
\eqref{eq:weak-conic-expansion}, proving the conic basis assertions.
Complementation gives the anticonic basis for $\graphs$ and the
anticonic basis for $\overline{\graphs}_n$.

Finally, the map to $\Theta(\graphs_*)$ sends $e$ to $1$, and every
embedding factors into one-point extensions. The spanning statements
therefore imply the asserted $\Z$-algebra generation.
\end{proof}

\begin{remark}
The two families need not both be bases in a restricted class.
{For example, adjoining a cone vertex to $K_2$ gives a
triangle. Its conic class in $\graphs_3$ is therefore zero.
Expanding this class in the homogenized anticonic variables gives}
\[
  b_{K_2}-2b_{\pt}+b_{\varnothing}=2e
  \qquad\text{in }\Theta^{\mathrm w}(\graphs_3).
\]
Dually,
\[
  a_{\overline{K}_2}-2a_{\pt}+a_{\varnothing}=2e
  \qquad\text{in }\Theta^{\mathrm w}(\overline{\graphs}_3).
\]
{These relations explain our choice of the conic basis for
$\graphs_n$ and of the anticonic basis for $\overline{\graphs}_n$.}
\end{remark}

\par\begingroup
The quadratic composition relations are inhomogeneous in the one-point
classes and can impose linear relations among them. For example, we
shall see that duplicating a vertex as a false twin leaves its conic
class in $\Theta(\graphs_n)$ unchanged, although the two conic bases
give distinct basis elements of $\Theta^{\mathrm w}(\graphs_n)$ whenever both
are admissible.
\par\endgroup

\subsection{A reduced set of quadratic relations}\label{sec:quadratic}

Fix $n\geqslant3$ in this subsection.

After solving the linear amalgamation relations, it remains to
impose compatibility with composition. This is the quadratic part
of the marked-structure presentation; see
\cite[Section~2.3]{SnoPartialOrders}. Its complexity varies with
the class, as illustrated by sets and total orders in
\cite{HarSnoOligomorphic} and trees in \cite{HarNekSnoArboreal}.
For graphs, we can discard the symmetric relations and retain
only one quadratic relation for each pair of distinct one-point
types over a fixed base.

Let $A,B\subseteq V(G)$ define admissible one-point extensions,
and put
\[
  G_x:=G\cup_A\{x\},\qquad G_y:=G\cup_B\{y\},\qquad
  D_0:=G_x\cup_B\{y\},\qquad
  D_1:=G_x\cup_{B\cup\{x\}}\{y\}.
\]
Thus $D_0$ and $D_1$ have $x$ and $y$ nonadjacent and adjacent,
respectively. The graph $D_0$ is always $K_n$-free, whereas $D_1$
may be inadmissible. For $A\neq B$, the amalgamations are
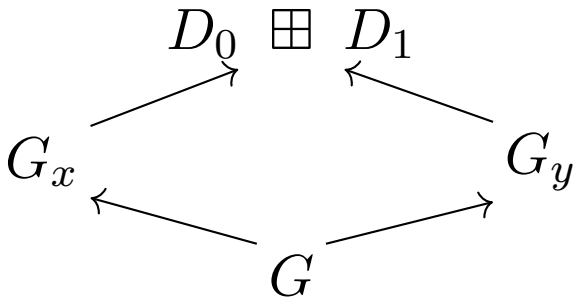
\[
\begin{tikzpicture}[every node/.style={inner sep=2pt}]
  \node (amalgams) at (0,.85) {$D_0\;\boxplus\;D_1$};
  \node (left) at (-1.65,0) {$G_x$};
  \node (right) at (1.65,0) {$G_y$};
  \node (base) at (0,-.75) {$G$};
  \draw[->] (base.north west) -- (left.south east);
  \draw[->] (base.north east) -- (right.south west);
  \draw[->] (left.north east) -- ([xshift=-10pt]amalgams.south);
  \draw[->] (right.north west) -- ([xshift=10pt]amalgams.south);
\end{tikzpicture}
\]
Define the two composition polynomials
\begin{align}
  Q_{xy}^{(n),0}[G;A,B]
    &:=t_x^{(n)}[G;A]t_y^{(n)}[G_x;B]
        -t_y^{(n)}[G;B]t_x^{(n)}[G_y;A],
        \label{eq:quadratic-nonedge}\\
  Q_{xy}^{(n)}[G;A,B]
    &:=t_x^{(n)}[G;A]t_y^{(n)}[G_x;B\cup\{x\}]
        -t_y^{(n)}[G;B]t_x^{(n)}[G_y;A\cup\{y\}].
        \label{eq:quadratic-edge}
\end{align}
When discussing defining relations, these expressions are regarded
as polynomials in the formal one-point generators, before taking
the quotient defining $\Theta(\graphs_n)$.

\begin{lemma}\label{lm:basis-quadratic-n}
The defining ideal of $\Theta(\graphs_n)$ in the polynomial ring
on isomorphism classes of admissible one-point extensions is
generated by the linear amalgamation relations and the adjacent-vertex relations
\[
  Q_{xy}^{(n)}[G;A,B]=0\qquad(A\neq B).
\]
\end{lemma}

\begin{proof}
We recall the argument for the marked-structure presentation
of \mbox{\cite[Proposition~2.7]{HarNekSnoArboreal}}. Give $X\hookrightarrow Y$
the product of the one-point weights along an ordering of $Y\setminus X$,
with empty product $1$. The two-step composition relations preserve the
product under adjacent transpositions, and concatenation gives
multiplicativity.

For $Y=X\cup\{y\}$, prove axiom (c) by adjoining the
vertices of $Z\setminus X$ one at a time. At each step the linear
relation expands every term in which $y$ is still new. An existing
identification of $y$ persists uniquely with weight $1$. Each final
diagram occurs once, since its restriction to $Y$ and each successive
base determines the intermediate amalgam.

Now induct on $|Y\setminus X|$. Write $Y=Y'\cup\{y\}$
and apply (c) to $Y'\leftarrow X\to Z$. Multiply by the weight of
$Y'\hookrightarrow Y$ and expand that weight over each intermediate
amalgam $W'$ by the one-point case. Multiplicativity gives the weight
of $Z\hookrightarrow W$ for each resulting amalgam $W$. Conversely,
the images of $Y'$ and $Z$ in $W$ induce $W'$, which is admissible
by heredity. Thus the sum counts each amalgamation diagram exactly once.

For graphs the two-step composition relations are
\mbox{\eqref{eq:quadratic-nonedge}} and \mbox{\eqref{eq:quadratic-edge}}.
If $D_1$ is inadmissible, both second factors in
\eqref{eq:quadratic-edge} are zero by convention.

When $A=B$, interchanging $x$ and $y$ identifies the corresponding
marked graphs, so both composition polynomials vanish identically.
When $A\neq B$, Lemma~\ref{lem:one-point} gives, modulo the
linear relations,
\[
  t_y^{(n)}[G_x;B]+t_y^{(n)}[G_x;B\cup\{x\}]=t_y^{(n)}[G;B],
  \qquad
  t_x^{(n)}[G_y;A]+t_x^{(n)}[G_y;A\cup\{y\}]=t_x^{(n)}[G;A].
\]
Consequently,
\begin{align*}
  Q_{xy}^{(n),0}[G;A,B]+Q_{xy}^{(n)}[G;A,B]
    &=t_x^{(n)}[G;A]t_y^{(n)}[G;B]-t_y^{(n)}[G;B]t_x^{(n)}[G;A]\\
    &=0.
\end{align*}
Thus the nonadjacent-vertex relation follows from the adjacent
one and the linear relations.
\end{proof}

The lemma reduces the
family of relations; it does not assert that the retained
relations are independent of one another.

\subsection{Complementation}\label{sec:complementation}

\begin{lemma}\label{lem:complementation}
For $n\geqslant2$, graph complementation induces an isomorphism of rings
\[
  \epsilon_*\colon\Theta(\graphs_n)
      \xrightarrow{\sim}\Theta(\overline{\graphs}_n),\qquad
  t^{(n)}[G;H]\longmapsto
      \overline t^{(n)}[\overline G;V(G)\setminus H],
\]
and the same formula defines an involution of $\Theta(\graphs)$. It sends
$a_G$ to $b_{\overline G}$. For all finite graphs $G$ and $F$ and all
$H\subseteq V(G)$,
\[
  \notationchange{\overline{c}_F}(G,H)=\notationchange{c_{\overline F}}(\overline G,V(G)\setminus H),\qquad
  \notationop{\bartw}(G;H)=\notationop{\tw}(\overline G;V(G)\setminus H).
\]
\end{lemma}

\begin{proof}
Graph complementation $\epsilon$ gives a \emph{definitional equivalence}
between the complete theories $T_{\graphs_n}=\Th(R_n)$ and
$T_{\overline{\graphs}_n}=\Th(\notationchange{\overline{R}_n})$; see
\cite[Section~2]{AMNSDefinitional} for this terminology. Explicitly,
using distinct adjacency symbols $E$ and $E'$ for the two theories,
the defining formulas are
\[
  E'(x,y)\ \longleftrightarrow\ x\neq y\land\neg E(x,y),\qquad
  E(x,y)\ \longleftrightarrow\ x\neq y\land\neg E'(x,y).
\]
These are parameter-free, quantifier-free interpretations that leave
the domain and equality unchanged. Their composites are the identity,
since the adjacency relations are irreflexive. Thus this is, in
particular, a bi-interpretation, with no change of domain or quotient.

On finite structures, $\epsilon(G)=\overline G$ and $\epsilon$ leaves
the underlying maps of induced embeddings unchanged. This gives
mutually inverse functors between the two graph classes with their
embeddings and identifies their amalgamation diagrams. Consequently,
$\epsilon$ induces the \emph{isomorphism of rings} $\epsilon_*$.
This sends $a_G$ to $b_{\overline G}$ and the false-twin core to the
true-twin core.
The class $\graphs$ is mapped to itself by complementation, and the same
argument gives the involution of $\Theta(\graphs)$. For every
$S\subseteq V(G)$, applying $\overline{\rho}(G)\cong\overline{\rho(\overline G)}$ to
$G[S]$ gives $\rho(\overline G[S])\cong\overline{\overline{\rho}(G[S])}$, so the
sums~\eqref{eq:minus-coefficient} and~\eqref{eq:plus-coefficient} correspond
term by term. This gives the identity for $\notationchange{\overline{c}_F}$. The identity for
$\notationop{\bartw}$ was noted in Section~\ref{sec:twins}.
\end{proof}

\part{The rings \texorpdfstring{$\Theta(\graphs_n)$ and $\Theta(\overline{\graphs}_n)$}{Theta(Gn) and Theta(Gn-bar)}}\label{part:rings}

In this part we derive the consequences of Theorem~\ref{thm:main}. By
Lemma~\ref{lem:complementation}, every statement about $\Theta(\graphs_n)$
has a counterpart for $\Theta(\overline{\graphs}_n)$, with anticonic classes,
true twins, $\overline{\rho}$ and $\sim_+$ in place of conic classes, false twins,
$\rho$ and $\sim_-$.

\section{The main theorem}\label{sec:ring-statements}

This section corresponds to Sections~\ref{ss:main} and~\ref{ss:all}. We
restate Theorem~\ref{thm:main}, rewrite its one-point formula in terms of
the coefficients $\notationchange{c_F}$, treat the case $n=2$, record the first
consequences, and deduce Theorem~\ref{thm:complement}.

\Needspace{8\baselineskip}
\subsection{The statement}\label{sec:statement}

\MainTheorem*

We write part~(b) as
\begin{equation}\label{eq:theta-n}
  \Theta(\graphs_n)\cong
  \frac{\Z[a_F:F\in\mathscr F_n^-]}{I_n},
  \qquad I_n=\langle a_Fa_L:F,L\in\mathscr F_n^-,\ F\sim_- L\rangle.
\end{equation}
Grouping the subsets in part~(c) by the isomorphism types of their
false-twin cores gives, with the zero convention for inadmissible
extensions,
\begin{equation}\label{eq:tn-evaluation}
  t^{(n)}[G;H]=\sum_{F\in\mathscr F_n^-}\notationchange{c_F}(G,H)a_F-\notationop{\tw}(G;H)
\end{equation}
for every $G\in\graphs_n$ and $H\subseteq V(G)$.

\subsection[c-coefficients versus tw-coefficient]{\texorpdfstring{$c$-coefficients versus $\tw$-coefficient}{c-coefficients versus tw-coefficient}}\label{sec:conic-versus-twin}
The two kinds of coefficients are to be expected. The $\tw$-term
comes from equality $x=v$, while the $c_F$-coefficients come from adjacency
conditions $x\sim v$. Grouping the adjacency terms by false-twin core uses
the coarser equivalence of having the same open neighborhood in the induced
graph.

In the amalgamation used to prove~\eqref{eq:conic-expansion}, the cone
vertex $x$ is adjacent to every vertex of $H$. To obtain $t^{(n)}[G;H]$,
we exclude both $x\sim v$ and $x=v$ for each $v\in V(G)\setminus H$.
Inclusion--exclusion then gives both terms of~\eqref{eq:tn-evaluation}.
Let $S$ consist of $H$ and the vertices selected for adjacency.
\begin{itemize}
  \item If no equality is selected, we amalgamate the cone over $G[S]$ with $G$.
    This gives $(-1)^{|S\setminus H|}a_{G[S]}$, which is zero if $G[S]$
    contains $K_{n-1}$. Since $a_{G[S]}=a_{\rho(G[S])}$ by
    Theorem~\ref{thm:main}(a), grouping the remaining terms by the isomorphism
    type $F$ of $\rho(G[S])$ gives $\notationchange{c_F}(G,H)$ as in~\eqref{eq:minus-coefficient}.
  \item If an equality $x=v$ is selected, no other equality is possible.
    The identification contributes the unit precisely when
    $S\subseteq N_G(v)$. The minus sign for selecting $x=v$ gives
    \[
      -\sum_{H\subseteq S\subseteq N_G(v)}(-1)^{|S\setminus H|}
        =-\delta(N_G(v)=H).
    \]
    The sum is empty if $H\nsubseteq N_G(v)$. If $H\subsetneq N_G(v)$,
    including or omitting a fixed vertex of $N_G(v)\setminus H$ pairs
    the summands with opposite signs. Summing over $v$ gives $-\notationop{\tw}(G;H)$.
\end{itemize}
Part~\ref{part:complexes} gives a graph-theoretic interpretation of the
other term: by Proposition~\ref{isc:prop:euler}, each conic coefficient is
the negative of the augmented Euler characteristic of the corresponding
pair of links.

\subsection{The case \texorpdfstring{$n=2$}{n=2}}

\begin{proposition}\label{prop:n-two}
One has $\Theta(\graphs_2)\cong\Z[a_{\varnothing}]$ and
$\Theta(\overline{\graphs}_2)\cong\Z[b_{\varnothing}]$. In each presentation
the generator is the class $t$ of adding one point to the empty set, and
$t^{(2)}[G;\varnothing]=t-|V(G)|$, respectively
$\overline t^{(2)}[G;V(G)]=t-|V(G)|$.
\end{proposition}

\begin{proof}
For $n=2$, both graph theories are definitionally equivalent to the
theory of an infinite set in the language of equality. Adjacency
is defined by $x\ne x$ in the edgeless graph and by $x\ne y$ in
the complete graph. Thus the finite structures and embeddings in
either presentation are just finite sets and injections. Harman and
Snowden compute $\Theta(\mathrm{Sets})\cong\Z[t]$
\cite[Proposition~14.16]{HarSnoOligomorphic}, and adding a point to a set
of size $m$ has measure $t-m$ \cite[Example~6.6]{HarSnoOligomorphic}.
\end{proof}

Here $t$ is the same parameter
that gives the dimension of the generating permutation object in
Deligne's category $\uRep(S_t)$ \cite{DeligneSt}.

\subsection{First consequences}\label{sec:first-consequences}

\FamiliesCorollary*

\begin{proof}
By Section~\ref{ss:measures}, $k$-valued measures on $\graphs_n$ are ring
homomorphisms $\Theta(\graphs_n)\to k$. By Theorem~\ref{thm:main}(b), these
are the assignments $a_F\mapsto z_F$ with $z_Fz_L=0$ whenever $F\sim_-L$,
and Theorem~\ref{thm:main}(c) gives their values on one-point extensions.
\end{proof}

The next two statements compare a marked set with the false-twin classes
of the base. Write $G^\circ=\rho(G)$, taking the false-twin classes themselves as
its vertices, and write $H^\circ$ for the classes meeting $H$.

\begin{lemma}\label{isc:cor:marked}
If $H$ is a union of classes, then
$\notationchange{c_F}(G,H)=\notationchange{c_F}(G^\circ,H^\circ)$ for every $F$. Otherwise
$\notationchange{c_F}(G,H)=0$ for every $F$.
\end{lemma}
\begin{proof}
Suppose $v\in H$ and $w\notin H$ belong to the same class. Each superset $S$ of $H$ omitting $w$ satisfies
$\rho(G[S])\cong\rho(G[S\cup\{w\}])$. Their contributions to $\notationchange{c_F}(G,H)$ cancel. If $H$ is a union of classes, group
the supersets $S$ by the classes they meet. An additional class $B$ that
is met contributes $\sum_{\varnothing\ne T\subseteq B}(-1)^{|T|}=-1$.
The core $\rho(G[S])$ depends only on the set of classes met. The grouped sum is exactly
the coefficient on $G^\circ$ with marked set $H^\circ$.
\end{proof}

\begin{corollary}\label{cor:separated-twins}
Let $n\geqslant3$, $G\in\graphs_n$ and $H\subseteq V(G)$.
\begin{enumerate}
\item[(a)] If $H$ meets a false-twin class of $G$ without containing it,
then $t^{(n)}[G;H]=0$.
\item[(b)] If $H$ is a union of false-twin classes, then
$t^{(n)}[G;H]=t^{(n)}[G^\circ;H^\circ]-(|B|-1)$ when $H^\circ=N_{G^\circ}(B)$ for a
class $B$, and $t^{(n)}[G;H]=t^{(n)}[G^\circ;H^\circ]$ otherwise.
\end{enumerate}
\end{corollary}

\begin{proof}
Apply~\eqref{eq:tn-evaluation} and Lemma~\ref{isc:cor:marked}. If $H$ meets
a class only in part, it cannot be an open neighborhood, since a vertex
adjacent to one member of a class of false twins is adjacent to all of
them. Both terms of~\eqref{eq:tn-evaluation} then vanish. For a union of
classes the coefficients agree, and the twin counts differ only when
$H^\circ=N_{G^\circ}(B)$. Such a class $B$ is unique. The twin counts are
then $|B|$ and $1$.
\end{proof}

Part~(a) is Proposition~\ref{prop:01-false-twin-pairs}, recovered here from
Theorem~\ref{thm:main}. Proposition~\ref{prop:01-false-twin-pairs} is proved
directly in Part~\ref{part:proof}.
Figure~\ref{fig:split-twins} shows the cancellation behind
Corollary~\ref{cor:separated-twins}(a) in the smallest connected case.

\begin{figure}[!htbp]
\centering
$\displaystyle
t^{(n)}[P_3;\{a\}]=
\OnePointPicture{\begin{tikzpicture}[x=1cm,y=1cm]
  \node[fig link vertex] (a) at (0,0) {};
  \node[graph vertex] (b) at (0.8,0) {};
  \node[fig link vertex] (c) at (1.6,0) {};
  \node[marked vertex] (x) at (0,0.8) {};
  \draw[class edge] (a)--(b)--(c) (x)--(a);
  \node[class label,below=3pt] at (a){$a$};
  \node[class label,below=3pt] at (b){$b$};
  \node[class label,below=3pt] at (c){$c$};
  \node[class label,right=5pt] at (x){$x$};
\end{tikzpicture}}=0
\qquad\qquad
\renewcommand{\arraystretch}{1.15}
\begin{array}{@{}c@{\quad}c@{\quad}c@{}}
 S & \rho(P_3[S]) & (-1)^{|S\setminus\{a\}|}\\ \hline
 \{a\} & \pt & +\\
 \{a,c\} & \pt & -\\[2pt]
 \{a,b\} & K_2 & -\\
 \{a,b,c\} & K_2 & +
\end{array}$
\caption{Corollary~\ref{cor:separated-twins}(a) in the smallest connected
case. In the path $a-b-c$ the vertices $a$ and $c$ are false twins (blue), and
the new vertex $x$ is adjacent to $a$ but not to $c$. In
Theorem~\ref{thm:main}(c), for $c\notin S$ the subsets $S$ and $S\cup\{c\}$
have the same false-twin core and opposite signs, and no vertex of $P_3$ has neighborhood $\{a\}$. Hence
$t^{(n)}[P_3;\{a\}]=0$ for every $n\geqslant3$. Proposition~\ref{prop:01-false-twin-pairs}
proves this vanishing directly; it drives Step~1 of the proof.}
\label{fig:split-twins}
\end{figure}

\subsection{Complements}\label{sec:complements}

\ComplementTheorem*

\begin{proof}
The isomorphism $\epsilon_*$ of Lemma~\ref{lem:complementation} sends $a_F$
to $b_{\overline F}$. The map $F\mapsto\overline F$ is a bijection from
$\mathscr F_n^-$ to $\mathscr F_n^+$, under which $\sim_-$ corresponds
to~$\sim_+$. Apply $\epsilon_*$ to Theorem~\ref{thm:main}(b).
\end{proof}

Applying $\epsilon_*$ to Theorem~\ref{thm:main}(a) and
to~\eqref{eq:tn-evaluation}, and using the identities for $\notationchange{\overline{c}_F}$ and $\notationop{\bartw}$
in Lemma~\ref{lem:complementation}, gives $b_G=b_{\overline{\rho}(G)}$ for
$G\in\overline{\graphs}_{n-1}$, and
\begin{equation}\label{eq:tbar-evaluation}
  \overline t^{(n)}[G;H]
    =\sum_{F\in\mathscr F_n^+}\notationchange{\overline{c}_F}(G,H)b_F-\notationop{\bartw}(G;H).
\end{equation}

\section{Structure of the ring}\label{sec:shape}

This section corresponds to Section~\ref{ss:shape} up to
Corollary~\ref{cor:reduced}. Theorem~\ref{thm:structure} is proved at the end
of Section~\ref{sec:spectrum}. We describe the measures with values in reduced
rings and determine the spectrum, the
local rings and the fibers of $\Theta(\graphs_n)$ over $\Z[a_\varnothing]$.

\begin{definition}\label{def:nonempty-conic-ideal}
As in Section~\ref{ss:shape}, put $s=a_\varnothing$, and for $n\geqslant3$
let $\mathfrak n_n\subseteq\Theta(\graphs_n)$ be the ideal generated by the
$a_F$ with $F\in\mathscr F_n^-\setminus\{\varnothing\}$. Put
$\mathfrak n_2=0$ and $S=\Z[s]$.
\end{definition}

\StructureTheorem*

\subsection{The monomial basis and finite generation}\label{sec:monomial-basis}
For $n\geqslant3$, let $\mathcal U_n$ be the collection of finite sets of pairwise unlinked
members of $\mathscr F_n^-\setminus\{\varnothing\}$, including the
empty set. Let $\mathcal U_n^0$ consist of those sets all of whose
members have no isolated vertex. Put
\[
  m_\sigma=\prod_{F\in\sigma}a_F
  \quad\text{(with empty product $1$)}.
\]
To avoid a clash with the generator $a_\varnothing=s$ indexed by the
empty graph, we write $m_\sigma$ for this product rather than $a_\sigma$. Thus
$m_\varnothing=1$ is the empty product.

Since the ideal $I_n$ in~\eqref{eq:theta-n} is generated by monomials with
coefficient $1$, the monomials not divisible by any linked product
form a $\Z$-basis of the quotient. This remains true for infinitely
many variables, since each polynomial has finite support.
Every nonempty $F$ is linked to itself, so $a_F$ occurs with exponent
at most one. A positive power of $s$ can occur precisely when the
other factors have no isolated vertices.

\begin{corollary}\label{cor:rank}
As an abelian group,
\begin{equation}\label{eq:additive-decomposition}
  \Theta(\graphs_n)
   \cong\bigoplus_{\sigma\in\mathcal U_n}\Z m_\sigma
       \;\oplus\!
       \bigoplus_{\substack{j\geqslant1\\\sigma\in\mathcal U_n^0}}
                     \Z s^jm_\sigma.
\end{equation}
The ring is torsion-free as an abelian group.
In particular, its $\Z$-rank is infinite for every $n\geqslant3$.
For $n\geqslant4$, the ring $\Q\otimes_{\Z}\Theta(\graphs_n)$ is not
finitely generated as a $\Q$-algebra. In particular,
$\Theta(\graphs_n)$ is not finitely generated as a $\Z$-algebra,
whereas $\Theta(\graphs_3)$ is generated by two elements.
\end{corollary}

\begin{proof}
{The monomial basis above gives \mbox{\eqref{eq:additive-decomposition}}.
The powers of $s$ show that the $\Z$-rank is infinite.} For $n\geqslant4$, the cycles $C_m$ with
$m\geqslant5$ are pairwise nonisomorphic false-twin-free graphs
in $\graphs_{n-1}$ and give infinitely many independent degree-one
generators. The grading by total degree shows that a variable outside
the finite support of a collection of polynomials cannot lie in the
subalgebra they generate.
The same argument applies after tensoring with $\Q$.
Here the $\Z$-rank of a ring $A$ means
$\dim_{\Q}(\Q\otimes_{\Z}A)$.
For $n=3$, a false-twin-free edgeless graph has at most one vertex, so
$\mathscr F_3^-=\{\varnothing,\pt\}$ and $\Theta(\graphs_3)$ is generated by
$a_\varnothing$ and $a_\pt$.
\end{proof}

The following decomposition refines~\eqref{eq:additive-decomposition} by
recording the action of~$s$.

\begin{proposition}\label{prop:spec-module}
For $n\geqslant3$, there is a decomposition of $S$-modules
\begin{equation}\label{eq:spec-module}
 \Theta(\graphs_n)=S\cdot1
 \ \oplus\!
 \bigoplus_{\substack{\sigma\in\mathcal U_n^0\\\sigma\ne\emptyset}}
     S m_\sigma
 \ \oplus\!
 \bigoplus_{\sigma\in\mathcal U_n\setminus\mathcal U_n^0}
     \bigl(\frac{S}{(s)}\bigr)m_\sigma .
\end{equation}
For $\sigma,\sigma'\in\mathcal U_n$, the product $m_\sigma m_{\sigma'}$ is $m_{\sigma\cup\sigma'}$ if $\sigma$
and $\sigma'$ are disjoint and their union is pairwise unlinked, and is
zero otherwise. For $r\geqslant1$, the summands with $|\sigma|\geqslant r$
give $\mathfrak n_n^r$.
\end{proposition}

\begin{proof}
By the monomial basis of Corollary~\ref{cor:rank}, the surviving
monomials are precisely those not divisible by a linked product.
Each $a_F$ with $F\ne\varnothing$ occurs at most once. Also,
$F\sim_-\varnothing$ precisely when $F$ has an isolated vertex.
Thus every power of $s$ is allowed on $m_\sigma$ when
$\sigma\in\mathcal U_n^0$, and otherwise $s m_\sigma=0$.
In the latter case $\sigma$ is a singleton, since the reduced link of an
isolated vertex is empty and embeds into every graph. This proves
\eqref{eq:spec-module} and the multiplication rule. A surviving
monomial belongs to $\mathfrak n_n^r$ precisely when it contains at
least $r$ distinct nonempty factors, by the same basis.
\end{proof}

\subsection[The reduced rings and their measures]{The reduced rings and their measures}\label{sec:reduced-measures}
The following proposition describes the rather small reduced parts of the
theta rings under consideration.
\par\begingroup
\begin{proposition}\label{prop:reduced}
For every $n\geqslant2$,
\[
  \Theta(\graphs_n)_{\mathrm{red}}\cong\Z[a_{\varnothing}],\qquad
  \Theta(\overline{\graphs}_n)_{\mathrm{red}}\cong\Z[b_{\varnothing}].
\]
\end{proposition}
\par\endgroup
\begin{proof}
For $n\geqslant3$, the nonempty conic generators are square-zero.
Their ideal $\mathfrak n_n$ is therefore nil, with reduced quotient $\Z[a_{\varnothing}]$.
Lemma~\ref{lem:complementation} gives the second assertion.
For $n=2$, see Proposition~\ref{prop:n-two}.
\end{proof}

\par\begingroup
Both $a_{\varnothing}$ and $b_{\varnothing}$ represent the class
$[\varnothing\to\pt]$. However, the two quotient maps of
Proposition~\ref{prop:reduced} give different measures:
\begin{itemize}
  \item $\tau^{(n)}_{\mathrm{red}}\colon\Theta(\graphs_n)\to\Z[a_{\varnothing}]$
    vanishes on every conic class with nonempty base.
  \item $\overline\tau^{(n)}_{\mathrm{red}}\colon\Theta(\overline{\graphs}_n)\to\Z[b_{\varnothing}]$
    vanishes on every anticonic class with nonempty base.
\end{itemize}
\par\endgroup
 For $n\geqslant3$, the values of the universal measures $\tau^{(n)}$ and
$\overline\tau^{(n)}$ and of their reductions on the first three embeddings are
\[
\begingroup
\renewcommand{\arraystretch}{1.22}
\begin{array}{@{}l@{\quad}cc@{\qquad}cc@{}}
  \toprule
   & \multicolumn{2}{c}{\text{Conic}} & \multicolumn{2}{c}{\text{Anticonic}}\\
  \cmidrule(lr){2-3}\cmidrule(lr){4-5}
  \text{Embedding} & \tau^{(n)} & \tau^{(n)}_{\mathrm{red}} &
                    \overline\tau^{(n)} & \overline\tau^{(n)}_{\mathrm{red}}\\
  \midrule
  \varnothing\to\pt & a_{\varnothing} & a_{\varnothing} & b_{\varnothing} & b_{\varnothing}\\
  \pt\to K_2 & a_{\pt} & 0 & b_{\varnothing}-b_{\pt}-1 & b_{\varnothing}-1\\
  \pt\to\overline{K}_2 & a_{\varnothing}-a_{\pt}-1 & a_{\varnothing}-1 & b_{\pt} & 0\\
  \bottomrule
\end{array}
\endgroup
\]
\par\begingroup

Let $\mu_t$ be the measure on finite sets for which adding a point
to a set of size $m$ has value $t-m$ \cite[Example~6.6]{HarSnoOligomorphic}.
Write $\iota_n\colon\mathrm{Sets}\to\graphs_n$ and
$\overline\iota_n\colon\mathrm{Sets}\to\overline{\graphs}_n$ for the inclusions
of finite sets as edgeless graphs and as complete graphs, respectively. Then
\[
  \tau^{(n)}_{\mathrm{red}}\circ\iota_n=\mu_{a_\varnothing},\qquad
  \overline\tau^{(n)}_{\mathrm{red}}\circ\overline\iota_n=\mu_{b_\varnothing}.
\]
Indeed, for $n\geqslant3$, adding an isolated vertex to an edgeless
graph of size $m$ has value $a_{\varnothing}-m$ under $\tau^{(n)}_{\mathrm{red}}$
by \mbox{\eqref{eq:tn-evaluation}}. By complementation, the value of
$K_m\to K_{m+1}$ under $\overline\tau^{(n)}_{\mathrm{red}}$ is $b_{\varnothing}-m$.
Every injection of finite sets is a composite of one-point additions, so
this proves both identities; for $n=2$ see Proposition~\ref{prop:n-two}. Since
the targets are reduced, $\tau^{(n)}_{\mathrm{red}}$ and $\overline\tau^{(n)}_{\mathrm{red}}$
are in turn determined by their values on $[\varnothing\to\pt]$.

Thus $a_{\varnothing}$ is the Deligne
parameter $t$ of $\uRep(S_t)$, and $b_{\varnothing}$ is $\overline t$,
its twist by complementation of the adjacency relation.
\par\endgroup

\subsection[Twin Measures on Free Amalgamation Classes]{\texorpdfstring{Twin Measures on Free Amalgamation Classes}{Twin Measures on Free Amalgamation Classes}}\label{sec:twin-measures}

\begin{corollary}\label{cor:reduced}
Let $n\geqslant 3$ and let $k$ be a reduced ring, for instance a field. The
$k$-valued measures on $\graphs_n$ are the measures $\mu_t$, $t\in k$, given on a
one-point extension that stays in $\graphs_n$ by
\[
\mu_t\bigl(G\to G\cup_H\{x\}\bigr)=
\begin{cases}
t-\#\{\text{isolated vertices of }G\}, & H=\varnothing,\\[2pt]
-\,\#\{v\in V(G):N_G(v)=H\}, & H\neq\varnothing.
\end{cases}
\]
\end{corollary}

\begin{proof}[Proof of Corollary~\ref{cor:reduced}]
A ring homomorphism from $\Theta(\graphs_n)$ to a reduced ring $k$ kills the
nil ideal $\mathfrak n_n$, so by Proposition~\ref{prop:reduced} it factors
through $\tau^{(n)}_{\mathrm{red}}$ and is determined by the image $t\in k$ of
$a_\varnothing$. Every $t\in k$ occurs, since $\Z[a_\varnothing]$ is a
polynomial ring. By~\eqref{eq:tn-evaluation} and
$\notationchange{c_{\varnothing}}(G,H)=\delta(H=\varnothing)$,
\[
  \tau^{(n)}_{\mathrm{red}}\bigl(t^{(n)}[G;H]\bigr)
    =\delta(H=\varnothing)\,a_\varnothing-\notationop{\tw}(G;H).
\]
For $H=\varnothing$ the twin count is the number of isolated vertices
of~$G$.
\end{proof}

The formula of Corollary~\ref{cor:reduced} extends much further. Its
construction uses only free amalgamation. In a free amalgam the two structures meet in the
base, and every relation tuple comes from one of the two sides.
We assume finite amalgamation sums.

\MakeLinkTarget*{twin-measure-restated}%
\TwinMeasureTheorem*

\begin{proof}[Proof of Theorem~\ref{thm:twin-measure}]
Work over $\Z[t]$ and write $w(B,x)$ for the right-hand side of the
formula. Every other parameter is obtained by specialization.

\emph{The linear relation.}
Fix $B=A\cup\{x\}$ and any extension $A\subseteq C$. An amalgam identifying
$x$ with a point $c\in C\setminus A$ contributes $1$. Such an identification
is possible precisely when $x\mapsto c$ gives an isomorphism over $A$ from
$B$ to $A\cup\{c\}$. Let $I$ be the set of these points. Write $D$ for an
amalgam in which $x$ is new, so $D=C\cup\{x\}$. We must show that
\[
 w(B,x)=|I|+\sum_D w(D,x).
\]
If $x$ is isolated in $B$, it stays isolated in just one $D$, the free
amalgam. If it is not isolated in $B$, it stays nonisolated in every $D$.
This accounts for the coefficient of $t$.

For the twin count, fix $c\in C$. To make $x$ a twin of $c$, freely amalgamate $C$ with a second copy of $C$ over
$C\setminus\{c\}$, with $x$ as the second copy of $c$. This is the only possibility, since the
transposition forces every relation tuple involving $x$ alone among the two
copies, and no tuple may involve both. Thus this gives an amalgam of $B$
and $C$ exactly when its restriction to $A\cup\{x\}$ is $B$. For $c\in A$
this says that $c$ is already a twin of $x$ in $B$. For $c\in C\setminus A$
it says that $c\in I$. Counting the pairs $(D,c)$ in this way gives the
twin count in $B$ plus $|I|$. Its minus sign cancels the identifications.

\emph{The quadratic relation.}
Now let $x,y$ be distinct points of $D$ and write $D-x=D\setminus\{x\}$.
The two orders of adjoining them must give
\[
 w(D-y,x)\,w(D,y)=w(D-x,y)\,w(D,x).
\]
Deleting an isolated point or one of a pair of twins preserves isolation
and twinhood among the remaining points. For an isolated point this follows
because it occurs in no tuple with another point. For a twin $y$, let $z$
be its surviving twin. A tuple involving $y$ can be recovered from the
corresponding tuple with $z$ in its place, and no tuple contains both.
In particular, a surviving twin of $z$ is also a twin of $y$. Indeed, it has no tuple with $z$, hence none with $y$, and the three copies may
be interchanged. This proves the deletion assertion, including pairs
containing $z$.

If $y$ is isolated or has a twin, it follows that
$w(D-y,x)=w(D,x)+\mathbf1_{\{x,y\text{ are twins in }D\}}$.
The same identity holds with $x$ and $y$ exchanged when $x$ is isolated
or has a twin. If $x,y$ are twins, then $w(D,x)=w(D,y)$, so the two products
agree. If they are not twins, deletion leaves the other weight unchanged
whenever the deleted point is isolated or has a twin. Every other point
has weight zero, so the products agree in this case as well.

The resulting unital map $\Theta(\mathfrak F)\to\Z[t]$ proves nonvanishing.
It is surjective as soon as there is a singleton, since adjoining it to the
empty structure has value $t$. Finally,
take $D$ induced on the distinct entries of a relation tuple of support
size at least two. Every $x\in D$ occurs in that tuple with every other
point of $D$. It is neither isolated nor a twin of any of them. Hence
$\mu_t^{\mathfrak F}(D-x\hookrightarrow D)=0$, which rules out regularity.
\end{proof}

In the absence of such a tuple, every structure is a free union of its
singletons. With one singleton type this gives finite sets. With several,
the nonregularity conclusion can fail even for a class different from
$\mathrm{Sets}$. For finite $2$-colored sets, adding a point of a color already
represented $j$ times has value $t-j$. Over $\Q(t)$ all these values are
units, so the twin measure is regular.

\Needspace{17\baselineskip}
\subsection{Prime ideals, local rings and fibers}\label{sec:spectrum}

\begin{theorem}\label{thm:spec-primes}
For $n\geqslant2$, the nilradical of $\Theta(\graphs_n)$ is $\mathfrak n_n$,
with quotient $S$. The projection
$\operatorname{Spec}\Theta(\graphs_n)\to\mathbb A^1_{\Z}$ is a universal
homeomorphism with a section given by reduction. Every prime ideal of
$\Theta(\graphs_n)$ has the form $\mathfrak P=\mathfrak n_n+\mathfrak q\Theta(\graphs_n)$ for
a unique $\mathfrak q\in\operatorname{Spec} S$. Its height and residue
field are given by the following table.
\begin{center}
\renewcommand{\arraystretch}{1.18}
\begin{tabular}{@{}l l c l@{}}
\toprule
$\mathfrak q$ & \normalfont Parameters & \normalfont Height & \normalfont Residue field\\
\midrule
$(0)$ & & $0$ & $\Q(s)$\\
$(f)$ & $f$ \normalfont primitive, irreducible in $\Q[s]$ & $1$ & $\frac{\Q[s]}{(f)}$\\
$(p)$ & $p$ \normalfont a rational prime & $1$ & $\mathbb F_p(s)$\\
$(p,\widetilde g)$ & $g$ \normalfont monic irreducible in $\mathbb F_p[s]$ & $2$ &
     $\frac{\mathbb F_p[s]}{(g)}$\\
\bottomrule
\end{tabular}
\end{center}
Here $f\in\Z[s]$ is nonconstant and is taken up to sign, and
$\widetilde g$ is any integral lift of $g$.
The spectrum is irreducible of dimension $2$, with generic point
$\mathfrak n_n$. Its closed points are those in the last row.
The generic point specializes to every point. From height one the
strict specializations are $(p)$ to $(p,\widetilde g)$ and $(f)$ to
$(p,\widetilde g)$ when $g$ divides $f\bmod p$.
\end{theorem}

\begin{proof}
Every nonempty $F$ is linked to itself, since the reduced link of any of its vertices
embeds in $F$. Thus $a_F^2=0$. Any element of $\mathfrak n_n$ lies
in an ideal generated by finitely many such classes. An ideal generated
by $r$ square-zero elements has zero $(r+1)$-st power, since a product
of $r+1$ generators repeats a factor. The ideal $\mathfrak n_n$ is
therefore nil. For $n\geqslant3$, killing its generators leaves $\Z[s]$ by
Theorem~\ref{thm:main}, since the empty graph is unlinked to itself.
For $n=2$, Proposition~\ref{prop:n-two} gives $\Theta(\graphs_2)=\Z[s]$.
This identifies the nilradical, as in Proposition~\ref{prop:reduced}.

Every prime contains $\mathfrak n_n$, so reduction identifies the
underlying spaces and the residue fields
\cite[Tag~0BR6]{SpecStacks}. The inclusion $S\hookrightarrow \Theta(\graphs_n)$
splits the quotient map $\tau^{(n)}_{\mathrm{red}}$. After a base change $S\to D$ the augmentation
$D\otimes_S \Theta(\graphs_n)\to D$ is still split, and its kernel is generated by
the images of the nonempty conic classes. Each element of the kernel
is again nilpotent by the finite-generator argument. Hence the
projection remains a homeomorphism after every base change.

A prime of $S$ contracting to $(0)$ in $\Z$ extends to a prime of
$\Q[s]$. These are zero and the ideals generated by irreducible
polynomials. Gauss's lemma gives the primitive generators on
contraction. Primes over $(p)$ are the inverse images of the primes of
$\mathbb F_p[s]$. Taking the fraction field of each prime quotient
gives the displayed residue fields.

A primitive $f$ cannot belong to $(p)$, and
$(f)\subseteq(p,\widetilde g)$ precisely when $g\mid(f\bmod p)$.
Choose a prime avoiding the leading coefficient of $f$. The reduction
is nonconstant and has an irreducible factor, giving a closed
specialization of $(f)$. The two polynomial rings over fields have
no strict inclusions between their nonzero prime ideals. This proves
the asserted specialization rules and heights. In particular,
$(0)\subsetneq(p)\subsetneq(p,s)$ gives a chain of length two, and
the unique minimal prime of $\Theta(\graphs_n)$ is $\mathfrak n_n$.
\end{proof}

Put $\overline s=b_\varnothing$ and let $\overline{\mathfrak n}_n$ be the
ideal of nonempty anticonic generators, with $\overline{\mathfrak n}_2=0$.
For $n\geqslant2$, Lemma~\ref{lem:complementation} gives
\[
 \Theta(\graphs_n)\xrightarrow{\ \sim\ }\Theta(\overline{\graphs}_n),
 \qquad a_F\longmapsto b_{\overline F}.
\]
This isomorphism carries
$s$ to $\overline s$ and $\mathfrak n_n$ to $\overline{\mathfrak n}_n$.
Thus the two spectra are isomorphic as schemes. In the barred ring the
prime over $\mathfrak q\subseteq\Z[\overline s]$ is
\[
  (\overline\tau^{(n)}_{\mathrm{red}})^{-1}(\mathfrak q)
  =\overline{\mathfrak n}_n+\mathfrak q\Theta(\overline{\graphs}_n).
\]
Its height, specializations, and residue field are those of
Theorem~\ref{thm:spec-primes} with $s$ replaced by $\overline s$.

\begin{corollary}\label{cor:spec-local}
Let $\mathfrak P$ lie over $\mathfrak q\in\operatorname{Spec}S$.
The local ring at $\mathfrak P$ and the coordinate ring of the fiber
over $\mathfrak q$ are respectively
\[
 \Theta(\graphs_n)_{\mathfrak P}=S_{\mathfrak q}\otimes_S \Theta(\graphs_n),\qquad
 \kappa(\mathfrak q)\otimes_S \Theta(\graphs_n).
\]
For $n\geqslant3$, their multiplication and additive decompositions
are obtained by the corresponding scalar extensions in
\eqref{eq:spec-module}. Each fiber has one point with residue field
$\kappa(\mathfrak q)$. Over $S$ the projection is flat everywhere
for $n=2$ and exactly over $D(s)$ for $n\geqslant3$. The ring $\Theta(\graphs_n)$ is free as a $\Z$-module.
\end{corollary}

\begin{proof}
In $S_{\mathfrak q}\otimes_S \Theta(\graphs_n)$ the quotient by the extended nil
ideal is $S_{\mathfrak q}$. An element reducing to a unit is a unit
by the finite geometric series for a nilpotent. This gives a local
ring with the required localization property. The same argument over
$\kappa(\mathfrak q)$ gives the assertion about the fiber.

For $n=2$ the projection is the identity. Suppose $n\geqslant3$. If $s\notin\mathfrak q$, the isolated-vertex summands vanish in
both scalar extensions, and the remaining summands are free. If
$s\in\mathfrak q$, every allowed monomial $m_\sigma$ survives in
the fiber, and the isolated-vertex summands in the local ring have
coefficient module $\frac{S_{\mathfrak q}}{sS_{\mathfrak q}}$. In particular,
$s$ kills the nonzero $a_{\pt}$ there. Since multiplication by $s$
is injective on $S_{\mathfrak q}$, the local ring cannot be flat
over $S_{\mathfrak q}$. Finally, the monomial basis is a $\Z$-basis.
\end{proof}

For $\Theta(\overline{\graphs}_n)$ the same formulas hold for the
$b_F$, with coefficient ring $\Z[\overline s]$ and linked relation
$F\sim_+L$ if $\overline F\sim_-\overline L$. A universal vertex of
$F$ becomes an isolated vertex of $\overline F$. Thus the summands
killed by $\overline s$ are precisely those indexed by a base with a
universal vertex.

\begin{proof}[Proof of Theorem~\ref{thm:structure}]
Part~(a) is the monomial basis of Section~\ref{sec:monomial-basis}, and
torsion-freeness is part of Corollary~\ref{cor:rank}. In part~(b),
Theorem~\ref{thm:spec-primes} identifies the nilradical with $\mathfrak n_n$
and the reduced quotient with $\Z[s]$ (see also
Proposition~\ref{prop:reduced}); its proof gives the splitting, and its
statement gives the universal homeomorphism. Part~(c) is
Corollary~\ref{cor:rank}.
\end{proof}

\section{Small values of \texorpdfstring{$n$}{n} and the nilradical}\label{sec:small-n}

This section corresponds to Section~\ref{ss:small}. We treat the cases
$n=3$, $n=4$ and $n\geqslant5$, and then determine the powers of the
nilradical for every~$n$. Theorem~\ref{thm:spec-threshold} proves the last
column of Table~\ref{tab:n}.

\subsection{The triangle-free case}\label{sec:triangle-free}
The triangle-free case was announced in \cite[Section~4.2]{NeTh}.
Here $s=a_{\varnothing}$ and $p=a_{\pt}$ generate the theta ring as a
$\Z$-algebra. Among the classes $\graphs_n$ with $n\geqslant2$, finite
generation occurs precisely for $n=2,3$ (see Corollary~\ref{cor:rank}).

\TriangleFreeTheorem*

\begin{proof}
The only false-twin-free edgeless graphs are $\varnothing$ and
$\pt$. {The point is linked to both bases, while the empty graph
is linked only to the point. This gives the stated presentation.}
Every nonempty independent set contributes
$a_{\pt}$ to the conic expansion. Independent supersets of $H$
are exactly the sets $H\cup X$, where $X$ is independent in
$G\setminus N_G[H]$. Their signed sum is
$I_{G\setminus N_G[H]}(-1)$. If $H=\varnothing$, its empty superset
contributes $a_{\varnothing}$ rather than $a_{\pt}$, giving the
term $(s-p)\,\delta_{H,\varnothing}$.
\end{proof}

\begin{example}
The empty base gives $t^{(3)}[\varnothing;\varnothing]=a_{\varnothing}$.
For the one-vertex base,
\[
  t^{(3)}[\pt;V(\pt)]=a_{\pt},\qquad
  t^{(3)}[\pt;\varnothing]=a_{\varnothing}-a_{\pt}-1.
\]
\end{example}

\subsection{The case \texorpdfstring{$n=4$}{n=4}}

\par\begingroup
For $K_4$-free graphs the theta ring already requires infinitely many
generators over $\Z$. Its quadratic relations still have a simple
form. This is the last value of $n$ for which every product of two
conic generators with nonempty bases vanishes.

\begin{theorem}\label{thm:theta-four}
Put $s=a_{\varnothing}$ and let $\mathscr T=\mathscr F_4^-\setminus\{\varnothing\}$,
the set of isomorphism classes of nonempty false-twin-free triangle-free
graphs. The conic classes induce an isomorphism
\[
 \Theta(\graphs_4)\cong
 \frac{\Z[s,a_F:F\in\mathscr T]}
      {\langle a_Fa_L:F,L\in\mathscr T\rangle+
       \langle s a_F:F\in\mathscr T,\ F\text{ has an isolated vertex}\rangle}.
\]
The nonzero quadratic conic monomials are $s^2$ and the $s a_F$ for
$F\in\mathscr T$ without isolated vertices.
\end{theorem}
\begin{proof}
Since $F$ is triangle-free, $F[N_F(v)]$ is edgeless. Thus $\lambda_F(v)$
is $\varnothing$ if $v$ is isolated and $\pt$ otherwise. Both embed in
every nonempty graph, so $F\sim_- L$ for all $F,L\in\mathscr T$.

The empty graph has no vertex, so $F\sim_-\varnothing$ exactly when
$F$ has an isolated vertex, and $\varnothing\not\sim_-\varnothing$.
Theorem~\ref{thm:main} now gives the stated presentation. For example,
$s a_{K_2}\ne0$.
\end{proof}
\par\endgroup

\subsection{The case \texorpdfstring{$n\geqslant5$}{n>=5}}\label{sec:five}

\par\begingroup
The theta ring remains infinitely generated for $n\geqslant5$,
and two nonempty conic bases can be unlinked. For $F,L\in\mathscr F_n^-$,
Theorem~\ref{thm:main} gives $a_Fa_L=0$ precisely when $F$ and $L$
are linked in the sense of Definition~\ref{intro:def-linked}. The following
pair (Figure~\ref{fig:five-bases}) already gives a nonzero product for $n=5$.

\begin{proposition}\label{prop:five-unlinked}
Let $\mathrm{Ico}$ be the icosahedral graph. Let $\mathrm{Bd}$ be the graph on a $3\times5$
board in which two squares are adjacent if and only if they differ in
both row and column. Then
\[
  a_{\mathrm{Ico}}a_{\mathrm{Bd}}\ne0 \qquad \text{in }\Theta(\graphs_5).
\]
\end{proposition}
\par\endgroup

\begingroup
\font\boardnumberfont=cmbx6 at 7pt\relax
\font\cubenumberfont=cmbx6 at 6.7pt\relax

\tikzset{edge/.style={draw=black!50,line width=.52pt},link/.style={draw=graphblue,line width=1pt},spoke/.style={draw=graphvermilion,line width=.8pt},chosen/.style={draw=graphvermilion,fill=graphvermilion!17,line width=.9pt},near/.style={draw=graphblue,fill=graphblue!14,line width=.75pt},other/.style={draw=black,fill=white,line width=.7pt},boardnum/.style={font=\boardnumberfont,inner sep=0pt},cubenum/.style={font=\cubenumberfont,inner sep=0pt},panel/.style={font=\rmfamily\bfseries\small},coordlabel/.style={font=\rmfamily\scriptsize},rowname/.style={font=\rmfamily\bfseries\scriptsize},linktitle/.style={font=\normalsize}}

\begin{figure}[!htbp]
\centering
\resizebox{.94\linewidth}{!}{%
\begin{tikzpicture}[x=.38pt,y=-.38pt]
\path[use as bounding box] (0,0) rectangle (1260,542);
\node[panel] at (280.000,20.000) {$\mathrm{Ico}$~~Icosahedral graph};
\node[panel] at (860.000,20.000) {$\mathrm{Bd}$~~Board graph};
\draw[edge] (13.240,495.200) -- (545.620,495.200);
\draw[edge] (13.240,495.200) -- (280.000,100.000);
\draw[edge] (545.620,495.200) -- (403.411,424.772);
\draw[edge] (545.620,495.200) -- (280.000,100.000);
\draw[edge] (545.620,495.200) -- (384.351,311.674);
\draw[edge] (545.620,495.200) -- (279.471,467.052);
\draw[edge] (403.411,424.772) -- (336.089,335.541);
\draw[edge] (403.411,424.772) -- (384.351,311.674);
\draw[edge] (403.411,424.772) -- (279.471,467.052);
\draw[edge] (403.411,424.772) -- (279.539,419.318);
\draw[edge] (336.089,335.541) -- (279.797,240.855);
\draw[edge] (336.089,335.541) -- (384.351,311.674);
\draw[edge] (336.089,335.541) -- (279.539,419.318);
\draw[edge] (336.089,335.541) -- (223.232,335.541);
\draw[edge] (279.797,240.855) -- (280.000,100.000);
\draw[edge] (279.797,240.855) -- (384.351,311.674);
\draw[edge] (279.797,240.855) -- (223.232,335.541);
\draw[edge] (279.797,240.855) -- (175.038,311.674);
\draw[edge] (280.000,100.000) -- (384.351,311.674);
\draw[edge] (280.000,100.000) -- (175.038,311.674);
\draw[link] (13.240,495.200) -- (279.471,467.052);
\draw[link] (13.240,495.200) -- (175.038,311.674);
\draw[link] (279.471,467.052) -- (279.539,419.318);
\draw[link] (279.539,419.318) -- (223.232,335.541);
\draw[link] (223.232,335.541) -- (175.038,311.674);
\draw[spoke] (13.240,495.200) -- (155.653,424.772);
\draw[spoke] (155.653,424.772) -- (279.471,467.052);
\draw[spoke] (155.653,424.772) -- (279.539,419.318);
\draw[spoke] (155.653,424.772) -- (223.232,335.541);
\draw[spoke] (155.653,424.772) -- (175.038,311.674);
\filldraw[near] (13.240,495.200) circle[radius=3.15pt];
\filldraw[other] (545.620,495.200) circle[radius=3.15pt];
\filldraw[other] (403.411,424.772) circle[radius=3.15pt];
\filldraw[other] (336.089,335.541) circle[radius=3.15pt];
\filldraw[other] (279.797,240.855) circle[radius=3.15pt];
\filldraw[other] (280.000,100.000) circle[radius=3.15pt];
\filldraw[chosen] (155.653,424.772) circle[radius=3.15pt];
\filldraw[near] (279.471,467.052) circle[radius=3.15pt];
\filldraw[near] (279.539,419.318) circle[radius=3.15pt];
\filldraw[near] (223.232,335.541) circle[radius=3.15pt];
\filldraw[near] (175.038,311.674) circle[radius=3.15pt];
\filldraw[other] (384.351,311.674) circle[radius=3.15pt];
\draw[edge] (845.000,145.350) -- (627.541,474.750);
\draw[edge] (845.000,145.350) -- (709.380,427.500);
\draw[edge] (845.000,145.350) -- (750.300,403.875);
\draw[edge] (845.000,145.350) -- (791.220,380.250);
\draw[edge] (845.000,145.350) -- (1062.459,474.750);
\draw[edge] (845.000,145.350) -- (980.620,427.500);
\draw[edge] (845.000,145.350) -- (939.700,403.875);
\draw[edge] (845.000,145.350) -- (898.780,380.250);
\draw[edge] (845.000,192.600) -- (627.541,474.750);
\draw[edge] (845.000,192.600) -- (668.461,451.125);
\draw[edge] (845.000,192.600) -- (750.300,403.875);
\draw[edge] (845.000,192.600) -- (791.220,380.250);
\draw[edge] (845.000,192.600) -- (1062.459,474.750);
\draw[edge] (845.000,192.600) -- (1021.539,451.125);
\draw[edge] (845.000,192.600) -- (939.700,403.875);
\draw[edge] (845.000,192.600) -- (898.780,380.250);
\draw[edge] (845.000,239.850) -- (627.541,474.750);
\draw[edge] (845.000,239.850) -- (668.461,451.125);
\draw[edge] (845.000,239.850) -- (709.380,427.500);
\draw[edge] (845.000,239.850) -- (791.220,380.250);
\draw[edge] (845.000,239.850) -- (1062.459,474.750);
\draw[edge] (845.000,239.850) -- (1021.539,451.125);
\draw[edge] (845.000,239.850) -- (980.620,427.500);
\draw[edge] (845.000,239.850) -- (898.780,380.250);
\draw[edge] (845.000,287.100) -- (627.541,474.750);
\draw[edge] (845.000,287.100) -- (668.461,451.125);
\draw[edge] (845.000,287.100) -- (709.380,427.500);
\draw[edge] (845.000,287.100) -- (750.300,403.875);
\draw[edge] (845.000,287.100) -- (1062.459,474.750);
\draw[edge] (845.000,287.100) -- (1021.539,451.125);
\draw[edge] (845.000,287.100) -- (980.620,427.500);
\draw[edge] (845.000,287.100) -- (939.700,403.875);
\draw[edge] (627.541,474.750) -- (1021.539,451.125);
\draw[edge] (627.541,474.750) -- (980.620,427.500);
\draw[edge] (627.541,474.750) -- (939.700,403.875);
\draw[edge] (627.541,474.750) -- (898.780,380.250);
\draw[edge] (668.461,451.125) -- (1062.459,474.750);
\draw[edge] (709.380,427.500) -- (1062.459,474.750);
\draw[edge] (750.300,403.875) -- (1062.459,474.750);
\draw[edge] (791.220,380.250) -- (1062.459,474.750);
\draw[link] (668.461,451.125) -- (980.620,427.500);
\draw[link] (668.461,451.125) -- (939.700,403.875);
\draw[link] (668.461,451.125) -- (898.780,380.250);
\draw[link] (709.380,427.500) -- (1021.539,451.125);
\draw[link] (709.380,427.500) -- (939.700,403.875);
\draw[link] (709.380,427.500) -- (898.780,380.250);
\draw[link] (750.300,403.875) -- (1021.539,451.125);
\draw[link] (750.300,403.875) -- (980.620,427.500);
\draw[link] (750.300,403.875) -- (898.780,380.250);
\draw[link] (791.220,380.250) -- (1021.539,451.125);
\draw[link] (791.220,380.250) -- (980.620,427.500);
\draw[link] (791.220,380.250) -- (939.700,403.875);
\draw[spoke] (845.000,98.100) -- (668.461,451.125);
\draw[spoke] (845.000,98.100) -- (709.380,427.500);
\draw[spoke] (845.000,98.100) -- (750.300,403.875);
\draw[spoke] (845.000,98.100) -- (791.220,380.250);
\draw[spoke] (845.000,98.100) -- (1021.539,451.125);
\draw[spoke] (845.000,98.100) -- (980.620,427.500);
\draw[spoke] (845.000,98.100) -- (939.700,403.875);
\draw[spoke] (845.000,98.100) -- (898.780,380.250);
\filldraw[chosen] (845.000,98.100) circle[radius=5.1pt];
\node[boardnum] at (845.000,98.100) {1};
\filldraw[other] (845.000,145.350) circle[radius=5.1pt];
\node[boardnum] at (845.000,145.350) {2};
\filldraw[other] (845.000,192.600) circle[radius=5.1pt];
\node[boardnum] at (845.000,192.600) {3};
\filldraw[other] (845.000,239.850) circle[radius=5.1pt];
\node[boardnum] at (845.000,239.850) {4};
\filldraw[other] (845.000,287.100) circle[radius=5.1pt];
\node[boardnum] at (845.000,287.100) {5};
\filldraw[other] (627.541,474.750) circle[radius=5.1pt];
\node[boardnum] at (627.541,474.750) {1};
\filldraw[near] (668.461,451.125) circle[radius=5.1pt];
\node[boardnum] at (668.461,451.125) {2};
\filldraw[near] (709.380,427.500) circle[radius=5.1pt];
\node[boardnum] at (709.380,427.500) {3};
\filldraw[near] (750.300,403.875) circle[radius=5.1pt];
\node[boardnum] at (750.300,403.875) {4};
\filldraw[near] (791.220,380.250) circle[radius=5.1pt];
\node[boardnum] at (791.220,380.250) {5};
\filldraw[other] (1062.459,474.750) circle[radius=5.1pt];
\node[boardnum] at (1062.459,474.750) {1};
\filldraw[near] (1021.539,451.125) circle[radius=5.1pt];
\node[boardnum] at (1021.539,451.125) {2};
\filldraw[near] (980.620,427.500) circle[radius=5.1pt];
\node[boardnum] at (980.620,427.500) {3};
\filldraw[near] (939.700,403.875) circle[radius=5.1pt];
\node[boardnum] at (939.700,403.875) {4};
\filldraw[near] (898.780,380.250) circle[radius=5.1pt];
\node[boardnum] at (898.780,380.250) {5};
\node[rowname] at (845.000,68.100) {A};
\node[rowname] at (601.541,484.750) {B};
\node[rowname] at (1088.459,484.750) {C};
\node[coordlabel] at (1060.500,67.000) {1};
\node[coordlabel] at (1095.500,67.000) {2};
\node[coordlabel] at (1130.500,67.000) {3};
\node[coordlabel] at (1165.500,67.000) {4};
\node[coordlabel] at (1200.500,67.000) {5};
\node[coordlabel] at (1025.000,99.500) {A};
\path[draw=black!45,line width=.35pt,fill=graphvermilion!17] (1043.000,82.000) rectangle (1078.000,117.000);
\fill[graphvermilion] (1060.500,99.500) circle[radius=1.8pt];
\path[draw=black!45,line width=.35pt,fill=white] (1078.000,82.000) rectangle (1113.000,117.000);
\path[draw=black!45,line width=.35pt,fill=white] (1113.000,82.000) rectangle (1148.000,117.000);
\path[draw=black!45,line width=.35pt,fill=white] (1148.000,82.000) rectangle (1183.000,117.000);
\path[draw=black!45,line width=.35pt,fill=white] (1183.000,82.000) rectangle (1218.000,117.000);
\node[coordlabel] at (1025.000,134.500) {B};
\path[draw=black!45,line width=.35pt,fill=white] (1043.000,117.000) rectangle (1078.000,152.000);
\path[draw=black!45,line width=.35pt,fill=graphblue!14] (1078.000,117.000) rectangle (1113.000,152.000);
\path[draw=black!45,line width=.35pt,fill=graphblue!14] (1113.000,117.000) rectangle (1148.000,152.000);
\path[draw=black!45,line width=.35pt,fill=graphblue!14] (1148.000,117.000) rectangle (1183.000,152.000);
\path[draw=black!45,line width=.35pt,fill=graphblue!14] (1183.000,117.000) rectangle (1218.000,152.000);
\node[coordlabel] at (1025.000,169.500) {C};
\path[draw=black!45,line width=.35pt,fill=white] (1043.000,152.000) rectangle (1078.000,187.000);
\path[draw=black!45,line width=.35pt,fill=graphblue!14] (1078.000,152.000) rectangle (1113.000,187.000);
\path[draw=black!45,line width=.35pt,fill=graphblue!14] (1113.000,152.000) rectangle (1148.000,187.000);
\path[draw=black!45,line width=.35pt,fill=graphblue!14] (1148.000,152.000) rectangle (1183.000,187.000);
\path[draw=black!45,line width=.35pt,fill=graphblue!14] (1183.000,152.000) rectangle (1218.000,187.000);
\end{tikzpicture}
}
\caption{{The bases $\mathrm{Ico},\mathrm{Bd}$. Vermilion marks the chosen vertex and
blue its induced neighborhood. In $\mathrm{Bd}$ the rays are rows and the labels
are columns. The inset shows $N_{\mathrm{Bd}}(A1)$.}}\label{fig:five-bases}
\end{figure}
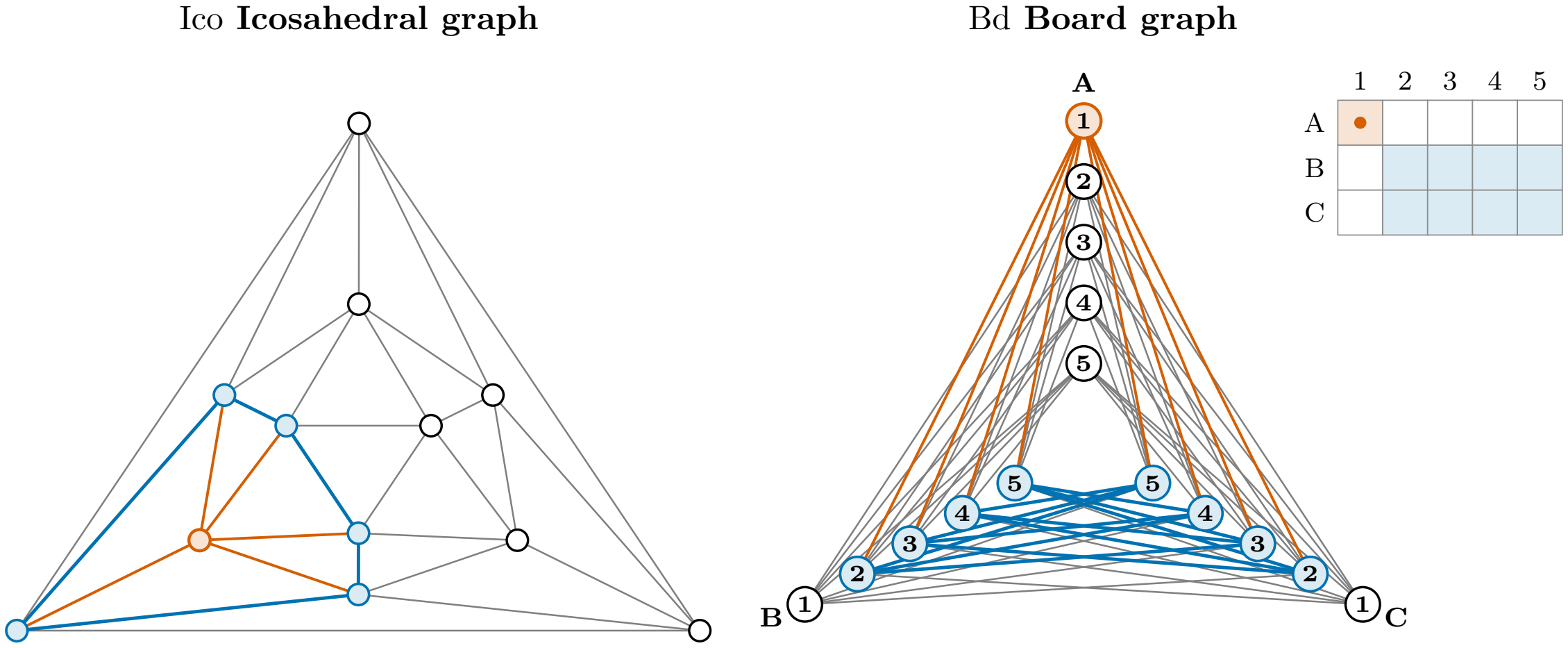

\begin{proof}[Proof of Proposition~\ref{prop:five-unlinked}]
{For every $v\in V(\mathrm{Ico})$, one has $\mathrm{Ico}[N_{\mathrm{Ico}}(v)]\cong C_5$.
In $\mathrm{Bd}$, the set $N_{\mathrm{Bd}}(A1)$ consists of the squares in rows $B,C$ and
columns $2,3,4,5$. Each of these two rows is independent. Between
them all edges are present except the four same-column pairs, which
form a matching $M$. Thus $\mathrm{Bd}[N_{\mathrm{Bd}}(A1)]\cong K_{4,4}\setminus M$, the
cube. The same description holds at every vertex by permuting rows
and columns.}

\begin{figure}[H]
\centering
\resizebox{.94\linewidth}{!}{%
\begin{tikzpicture}[x=1pt,y=-1pt]
\path[use as bounding box] (0,0) rectangle (473,146);
\node[linktitle] at (104.000,9.000) {$\mathrm{Ico}[N_{\mathrm{Ico}}(v)]\cong C_5$};
\node[linktitle] at (345.000,9.000) {$\mathrm{Bd}[N_{\mathrm{Bd}}(A1)]\cong K_{4,4}\setminus M$};
\draw[link,line width=1.15pt] (104.000,36.000) -- (149.651,69.167);
\draw[link,line width=1.15pt] (149.651,69.167) -- (132.214,122.833);
\draw[link,line width=1.15pt] (132.214,122.833) -- (75.786,122.833);
\draw[link,line width=1.15pt] (75.786,122.833) -- (58.349,69.167);
\draw[link,line width=1.15pt] (58.349,69.167) -- (104.000,36.000);
\filldraw[near] (104.000,36.000) circle[radius=3.4pt];
\filldraw[near] (149.651,69.167) circle[radius=3.4pt];
\filldraw[near] (132.214,122.833) circle[radius=3.4pt];
\filldraw[near] (75.786,122.833) circle[radius=3.4pt];
\filldraw[near] (58.349,69.167) circle[radius=3.4pt];
\draw[link,line width=1.15pt] (293.970,62.560) -- (367.680,62.560);
\draw[link,line width=1.15pt] (293.970,62.560) -- (322.320,35.830);
\draw[link,line width=1.15pt] (293.970,62.560) -- (293.970,128.170);
\draw[link,line width=1.15pt] (322.320,101.440) -- (396.030,101.440);
\draw[link,line width=1.15pt] (322.320,101.440) -- (322.320,35.830);
\draw[link,line width=1.15pt] (322.320,101.440) -- (293.970,128.170);
\draw[link,line width=1.15pt] (367.680,128.170) -- (396.030,101.440);
\draw[link,line width=1.15pt] (367.680,128.170) -- (367.680,62.560);
\draw[link,line width=1.15pt] (367.680,128.170) -- (293.970,128.170);
\draw[link,line width=1.15pt] (396.030,35.830) -- (396.030,101.440);
\draw[link,line width=1.15pt] (396.030,35.830) -- (367.680,62.560);
\draw[link,line width=1.15pt] (396.030,35.830) -- (322.320,35.830);
\filldraw[near] (293.970,62.560) circle[radius=6.55pt];
\node[cubenum] at (293.970,62.560) {B2};
\filldraw[near] (367.680,62.560) circle[radius=6.55pt];
\node[cubenum] at (367.680,62.560) {C3};
\filldraw[near] (367.680,128.170) circle[radius=6.55pt];
\node[cubenum] at (367.680,128.170) {B4};
\filldraw[near] (293.970,128.170) circle[radius=6.55pt];
\node[cubenum] at (293.970,128.170) {C5};
\filldraw[near] (322.320,35.830) circle[radius=6.55pt];
\node[cubenum] at (322.320,35.830) {C4};
\filldraw[near] (396.030,35.830) circle[radius=6.55pt];
\node[cubenum] at (396.030,35.830) {B5};
\filldraw[near] (396.030,101.440) circle[radius=6.55pt];
\node[cubenum] at (396.030,101.440) {C2};
\filldraw[near] (322.320,101.440) circle[radius=6.55pt];
\node[cubenum] at (322.320,101.440) {B3};
\end{tikzpicture}
}
\caption{{The graphs induced on the open neighborhoods in
\mbox{Figure~\ref{fig:five-bases}}. Both are false-twin-free, so
applying $\rho$ gives the same graphs up to isomorphism.}}\label{fig:five-links}
\end{figure}
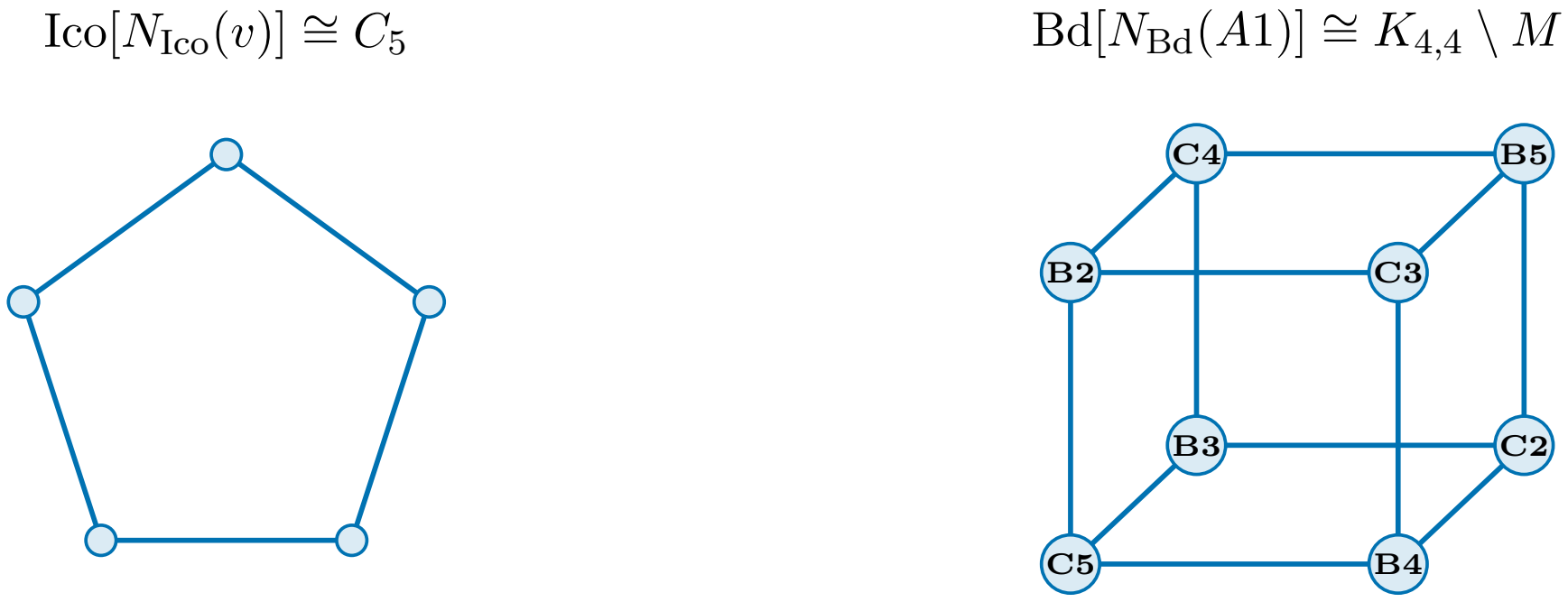

{Both graphs in \mbox{Figure~\ref{fig:five-links}} are
triangle-free, so $\mathrm{Ico}$ and $\mathrm{Bd}$ are $K_4$-free. The pentagon and the cube
are also false-twin-free. In the pentagon the five neighbor pairs are
distinct, and on each side of $K_{4,4}\setminus M$ each vertex omits
a different vertex of the opposite side. If either base had two false
twins, they would have a common neighbor, since neither base has an
isolated vertex. They would remain false twins in the graph induced
on its neighborhood. Hence $\mathrm{Ico},\mathrm{Bd}\in\mathscr F_5^-$, with reduced links
$C_5$ and $K_{4,4}\setminus M$, respectively.}

{In $\overline{\mathrm{Bd}}$, adjacent squares share a row or a column.
On an induced cycle of length at least four, consecutive edges must
alternate between rows and columns, since two successive steps in one
row or column give a chord. Such a cycle has even length. Since
$C_5\cong\notationchange{\overline{C}_5}$, it follows that $C_5$ does not embed in $\mathrm{Bd}$.}

{Conversely, the cube contains the independent set
$\{B2,B3,B4,B5\}$. Fix $v\in V(\mathrm{Ico})$. Outside the closed neighborhood
$N_{\mathrm{Ico}}[v]$ lie the antipode of $v$ and its five neighbors. These five
neighbors induce a pentagon. An independent set containing $v$ can
therefore contain at most two further vertices. Thus the cube does
not embed in $\mathrm{Ico}$. We conclude that $\mathrm{Ico}\not\sim_-\mathrm{Bd}$, and
\mbox{Theorem~\ref{thm:main}} gives $a_{\mathrm{Ico}}a_{\mathrm{Bd}}\ne0$.}
\end{proof}
\endgroup

\begin{remark}\label{rem:linked-products}
For every nonempty $F\in\graphs_{n-1}$, one has $a_F^2=0$.
Mixed products need not vanish: for example,
$a_{\varnothing}a_{K_2}\neq0$ for every $n\geqslant4$.
{For products with both bases nonempty, see
\mbox{Proposition~\ref{prop:conic-ideal-square}}.}
\end{remark}

The following proposition summarizes when a product of two conic
generators with nonempty bases can be nonzero.

\begin{proposition}\label{prop:conic-ideal-square}
One has $\mathfrak n_n^2=0$ for $n=3,4$ and
$\mathfrak n_n^2\ne0$ for every $n\geqslant5$.
\end{proposition}
\begin{proof}
The square is generated by the products $a_Fa_L$ with both bases
nonempty. For $n=3$ the only nonempty reduced base is $\pt$, and
$a_{\pt}^2=0$ by Theorem~\ref{thm:n3}.
Theorem~\ref{thm:theta-four} gives the assertion for $n=4$.
For $n\geqslant5$ the graphs $\mathrm{Ico},\mathrm{Bd}$ of Proposition~\ref{prop:five-unlinked}
still belong to $\mathscr F_n^-$, and linkedness depends only on the
two graphs. Thus $a_{\mathrm{Ico}}a_{\mathrm{Bd}}\ne0$ in each of these rings by
Theorem~\ref{thm:main}.
\end{proof}

\subsection{Conic products of arbitrary degree}\label{sec:arbitrary-degree}

By Proposition~\ref{prop:conic-ideal-square},
$\mathfrak n_n^2=0$ for $n=3,4$.
For $n\geqslant5$, the product $a_{\mathrm{Ico}}a_{\mathrm{Bd}}$ of
\mbox{Proposition~\ref{prop:five-unlinked}} extends to nonzero products
of every degree at least two in every fiber over $S$ and in every local ring
(Proposition~\ref{prop:spec-extension}).

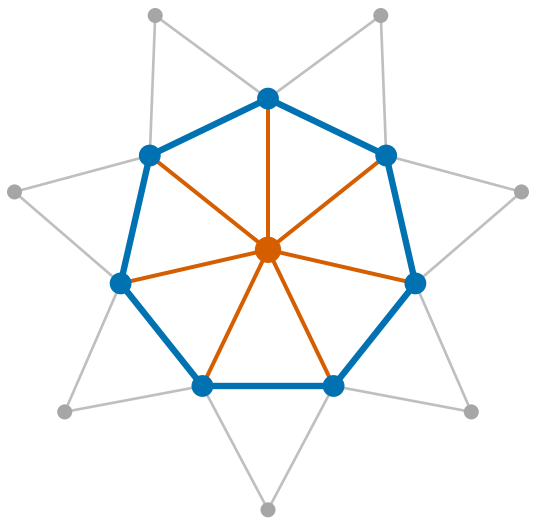
\begin{figure}[H]
\centering
\begin{tikzpicture}[x=1cm,y=1cm]
  \foreach \i in {0,...,6}{\coordinate (u\i) at ({90+360*\i/7}:1.0);}
  \foreach \i in {0,...,6}{\coordinate (w\i) at ({90+360*(\i+0.5)/7}:1.72);}
  \foreach \i [evaluate=\i as \j using {int(mod(\i+1,7))}] in {0,...,6}
    {\draw[black!25,line width=.5pt] (u\i)--(w\i)--(u\j);}
  \foreach \i in {0,...,6}{\draw[fig spoke] (0,0)--(u\i);}
  \foreach \i [evaluate=\i as \j using {int(mod(\i+1,7))}] in {0,...,6}
    {\draw[fig link edge] (u\i)--(u\j);}
  \foreach \i in {0,...,6}{\node[fig link vertex] at (u\i){};
    \node[circle,fill=black!35,inner sep=1pt] at (w\i){};}
  \node[fig chosen] at (0,0){};
\end{tikzpicture}
\caption{Locally, the graphs of Lemma~\ref{lem:spec-tiling} look like the
hyperbolic tessellation with $q$ triangles at each vertex (here $q=7$). The
neighborhood of every vertex induces the cycle $C_q$ (blue), which is
therefore its reduced link.}
\label{fig:heptagon}
\end{figure}

Recall from the proof of Proposition~\ref{prop:five-unlinked} that
the bases $\mathrm{Ico},\mathrm{Bd}$ are unlinked and belong to $\mathscr F_5^-$, with
reduced links
$C_5$ and the cube $K_{4,4}\setminus M$, respectively, where $M$ is a
perfect matching. To adjoin further factors to $a_{\mathrm{Ico}}a_{\mathrm{Bd}}$, we use bases
whose reduced links are longer cycles (Figure~\ref{fig:heptagon}).

\begin{lemma}\label{lem:spec-tiling}
For each $q\geqslant7$ there is a finite $K_4$-free, false-twin-free
graph in which the induced neighborhood of each vertex is
$C_q$. It has no induced cycle of length $m$ with $4\leqslant m<q$.
\end{lemma}

\begin{proof}
Consider the regular triangular tessellation of the hyperbolic plane
with $q$ triangles at each vertex. Its symmetry group acts
transitively on the vertices and has finite vertex stabilizers.
It is a finitely generated linear group and hence is residually finite
by Malcev's theorem~\cite{SpecMalcev}. For the tessellation and
the finite quotient construction, see
\cite[Sections~4.5 and~7.1]{SpecCLST}.

In the tessellation a simple cycle of length $m$ bounds a finite
triangulated disk. Let $u$ be the number of interior vertices. If
$m\geqslant4$ and the cycle is induced, then $u\geqslant1$, since a
triangulation of an $m$-gon without interior vertices requires a
chord. Each boundary vertex has degree at least $3$ in the disk.
Indeed, degree $2$ would give a triangle joining its two boundary
neighbors. If $m=3$ and the cycle does not bound a face, the same
bounds hold, since degree $2$ would make the boundary triangle a face.

Let $E$ and $T$ denote the numbers of edges and triangles of the disk.
Euler's formula $u+m-E+T=1$ and the edge count $3T=2E-m$ give
$E=3u+2m-3$. Every interior vertex has degree $q$. It follows that
\[
 3m\ \leqslant\sum_{v\,\text{on the boundary}}\deg_{\rm disk}(v)
       =2E-qu=4m-6-(q-6)u .
\]
Since $u\geqslant1$, we get $m\geqslant q$. In particular every
$3$-cycle bounds a face. Consecutive neighbors of a vertex are
adjacent around its $q$ incident faces. An additional edge between
neighbors would give a nonfacial triangle. Thus each vertex
neighborhood induces $C_q$.

Fix a vertex $v$. Only finitely many nonidentity symmetries $g$
satisfy $d(v,gv)\leqslant2q+1$, since the ball and the stabilizer
of $v$ are finite. For each of these elements take a finite quotient in which its image
is nontrivial. The intersection of the kernels is a finite-index
normal subgroup avoiding all of them. Transitivity and
normality give $d(w,gw)>2q+1$ at every vertex $w$ for every
nonidentity element $g$ of this subgroup.

In the finite quotient, each induced ball of radius $q$ is isomorphic
to the corresponding ball in the tessellation. Paths lift one edge at a
time, so the latter ball maps onto the former. Identifying two of its
vertices would give a displacement of at most $2q$. A new edge between
the images of $x,y$ would give $x\sim gy$ for some nonidentity $g$ and
hence $d(y,gy)\leqslant d(y,x)+1\leqslant2q+1$. Thus the ball embeds
as an induced subgraph. Every vertex neighborhood and every cycle of
length less than $q$ lies in such a ball.

It follows that all vertex neighborhoods in the quotient are $C_q$ and
there is no induced cycle of length $4,\ldots,q-1$. A $K_4$ would give
a triangle in a vertex neighborhood. Two false twins, together with two
nonadjacent vertices of their common $C_q$ neighborhood, would induce
a $4$-cycle. This proves the lemma.
\end{proof}

\begin{proposition}\label{prop:spec-extension}
There are bases $F_1,F_2,\ldots\in\mathscr F_5^-$ such that, for every
$n\geqslant5$ and every finite $J\subseteq\{1,2,\ldots\}$, the product
\[
             a_{\mathrm{Ico}}a_{\mathrm{Bd}}\prod_{j\in J}a_{F_j}
\]
spans a free $S$-summand of $\mathfrak n_n^{2+|J|}$. Its image is
nonzero in every local ring of $\Theta(\graphs_n)$ and in every fiber
over $S$.
\end{proposition}

\begin{proof}
Choose $q_1>15$ and take $F_1$ as in Lemma~\ref{lem:spec-tiling} for
$q=q_1$. Having chosen $F_1,\ldots,F_i$, choose
$q_{i+1}>\max\{q_i,|V(F_1)|,\ldots,|V(F_i)|\}$ and apply the lemma
with $q=q_{i+1}$ to obtain $F_{i+1}$. For every $v\in V(F_i)$ we have
$\lambda_{F_i}(v)\cong C_{q_i}$, since this cycle is false-twin-free.
If $i<j$, then $C_{q_j}$ has more vertices than $F_i$ and $F_j$
has no induced $C_{q_i}$. Thus $F_i\not\sim_-F_j$.

The graphs $\mathrm{Ico}$ and $\mathrm{Bd}$ have $12$ and $15$ vertices, respectively, so
neither contains $C_{q_i}$. Conversely, $F_i$ contains no induced
$C_5$ and no induced $C_4$. As the cube contains an induced $C_4$,
neither reduced link of the two original bases embeds in $F_i$.
Thus $\mathrm{Ico},\mathrm{Bd}$ and all the $F_i$ are pairwise unlinked. They are
$K_4$-free and have no isolated vertices. For every $n\geqslant5$ the
summand of \eqref{eq:spec-module} indexed by these two bases and the
$F_j$ for $j\in J$ is therefore free over $S$. Its generator has
$2+|J|$ nonempty factors, so the assertion follows from
Proposition~\ref{prop:spec-module} and Corollary~\ref{cor:spec-local}.
\end{proof}

\subsection[The powers of the nilradical at a point]{The powers of the nilradical at a point}\label{sec:nilradical-powers}

\par\begingroup
\begin{theorem}\label{thm:spec-threshold}
For $n\geqslant2$, the nonreduced locus of $\operatorname{Spec}\Theta(\graphs_n)$ and the powers of
its nilradical are as follows.
\begin{center}
\renewcommand{\arraystretch}{1.18}
\begin{tabular}{@{}c l l@{}}
\toprule
$n$ & \normalfont Nonreduced locus & \normalfont Nilradical\\
\midrule
$2$ & \normalfont empty & $0$\\
$3$ & $V(s)$ & $\bigl(\frac{S}{(s)}\bigr)a_{\pt}$, \normalfont square-zero\\
$4$ & $\mathbb A^1_{\Z}$ & \normalfont nonzero and square-zero\\
$\geqslant5$ & $\mathbb A^1_{\Z}$ & $\mathfrak n_n^r\ne0$ \normalfont for all $r\geqslant1$\\
\bottomrule
\end{tabular}
\end{center}
For $n\geqslant4$ every local ring and every fiber over $S$ is
non-Noetherian. For $n\geqslant5$ the nilradical has nonzero powers
of every order in each of these local rings and fibers. The same
assertions hold for $\Theta(\overline{\graphs}_n)$ over $\Z[\overline s]$.
\end{theorem}

\begin{proof}
For $n=2$ we have $\Theta(\graphs_2)=S$. For $n=3$, Theorem~\ref{thm:n3} gives
$\Theta(\graphs_3)=S\oplus \bigl(\frac{S}{(s)}\bigr)a_{\pt}$ with square-zero second
summand. This summand has a nonzero fiber exactly on $V(s)$. At $n=4$ the nilradical still has square zero by
\mbox{Theorem~\ref{thm:theta-four}}, and its support is now the whole line.
Indeed, for every $n\geqslant4$ the admissible base $K_2$ has no isolated
vertices, so $a_{K_2}$ spans a free $S$-summand and survives in every
stalk and fiber.

For $n\geqslant4$, the cycles $C_m$, $m\geqslant5$, give infinitely
many admissible reduced bases without isolated vertices. Distinct
vertices with the same two neighbors would lie on a $4$-cycle, so
each $C_m$ is false-twin-free. By \eqref{eq:spec-module}, their
classes give distinct free $S$-summands of
$\frac{\mathfrak n_n}{\mathfrak n_n^2}$. After localization at
$\mathfrak q$ and reduction to $\kappa(\mathfrak q)$ they remain
linearly independent. By the multiplication rule, the fiber nilradical modulo its square
therefore has infinite dimension over $\kappa(\mathfrak q)$.
A finitely generated ideal would give a finite-dimensional quotient
here, so the fiber ring is non-Noetherian. The fiber ring is a quotient
of the local ring by Corollary~\ref{cor:spec-local}, and hence the local
ring is non-Noetherian as well.

For $n\geqslant5$ and $r\geqslant2$, take $|J|=r-2$ in
Proposition~\ref{prop:spec-extension}. The indicated product belongs
to the $r$-th power of the nilradical and survives in every local ring
and fiber. The case $r=1$ follows from $a_{K_2}$.
Thus for $n\geqslant5$ every finitely generated subideal of $\mathfrak n_n$
is nilpotent, but $\mathfrak n_n$ is not. Lemma~\ref{lem:complementation}
gives the assertions for $\Theta(\overline{\graphs}_n)$.
\end{proof}
\par\endgroup

\section{Regularity and imaginary sorts}\label{sec:consequences}

Corollary~\ref{cor:nonregular} and Theorem~\ref{thm:eq}, the remaining results of
Section~\ref{ss:shape}, are proved in Sections~\ref{sec:nonregular} and~\ref{sec:imaginaries}, respectively. Both concern the framework of~\cite{HarSnoOligomorphic}:
the regularity of measures and the complete theta ring.

\Needspace{7\baselineskip}
\subsection{Regularity}\label{sec:nonregular}

\NonregularCorollary*

We show that adjoining a disjoint ordered edge has value zero over every
finite base. This also gives the obstruction after naming parameters.
\begin{proof}[Proof of Corollary~\ref{cor:nonregular}]
Add to $G$ an isolated vertex $y$, and then a vertex $x$ adjacent to $y$ only.
If $G$ has an isolated vertex $z$, then $y$ and $z$ are false twins and $x$ is
adjacent to exactly one of them, so the class of the second step vanishes
(Corollary~\ref{cor:separated-twins}(a)). Otherwise neither step
has a twin term in~\eqref{eq:tn-evaluation}. Every base in the expansion of the
second step contains the isolated vertex $y$, so by Definition~\ref{intro:def-linked}
and Theorem~\ref{thm:main} its conic class annihilates every generator $a_F$,
and hence the class of the first step. For $G=\varnothing$ this is the relation
$a_\varnothing a_\pt=0$: the ordered edges of $R_n$ form a set of measure zero.

In the language of~\cite{HarSnoOligomorphic}, the value of a measure on an embedding $X\to Y$
is the measure of the set of embeddings of $Y$ in $R_n$ that extend a fixed embedding
of~$X$; by homogeneity this set is transitive for the pointwise stabilizer of
the copy of~$X$. A measure is regular if its values on all transitive sets are
units, and quasi-regular if its restriction to some open subgroup is regular
\cite[Definition~3.18]{HarSnoOligomorphic}; regularity is inherited by open subgroups
\cite[Proposition~3.20]{HarSnoOligomorphic}. Let $U$ be an open subgroup of
$\operatorname{Aut}(R_n)$. It contains the pointwise stabilizer $U_A$ of a
finite set $A$ of vertices, and $U_A$ acts transitively on the ordered pairs of
adjacent vertices outside $A$ that have no neighbor in~$A$. The measure of
this set is the value on $R_n[A]\to R_n[A]\sqcup K_2$, which is zero and hence
not a unit. So the restriction of the measure to $U_A$ is not regular, and
neither is its restriction to~$U$. Finally, a homomorphism out of
$\Theta(\graphs_n^{\mathrm{eq}})$ restricts to $\Theta(\graphs_n)$, and the transitive set
above keeps its measure, so the same argument applies.
\end{proof}
\subsection[The theta ring with imaginaries]{\texorpdfstring{The theta ring of $\graphs_n^{\mathrm{eq}}$}{The theta ring with imaginaries}}\label{sec:imaginaries}

Write $T_n=T_{\graphs_n}$, and let $T_n^{\mathrm{eq}}$ be its
expansion by imaginary sorts. We use $\Theta(\graphs_n^{\mathrm{eq}})$
as shorthand for $\Theta(T_n^{\mathrm{eq}})$.
Recall that a theory has \emph{weak elimination of imaginaries}
if every imaginary element $e$ has a finite real tuple $c$ such that
$e\in\operatorname{dcl}^{\mathrm{eq}}(c)$ and
$c\in\operatorname{acl}^{\mathrm{eq}}(e)$.

Weak elimination of imaginaries gives a finite cover of each
imaginary orbit by a real tuple orbit. We compute the measure of the
imaginary orbit by dividing by the degree of the cover. The reduced
measure of \mbox{Proposition~\ref{prop:reduced}} accounts for the
denominators that can occur.

For a family of variables $(X_i)_{i\in I}$, write
$\Z\langle X_i:i\in I\rangle$ for the subring of $\Q[X_i:i\in I]$
consisting of polynomials that take integer values on $\Z^I$.
Every polynomial uses only finitely many variables. The products
$\prod_{i\in I}\binom{X_i}{m_i}$, where the $m_i$ are nonnegative
integers and only finitely many are nonzero, form a $\Z$-basis;
see \cite[Section~5.4]{HarSnoOligomorphic}.
For a torsion-free ring $A$, its \emph{binomial closure} is the
smallest subring of $\Q\otimes_{\Z}A$ containing $A$ and closed
under all operations
\[
 x\longmapsto\binom{x}{m}
   =\frac{x(x-1)\cdots(x-m+1)}{m!},\qquad m\geqslant0.
\]

Put $A_n=\Theta(\graphs_n)$, and recall $s$ and $\mathfrak n_n$ from
Definition~\ref{def:nonempty-conic-ideal}. By Theorem~\ref{thm:spec-primes}, $\mathfrak n_n$ is the kernel
of $\tau^{(n)}_{\mathrm{red}}\colon A_n\to\Z[s]$ for every $n\geqslant2$.

\EqTheorem*

The proof also gives generators and a presentation of this ring.

\begin{proposition}\label{prop:theta-eq}
For $n\geqslant3$, one has
\begin{equation}\label{eq:theta-eq}
 \begin{split}
 \Theta(\graphs_n^{\mathrm{eq}})
 &\cong\Z\left[\binom{a_F}{m}:
       F\in\mathscr F_n^-,\ m\geqslant0\right]\\
 &=\Z\langle s\rangle\oplus
       \bigl(\Q\otimes_{\Z}\mathfrak n_n\bigr)
       \ \subseteq\ \Q\otimes_{\Z}A_n.
 \end{split}
\end{equation}
The direct sum is additive, with multiplication inherited from
$\Q\otimes_{\Z}A_n$. In the variables $X_F$, we use the
same notation $I_n$ for the extension of the ideal in
\mbox{\eqref{eq:theta-n}} to the rational polynomial ring:
\[
 I_n=\langle X_FX_L:F,L\in\mathscr F_n^-,\ F\sim_-L\rangle
          \subseteq\Q[X_F:F\in\mathscr F_n^-].
\]
Then evaluation at $X_F=a_F$ gives
\begin{equation}\label{eq:theta-eq-presentation}
 \Theta(\graphs_n^{\mathrm{eq}})\cong
 \frac{\Z\langle X_F:F\in\mathscr F_n^-\rangle}
 {\Z\langle X_F:F\in\mathscr F_n^-\rangle\cap I_n}.
\end{equation}
For $n=2$, one has $\Theta(\graphs_2^{\mathrm{eq}})\cong
\Z\langle s\rangle$.
\end{proposition}

\begin{proof}[Proof of Theorem~\ref{thm:eq} and Proposition~\ref{prop:theta-eq}]
The class $\graphs_n$ is closed under free amalgamation: in a free
amalgam, a clique lies entirely in one of the two original graphs.
The weak elimination of imaginaries theorem for free homogeneous
structures therefore applies to $T_n$; see
\cite[Lemma~2.7]{MacTenFree} and
\cite[Theorem~1.1(a)]{ConantFree}. This also covers $n=2$, when the
limit is an infinite edgeless graph.

Real algebraic closure in $T_n$ is trivial. Indeed, over a finite
graph $A$, any one-point extension can be freely amalgamated with
arbitrarily many copies of itself over $A$. Homogeneity then gives
infinitely many realizations of the type of the new vertex over $A$.
Finite character gives the assertion over arbitrary parameter sets.

Put $\Gamma=\operatorname{Aut}(R_n)$ and $E_n=\Theta(T_n^{\mathrm{eq}})$.
In the language of stabilizer classes, $A_n$ uses the pointwise
stabilizers of finite real tuples, and $E_n$ uses all open subgroups
of $\Gamma$. To see how these are related, let $e$ be an imaginary,
let $c$ be a weak real code for $e$, and let $F$ be the set of entries
of $c$. The stabilizer of $e$ contains the pointwise stabilizer of
$F$. It also preserves $F$ setwise: each conjugate of an entry of $c$
over $e$ is algebraic over $e$, hence over $c$, and real algebraic
closure is trivial. By homogeneity the orbit of $e$ is therefore
$\operatorname{Emb}(F,R_n)/H$ for a subgroup $H\leqslant
\operatorname{Aut}(F)$. The ordered embeddings give a cover of degree
$|H|$.

It follows from \cite[Proposition~2.10]{NekSnoDistal}, applied with
all primes, that $A_n\to E_n$ is an isomorphism after tensoring with
$\Q$. By \cite[Theorem~5.1]{HarSnoOligomorphic}, $E_n$ is binomial
and in particular torsion-free. The ring $A_n$ is also torsion-free
by Corollary~\ref{cor:rank} for $n\geqslant3$ and by $A_2=\Z[s]$.
We may thus identify $A_n\subseteq E_n\subseteq\Q\otimes_{\Z}A_n$.

Consider a map to a transitive imaginary orbit. Pull it back along an
ordered real cover $\operatorname{Emb}(C,R_n)$ of its target.
Base change preserves its measure, and the pullback is a finite
union of orbits. On each orbit, adjoin the named tuple $C$ to a weak
real code for a point of the orbit. The same stabilizer argument gives
a cover by $\operatorname{Emb}(D,R_n)$ for a finite $D\supseteq C$,
with covering group $H\leqslant\operatorname{Aut}(D/C)$ fixing $C$
pointwise. The composite map to $\operatorname{Emb}(C,R_n)$ is
restriction of embeddings. Since a finite cover has measure its degree,
this orbit contributes $[C\hookrightarrow D]/|H|$.

We compute the reduction of this fraction. For a one-point extension
of a graph $L$ with neighborhood $U$, formula~\eqref{eq:tn-evaluation}
gives the reduced value
\[
  s\,\delta(U=\varnothing)-\#\{w\in V(L):N_L(w)=U\}.
\]
For $n=2$ this is the finite-set formula of Proposition~\ref{prop:n-two}.
Thus a step with nonzero reduced value adds either an isolated vertex
or a false twin of an existing vertex. Let $m_0$ be the number of
isolated vertices of $C$, and let $m_1,\ldots,m_r$ be the sizes of
its nonisolated false-twin classes. If the reduced value of
$[C\hookrightarrow D]$ is nonzero, factor the embedding into one-point
extensions. At each step the isolated class gains a vertex or one of
the other classes gains a copy. These classes remain distinguished by
their neighborhoods in $C$. If class $i$ gains $k_i$ vertices, the
product of the one-point values is
\[
 (s-m_0)_{k_0}\prod_{i=1}^r(-m_i)_{k_i},
 \qquad (z)_k=z(z-1)\cdots(z-k+1),\quad (z)_0=1.
\]
The group $H$ acts faithfully on the new vertices and preserves each
of their classes. Hence $|H|$ divides $\prod_{i=0}^r k_i!$. Dividing
the last display by $|H|$ gives
\[
 \frac{\prod_{i=0}^r k_i!}{|H|}
 \binom{s-m_0}{k_0}\prod_{i=1}^r\binom{-m_i}{k_i},
\]
which takes integer values at every integer $s$. The same conclusion
holds when the reduced value is zero. Summing over the orbits, we
obtain
\[
 E_n\ \subseteq\ \Z\langle s\rangle\oplus
                   (\Q\otimes_{\Z}\mathfrak n_n).
\]
Here the sum is direct since reduction restricts to the identity on
$\Q[s]$.

For the reverse inclusion, $E_n$ contains the binomial closure of
$A_n$, and this closure contains $\Z\langle s\rangle$. For $n=2$
this already gives equality. Suppose $n\geqslant3$.
For $F\ne\varnothing$, one has $a_F^2=0$, and hence
\[
 \binom{a_F}{m}=\frac{(-1)^{m-1}}{m}a_F
 \qquad(m\geqslant1).
\]
Consequently the binomial closure contains every rational
multiple of every nonempty conic generator. Multiplication by
$A_n$ shows that it contains $\Q\otimes_{\Z}\mathfrak n_n$.
The two inclusions now identify $E_n$ with the binomial
closure of $A_n$ and give the direct sum in \mbox{\eqref{eq:theta-eq}}.

For $n\geqslant3$, evaluate the integer-valued polynomial ring at
$X_F=a_F$. By the binomial basis above, its image is
generated by the $\binom{a_F}{m}$.
This image is closed under binomial operations: if a polynomial
$P$ takes integer values, so does $\binom{P}{m}$, and evaluation
commutes with these operations. Conversely, every binomial
subring containing the $a_F$ contains all these generators.
The image is therefore exactly the binomial closure of $A_n$.
Theorem~\ref{thm:main} identifies the kernel of evaluation on
$\Q[X_F:F\in\mathscr F_n^-]$ with $I_n$; restricting to
the integer-valued polynomial ring proves
\eqref{eq:theta-eq-presentation}.
\end{proof}

In particular, passage to imaginary sorts does not change the
rationalized ring, and
\[
 \Theta(\graphs_n^{\mathrm{eq}})_{\mathrm{red}}
   \cong\Z\langle s\rangle.
\]
For $n\geqslant3$, the ideal $\Q\otimes_{\Z}\mathfrak n_n$ is nil,
since each of its elements involves only finitely many square-zero
generators, and $\Z\langle s\rangle\subseteq\Q[s]$ is reduced.
The case $n=2$ is immediate.
In particular, the complete ring is never finitely generated over $\Z$.
The coefficients of finitely many polynomials in $\Q[s]$ involve only finitely
many primes in their denominators, whereas $\binom{s}{p}$ has leading
coefficient $1/p!$ for every prime $p$.

\Needspace{8\baselineskip}
\begin{corollary}[Field-valued measures]\label{cor:field-measure-extensions}
Fix $n\geqslant2$ and a field $k$. Let $\mu$ be a $k$-valued measure
on $\graphs_n$, and write $t=\mu(a_\varnothing)$ as before.
\begin{itemize}
\item $\operatorname{char}(k)=0$: $\mu$ extends uniquely to a $k$-valued
measure on $\graphs_n^{\mathrm{eq}}$.
\item $\operatorname{char}(k)=p>0$: $\mu$ extends to a $k$-valued measure
on $\graphs_n^{\mathrm{eq}}$ precisely when $t$ belongs to the prime
subfield $\mathbb F_p\subseteq k$. In that case the extensions are indexed
by the $p$-adic integers $z\in\Z_p$ whose residue modulo $p$ is $t$.
\end{itemize}
\end{corollary}
This follows immediately from the description of the reduced rings above.
For the positive-characteristic argument in the case of finite sets,
see~\cite[\S14.7]{HarSnoOligomorphic}.

\section{The Rado graph}\label{sec:stable-rings}

This section corresponds to Section~\ref{ss:rado}. Theorem~\ref{thm:allgraphs}
is proved in Section~\ref{sec:stable-measures} by letting $n$ tend to infinity. We deduce that the complete
theta ring of $\Aut(R)$ is nonzero (Corollary~\ref{cor:rado-complete}).

\subsection{The stable measures}\label{sec:stable-measures}

Let $\mathscr F^-=\bigcup_{n\geqslant3}\mathscr F_n^-$ and
$\mathscr F^+=\bigcup_{n\geqslant3}\mathscr F_n^+$ denote the
isomorphism classes of all finite false-twin-free and true-twin-free
graphs, respectively. For these graphs, we use the linked relations
$\sim_\pm$ of Section~\ref{sec:twin-cores}. The Henson theta ring and the
complement-Henson ring have the following presentations.
\begin{align*}
  \mathcal H&:=\frac{\Z[\alpha_F:F\in\mathscr F^-]}
       {\langle\alpha_F\alpha_L:
                     F,L\in\mathscr F^-,\ F\sim_-L\rangle},\\
  \overline{\mathcal H}&:=\frac{\Z[\beta_F:F\in\mathscr F^+]}
       {\langle\beta_F\beta_L:
                     F,L\in\mathscr F^+,\ F\sim_+L\rangle}.
\end{align*}
At stage $n\geqslant3$, a false-twin-free graph $F$ indexes a conic
generator precisely when $\omega(F)<n-1$. Whether two such bases are
linked depends only on the two graphs. Thus sending $a_F$ to the
generator with the same base at stage $n+1$ preserves the defining
relations. Setting the new generators to zero gives a retraction, so
the map is injective.

For a one-point extension in $\graphs_n$, the stage inclusion
sends $t^{(n)}[G;H]$ to $t^{(n+1)}[G;H]$ exactly when
$c_F(G,H)=0$ for every newly admissible reduced conic base $F$, that is,
for every such $F$ with $\omega(F)=n-1$.
For example, adjoin an isolated vertex to $K_2$. In the
conic expansion the empty subset contributes $s=a_\varnothing$, the two
singletons contribute $-2a_{\pt}$, and the whole edge contributes
$a_{K_2}$ as soon as its cone $K_3$ is admissible. Thus
\[
  t^{(3)}[K_2;\varnothing]=s-2a_{\pt},\qquad
 t^{(4)}[K_2;\varnothing]=s-2a_{\pt}+a_{K_2}.
\]

Every finite false-twin-free graph occurs at some stage. It follows that
$\mathcal H=\varinjlim_{n\geqslant3}\Theta(\graphs_n)$ with these maps.
Complementation gives
$\overline{\mathcal H}=\varinjlim_{n\geqslant3}\Theta(\overline{\graphs}_n)$
with the corresponding maps on anticonic generators.
Fix a one-point class $t[G;H]$. Once $n>|V(G)|+1$, every
induced subgraph of $G$ is an admissible base in both one-point
formulas. The coefficients $\notationchange{c_F}(G,H)$ and $\notationchange{\overline{c}_F}(G,H)$ in
\mbox{\eqref{eq:minus-coefficient}} and \mbox{\eqref{eq:plus-coefficient}}
and the twin counts depend only on $G$ and $H$. Thus the conic formula
gives a stable value in $\mathcal H$, and the anticonic formula gives
one in $\overline{\mathcal H}$. These values define measures on
$\graphs$ because each composition or amalgamation identity can be
checked at a single sufficiently large stage.

\AllGraphsTheorem*

In terms of the coefficients~\eqref{eq:minus-coefficient}
and~\eqref{eq:plus-coefficient}, the two measures are given by
\begin{align}
  \tau(t[G;H])
    &=\sum_{F\in\mathscr F^-}
                   \notationchange{c_F}(G,H)\alpha_F-\notationop{\tw}(G;H),
                   \label{eq:tau-infty}\\
  \overline\tau(t[G;H])
    &=\sum_{F\in\mathscr F^+}
                   \notationchange{\overline{c}_F}(G,H)\beta_F-\notationop{\bartw}(G;H).
                   \label{eq:taubar-infty}
\end{align}
Both sums have finite support.

\begin{proof}[Proof of Theorem~\ref{thm:allgraphs}]
Any fixed composition or amalgamation relation involves finitely
many finite graphs. Choose $n$ so large that every graph involved,
including all its amalgamations, has fewer than $n-1$ vertices.
The relation and all its amalgamations then belong to
$\graphs_n$, and formula~\eqref{eq:tau-infty} agrees on them
with~\eqref{eq:tn-evaluation} after sending $a_F$ to $\alpha_F$.
This substitution is well defined on~\eqref{eq:theta-n}, since
linkedness does not depend on $n$ and every linked product
vanishes in $\mathcal H$.
Theorem~\ref{thm:main} therefore supplies all the measure
relations. Measures on general embeddings are obtained by
multiplying along one-point factorizations; the same finite
argument shows independence of the factorization. Lemma~\ref{lem:complementation}
gives~\eqref{eq:taubar-infty}.

Finite support follows directly from the subset sums defining
$\notationchange{c_F}(G,H)$ and $\notationchange{\overline{c}_F}(G,H)$. If $F$ is false-twin-free, then
$\tau(a_F)=\alpha_F$; if $F$ is true-twin-free, then
$\overline\tau(b_F)=\beta_F$. Hence both maps are
surjective.\par
Each target contains a polynomial ring in its empty-graph parameter{,
$\alpha_{\varnothing}$ in} $\mathcal H$ {and
$\beta_{\varnothing}$ in} $\overline{\mathcal H}$.
As in Corollary~\ref{cor:rank}, the infinitely many variables remain
independent in degree one, so neither target is finitely generated
even after tensoring with $\Q$. These observations give the asserted
conclusions for $\Theta(\graphs)$.

Finally, the anticonic expansion gives
\[
  a_{\pt}=b_{\varnothing}-b_{\pt}-1.
\]
Composing $\overline\tau$ with the homomorphism $\overline{\mathcal H}\to\Z$
that sends every $\beta_F$ to zero sends $a_{\pt}$ to $-1$.
Thus $a_{\pt}^2\neq0$ in $\Theta(\graphs)$, whereas
$\tau(a_{\pt}^2)=\alpha_{\pt}^2=0$.
Lemma~\ref{lem:complementation} shows that $\overline\tau$ also has
nonzero kernel.\qedhere
\end{proof}

The formula for $\tau(a_G)$ gives $\mathscr P\subseteq\ker\tau$.
To see that the inclusion is strict, specialize the independent-set measure
of \mbox{\cite{GraphsII}} at $c=d=0$. This measure vanishes
on $\mathscr P$ and sends $a_{\pt}^2$ to $s^2$ in $\Z[s]$.
Thus $a_{\pt}^2\in\ker\tau\setminus\mathscr P$.
Complementation gives $\overline{\mathscr P}\subsetneq\ker\overline\tau$.

\subsection{The complete theta ring of the Rado graph}\label{sec:complete-rado-ring}
\leavevmode\par\nobreak

\begin{lemma}[{Folklore, see \cite[Theorem~4]{CameronSSIP}}]\label{rem:rado-covers}
For every open subgroup $U\leqslant\Aut(R)$ there is a finite induced
subgraph $F\subset R$ whose setwise stabilizer contains $U$ and whose
pointwise stabilizer has finite index in $U$.
\end{lemma}

\begin{corollary}\label{cor:rado-complete}
For the Rado graph $R$, the natural map induces an isomorphism
\[
 \Q\otimes_{\Z}\Theta(\graphs)\ \xrightarrow{\ \sim\ }\
 \Q\otimes_{\Z}\Theta(\Aut(R)).
\]
In particular, the complete theta ring of $\Aut(R)$ is nonzero, and its
rationalization is not finitely generated as a $\Q$-algebra.
\end{corollary}
\begin{proof}
The finite indices in Lemma~\ref{rem:rado-covers}
are invertible over~$\Q$, so the displayed
isomorphism follows from~\cite[Proposition~2.10]{NekSnoDistal}.
The conclusions now follow from Theorem~\ref{thm:allgraphs} and
the surjection onto $\mathcal H$, which contains $\Z[\alpha_\varnothing]$.
\end{proof}

Using the rational identification of Corollary~\ref{cor:rado-complete},
restrict $\Q\otimes\tau$ to obtain a map
$\tau^{\mathrm{eq}}\colon\Theta(\Aut(R))\to\Q\otimes\mathcal H$.
To see that its image lies in $\mathcal H^{\mathrm{eq}}$, consider the
class of an imaginary orbit map. The ordered-cover argument of
Section~\ref{sec:imaginaries} expresses this class as a finite sum of
terms $[C\hookrightarrow D]/|J|$, with $J\leqslant\Aut(D/C)$ fixing
$C$ pointwise. Choose $n$ large enough that all the graphs $D$ in the
sum embed in $R_n$ and all the real embedding classes in the sum have
stabilized. At this stage the map
$\operatorname{Emb}(D,R_n)/J\to\operatorname{Emb}(C,R_n)$ induced by
restriction has measure $\tau([C\hookrightarrow D])/|J|$ in
$\Q\otimes\mathcal H$, since its ordered cover has degree $|J|$.
Summing these measures shows that the image of the original class lies in
$\Theta(\graphs_n^{\mathrm{eq}})\subseteq\mathcal H^{\mathrm{eq}}$.

For the reverse inclusion, the image contains $\mathcal H$ because
$\tau$ is surjective. It is also closed under binomial operations.
Indeed, for $x\in\Theta(\Aut(R))$ and $m\geqslant0$, the element
$\binom{x}{m}$ belongs to the same ring by
\cite[Theorem~5.1]{HarSnoOligomorphic}, and
$\tau^{\mathrm{eq}}\bigl(\binom{x}{m}\bigr)
=\binom{\tau^{\mathrm{eq}}(x)}{m}$ because $\Q\otimes\tau$ is a
$\Q$-algebra map. Hence the image contains the binomial closure of
$\mathcal H$. By Theorem~\ref{thm:eq} this closure is the increasing
union of the rings $\Theta(\graphs_n^{\mathrm{eq}})$, namely
$\mathcal H^{\mathrm{eq}}$. This proves
$\operatorname{im}(\tau^{\mathrm{eq}})=\mathcal H^{\mathrm{eq}}$, as
claimed in Figure~\ref{fig:rings}.

\part{Proof of the main theorem}\label{part:proof}

\section{Outline of the proof}\label{sec:proof-outline}

\begin{figure}[H]
\centering
\begin{tikzpicture}[x=1cm,y=1cm,font=\small]
  \node[fig box,fill=white,text width=14.6cm] (s0) at (0,0)
    {\textbf{Step 0} (Section~\ref{sec:onepoints}). The conic classes generate,
     and the linear\\ amalgamation relations impose no relation among them
     (Corollary~\ref{Lm:Linear_basis});\\ of the composition relations, the
     adjacent ones suffice (Lemma~\ref{lm:basis-quadratic-n}).};
  \node[fig box,fill=figpartthree,text width=4.3cm,minimum height=2.4cm] (s1) at (-5.15,-2.45)
    {\textbf{Step 1} (Section~\ref{sec:main-proofs})\\ splitting a false-twin pair
     kills a one-point class (Proposition~\ref{prop:01-false-twin-pairs}); hence
     $a_G=a_{\rho(G)}$};
  \node[fig box,fill=figpartthree,text width=4.3cm,minimum height=2.4cm] (s2) at (0,-2.45)
    {\textbf{Step 2} (Section~\ref{sec:zero-products})\\ linked products vanish:
     $a_Fa_H=0$ whenever $F\sim_-H$ (Theorem~\ref{linked-vanishing})};
  \node[fig box,fill=figpartthree,text width=4.3cm,minimum height=2.4cm] (s3) at (5.15,-2.45)
    {\textbf{Step 3} (Section~\ref{sec:universal-kn-measure})\\ a measure
     $\Phi\colon\Theta(\graphs_n)\to B_n$ with $a_F\mapsto z_F$
     (Proposition~\ref{prop:linked-survival})};
  \node[fig note,text width=4.3cm,anchor=north] (t1) at ($(s1.south)+(0,-0.08)$)
    {$n$-siblings, twin-injections,\\ $T$-variables, descent};
  \node[fig note,text width=4.3cm,anchor=north] (t2) at ($(s2.south)+(0,-0.08)$)
    {twin splitting, completion,\\ five-vertex path, heights};
  \node[fig note,text width=4.3cm,anchor=north] (t3) at ($(s3.south)+(0,-0.08)$)
    {inclusion--exclusion,\\ false-twin invariance};
  \node[fig box,text width=5.4cm] (psi) at (-2.575,-5.35)
    {$\Psi\colon B_n\twoheadrightarrow\Theta(\graphs_n)$, $\ z_F\mapsto a_F$};
  \node[fig box,fill=figpartone,text width=4.2cm] (thm) at (3.45,-5.35)
    {\textbf{Theorem~\ref{thm:main}}: $\Psi$ and $\Phi$ are inverse
     (Section~\ref{sec:completion})};
  \draw[fig arrow] (s0.south -| s1.north) -- (s1.north);
  \draw[fig arrow] (s0.south -| s2.north) -- (s2.north);
  \draw[fig arrow] (s0.south -| s3.north) -- (s3.north);
  \draw[fig arrow] (s1.east) -- (s2.west);
  \draw[fig arrow] (t1.south) -- (psi.north -| t1.south);
  \draw[fig arrow] (t2.south) -- (psi.north -| t2.south);
  \draw[fig arrow] (psi.east) -- (thm.west);
  \draw[fig arrow] (t3.south) -- (thm.north -| t3.south);
\end{tikzpicture}
\caption{The structure of the proof of Theorem~\ref{thm:main}. Steps~1 and~2
give the surjection $\Psi$, and Step~3 gives its inverse $\Phi$. Gray notes
list the main tools of each step.}
\label{fig:proof-structure}
\end{figure}
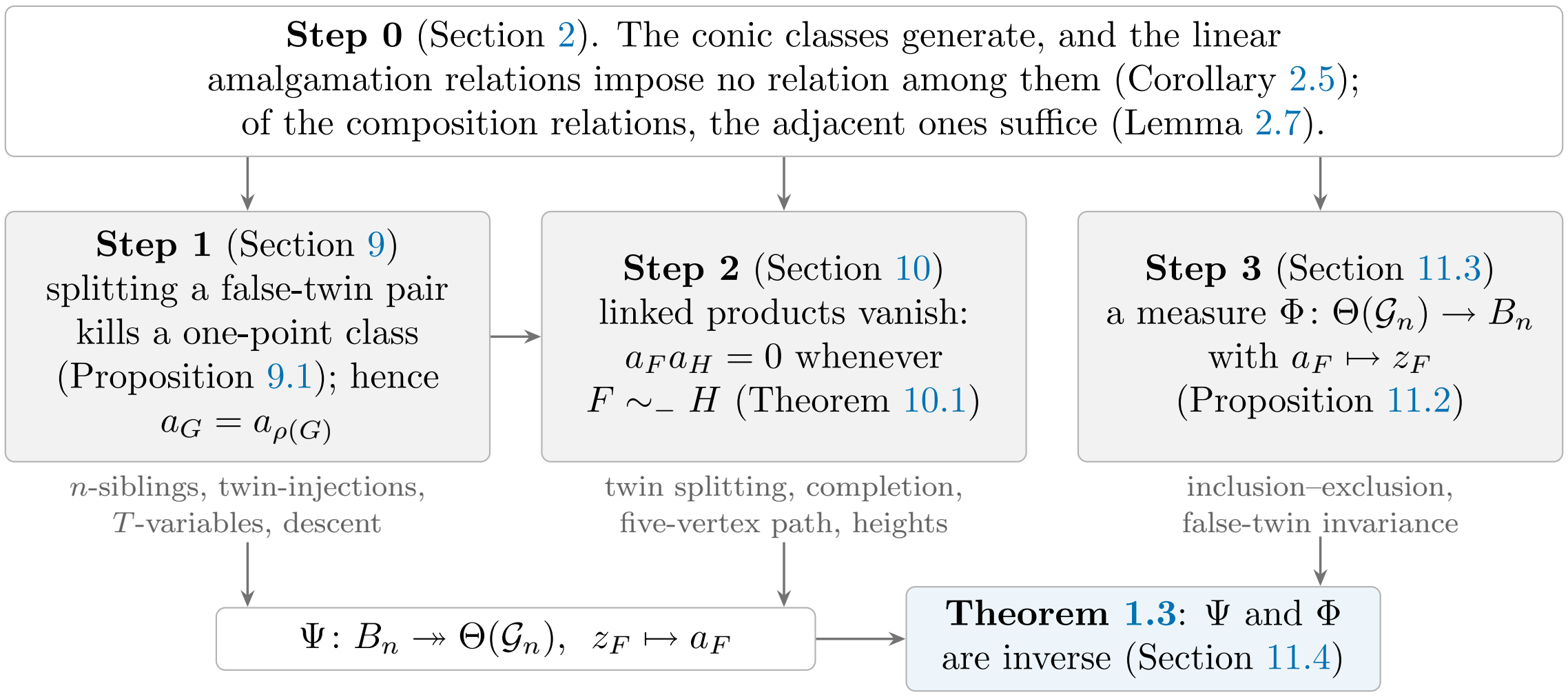

Throughout this part, fix $n\geqslant3$ and work in $\Theta(\graphs_n)$.
By Corollary~\ref{Lm:Linear_basis}, the linear amalgamation relations
express every one-point class through conic classes and impose no relation
among them. By Lemma~\ref{lm:basis-quadratic-n}, the remaining relations
are the adjacent composition relations. This is Step~0 of
Section~\ref{ss:proof}. The proof has three further steps, one in each of
the following sections. Figure~\ref{fig:proof-structure} shows how the
steps fit together.

\emph{Step~1} (Section~\ref{sec:main-proofs}). A one-point class vanishes
if the new vertex is adjacent to exactly one of two false twins
(Proposition~\ref{prop:01-false-twin-pairs}). Consequently
$a_F=a_{\rho(F)}$ for every $F\in\graphs_{n-1}$
(Corollary~\ref{linked-twin-reduction}), which is part~(a) of
Theorem~\ref{thm:main}.

\smallskip
\emph{Step~2} (Section~\ref{sec:zero-products}). Linked products vanish:
$a_Fa_H=0$ whenever $F\sim_-H$ (Theorem~\ref{linked-vanishing}).

\smallskip
\emph{Step~3} (Section~\ref{sec:universal-kn-measure}). There is a measure with
values in
\[
B_n=\Z[z_F:F\in\mathscr F_n^-]/\langle z_Fz_H:F\sim_-H\rangle
\]
that sends $a_F$ to $z_F$ (Proposition~\ref{prop:linked-survival}).

Steps~1 and~2 give a surjection $B_n\to\Theta(\graphs_n)$, and Step~3 gives
its inverse. The proof of Theorem~\ref{thm:main} is completed in
Section~\ref{sec:completion}.

\Needspace{11\baselineskip}
\section{False-twin redundancy}\label{sec:main-proofs}

The main results of this section are the following two statements.

\begin{proposition}\label{prop:01-false-twin-pairs}
Let $t_x^{(n)}[G;H]$ be a one-point class in $\Theta(\graphs_n)$.
Suppose that $G$ has distinct vertices $y,z$ such that
\[
  y\in H,\qquad z\notin H,\qquad
  y\not\sim z,\qquad N_G(y)=N_G(z).
\]
Then $t_x^{(n)}[G;H]=0$.
\end{proposition}

We call such a pair $\{y,z\}$ a \emph{$\{0,1\}$-false-twin pair}
for the marked class: the vertices are false twins in the base,
but exactly one is adjacent to the marked vertex.

\begin{corollary}\label{linked-twin-reduction}
For every $F\in\graphs_{n-1}$, one has $a_F=a_{\rho(F)}$.
\end{corollary}

We first establish two tools: deletion of $n$-siblings
(Section~\ref{sec:n-siblings}) and twin-injections
(Section~\ref{sec:twin-injections}). A vanishing result for $T$-variables
is proved in Section~\ref{sec:T-variables}. Proposition~\ref{prop:01-false-twin-pairs}
is proved in Section~\ref{sec:01-false-twins} by extending this result to
classes with a $\{0,1\}$-false-twin pair.
The resulting vanishing theorem identifies the conic classes with those of
their false-twin cores (Section~\ref{sec:reduction-cone-bases}).

\subsection{\texorpdfstring{$n$-siblings}{n-siblings}}\label{sec:n-siblings}

In the marked extension $G\rightarrow G\cup_H\{x\}$, the neighborhood of $x$
is $H$. We call a vertex $v\in V(G)\setminus H$ an
\emph{$n$-sibling} of $x$ if $G[N_G(v)\cap H]$ contains a copy
of $K_{n-2}$. If, in addition, $N_G(v)=H$, we call $v$ a
\emph{false $n$-twin} of $x$. Thus a false $n$-twin is a false
twin whose common neighborhood with $x$ contains $K_{n-2}$.
The following lemma is the basic linear consequence of
$K_n$-freeness used below.

\begin{lemma}\label{lm:n-siblings}
Let $t_x^{(n)}[G;H]$ be admissible, and let $v$ be an $n$-sibling of
$x$. Then
\begin{equation}\label{eq:n-sibling-deletion}
  t_x^{(n)}[G;H]
    =t_x^{(n)}[G\setminus\{v\};H]-\delta(N_G(v)=H).
\end{equation}
\end{lemma}

\begin{proof}
Put $G_0=G\setminus\{v\}$ and amalgamate
$G_0\cup_H\{x\}$ with $G$ over $G_0$. If $x$ and $v$ remain
distinct, they cannot be adjacent: together with a copy of
$K_{n-2}$ in their common neighborhood, such an edge would give a
$K_n$. Hence the only proper amalgamation is $G\cup_H\{x\}$.
The vertices can be identified precisely when $N_G(v)=H$.
The amalgamations are therefore represented by
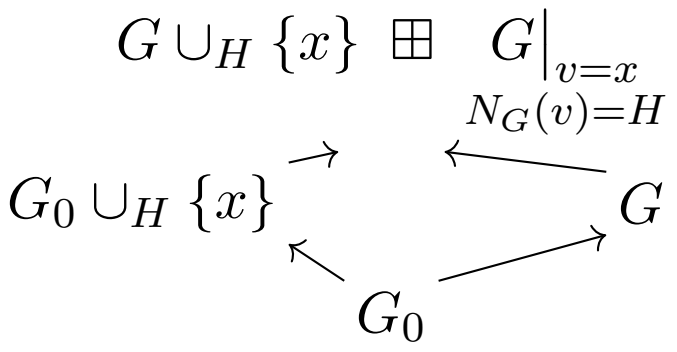
\[
\begin{tikzpicture}[every node/.style={inner sep=2pt}]
  \node (amalgams) at (0,.85) {$\displaystyle
    G\cup_H\{x\}\;\boxplus\;
    \underset{N_G(v)=H}{G\big|_{v=x}}$};
  \node (left) at (-1.65,0) {$G_0\cup_H\{x\}$};
  \node (right) at (1.65,0) {$G$};
  \node (base) at (0,-.75) {$G_0$};
  \draw[->] (base.north west) -- (left.south east);
  \draw[->] (base.north east) -- (right.south west);
  \draw[->] (left.north east) -- ([xshift=-10pt]amalgams.south);
  \draw[->] (right.north west) -- ([xshift=10pt]amalgams.south);
\end{tikzpicture}
\]
Here $G\big|_{v=x}$ denotes $G$ with $v$ identified with the
marked vertex. Its contribution is $1$, since the embedding from
$G$ is an isomorphism. The amalgamation relation gives
\eqref{eq:n-sibling-deletion}.
\end{proof}

The clique size $n-2$ is maximal: a common neighborhood containing
$K_{n-1}$ would already form a $K_n$ with $x$. An $n$-sibling
therefore records exactly the obstruction to adding an edge from
$x$ to a nonneighbor.

Write
\[
  S_n(G,H):=\{v\in V(G)\setminus H:
                    G[N_G(v)\cap H]\text{ contains }K_{n-2}\},
  \qquad
  \operatorname{sib}_n(G;H):=G\setminus S_n(G,H).
\]
This reduction depends on the marked neighborhood $H$, not just
on the unmarked graph $G$.

\begin{proposition}\label{prop:no-n-siblings}
For every admissible $t_x^{(n)}[G;H]$, one has
\begin{equation}\label{eq:all-siblings-deletion}
  t_x^{(n)}[G;H]
    =t_x^{(n)}[\operatorname{sib}_n(G;H);H]
       -\delta\bigl(G[H]\text{ contains }K_{n-2}\bigr)\notationop{\tw}(G;H).
\end{equation}
In particular, if $G[H]$ contains $K_{n-2}$, the correction term
is simply $\notationop{\tw}(G;H)$.
\end{proposition}

\begin{proof}
Delete the vertices of $S_n(G,H)$ successively using
Lemma~\ref{lm:n-siblings}. None lies in $H$, so the common
neighborhoods inside $H$ remain unchanged. Each vertex to be
deleted remains an $n$-sibling until it is removed.

No new false twins of $x$ arise during this process. Indeed, a
vertex missing a neighbor in $H$ continues to miss it. If a vertex
$v$ is adjacent to every vertex of $H$, it cannot be adjacent to
any other $w\in S_n(G,H)$: an edge $vw$, together with a copy of
$K_{n-2}$ in $N_G(w)\cap H$, would form a $K_n$ in $G$.
Thus deletion does not change the neighborhood of such a vertex
except by removing the vertex itself. The correction terms count
exactly the original false twins belonging to $S_n(G,H)$. All
false twins belong to this set when $G[H]$ contains $K_{n-2}$;
otherwise $S_n(G,H)$ is empty. This proves the formula.
\end{proof}

\begin{example}
Take $n=4$ and consider the marked graph of Figure~\ref{fig:twin-expansion}.
The starred vertex and the blue vertex have the same open neighborhood,
the three vertices in the central column. This path contains an edge, so the
blue vertex is a false $4$-twin of the starred vertex. Deleting that twin
gives the following instance of Lemma~\ref{lm:n-siblings}.
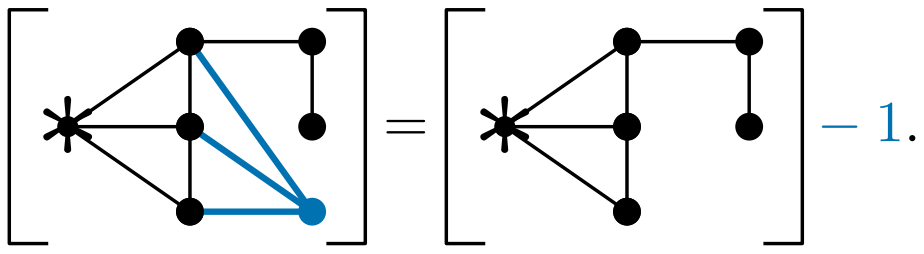
\[
  \TwinMarkedClass{1}{black}{black}
  = \TwinMarkedClass{0}{black}{black} \mathbin{\textcolor{twinBlue}{-}}\textcolor{twinBlue}{1}.
\]
\end{example}

\subsection{Twin-injections}\label{sec:twin-injections}

Adjoining a false $n$-twin allows us to compare two quadratic
relations and obtain an identity with a linear term. Retain the
notation $G_x,G_y,D_1$ of Section~\ref{sec:quadratic}, assume $A\neq B$, and suppose that
$G[A]$ contains $K_{n-2}$. Introduce a new vertex $\widetilde x$
and put
\[
  \widetilde G:=G\cup_A\{\widetilde x\},\qquad
  C:=\widetilde G\cup_A\{x\},\qquad
  \widetilde D_1:=C\cup_{B\cup\{x\}}\{y\}.
\]
In $C$, the vertices $x$ and $\widetilde x$ are nonadjacent false
$n$-twins. The graph $C$ is admissible since duplicating a
false twin preserves clique number. The tops of the two \revisedTerm{amalgamation diagrams} are
admissible simultaneously: the only neighbors of $\widetilde x$ in
$\widetilde D_1$ are the vertices of $A$. We compare
$Q_{xy}^{(n)}[G;A,B]=0$ with
$Q_{xy}^{(n)}[\widetilde G;A,B]=0$, represented by the two \revisedTerm{amalgamation diagrams}
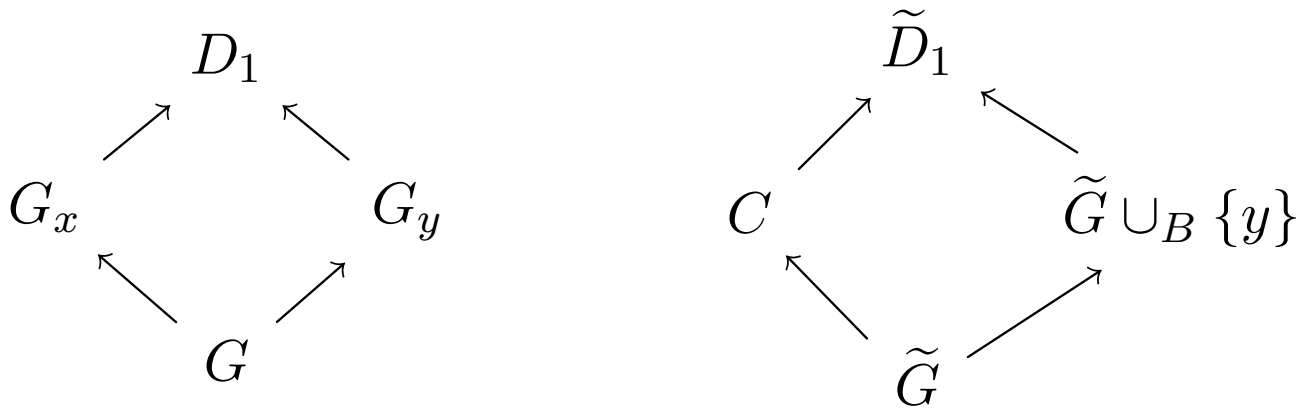
\[
\begin{tikzcd}[row sep=1em,column sep=1em]
  & D_1 & \\
  G_x \arrow[ur] & & G_y \arrow[ul] \\
  & G \arrow[ul] \arrow[ur] &
\end{tikzcd}
\qquad\qquad
\begin{tikzcd}[row sep=1em,column sep=1em]
  & \widetilde D_1 & \\
  C \arrow[ur] & & \widetilde G\cup_B\{y\} \arrow[ul] \\
  & \widetilde G \arrow[ul] \arrow[ur] &
\end{tikzcd}
\]
At the top of the second \revisedTerm{amalgamation diagram}, $y$ is adjacent to $x$
and nonadjacent to $\widetilde x$.

\begin{proposition}[Twin-injection identity]\label{prop:twin-injection}
Under these assumptions, set
\[
  U:=t_x^{(n)}[G;A],\qquad
  P:=t_y^{(n)}[G_x;B\cup\{x\}],\qquad
  S:=t_x^{(n)}[G_y;A\cup\{y\}],\qquad
  R:=t_y^{(n)}[C;B\cup\{x,\widetilde x\}].
\]
Then
\begin{equation}\label{eq:twin-injection}
  R-P=UR-PS.
\end{equation}
The zero convention applies if the extensions defining $P$, $S$,
or $R$ are inadmissible.
\end{proposition}

\begin{proof}
Put $V=t_y^{(n)}[G;B]$. Reading the first \revisedTerm{amalgamation diagram} gives
\begin{equation}\label{eq:twin-injection-first}
  UP=VS.
\end{equation}
In the second \revisedTerm{amalgamation diagram}, adjoining $x$ first has value $U-1$, since
$\widetilde x$ is a false $n$-twin of $x$. Adjoining $y$ next has
value $P-R$: the two amalgamations of the extension defining $P$
with the additional twin distinguish whether $y$ is adjacent to
$\widetilde x$. Identification with $\widetilde x$ is impossible
because $y$ is adjacent to $x$.

In the other order, adjoining $y$ first has value $V-P$ by
Lemma~\ref{lem:one-point}, since $A\ne B$. After $y$ is present,
$\widetilde x$ is still an $n$-sibling of $x$, but $y$ distinguishes
them. Deleting $\widetilde x$ by Lemma~\ref{lm:n-siblings} gives
$S$ with no constant correction. If the top is inadmissible,
both second factors are zero by convention. Thus
\begin{equation}\label{eq:twin-injection-second}
  (U-1)(P-R)=(V-P)S.
\end{equation}
Expanding and using~\eqref{eq:twin-injection-first} gives
$R-P=UR-PS$.\qedhere
\end{proof}

We now give the argument for~\eqref{eq:twin-injection} in graphical form.\footnote{Compare
  the diagrammatic arguments in Lachlan--Woodrow \cite{LacWooGraphs}.}
\begingroup
\tikzset{
  neighborhood cone/.style={draw=black!45,line width=.25pt},
  injection edge/.style={class edge},
  injection label/.style={class label},
  pics/cone x/.style={code={
    \path[neighborhood cone]
      (0.0742,0.1043) -- (-.85,.9) -- (-0.6270,-0.0252);
  }},
  pics/cone twin/.style={code={
    \path[neighborhood cone]
      (0.1258,0.0296) -- (-.25,1.35) -- (-0.6258,0.0296);
  }},
  pics/cone y/.style={code={
    \path[neighborhood cone]
      (0.6270,-0.0252) -- (.85,.9) -- (-0.0742,0.1043);
  }},
  pics/injection base/.style={code={
    \draw[line width=.35pt] (0,0) ellipse (.85 and .32);
    \draw[line width=.3pt] (-.25,0) ellipse (.38 and .20);
    \draw[line width=.3pt] (.25,0) ellipse (.38 and .20);
    \node[injection label] at (-.38,0) {$A$};
    \node[injection label] at (.38,0) {$B$};
    \node[injection label] at (.73,-.28) {$G$};
  }},
  pics/injection V/.style={code={
    \pic {injection base};
    \pic {cone y};
    \node[marked vertex] (vertexY) at (.85,.9) {};
    \node[injection label,right=5pt] at (vertexY) {$y$};
  }},
  pics/injection twin/.style={code={
    \pic {injection base};
    \pic {cone twin};
    \node[graph vertex] (twinX) at (-.25,1.35) {};
    \node[injection label,above=3pt] at (twinX) {$\widetilde x$};
  }},
  pics/injection Uminus/.style={code={
    \pic {injection base};
    \pic {cone x};
    \pic {cone twin};
    \node[marked vertex] (vertexX) at (-.85,.9) {};
    \node[graph vertex] (twinX) at (-.25,1.35) {};
    \node[injection label,above=5pt] at (vertexX) {$x$};
    \node[injection label,above=3pt] at (twinX) {$\widetilde x$};
  }},
  pics/injection Vtwin/.style={code={
    \pic {injection base};
    \pic {cone twin};
    \pic {cone y};
    \node[graph vertex] (twinX) at (-.25,1.35) {};
    \node[marked vertex] (vertexY) at (.85,.9) {};
    \node[injection label,above=3pt] at (twinX) {$\widetilde x$};
    \node[injection label,right=5pt] at (vertexY) {$y$};
  }},
  pics/injection Pminus/.style={code={
    \pic {injection base};
    \pic {cone x};
    \pic {cone twin};
    \pic {cone y};
    \node[graph vertex] (vertexX) at (-.85,.9) {};
    \node[graph vertex] (twinX) at (-.25,1.35) {};
    \node[marked vertex] (vertexY) at (.85,.9) {};
    \draw[injection edge] (vertexX)
      -- (vertexY);
    \node[injection label,above=5pt] at (vertexX) {$x$};
    \node[injection label,above=3pt] at (twinX) {$\widetilde x$};
    \node[injection label,right=5pt] at (vertexY) {$y$};
  }},
  pics/injection Stwin/.style={code={
    \pic {injection base};
    \pic {cone x};
    \pic {cone twin};
    \pic {cone y};
    \node[marked vertex] (vertexX) at (-.85,.9) {};
    \node[graph vertex] (twinX) at (-.25,1.35) {};
    \node[graph vertex] (vertexY) at (.85,.9) {};
    \draw[injection edge] (vertexX)
      -- (vertexY);
    \node[injection label,above=5pt] at (vertexX) {$x$};
    \node[injection label,above=3pt] at (twinX) {$\widetilde x$};
    \node[injection label,right=5pt] at (vertexY) {$y$};
  }},
  pics/injection U/.style={code={
    \draw[line width=.35pt] (0,0) ellipse (.85 and .32);
    \draw[line width=.3pt] (-.25,0) ellipse (.38 and .20);
    \pic {cone x};
    \node[injection label] at (-.25,0) {$A$};
    \node[injection label] at (.73,-.28) {$G$};
    \node[marked vertex] (vertexX) at (-.85,.9) {};
    \node[injection label,above=5pt] at (vertexX) {$x$};
  }},
  pics/injection P/.style={code={
    \pic {injection base};
    \pic {cone x};
    \pic {cone y};
    \node[graph vertex] (vertexX) at (-.85,.9) {};
    \node[marked vertex] (vertexY) at (.85,.9) {};
    \draw[injection edge] (vertexX)
      -- (vertexY);
    \node[injection label,above=5pt] at (vertexX) {$x$};
    \node[injection label,right=5pt] at (vertexY) {$y$};
  }},
  pics/injection S/.style={code={
    \pic {injection base};
    \pic {cone x};
    \pic {cone y};
    \node[marked vertex] (vertexX) at (-.85,.9) {};
    \node[graph vertex] (vertexY) at (.85,.9) {};
    \draw[injection edge] (vertexX)
      -- (vertexY);
    \node[injection label,above=5pt] at (vertexX) {$x$};
    \node[injection label,right=5pt] at (vertexY) {$y$};
  }},
  pics/injection R/.style={code={
    \pic {injection base};
    \pic {cone x};
    \pic {cone twin};
    \pic {cone y};
    \node[graph vertex] (vertexX) at (-.85,.9) {};
    \node[graph vertex] (twinX) at (-.25,1.35) {};
    \node[marked vertex] (vertexY) at (.85,.9) {};
    \draw[injection edge] (vertexX)
      -- (vertexY);
    \draw[injection edge] (twinX)
      -- (vertexY);
    \node[injection label,above=5pt] at (vertexX) {$x$};
    \node[injection label,above=3pt] at (twinX) {$\widetilde x$};
    \node[injection label,right=5pt] at (vertexY) {$y$};
  }}
}
\newcommand{\injectiongraph}[1]{%
  \OnePointPicture{\begin{tikzpicture}[scale=.7]
    \pic {injection #1};
  \end{tikzpicture}}}
\newcommand{\injectionstructure}[1]{%
  \begin{tikzpicture}[
    baseline={([yshift=-.5ex]current bounding box.center)},scale=.5,
    marked vertex/.style={graph vertex}]
    \pic {injection #1};
  \end{tikzpicture}}

\newsavebox{\injectionBaseBox}
\sbox{\injectionBaseBox}{\injectionstructure{base}}
\newsavebox{\injectionConeBox}
\sbox{\injectionConeBox}{\injectionstructure{U}}
\newsavebox{\injectionOtherBox}
\sbox{\injectionOtherBox}{\injectionstructure{V}}
\newsavebox{\injectionEdgeBox}
\sbox{\injectionEdgeBox}{\injectionstructure{P}}
\newsavebox{\injectionTwinBox}
\sbox{\injectionTwinBox}{\injectionstructure{twin}}
\newsavebox{\injectionDoubleBox}
\sbox{\injectionDoubleBox}{\injectionstructure{Uminus}}
\newsavebox{\injectionTwinOtherBox}
\sbox{\injectionTwinOtherBox}{\injectionstructure{Vtwin}}
\newsavebox{\injectionTwinEdgeBox}
\sbox{\injectionTwinEdgeBox}{\injectionstructure{Pminus}}

Write $Q_1$ and $Q_2$ for the adjacent-vertex relations
\mbox{\eqref{eq:twin-injection-first}} and \mbox{\eqref{eq:twin-injection-second}}, respectively:
\[
  Q_1\colon\ Q_{xy}^{(n)}[G;A,B]=0,\qquad
  Q_2\colon\ Q_{xy}^{(n)}[\widetilde G;A,B]=0.
\]
Figure~\ref{fig:twin-injection-comparison} shows the corresponding \revisedTerm{amalgamation diagrams}.
\begin{figure}[H]
\centering
\(\displaystyle
\begin{gathered}[t]
  Q_1\\[.3em]
  \begin{tikzcd}[row sep=.5em,column sep=-.7em]
    & {\usebox{\injectionEdgeBox}} & \\
    {\usebox{\injectionConeBox}} \arrow[ur]
      & & {\usebox{\injectionOtherBox}} \arrow[ul] \\
    & {\usebox{\injectionBaseBox}} \arrow[ul] \arrow[ur] &
  \end{tikzcd}
\end{gathered}
\qquad
\begin{gathered}[t]
  Q_2\\[.3em]
  \begin{tikzcd}[row sep=.5em,column sep=-.7em]
    & {\usebox{\injectionTwinEdgeBox}} & \\
    {\usebox{\injectionDoubleBox}} \arrow[ur]
      & & {\usebox{\injectionTwinOtherBox}} \arrow[ul] \\
    & {\usebox{\injectionTwinBox}} \arrow[ul] \arrow[ur] &
  \end{tikzcd}
\end{gathered}
\)
\caption{Amalgamation diagrams for $Q_1$ and $Q_2$, before and after adjoining the twin $\widetilde x$.}
\label{fig:twin-injection-comparison}
\end{figure}
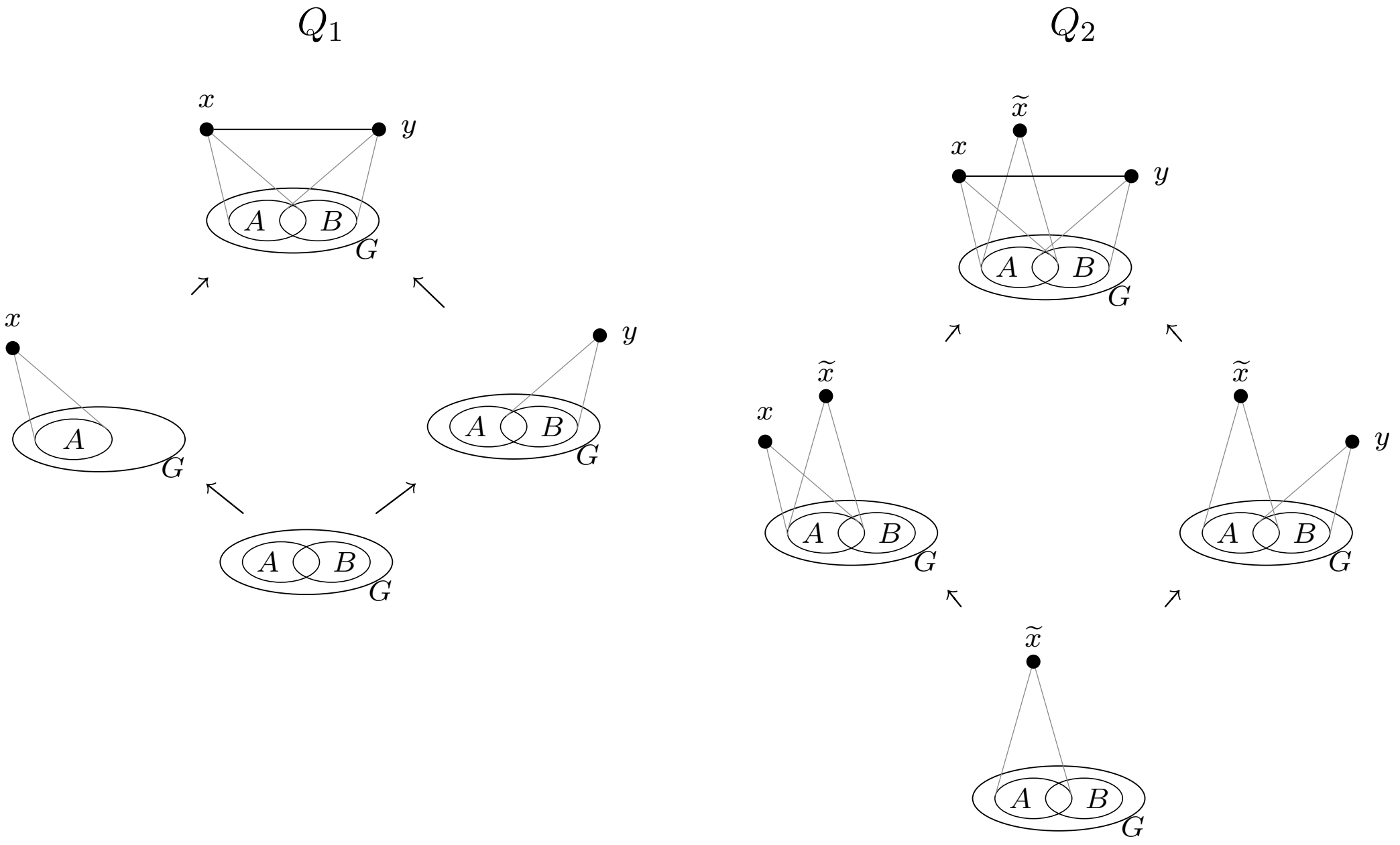

In the following pictures, the horizontal oval at the bottom is $G$,
and the inner ovals are $A$ and $B$. An unshaded cone from a vertex to an
inner oval denotes adjacency to every vertex in that subset, and
to no other vertices of $G$. The vertices $x,\widetilde x$ are
placed above the left side of $G$ and $y$ above the right side. Solid edges between these
vertices are drawn outside $G$; their absence denotes nonadjacency.
The marked vertex is an ordinary dot with a six-rayed star
superimposed on it. Unstarred
pictures in these \revisedTerm{amalgamation diagrams} denote whole graphs; bracketed pictures
with a star in the subsequent equations denote one-point classes.
As always, inadmissible extensions contribute zero.

Reading the two paths through each \revisedTerm{amalgamation diagram} gives the graphical
quadratic equations
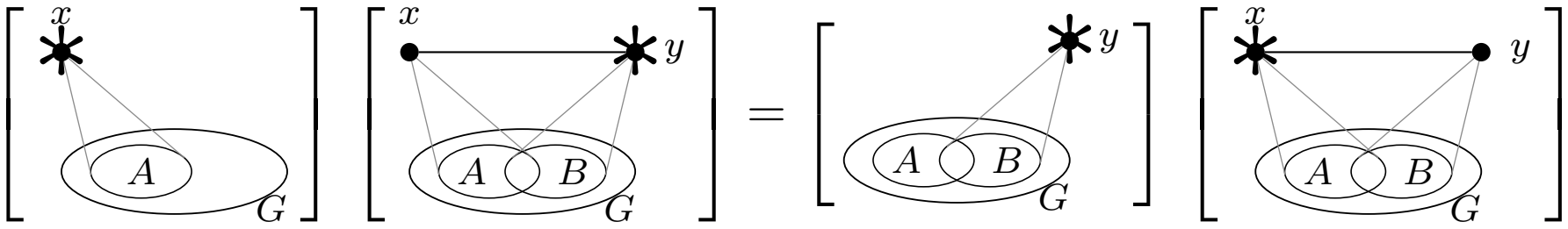
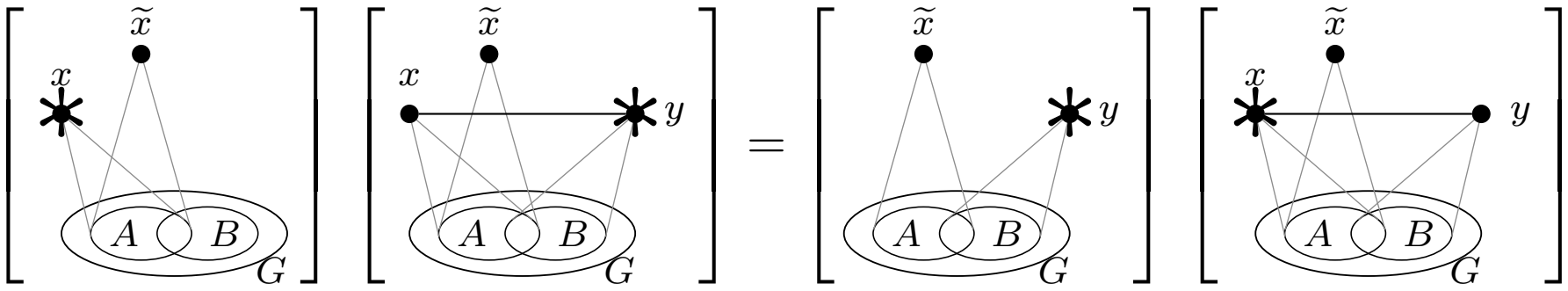
\[
\begin{gathered}
  \injectiongraph{U}\,\injectiongraph{P}
    =\injectiongraph{V}\,\injectiongraph{S}
  \qquad(Q_1),\\[.6em]
  \injectiongraph{Uminus}\,\injectiongraph{Pminus}
    =\injectiongraph{Vtwin}\,\injectiongraph{Stwin}
  \qquad(Q_2).
\end{gathered}
\]

The four factors in $Q_2$ simplify as follows:
{\allowdisplaybreaks[4]
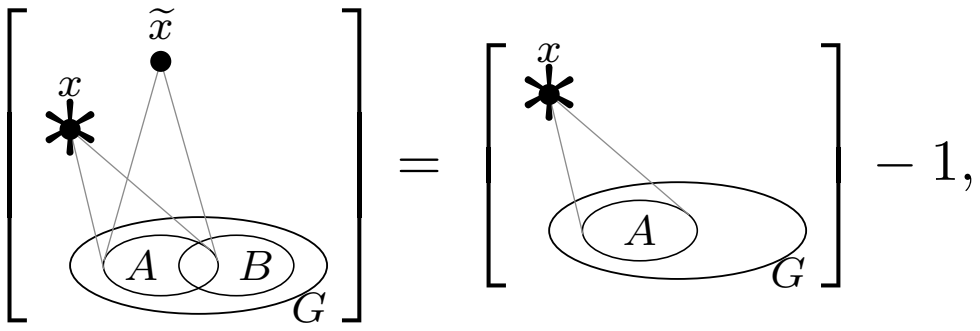
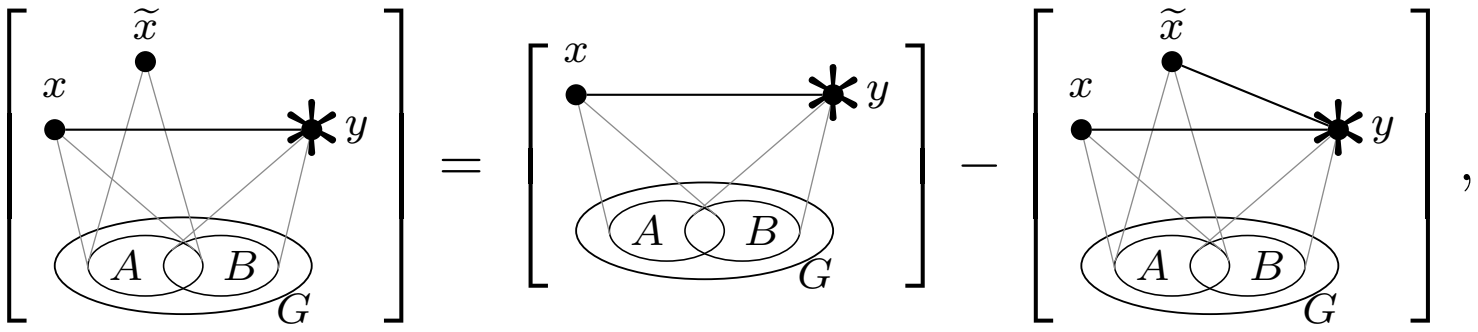
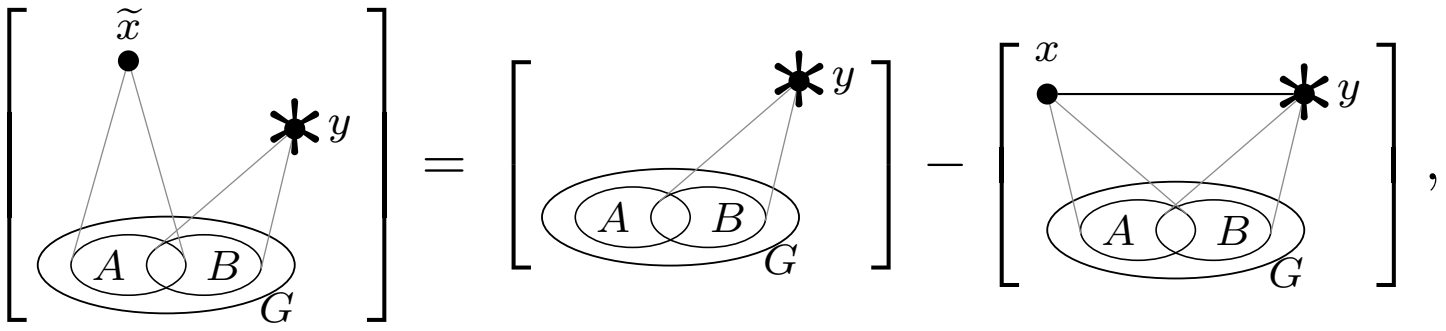
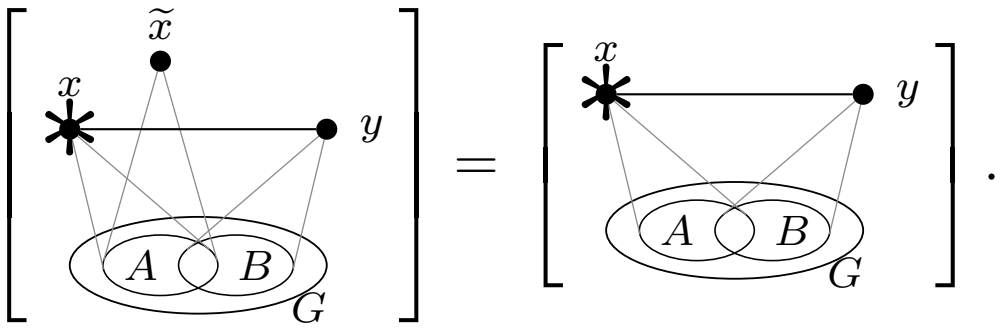
\begin{align*}
  \injectiongraph{Uminus}
    &={}\injectiongraph{U}-1,\\[.5em]
  \injectiongraph{Pminus}
    &={}\injectiongraph{P}-\injectiongraph{R},\\[.5em]
  \injectiongraph{Vtwin}
    &={}\injectiongraph{V}-\injectiongraph{P},\\[.5em]
  \injectiongraph{Stwin}
    &={}\injectiongraph{S}.
\end{align*}}
The first equality deletes a false $n$-twin of the marked vertex.
The middle two equalities are linear amalgamation relations; in
the third, we relabel $\widetilde x$ as $x$. For the last equality,
$\widetilde x$ is an $n$-sibling of the marked $x$, but is not a
false twin: $y$ is adjacent to $x$ and not to $\widetilde x$.
Thus Lemma~\ref{lm:n-siblings} deletes $\widetilde x$ without a
constant correction. This equality also holds when the marked
extension is inadmissible, since then both sides are zero.

Substituting these four graphical identities into $Q_2$ gives
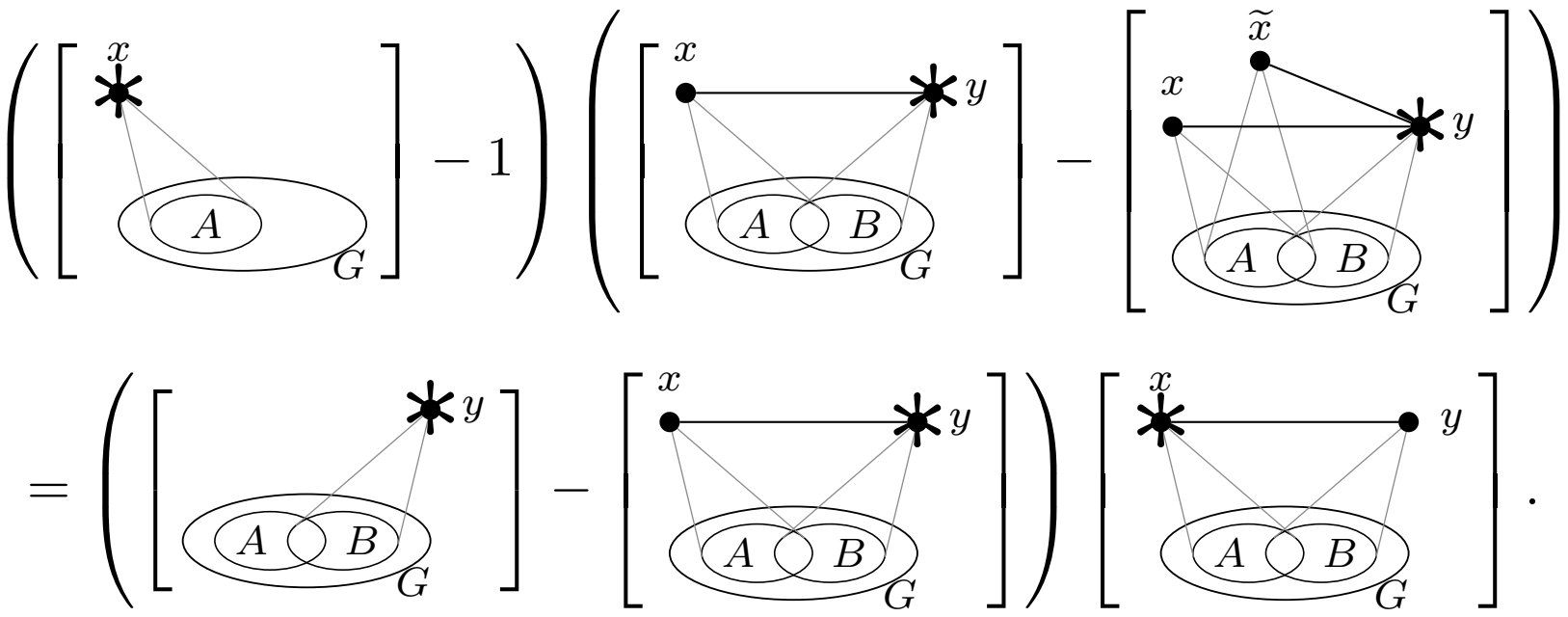
\[
\begin{gathered}
  \left(\injectiongraph{U}-1\right)
  \left(\injectiongraph{P}-\injectiongraph{R}\right)\\[.5em]
  =\left(\injectiongraph{V}-\injectiongraph{P}\right)
     \injectiongraph{S}.
\end{gathered}
\]
Expanding and subtracting $Q_1$, the common products cancel,
leaving
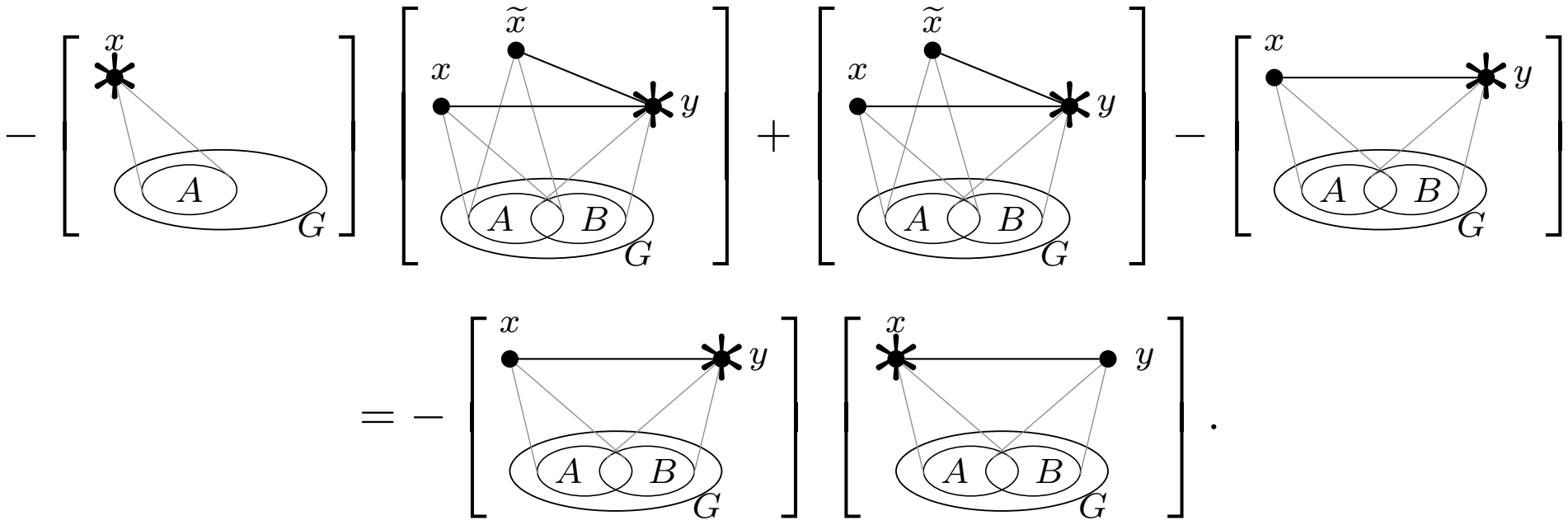
\[
\begin{gathered}
  -\injectiongraph{U}\,\injectiongraph{R}
     +\injectiongraph{R}-\injectiongraph{P}\\[.5em]
  =-\injectiongraph{P}\,\injectiongraph{S}.
\end{gathered}
\]
Finally, moving the first product to the right gives the desired
identity:
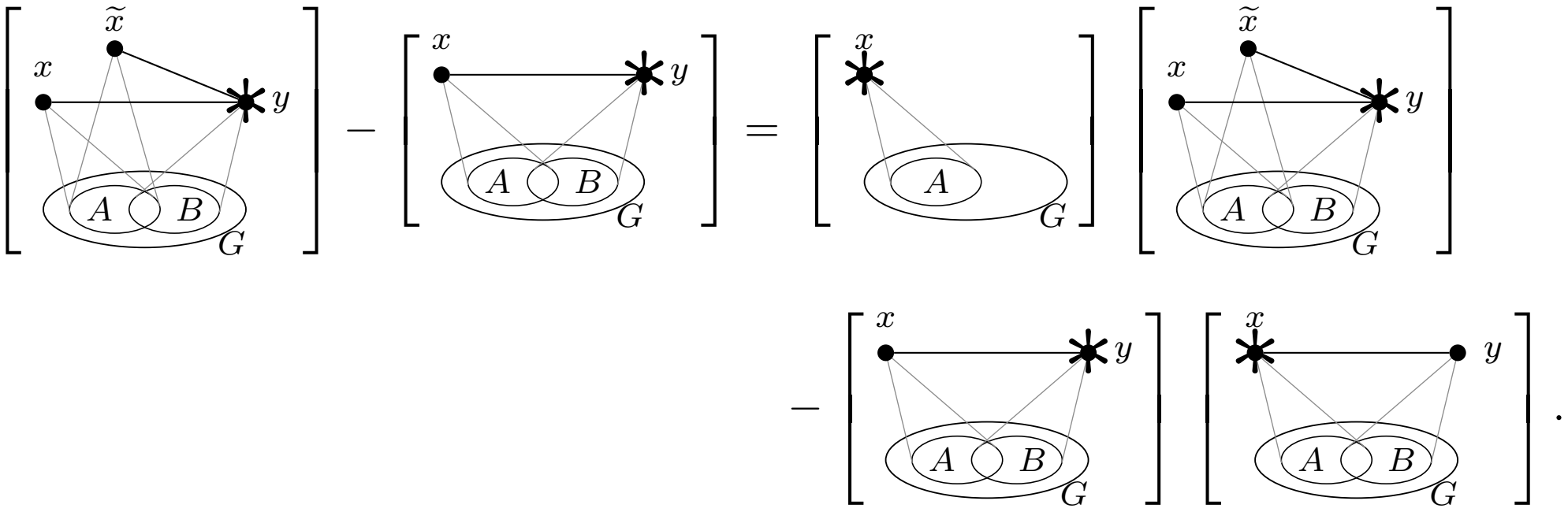
\[
\begin{aligned}
  \injectiongraph{R}-\injectiongraph{P}
    &={}\injectiongraph{U}\,\injectiongraph{R}\\[.7em]
    &\quad-\injectiongraph{P}\,\injectiongraph{S}.
\end{aligned}
\]
\endgroup

The left side of~\eqref{eq:twin-injection} compares the one-point
class before and after duplicating a base vertex as a false twin;
the right side expresses this difference through products of
one-point classes. This is the twin-injection relation we will use
to study the conic generators.

\begingroup
\tikzset{
  vanishing/.cd,
  vertices/.store in=\vanvertices,
  marks/.store in=\vanmarks,
  fans/.store in=\vanfans,
  edges/.store in=\vanedges,
  distinguished edges/.store in=\vandistinguishededges,
  ambient/.store in=\vanambient,
  clique/.store in=\vanclique,
  A label/.store in=\vanAlabel,
  B label/.store in=\vanBlabel,
  alpha height/.store in=\vanalphaheight,
  alpha label/.store in=\vanalphalabel,
  gamma label/.store in=\vangammalabel,
  delta label/.store in=\vandeltalabel,
  delta x/.store in=\vandeltax,
  z label/.store in=\vanzlabel,
  eta label/.store in=\vanetalabel,
  T/.style={vertices={x,alpha,z},marks={x},fans={x/A,alpha/B,z/B},
    edges={x/alpha},alpha height=1.25,alpha label={[a]},z label={[b]}},
  quadratic/.style={vertices={x,y,alpha,z,gamma,delta},marks={},
    fans={x/A,gamma/A,delta/A,y/B,alpha/B,z/B},
    edges={x/y,x/alpha,y/gamma},alpha label={[a]},z label={[b]},
    gamma label={[c]},delta label={[d]}},
  injected base/.style={vertices={alpha,z,gamma,delta,eta},marks={},
    fans={gamma/A,delta/A,alpha/B,z/B,eta/B},edges={eta/gamma},
    alpha label={[a]},z label={[b]},gamma label={[c]},delta label={[d]}},
  injected x/.style={injected base,vertices={x,alpha,z,gamma,delta,eta},
    fans={x/A,gamma/A,delta/A,alpha/B,z/B,eta/B},
    edges={x/alpha,eta/gamma}},
  injected y/.style={injected base,vertices={y,alpha,z,gamma,delta,eta},
    fans={gamma/A,delta/A,y/B,alpha/B,z/B,eta/B},
    edges={y/gamma,eta/gamma}},
  injected top/.style={quadratic,vertices={x,y,alpha,z,gamma,delta,eta},
    marks={},fans={x/A,gamma/A,delta/A,y/B,alpha/B,z/B,eta/B},
    edges={x/y,x/alpha,y/gamma,eta/gamma}},
  single base/.style={injected base,vertices={z,gamma,delta,eta},
    fans={gamma/A,delta/A,z/B,eta/B}},
  single x/.style={single base,vertices={x,z,gamma,delta,eta},
    fans={x/A,gamma/A,delta/A,z/B,eta/B}},
  single y/.style={single base,vertices={y,z,gamma,delta,eta},
    fans={gamma/A,delta/A,y/B,z/B,eta/B},edges={y/gamma,eta/gamma}},
  single top/.style={single base,vertices={x,y,z,gamma,delta,eta},
    fans={x/A,gamma/A,delta/A,y/B,z/B,eta/B},
    edges={x/y,y/gamma,eta/gamma}}
}
\newcommand{\vanishingpicture}[2][1.05]{%
  \begin{tikzpicture}[scale=#1,
    baseline={([yshift=-.5ex]current bounding box.center)},
    every node/.style={font=\scriptsize},
    van edge/.style={class edge},
    van cone/.style={draw=black!55,line width=.3pt}]
    \tikzset{vanishing/.cd,vertices={},marks={},fans={},edges={},distinguished edges={},ambient=0,clique=0,alpha height=.62,
      A label={A},B label={B},alpha label={\alpha},gamma label={\gamma},
      delta label={\delta},delta x=-1.05,z label={z},eta label={\widetilde y},#2}
    \coordinate (pos-x) at (-1.3,1.25);
    \coordinate (pos-y) at (1.3,1.25);
    \coordinate (pos-alpha) at (.35,\vanalphaheight);
    \coordinate (pos-gamma) at (-.35,.62);
    \coordinate (pos-delta) at (\vandeltax,-.85);
    \coordinate (pos-z) at (.31,-1.00);
    \coordinate (pos-eta) at (0,-1.35);
    \coordinate (B-left) at (.28,0);
    \coordinate (B-right) at (1.22,0);
    \ifnum\vanclique=1
      \coordinate (A-left) at (-1.45,0);
      \coordinate (A-right) at (-.13,0);
      \coordinate (K-left) at (-1.30,0);
      \coordinate (K-right) at (-.64,0);
    \else
      \coordinate (A-left) at (-1.22,0);
      \coordinate (A-right) at (-.28,0);
    \fi
    \ifnum\vanambient=1
      \ifnum\vanclique=1
        \draw[black!50,line width=.35pt] (0,0) ellipse (1.67 and .58);
        \node at (1.55,-.47) {$W$};
      \else
        \draw[black!50,line width=.35pt] (0,0) ellipse (1.48 and .44);
        \node at (1.4,-.43) {$W$};
      \fi
    \fi
    \ifnum\vanclique=1
      \draw[line width=.35pt] (-.79,0) ellipse (.66 and .36);
      \node at (-.39,0) {$\vanAlabel$};
    \else
      \draw[line width=.35pt] (-.75,0) ellipse (.47 and .25);
      \node at (-.75,0) {$\vanAlabel$};
    \fi
    \draw[line width=.35pt] (.75,0) ellipse (.47 and .25);
    \node at (.75,0) {$\vanBlabel$};
    \foreach \vertex in \vanvertices {
      \def\zname{z}%
      \ifx\vertex\zname
        \pic at (pos-z) {false twin ring};
      \fi
      \node[graph vertex] (\vertex) at (pos-\vertex) {};
    }
    \foreach \vertex/\region in \vanfans {
      \draw[van cone] (\region-left) -- (\vertex.center) -- (\region-right);
    }
    \foreach \first/\second in \vanedges {
      \draw[van edge] (\first) -- (\second);
    }
    \foreach \first/\second in \vandistinguishededges {
      \draw[primary graph line,line width=.8pt] (\first) -- (\second);
    }
    \ifnum\vanclique=1
      \filldraw[fill=white,line width=.4pt] (-.97,0) ellipse (.33 and .23);
      \node[inner sep=0pt] at (-.97,0) {$K$};
    \fi
    \foreach \vertex in \vanmarks {
      \node[marked vertex] at (pos-\vertex) {};
    }
    \foreach \vertex in \vanvertices {
      \ifcsname vanlabel\vertex\endcsname
        \csname vanlabel\vertex\endcsname
      \fi
    }
  \end{tikzpicture}}
\newcommand{\vanlabelx}{\node[above left=3pt] at (pos-x) {$x$};}
\newcommand{\vanlabely}{\node[above right=3pt] at (pos-y) {$y$};}
\newcommand{\vanlabelalpha}{\node[right=2pt] at (pos-alpha) {$\vanalphalabel$};}
\newcommand{\vanlabelgamma}{\node[left=2pt] at (pos-gamma) {$\vangammalabel$};}
\newcommand{\vanlabeldelta}{\node[below=2pt] at (pos-delta) {$\vandeltalabel$};}
\newcommand{\vanlabelz}{\node[below right=1pt] at (pos-z) {$\vanzlabel$};}
\newcommand{\vanlabeleta}{\node[below=2pt] at (pos-eta) {$\vanetalabel$};}
\newcommand{\vgraph}[2][.70]{\OnePointPicture{\vanishingpicture[#1]{#2}}}
\newsavebox{\vanBaseBox}
\newsavebox{\vanLeftBox}
\newsavebox{\vanRightBox}
\newsavebox{\vanTopBox}
\newcommand{\vanAmalgamationDiagram}[1]{%
  \sbox{\vanBaseBox}{\vanishingpicture[.70]{#1 base}}%
  \sbox{\vanLeftBox}{\vanishingpicture[.70]{#1 x}}%
  \sbox{\vanRightBox}{\vanishingpicture[.70]{#1 y}}%
  \sbox{\vanTopBox}{\vanishingpicture[.70]{#1 top}}%
  \begin{tikzcd}[row sep=.6em,column sep=.4em,ampersand replacement=\&]
    \& {\usebox{\vanTopBox}} \& \\
    {\usebox{\vanLeftBox}} \arrow[ur] \& \&
      {\usebox{\vanRightBox}} \arrow[ul] \\
    \& {\usebox{\vanBaseBox}} \arrow[ul] \arrow[ur] \&
  \end{tikzcd}}

\subsection{\texorpdfstring{$T$-variables}{T-variables}}\label{sec:T-variables}

Before turning to the general case, we consider a maximally
simplified version of the key computation.

\begin{definition}
Let $A,B\in\graphs_{n-1}$, and let $a,b$ be nonnegative integers.
Write $[a]$ and $[b]$ for disjoint independent sets of the indicated
sizes, also disjoint from $A$ and $B$. Define $T_x^{(n)}[A,a;B,b]$ to be
the one-point class depicted in Figure~\ref{fig:T-variable}:
\begin{itemize}
\item the marked vertex $x$ is adjacent to every vertex of $A$ and $[a]$;
\item every vertex of $B$ is adjacent to every vertex of $[a]$ and $[b]$;
\item there are no other edges except the edges within $A$ and within $B$.
\end{itemize}
In particular, the base has no edges between $A$ and the other
parts. The subscript $x$ records the marked vertex and may be
changed by relabeling. Empty blocks are allowed, since they occur
in the proof below.
\end{definition}

\begin{figure}[htbp]
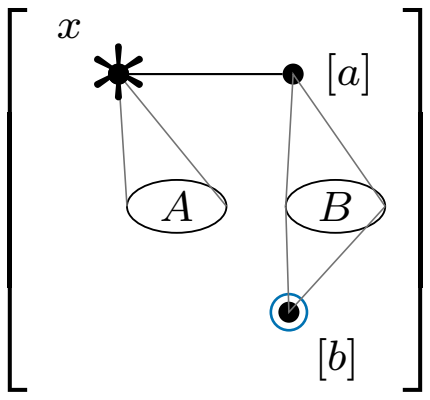

\centering
$\vgraph{T}$
\caption{The class $T_x^{(n)}[A,a;B,b]$. A labeled block $[a]$ or $[b]$
represents an independent set; a line to a block denotes adjacency
to every vertex in it.}
\label{fig:T-variable}
\end{figure}

We apply a twin-injection to a vertex in the block adjacent to
the marked vertex.

\begin{lemma}[$T$-vanishing]\label{lm:T-zero}
If $a,b\geqslant1$ and both $A$ and $B$ contain $K_{n-2}$, then
\[
  T_x^{(n)}[A,a;B,b]=0.
\]
\end{lemma}

\begin{proof}
Introduce the quadratic relation $Q_{xy}^{(n)}[A,c,d;B,a,b]$ associated
with the graph in Figure~\ref{fig:T-quadratic}. Here the blocks
$[c],[d]$ are attached to $A$, and $[a],[b]$ to $B$. More precisely,
$x$ is adjacent to $A,[a],y$, while $y$ is adjacent to $B,[c],x$;
all vertices of $[c]\cup[d]$ are adjacent to $A$, and all vertices
of $[a]\cup[b]$ are adjacent to $B$. There are no other edges
between the parts.

\begin{figure}[htbp]
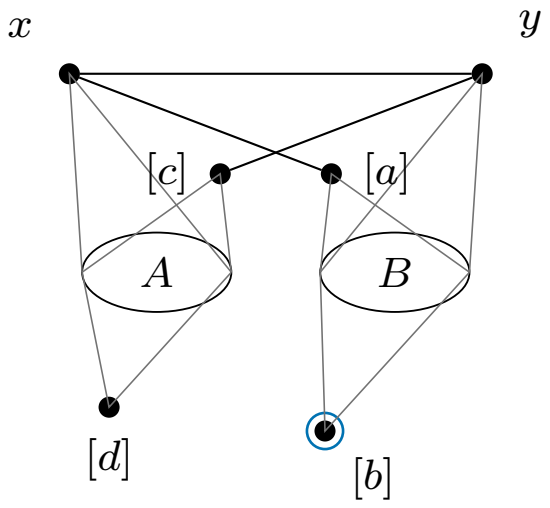

\centering
$\vanishingpicture{quadratic}$
\caption{The graph defining $Q_{xy}^{(n)}[A,c,d;B,a,b]$, with $x$ and
$y$ distinguished for the two orders of adjoining them.}
\label{fig:T-quadratic}
\end{figure}

First assume $a,c\geqslant1$ and $b,d\geqslant0$. Deleting
$n$-siblings in its four one-point factors gives
\begin{equation}\label{eq:T-quadratic}
\begin{split}
  T_x^{(n)}[A,a;B,b]\,T_y^{(n)}[B,c+1;A,d]
    =T_y^{(n)}[B,c;A,d]\,T_x^{(n)}[A,a+1;B,b].
\end{split}
\end{equation}
For example, before $y$ is added the vertices in $[c]\cup[d]$
are $n$-siblings of $x$; none is a false twin of $x$, since
$x$ is adjacent to the nonempty block $[a]$. The analogous
observation applies to the other three factors.

Now adjoin a false twin $\widetilde y$ of $y$ in the base of the
quadratic relation. It is adjacent to $B$ and $[c]$, and not to
$x,y,[a]$, or $[d]$. The resulting \revisedTerm{amalgamation diagram} is shown
in Figure~\ref{fig:T-injection}. With $x$ and $y$
interchanged, \mbox{\eqref{eq:twin-injection-second}} gives
\begin{equation}\label{eq:T-injected}
\begin{split}
  T_x^{(n)}[A,a;B,b+1]\,T_y^{(n)}[B,c+1;A,d]
    =\bigl(T_y^{(n)}[B,c;A,d]-1\bigr)
       T_x^{(n)}[A,a+1;B,b+1].
\end{split}
\end{equation}
The $-1$ comes from deleting the false $n$-twin $\widetilde y$
before $x$ is present. When $x$ is already present, $y$ is
adjacent to $x$ and $\widetilde y$ is not, so deleting
$\widetilde y$ has no constant correction. In the factors marked
by $x$, the block $[c]$ can still be deleted: its vertices are
$n$-siblings but not false twins of $x$.

Compare~\eqref{eq:T-injected} with~\eqref{eq:T-quadratic} with
$b$ replaced by $b+1$. The left sides coincide, and subtracting
shows that
\[
  T_x^{(n)}[A,a+1;B,b+1]=0.
\]
Thus the assertion holds when the first block has size at least
$2$ and the second has size at least $1$.

\begin{figure}[H]
\setlength{\captionindent}{4pt}
\makeatletter
\let\pairedcaptionfont\@captionfont
\def\@captionfont{\pairedcaptionfont\raggedright}
\makeatother
\centering
\begin{minipage}[t]{.49\linewidth}\centering
\vspace{0pt}
\resizebox{\linewidth}{!}{$\vanAmalgamationDiagram{injected}$}
\caption{The $y$-twin-injection into $Q_{xy}^{(n)}[A,c,d;B,a,b]$.
The additional vertex $\widetilde y$ remains in the base of
both one-point factorizations.}
\label{fig:T-injection}
\end{minipage}\hfill
\begin{minipage}[t]{.49\linewidth}\centering
\vspace{0pt}
\resizebox{\linewidth}{!}{$\vanAmalgamationDiagram{single}$}
\caption{The same injection with the block $[a]$ absent. This is
the composition relation used for the remaining case $a=1$.}
\label{fig:T-single}
\end{minipage}
\end{figure}

It remains to prove the case of a first block of size $1$.
Choose $c\geqslant2$, $d\geqslant1$, and $b\geqslant0$, and
make the same $y$-twin-injection into $Q_{xy}^{(n)}[A,c,d;B,0,b]$;
see Figure~\ref{fig:T-single}. Here
\mbox{\eqref{eq:twin-injection-second}} gives
\begin{equation}\label{eq:T-single}
\begin{split}
  \bigl(T_x^{(n)}[A,0;B,b+1]-d\bigr)T_y^{(n)}[B,c+1;A,d]
    =\bigl(T_y^{(n)}[B,c;A,d]-1\bigr)T_x^{(n)}[A,1;B,b+1].
\end{split}
\end{equation}
Indeed, the vertices of $[d]$ are now false $n$-twins of $x$
in the first factor, while those of $[c]$ are not: they are
adjacent to $\widetilde y$. This accounts for the correction $-d$.
The two classes $T_y^{(n)}[B,c+1;A,d]$ and $T_y^{(n)}[B,c;A,d]$ vanish
by the case already proved. Equation~\eqref{eq:T-single}
therefore gives $T_x^{(n)}[A,1;B,b+1]=0$, as required.
\end{proof}

\subsection{\texorpdfstring{$\{0,1\}$-false-twin pairs}{\{0,1\}-false-twin pairs}}
\label{sec:01-false-twins}

Recall that a pair $\{y,z\}$ as in
Proposition~\ref{prop:01-false-twin-pairs} is a
$\{0,1\}$-false-twin pair for the marked class.

\begin{example}
The smallest example is
\[
  t^{(n)}[\pt_1\sqcup\pt_2;\{\pt_1\}]
  =\OnePointPicture{\begin{tikzpicture}
    \node[marked vertex] (marked) at (0,.25) {};
    \node[graph vertex] (neighbor) at (.7,.25) {};
    \node[graph vertex] at (.7,-.25) {};
    \draw[class edge] (marked) -- (neighbor);
  \end{tikzpicture}}=0.
\]
For $n=2$, the extension contains an edge, so it is inadmissible and its class is zero.
\end{example}

Proposition~\ref{prop:01-false-twin-pairs} is proved in the remainder of this subsection. This condition
already appeared in Section~\ref{sec:T-variables}: a vertex in
$[a]$ and a vertex in $[b]$ form a $\{0,1\}$-false-twin pair
in $T_x^{(n)}[A,a;B,b]$. Thus the requirement that both blocks be
nonempty is exactly the existence of such a pair among these
blocks. It suffices that the new vertex distinguish two false twins of the base.

We use the proof of Lemma~\ref{lm:T-zero} as a guide. For a class
with a fixed pair $\{y,z\}$, put
\[
  A:=H\setminus\{y\},\qquad B:=N_G(y)=N_G(z),\qquad
  W:=G\setminus\{y,z\}.
\]
Both $A$ and $B$ are subsets of $V(W)$. The $T$-configuration
is now visible inside the class, as in
Figure~\ref{fig:general-T}. Unlike the special case, $A$ and $B$
may overlap, there may be additional edges between them, and
there may be other vertices in $W$. All these vertices and edges
are retained throughout the argument.

\tikzset{vanishing/.cd,
  pair/.style={ambient=1,vertices={x,y,z},marks={x},
    fans={x/A,y/B,z/B},edges={x/y}},
  triple full/.style={ambient=1,vertices={x,y,alpha,z,gamma},marks={},
    fans={x/A,y/B,alpha/B,z/B,gamma/A},edges={x/y,x/alpha,y/gamma}},
  triple modified/.style={triple full,distinguished edges={z/gamma}},
  triple U/.style={ambient=1,vertices={x,alpha,z},marks={x},
    fans={x/A,alpha/B,z/B},edges={x/alpha}},
  triple P/.style={ambient=1,vertices={x,y,gamma},marks={y},
    fans={x/A,y/B,gamma/A},edges={x/y,y/gamma}},
  triple V/.style={ambient=1,vertices={y,gamma},marks={y},
    fans={y/B,gamma/A},edges={y/gamma}},
  triple S/.style={ambient=1,vertices={x,y,alpha,z},marks={x},
    fans={x/A,y/B,alpha/B,z/B},edges={x/y,x/alpha}},
  pair full/.style={ambient=1,vertices={x,y,z,gamma,delta},marks={},
    fans={x/A,y/B,z/B,gamma/A,delta/A},edges={x/y,y/gamma,z/gamma},
    gamma label={\{\gamma_1,\gamma_2\}}},
  pair U/.style={ambient=1,vertices={x,z},marks={x},
    fans={x/A,z/B},edges={}},
  pair P/.style={ambient=1,vertices={x,y,gamma,delta},marks={y},
    fans={x/A,y/B,gamma/A,delta/A},edges={x/y,y/gamma},
    gamma label={\{\gamma_1,\gamma_2\}}},
  pair V/.style={ambient=1,vertices={y,gamma,delta},marks={y},
    fans={y/B,gamma/A,delta/A},edges={y/gamma},
    gamma label={\{\gamma_1,\gamma_2\}}}}

\begin{figure}[htbp]
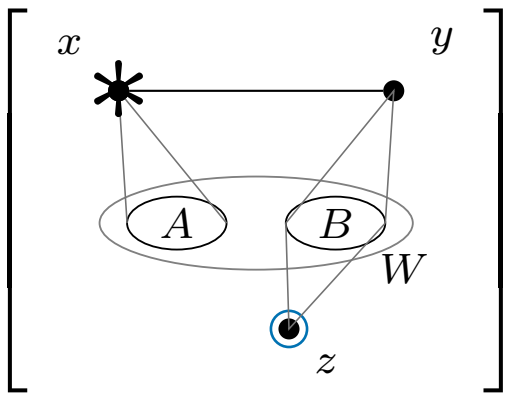

\centering
$ t_x^{(n)}[G;H]=\vgraph{pair} $
\caption{The $T$-configuration in a general marked class. In this
and the subsequent schematics, the thin gray oval stands for the
unchanged graph $W$. The regions labeled $A$ and $B$ need not be
disjoint; their relative positions do not specify intersections
or edges inside $W$.}
\label{fig:general-T}
\end{figure}

To complete the analogy, the role of $[c]$ can be played by
vertices $w\in B$ adjacent to all vertices of some
$K_{n-2}\subseteq G[A]$. Such a $w$ is adjacent to $y$ and is
an $n$-sibling of $x$. The analogous vertices outside $B$ play
the role of $[d]$. Interchanging $A,x$ with $B,y$ gives the other
two types. Figure~\ref{fig:general-blocks} illustrates the first
two types. We will specify the neighborhoods of each new vertex
explicitly, rather than assume that these sets already contain
suitable vertices.

\begin{figure}[htbp]
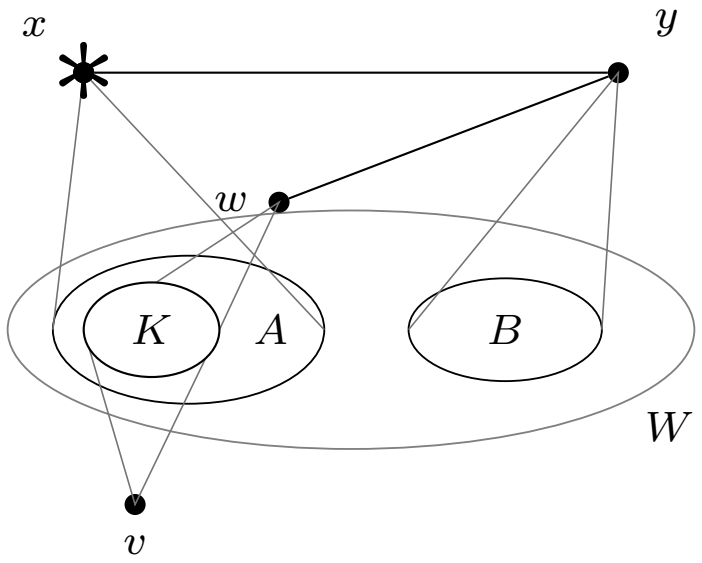

\centering
$\vanishingpicture[1.36]{ambient=1,vertices={x,y,gamma,delta},marks={x},
  fans={x/A,y/B,gamma/K,delta/K},edges={x/y,y/gamma},
  clique=1,gamma label={w},delta label={v}}$
\caption{The roles of the blocks $[c]$ and $[d]$: both $w$ and
$v$ are adjacent to a clique $K\cong K_{n-2}$ in $A$, but only
$w$ is adjacent to $y$. Other adjacencies in the fixed base are
not depicted.}
\label{fig:general-blocks}
\end{figure}

\begin{lemma}\label{lm:T-zero-bis}
Let $t_x^{(n)}[G;H]$ have a $\{0,1\}$-false-twin pair $\{y,z\}$.
If both $G[A]$ and $G[B]$ contain $K_{n-2}$, where
$A=H\setminus\{y\}$ and $B=N_G(y)$, then $t_x^{(n)}[G;H]=0$.
\end{lemma}

\begin{proof}
We follow the two stages of Lemma~\ref{lm:T-zero}.
We may assume that the marked extension is admissible.

\emph{First, the $\{0,1,1\}$-triple case.}
Suppose that $y,\alpha,z$ are false twins in the base, with
common neighborhood $B$, and that $x$ is adjacent to $y,\alpha$
and not to $z$. For this preliminary case, write
$W=G\setminus\{y,\alpha,z\}$ and
$A=H\setminus\{y,\alpha\}$, and assume that both $G[A]$ and
$G[B]$ contain $K_{n-2}$. Thus all three base vertices have
neighborhood exactly $B$ in $W$, and $x$ has neighborhood $A$
in $W$.

Add a vertex $\gamma$ with neighborhood $A\cup\{y\}$ and no
other neighbors. Apply the quadratic composition relation to
$x,y$ in the enlarged graph of Figure~\ref{fig:triple-quadratic}.
The new graph is admissible: before changing its adjacency to
$z$, $\gamma$ duplicates part of the neighborhood of $x$, with
the adjacency to $\alpha$ omitted.

\begin{figure}[htbp]
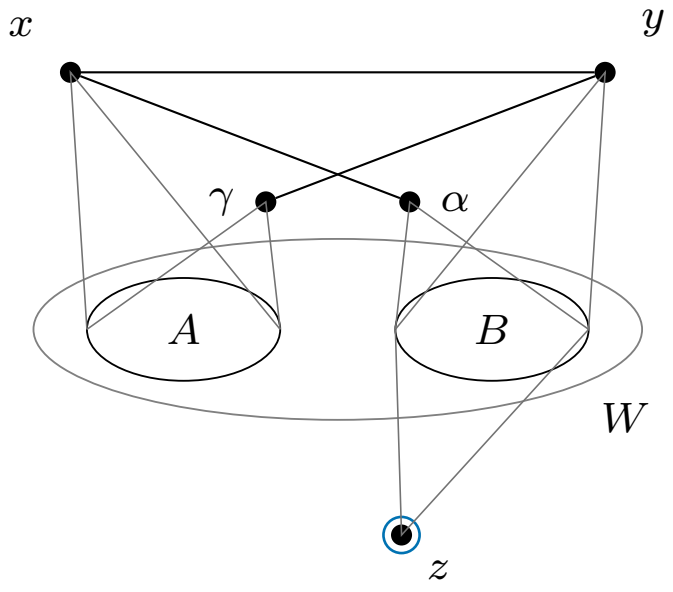

\centering
$\vanishingpicture[1.36]{triple full}$
\caption{The quadratic relation for the preliminary triple case.
The three vertices $y,\alpha,z$ have the same neighborhood $B$
in the unchanged graph $W$.}
\label{fig:triple-quadratic}
\end{figure}

Deleting $n$-siblings from the four factors gives the graphical
relation
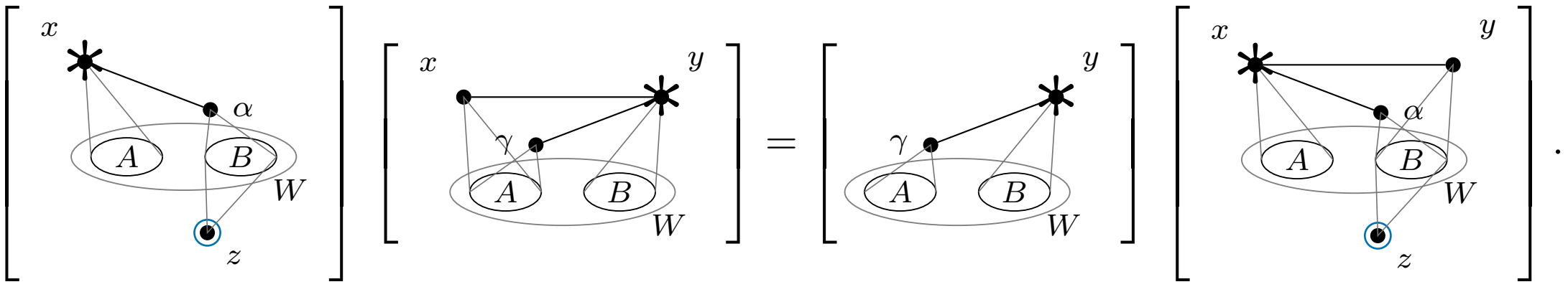
\begin{equation}\label{eq:triple-first}
  \vgraph{triple U}\,\vgraph{triple P}
    =\vgraph{triple V}\,\vgraph{triple S}.
\end{equation}
Here is the deletion in each factor. In the factors marked by
$x$, delete $\gamma$: it shares the clique in $A$ with $x$,
but is not a false twin, since it is not adjacent to $\alpha$.
In the factors marked by $y$, delete $\alpha$ and $z$, using
the clique in $B$. Neither is a false twin of $y$, because
$y$ is adjacent to $\gamma$ and they are not. These deletions
explain all four factors in~\eqref{eq:triple-first}, with no
constant corrections.

Modify the quadratic relation by adding the edge $z\gamma$,
as in Figure~\ref{fig:triple-modified}. This is still admissible.
Indeed, any clique using the new edge $z\gamma$ has its remaining
vertices in $A\cap B$, and replacing $z,\gamma$ by $y,x$ gives
a clique in the original admissible extension.

\begin{figure}[htbp]
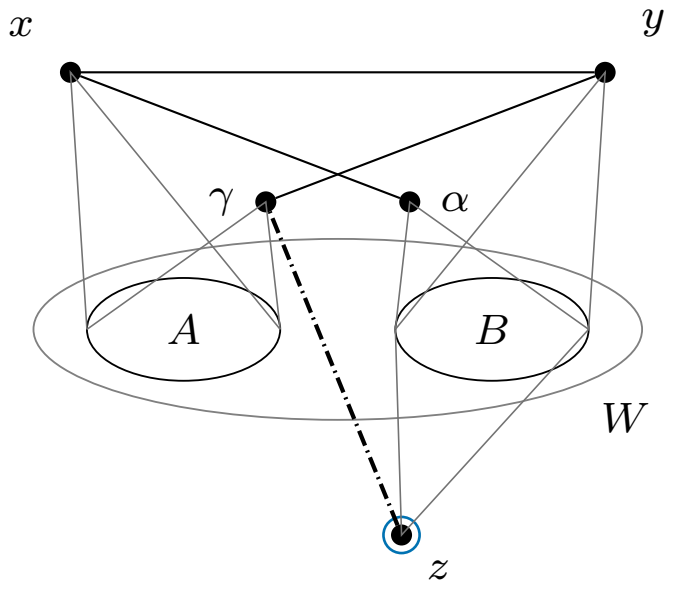

\centering
$\vanishingpicture[1.36]{triple modified}$
\caption{The modified relation. {Here $z$ is adjacent to
$\gamma$ and nonadjacent to $y$. Adding the dash-dotted edge $z\gamma$} changes
exactly one constant correction after
the $n$-sibling deletions.}
\label{fig:triple-modified}
\end{figure}

Applying \mbox{\eqref{eq:twin-injection-second}} with $z$
as the twin of $y$ gives
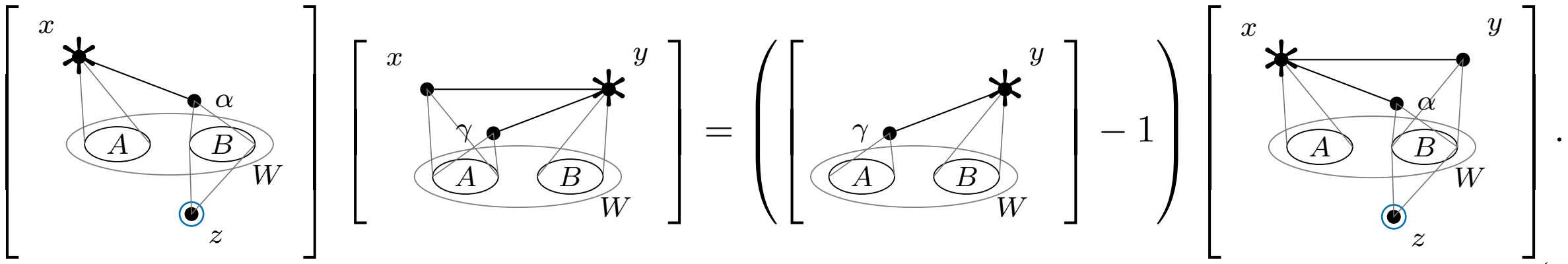
\begin{equation}\label{eq:triple-second}
  \vgraph{triple U}\,\vgraph{triple P}
    =\left(\vgraph{triple V}-1\right)\vgraph{triple S}.
\end{equation}
In the factor marked by $y$ before $x$ is adjoined, $z$ is now
a false $n$-twin of $y$, with common neighborhood
$B\cup\{\gamma\}$. Its deletion contributes $-1$. After $x$
has been adjoined, $y$ is adjacent to $x$ but $z$ is not, so
that deletion has no correction. The other deletions remain
unchanged. In particular, $\gamma$ is still not a false twin
of $x$, since their adjacencies to $\alpha$ and $z$ differ.
Subtracting~\eqref{eq:triple-first} and~\eqref{eq:triple-second}
therefore proves
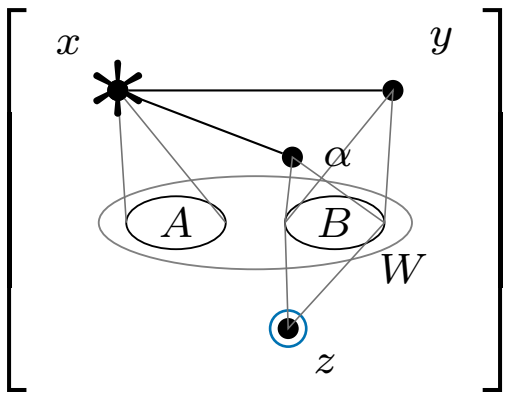
\[
  \vgraph{triple S}=0.
\]
This is the triple case required below.

\emph{Second, the $\{0,1\}$-pair case.}
Return to the original pair $y,z$, with $W=G\setminus\{y,z\}$,
$A=H\setminus\{y\}$, and $B=N_G(y)$.
Add two independent vertices $\gamma_1,\gamma_2$, each with
neighborhood $A\cup\{y,z\}$, and a vertex $\delta$ with
neighborhood $A$ only. There are no edges among these three
new vertices, nor from them to $x$. These extensions are
admissible: a clique through $\gamma_i$ contains at most one
of $y,z$, and can be compared with a clique through $x,y$ in
the original graph. A clique through $\delta$ is controlled
by the admissibility of the cone on $A$.

\begin{figure}[htbp]
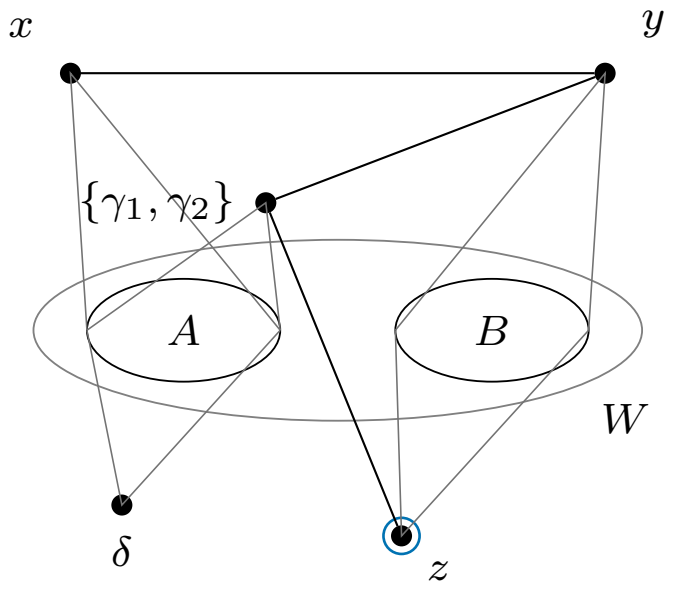

\centering
$\vanishingpicture[1.36]{pair full}$
\caption{The pair case. The block $\{\gamma_1,\gamma_2\}$
consists of two independent vertices, each adjacent to $A,y,z$;
$\delta$ is adjacent only to $A$.}
\label{fig:pair-quadratic}
\end{figure}

Apply the quadratic relation in Figure~\ref{fig:pair-quadratic}.
In the factors marked by $x$, the $\gamma_i$ and $\delta$ are
$n$-siblings. Each $\gamma_i$ has the additional neighbor $z$,
so its deletion has no correction. Before $y$ is adjoined,
$\delta$ is a false twin of $x$, whereas after $y$ is adjoined
it is not. In the factors marked by $y$, delete $z$ using the
clique in $B$; this contributes $-1$ precisely when $x$ is
absent. With these deletions,
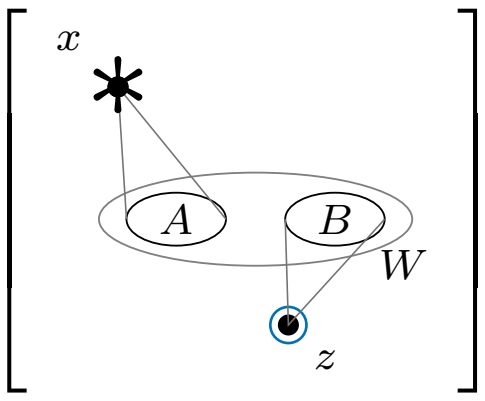
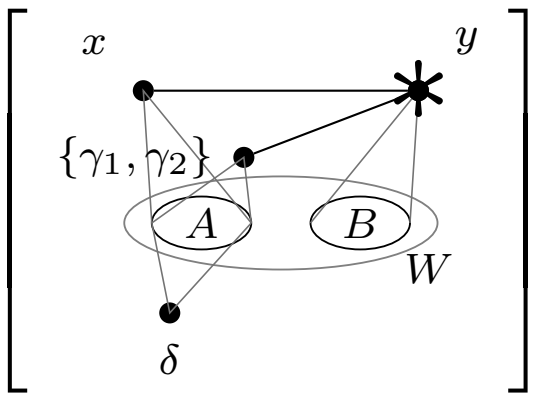
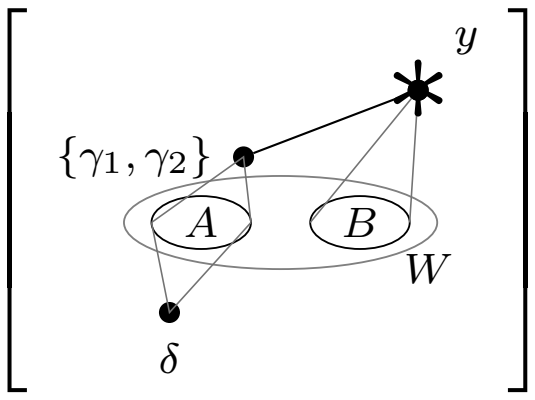
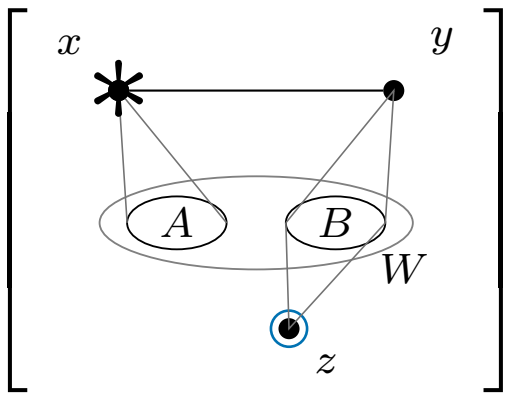
\mbox{\eqref{eq:twin-injection-second}} becomes
\begin{equation}\label{eq:pair-quadratic}
\begin{gathered}
  \left(\vgraph{pair U}-1\right)
    \underbrace{\vgraph{pair P}}_{=0}\\[.5em]
  =\left(\underbrace{\vgraph{pair V}}_{=0}-1\right)
    \vgraph{pair}.
\end{gathered}
\end{equation}
The two indicated factors vanish by the triple case, with the
roles of $A$ and $B$ interchanged: after $z$ has been deleted,
$\gamma_1,\gamma_2,\delta$ are false twins with common
neighborhood $A$, and the marked $y$ is adjacent to the first
two but not the third. Its remaining neighborhood contains the
clique in $B$; the extra vertex $x$ in the first of these factors
does not alter this triple. Equation~\eqref{eq:pair-quadratic}
therefore gives the desired vanishing.
\end{proof}

The next step is to remove both clique hypotheses. We begin
with the condition on $B$.

\begin{lemma}\label{lm:T-zero-n-0}
Let $t_x^{(n)}[G;H]$ have a $\{0,1\}$-false-twin pair $\{y,z\}$.
If $G[H\setminus\{y\}]$ contains $K_{n-2}$, then
$t_x^{(n)}[G;H]=0$.
\end{lemma}

\begin{proof}
We use linear amalgamation relations to enlarge the common
neighborhood of $y,z$ until it contains $K_{n-2}$.
Adjoin a new clique $L=\{\beta_1,\ldots,\beta_{n-2}\}$ to $G$,
with each $\beta_i$ adjacent to $y,z$ and to no other old
vertices. Denote the resulting base graph by $G'$. It belongs
to $\graphs_n$: a clique meeting $L$ contains at most one of
$y,z$, and has size at most $n-1$.

Amalgamating $G\cup_H\{x\}$ with $G'$ gives
\begin{equation}\label{eq:inflate-B}
  t_x^{(n)}[G;H]
    =\sum_{S\subseteq L}t_x^{(n)}[G';H\cup S].
\end{equation}
There is no identification term: each vertex of $L$ is adjacent
to both $y$ and $z$, whereas $x$ is adjacent to $y$ and not to
$z$. The sum records all choices of adjacency from $x$ to $L$;
inadmissible choices contribute zero. Graphically, this is
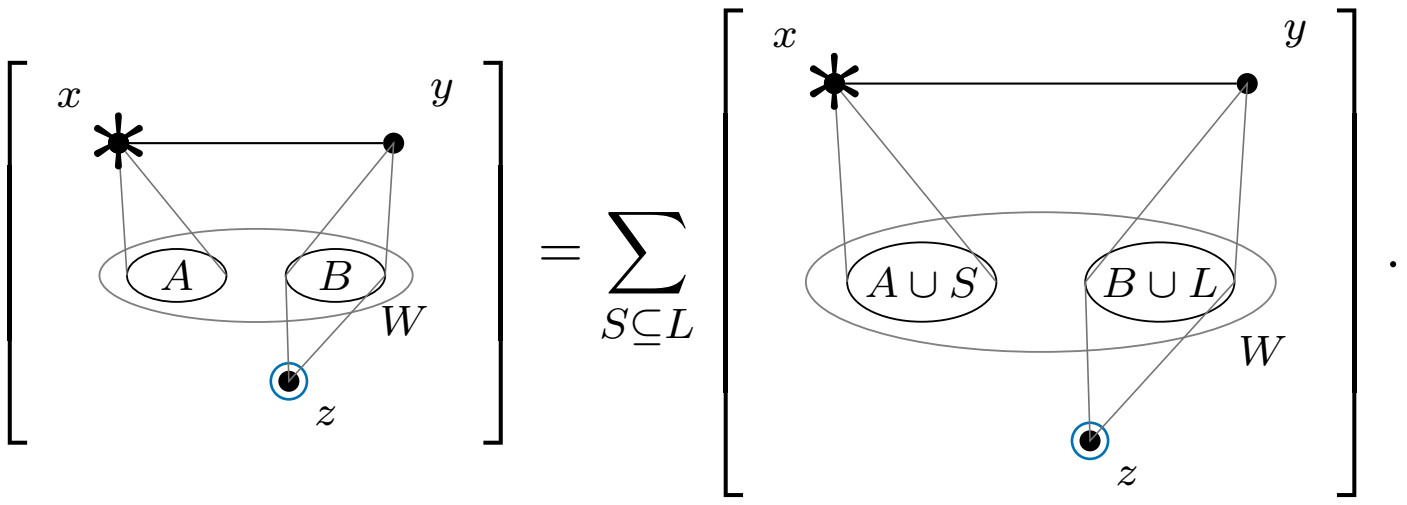
\[
  \vgraph{pair}
    =\sum_{S\subseteq L}
      \OnePointPicture{\vanishingpicture{pair,B label={B\cup L},A label={A\cup S}}}.
\]
In every summand, $y,z$ remain false twins in the base, their
common neighborhood contains the clique $L$, and the marked
neighborhood outside $y$ still contains the original clique
in $A$. Lemma~\ref{lm:T-zero-bis} makes every summand zero.
\end{proof}

Finally, we remove the remaining condition by descending induction.
For an admissible class with the fixed pair $\{y,z\}$, define its
\emph{$x/\{y,z\}$-clique number} by
\[
  \operatorname{cl}(x;y,z)
    :=\max\{\ell:K_\ell\subseteq G[H\setminus\{y\}]\}.
\]
We allow the empty clique $K_0$, so
$0\leqslant\operatorname{cl}(x;y,z)\leqslant n-2$.
The upper bound follows from admissibility of the extension by
$x$. The case $\operatorname{cl}(x;y,z)=n-2$ is
Lemma~\ref{lm:T-zero-n-0}.

We first display the descent step for $n-3$, following the
same sequence of linear and quadratic relations as above.

\tikzset{vanishing/.cd,
  descent zero/.style={pair,vertices={x,y,z,delta},
    fans={x/A,y/B,z/B,delta/K},delta label={\bar x},clique=1},
  descent one/.style={descent zero,delta x=-2.4,edges={x/y,x/delta}},
  descent 00/.style={descent zero,vertices={x,y,z,gamma,delta},
    fans={x/A,y/B,z/B,gamma/K,delta/K},edges={x/y,y/gamma,z/gamma}},
  descent 01/.style={descent 00,edges={x/y,y/gamma,z/gamma,x/gamma}},
  descent full/.style={descent 00,marks={}},
  descent U/.style={ambient=1,vertices={x,z,gamma,delta},marks={x},
    fans={x/A,z/B,gamma/K,delta/K},edges={z/gamma},
    delta label={\bar x},clique=1},
  descent P/.style={descent 00,marks={y}},
  descent V/.style={ambient=1,vertices={y,z,gamma,delta},marks={y},
    fans={y/B,z/B,gamma/K,delta/K},edges={y/gamma,z/gamma},
    delta label={\bar x},clique=1},
  descent P reduced/.style={ambient=1,vertices={x,y,gamma,delta},marks={y},
    fans={x/A,y/B,gamma/K,delta/K},edges={x/y,y/gamma},
    delta label={\bar x},clique=1},
  descent V reduced/.style={ambient=1,vertices={y,gamma,delta},marks={y},
    fans={y/B,gamma/K,delta/K},edges={y/gamma},
    delta label={\bar x},clique=1}}

\begin{lemma}\label{lm:T-zero-n-1-0}
Let $t_x^{(n)}[G;H]$ have a $\{0,1\}$-false-twin pair $\{y,z\}$.
If $G[H\setminus\{y\}]$ contains $K_{n-3}$, then
$t_x^{(n)}[G;H]=0$.
\end{lemma}

\begin{proof}
Put $A=H\setminus\{y\}$, $B=N_G(y)$, and fix a clique
$K\cong K_{n-3}$ in $G[A]$. Adjoin a vertex $\bar x$ adjacent
precisely to $K$, and denote the new base by $G_0$. The linear
amalgamation relation is
\begin{equation}\label{eq:descent-first-linear}
  t_x^{(n)}[G;H]
    =t_x^{(n)}[G_0;H]+t_x^{(n)}[G_0;H\cup\{\bar x\}].
\end{equation}
There is no identification term, since $x$ is adjacent to $y$
and $\bar x$ is not. In pictures, the relation is
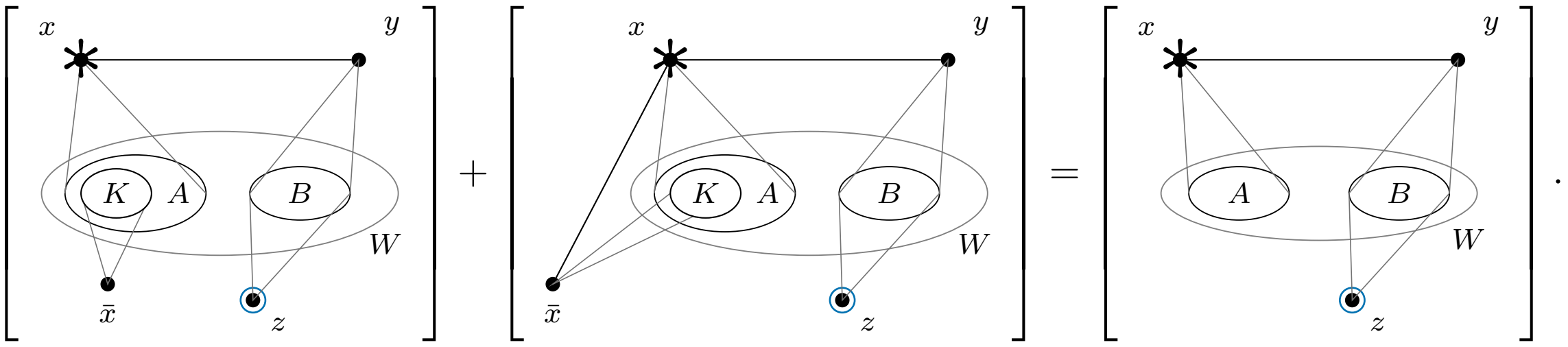
\[
  \vgraph[1.03]{descent zero}+\vgraph[1.03]{descent one}=\vgraph[1.03]{pair}.
\]
The second summand has the clique $K\cup\{\bar x\}$ of size
$n-2$ in the marked neighborhood outside $y$, and vanishes by
Lemma~\ref{lm:T-zero-n-0}. The pair $y,z$ is still a false-twin
pair in the new base. It is therefore enough to show that
$t_x^{(n)}[G_0;H]=0$.

Use one more linear relation. Adjoin a vertex $\gamma$ adjacent
precisely to $K\cup\{y,z\}$ and not to $\bar x$; call this
base $G_1$. Then
\begin{equation}\label{eq:descent-second-linear}
  t_x^{(n)}[G_0;H]
    =t_x^{(n)}[G_1;H]+t_x^{(n)}[G_1;H\cup\{\gamma\}].
\end{equation}
Again there is no identification, this time because $\gamma$
is adjacent to $z$ and $x$ is not. Graphically,
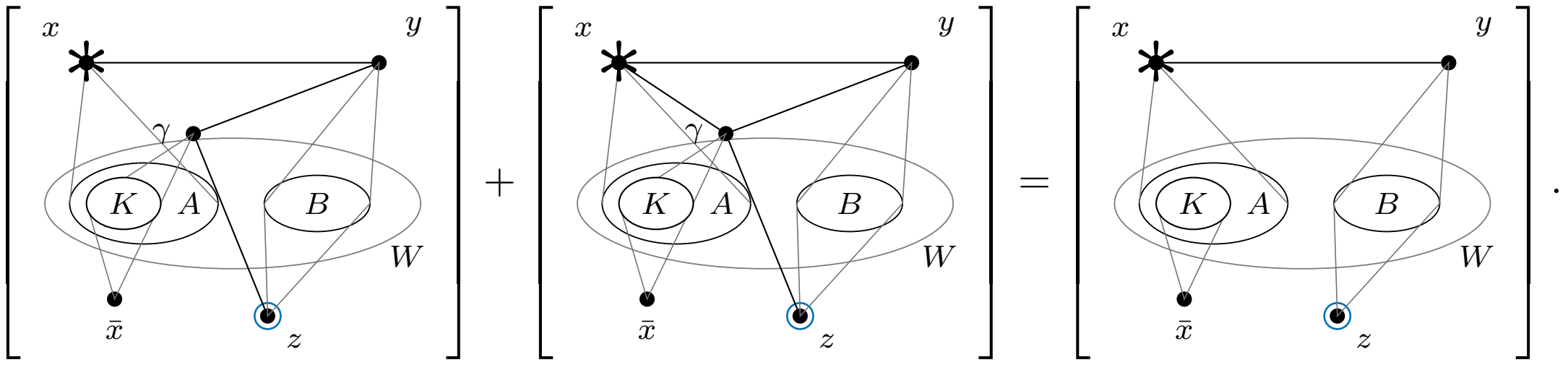
\[
  \vgraph[1.03]{descent 00}+\vgraph[1.03]{descent 01}=\vgraph[1.03]{descent zero}.
\]
The second summand vanishes for the same reason as before:
$K\cup\{\gamma\}$ is a clique of size $n-2$ in its marked
neighborhood outside $y$. It remains to prove that the first
summand is zero.

For this, consider the quadratic relation with distinguished
vertices $x,y$ in Figure~\ref{fig:descent-quadratic}.
The cones from $\bar x$ and $\gamma$ end at $K$, not at all of
$A$; this distinction is important when $A$ has additional vertices.

\begin{figure}[htbp]
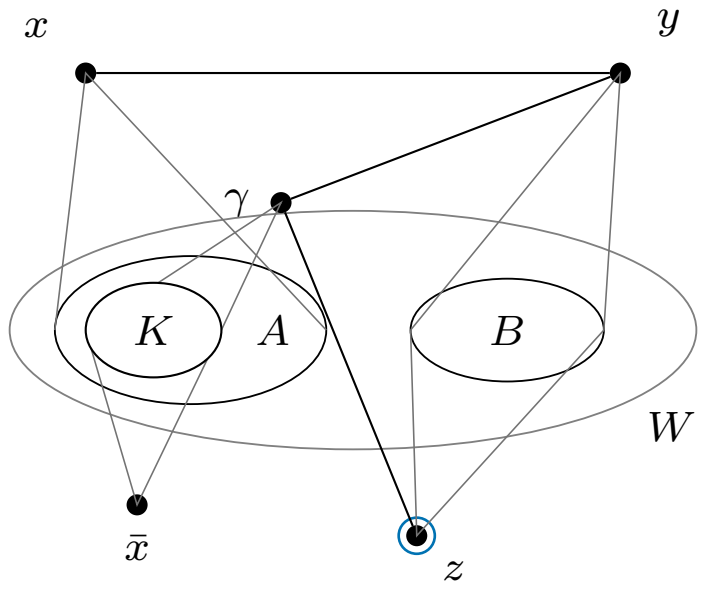

\centering
$\vanishingpicture[1.36]{descent full}$
\caption{The quadratic relation for the descent step. The
vertices $\bar x$ and $\gamma$ are adjacent to the chosen clique
$K\subseteq A$; only $\gamma$ is also adjacent to $y,z$. The
marked vertex $x$ retains its full neighborhood $A\cup\{y\}$.}
\label{fig:descent-quadratic}
\end{figure}

Comparing the two orders of adjoining $x,y$ as in
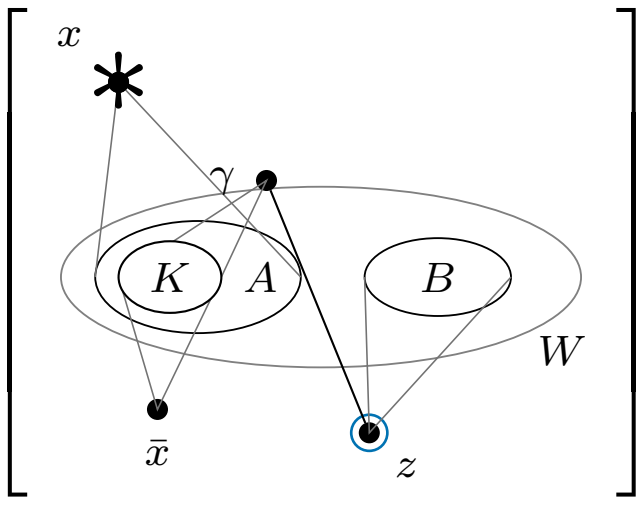
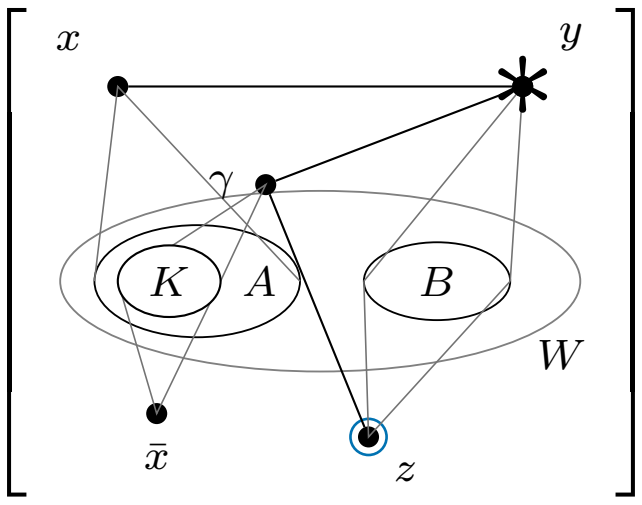
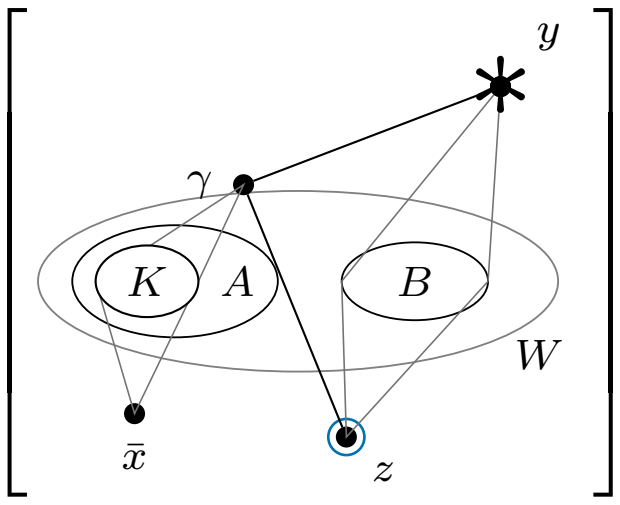
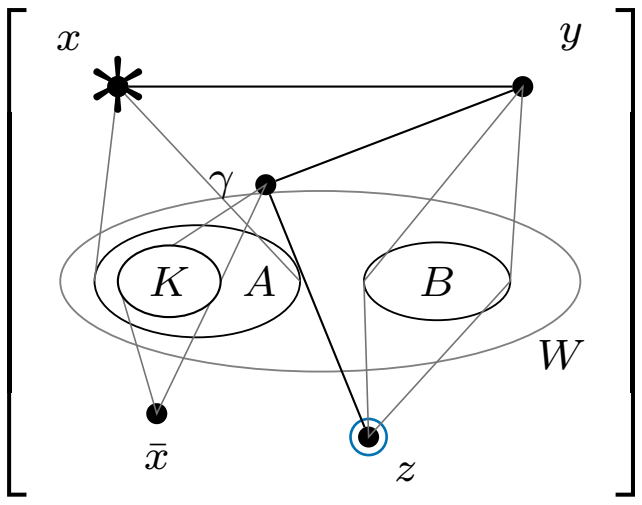
\mbox{\eqref{eq:twin-injection-second}} gives
\begin{equation}\label{eq:descent-quadratic}
  \begin{aligned}
    &\vgraph[1.03]{descent U}\,\vgraph[1.03]{descent P}\\[.4em]
    &\quad={}\vgraph[1.03]{descent V}\,\vgraph[1.03]{descent 00}.
  \end{aligned}
\end{equation}
To simplify these factors, we may assume that $B$ contains
$K_{n-2}$. To justify this reduction without assuming the result
being proved, apply the enlargement~\eqref{eq:inflate-B} to the
original class at the start of the argument. In every summand
the original $K\subseteq A$ remains, $y,z$ remain false twins,
and their common neighborhood contains the new clique $L$.
Summands whose marked neighborhood already contains a clique
of size $n-2$ vanish by Lemma~\ref{lm:T-zero-n-0}; the argument
above and below applies to every remaining summand. Thus no
condition on the original $B$ is being imposed.

In the second factor on the left of~\eqref{eq:descent-quadratic},
$z$ is an $n$-sibling of the marked $y$, but not a false twin,
since $y$ is adjacent to $x$ and $z$ is not. Deleting $z$ gives
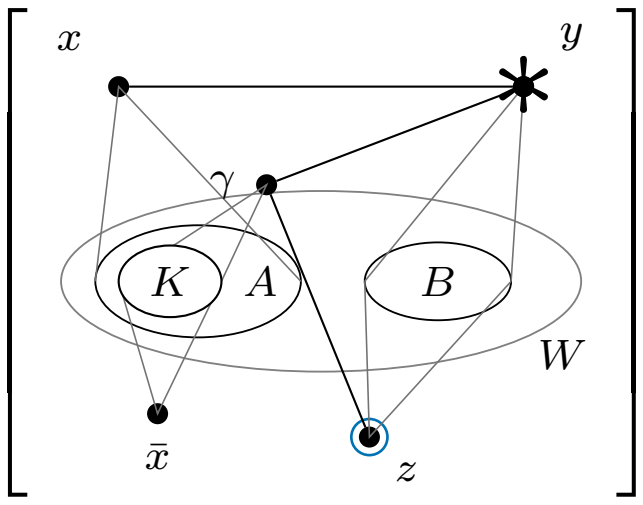
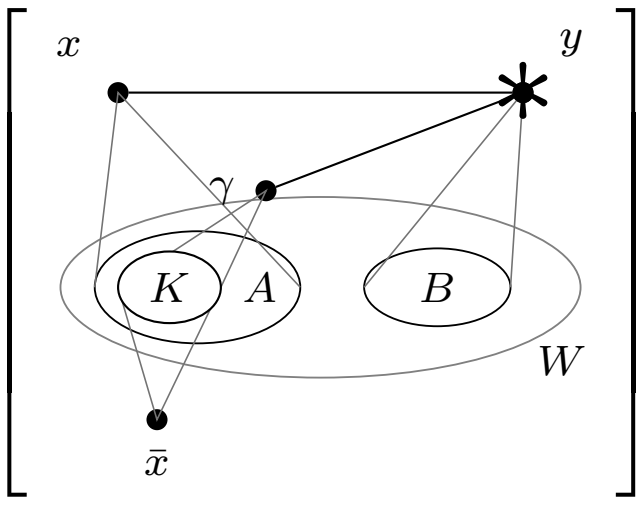
\begin{equation}\label{eq:descent-left-factor}
  \vgraph[1.03]{descent P}=\vgraph[1.03]{descent P reduced}=0.
\end{equation}
For the final equality, notice that \emph{$\bar x$ and $\gamma$}
are now false twins in the base, both with neighborhood exactly
$K$. The marked $y$ is adjacent to $\gamma$ and not to $\bar x$,
and its other neighbors include the clique in $B$.
Lemma~\ref{lm:T-zero-n-0}, applied with $y$ as the marked vertex,
therefore gives zero. This does not require $x$ and $\gamma$ to
be false twins: $x$ may have neighbors in $A\setminus K$.

In the first factor on the right, $x$ is absent. Now $z$ is a
false $n$-twin of the marked $y$, with neighborhood
$B\cup\{\gamma\}$. Hence
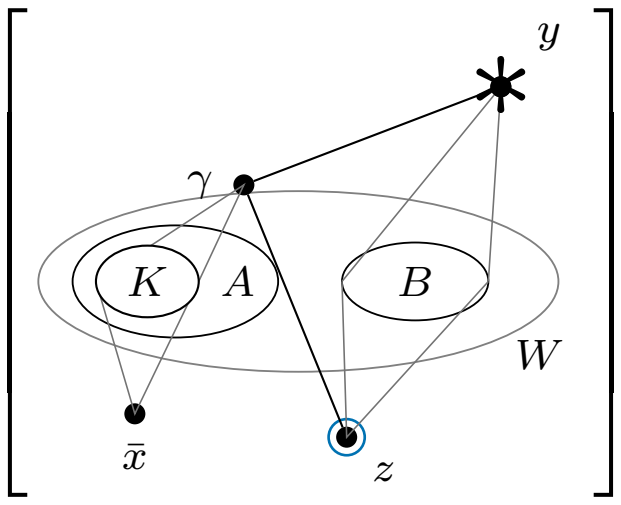
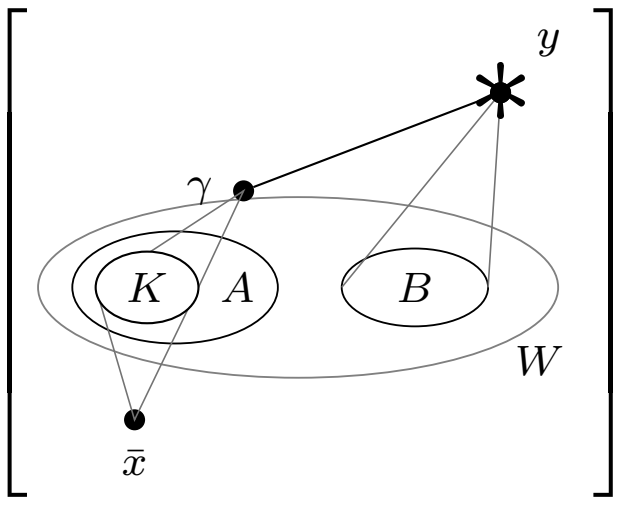
\begin{equation}\label{eq:descent-right-factor}
  \vgraph[1.03]{descent V}=\vgraph[1.03]{descent V reduced}-1=-1.
\end{equation}
The reduced class is again zero by
Lemma~\ref{lm:T-zero-n-0}, using the same pair
$\{\bar x,\gamma\}$ and the clique in $B$.
Substituting~\eqref{eq:descent-left-factor}
and~\eqref{eq:descent-right-factor}
into~\eqref{eq:descent-quadratic} proves
\[
  \vgraph[1.03]{descent 00}=0.
\]
The two linear relations now give the result. All the new bases
are admissible: the only neighbors of $\bar x$ are in $K$, and
a clique through $\gamma$ contains at most one of the nonadjacent
vertices $y,z$. Inadmissible marked extensions in the linear
sums are, as always, zero.
\end{proof}

\begin{proof}[Proof of Proposition~\ref{prop:01-false-twin-pairs}]
We may assume the marked extension is admissible. Descend on
$\ell=\operatorname{cl}(x;y,z)$. The case $\ell=n-2$ is
Lemma~\ref{lm:T-zero-n-0}; the first descent step was written
out in Lemma~\ref{lm:T-zero-n-1-0}.

For completeness, suppose that $0\leqslant\ell<n-2$ and that
vanishing has been proved for every larger clique number.
Choose $K\cong K_\ell$ in $G[A]$. Enlarge $B$ using
\eqref{eq:inflate-B}; every nonzero summand still contains this
$K$, and any summand with larger clique number is zero by
induction. We can consequently work with a summand for which
$B$ contains $K_{n-2}$.

Repeat exactly the two linear relations
\eqref{eq:descent-first-linear} and~\eqref{eq:descent-second-linear},
using this $K$ to define $\bar x$ and $\gamma$. The summands
where $x$ is adjacent to $\bar x$ or to $\gamma$ have a clique
of size $\ell+1$ in the marked neighborhood outside $y$;
they vanish by induction. For the remaining summand,
\eqref{eq:descent-quadratic} still applies. Its two simplified
factors are still $0$ and $-1$, by
\eqref{eq:descent-left-factor} and~\eqref{eq:descent-right-factor}:
these simplifications use the clique in $B$ and the false-twin
pair $\{\bar x,\gamma\}$ after deleting $z$, and do not require
$K$ itself to have size $n-3$ or $n-2$.
The remaining summand is therefore zero as well.

This includes $\ell=0$: take $K=\varnothing$, so $\bar x$
is isolated and $\gamma$ is adjacent only to $y,z$.
The descent proves the proposition.
\end{proof}
\endgroup

\begingroup
\subsection[Reduction of conic bases]{\texorpdfstring{{Reduction of conic bases}}{Reduction of conic bases}}\label{sec:reduction-cone-bases}

Throughout this subsection, conic classes belong to $\Theta(\graphs_n)$. We
omit their superscript $n$ and retain the convention $a_F=0$ when $F$
contains $K_{n-1}$.

\begin{proof}[Proof of Corollary~\ref{linked-twin-reduction}]
Suppose that $u,v$ are distinct false twins in $F$, and put
$B=F\setminus\{v\}$. Apply Lemma~\ref{lem:one-point} to the
conic extension of $B$ and the extension adding $v$. The
identification term is zero: the conic vertex is adjacent to $u$,
whereas $v$ is not. Hence
\[
 a_B=t^{(n)}[F;V(B)]+a_F=a_F.
\]
The second equality follows from
Proposition~\ref{prop:01-false-twin-pairs}, since the marked
vertex in the first summand distinguishes $u$ and $v$.
Deleting duplicate false twins gives the result.
\end{proof}
{Duplicating a false twin preserves the clique number.
If $F$ contains $K_{n-1}$, so does its core, and both conic
classes are zero.}
\endgroup

\section{Linked products vanish}\label{sec:zero-products}

The following theorem is proved in this section and gives Step~2.

\begin{theorem}[Linked-product vanishing]\label{linked-vanishing}
Let $F,L\in\graphs_{n-1}$. If
$\rho(F[N_F(v)])$ embeds inducedly in $L$ for some $v\in V(F)$,
then $a_Fa_L=0$. In particular, $a_Fa_L=0$ whenever
$F,L\in\mathscr F_n^-$ satisfy $F\mathrel{\sim_-}L$.
\end{theorem}

\par\begingroup
For the proof, fix $n\geqslant3$, put $k=n-2$, and write
$C=F[N_F(v)]$ and $D=F\setminus\{v\}$. We first consider the case
where $C$ embeds in $L$. We call $(F,v;L)$ a witness for the product
$a_Fa_L$ and define its height by
\begin{equation}\label{linked-height}
 \begin{split}
 r&=\omega(C),\qquad l=\omega(L),\qquad
 t=\omega\bigl(F\setminus(N_F(v)\cup\{v\})\bigr),\\
 h(F,v;L)&=r+l+t.
 \end{split}
\end{equation}
Since $v$ is adjacent to every vertex of $C$, admissibility gives
$r\leqslant k-1$ and $l,t\leqslant k$. In particular,
$0\leqslant h(F,v;L)\leqslant 3k-1$. If only $\rho(C)$ embeds in
$L$, we may duplicate vertices of its image as false twins until $C$
itself embeds. Corollary~\ref{linked-twin-reduction} preserves $a_L$.

Before the general case, we give the proof for $n=3$. Splitting the middle vertex of the
five-vertex path gives both quadratic relations $a_\varnothing a_\pt=0$ and $a_\pt^2=0$. The two neighbors of its
middle vertex meet every edge, and the nonempty independent subsets of
the path have total signed coefficient zero. For $n=4$, the same calculation
produces additional products, and their heights explain how the general
induction works.
\par\endgroup

Section~\ref{sec:twin-splitting} isolates the twin-splitting relation, and
Section~\ref{sec:completion-lemma} constructs the false-twin completion.
Sections~\ref{sec:path-three} and~\ref{sec:path-four} carry out the
five-path calculation for $n=3$ and $n=4$. Section~\ref{sec:height-matrix}
orders the products by height, and Section~\ref{sec:path-general} completes
the descending induction.

\begingroup
\subsection[Twin splitting]{\texorpdfstring{{Twin splitting}}{Twin splitting}}\label{sec:twin-splitting}

Write
\begin{equation}\label{linked-ell}
 \mathord{\ell^{(n)}}[G;A]:=
 \sum_{A\subseteq S\subseteq V(G)}(-1)^{|S\setminus A|}a_{G[S]}.
\end{equation}
Thus the one-point formula~\eqref{eq:conic-expansion} reads
$t^{(n)}[G;A]=\mathord{\ell^{(n)}}[G;A]-\notationop{\tw}(G;A)$.
We first isolate the composition identity used below.

\begin{lemma}[Twin splitting]\label{linked-twin-splitting}
Let $z\in V(G)$, $A=N_G(z)$, and
$B\subseteq V(G)\setminus\{z\}$. Add vertices $x,y$ whose
neighborhoods in $G$ are $A,B$, respectively, and add the edge $xy$.
If the full graph is $K_n$-free, then
\begin{equation}\label{linked-splitting-equation}
 \mathord{\ell^{(n)}}[G;B]\,
 \mathord{\ell^{(n)}}[G\cup_B\{y\};A\cup\{y\}]=0.
\end{equation}
\par\begingroup
Write $G_x=G\cup_A\{x\}$ and $G_y=G\cup_B\{y\}$, and let $D_1$
denote the full graph. Each arrow is labeled by its one-point class.
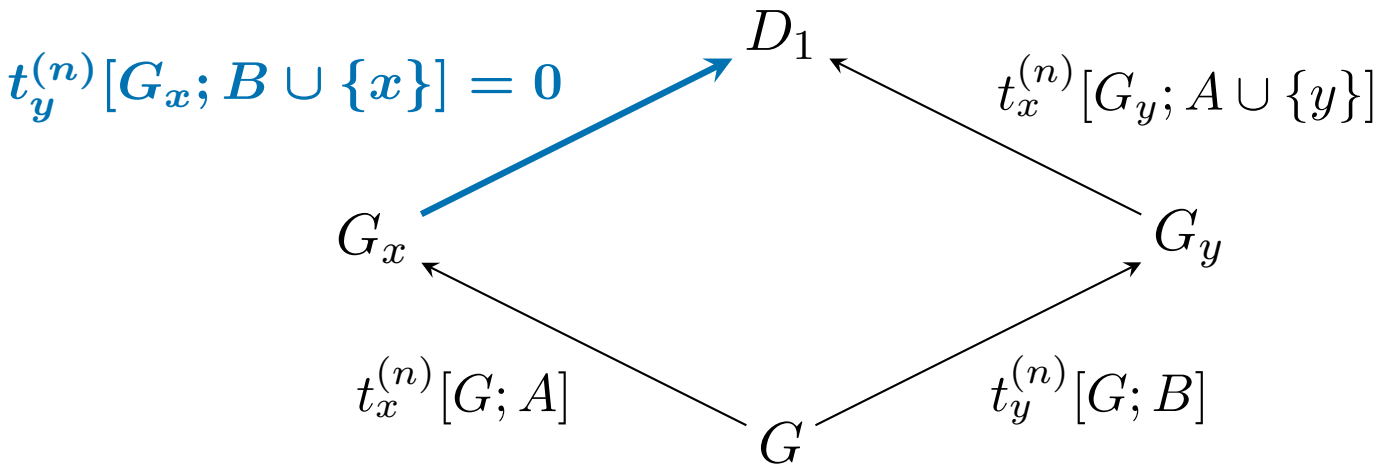
\[
\begin{tikzpicture}[>=stealth, every node/.style={inner sep=2pt},
                    arrow label/.style={font=\small}]
  \node (G) at (0,0) {$G$};
  \node (Gx) at (-2.7,1.35) {$G_x$};
  \node (Gy) at (2.7,1.35) {$G_y$};
  \node (D) at (0,2.7) {$D_1$};
  \draw[->] (G) -- node[arrow label,below left] {$t_x^{(n)}[G;A]$} (Gx);
  \draw[->] (G) -- node[arrow label,below right] {$t_y^{(n)}[G;B]$} (Gy);
  \draw[->,very thick,graphblue] (Gx) --
    node[arrow label,above left] {$\boldsymbol{t_y^{(n)}[G_x;B\cup\{x\}]=0}$} (D);
  \draw[->] (Gy) --
    node[arrow label,above right] {$t_x^{(n)}[G_y;A\cup\{y\}]$} (D);
\end{tikzpicture}
\]
\par\endgroup
\end{lemma}
\begin{proof}
{In $G_x$ the vertices $x$ and $z$ are nonadjacent and have
the same open neighborhood $A$. The marked vertex $y$ distinguishes these
false twins. It is adjacent to $x$ by construction and nonadjacent to
$z$ since $z\notin B$. By \mbox{Proposition~\ref{prop:01-false-twin-pairs}},
the upper-left embedding}
\mbox{$\textcolor{graphblue}{G_x\hookrightarrow D_1}$}
{therefore has class zero. Both paths give the same embedding
$G\hookrightarrow D_1$, so their products agree.}
\[
  \mbox{$\displaystyle
    t_y^{(n)}[G;B]\,t_x^{(n)}[G_y;A\cup\{y\}]
    =t_x^{(n)}[G;A]\,
      \underbrace{\textcolor{graphblue}{t_y^{(n)}[G_x;B\cup\{x\}]}}_{0}
    =0.$}
\]
It remains to remove the twin counts. If $N_G(w)=B$, then
$w\notin A$, because $z\notin B$. In $G\cup_B\{y\}$ the
vertices $w,y$ are false twins; $y$ is forced and $w$ optional
in the second $\mathord{\ell^{(n)}}$-sum. Pairing subsets that differ by $w$
and using Corollary~\ref{linked-twin-reduction} makes that sum
zero. If an old vertex $w$ has neighborhood $A\cup\{y\}$ in
$G\cup_B\{y\}$, then $w\in B$ and $N_G(w)=A=N_G(z)$.
In the first sum, $w$ is forced and its false twin $z$ optional,
so that sum is zero. These cases account for every nonzero
twin count. If both counts vanish, the displayed composition
identity already gives~\eqref{linked-splitting-equation}.
\end{proof}

\subsection{False-twin completion via biaffine finite planes}\label{sec:completion-lemma}

{Let $D$ and $E$ meet in a common induced graph $C$. We want to
keep $C$ fixed and add false twins on each side so that every vertex
outside $C$ sees a copy of the entire opposite outside part. The
difficulty is to choose the edges between the two sides while increasing
the clique number by at most one.}

\par\begingroup
For the edges between the two sides we use the biaffine plane over
$\mathbb F_q$. Its points are those of the affine plane, and its lines
are the nonvertical lines $y=ix+s$. Use one slope for each vertex of
$D\setminus C$ and one column for each vertex of $E\setminus C$. A line
meets each column once, and through a point there is exactly one line of
each slope. Thus the lines of a fixed slope and the points of a fixed column
are joined by a perfect matching in the incidence graph \cite[Definition~1 and Proposition~2(iii)]{AABL}.
Since two distinct lines have at most one common point, the edges
between the two sides contain no $K_{2,2}$.
For prime $q$ the same rule occurs in a construction of E.~Klein recorded by
Erd\H{o}s \cite[\S2, pp.~79--80]{Erd38}. In her array, the entry chosen in row $j$ has column index
$s+ij$, with initial index $s$ and increment $i$.
\par\endgroup

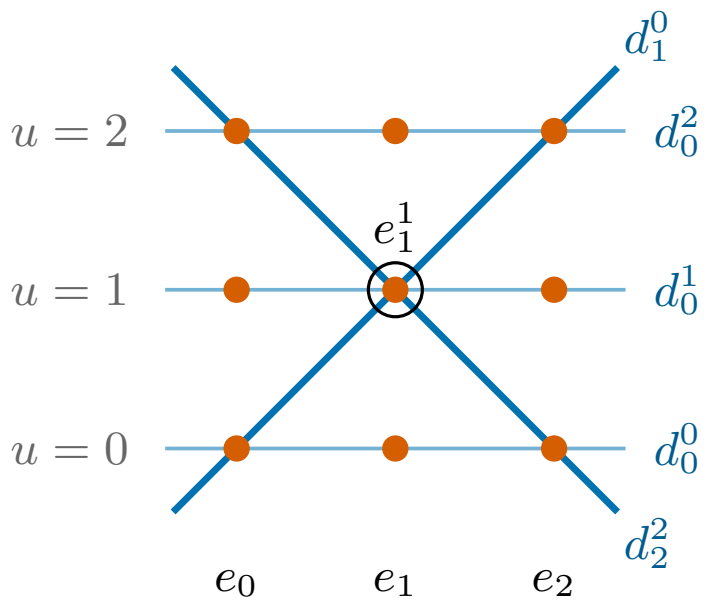
\begin{figure}[!htbp]
\centering
\begin{tikzpicture}[x=1.05cm,y=1.05cm,font=\footnotesize]
  \foreach \s in {0,1,2}{
    \draw[graphblue!55,line width=.7pt] (-0.45,\s)--(2.45,\s);
    \node[anchor=west,text=graphblue!80!black] at (2.5,\s){$d_0^{\s}$};
    \node[anchor=east,text=black!60] at (-0.55,\s){$u=\s$};}
  \draw[graphblue,line width=1.3pt] (-0.4,-0.4)--(2.4,2.4);
  \draw[graphblue,line width=1.3pt] (-0.4,2.4)--(2.4,-0.4);
  \node[anchor=south west,text=graphblue!80!black,inner sep=1pt] at (2.4,2.4){$d_1^0$};
  \node[anchor=north west,text=graphblue!80!black,inner sep=1pt] at (2.4,-0.4){$d_2^2$};
  \draw[black,line width=.6pt] (1,1) circle[radius=0.17];
  \node[anchor=south,inner sep=1pt] at (1,1.2){$e_1^1$};
  \foreach \j in {0,1,2}{
    \foreach \u in {0,1,2}{\node[fig chosen] at (\j,\u){};}
    \node at (\j,-0.85){$e_{\j}$};}
\end{tikzpicture}
\caption{The rule $d_i^s\sim e_j^u\iff u=s+ij$ in the proof of
Lemma~\ref{linked-completion}, for $q=3$. The copies $e_j^u$ are the points
$(j,u)$, one column for each $e_j$, and the copies $d_i^s$ are the lines
$y=ix+s$. Drawn are the three lines of slope~$0$ and the lines $d_1^0$ and
$d_2^2$; the other lines of slopes $1$ and~$2$ wrap around modulo~$3$. Every
line meets each column once, so the $e$-neighbors of $d_i^s$ induce a copy of
$E\setminus C$. Two distinct lines meet at most once ($d_0^1$, $d_1^0$ and
$d_2^2$ meet only at $e_1^1$), so the edges between the two sides contain no
$K_{2,2}$.}
\label{fig:biaffine}
\end{figure}

\begin{lemma}[\mbox{False-twin completion}]\label{linked-completion}
Let $D,E$ be $K_{k+1}$-free graphs meeting in an induced graph
$C$. After replacing vertices outside $C$ by false-twin copies,
they admit a common $K_{k+2}$-free host $U$ such that each vertex
outside $C$ is adjacent to an induced copy of the entire original
opposite outside part. Edges within either side, including its
edges to $C$, are preserved.
\end{lemma}

\begin{proof}
Choose a prime $q$ large enough to label the outside vertices
$d_i,e_j$ by distinct indices on each side in $\mathbb F_q$.
{Replace each $d_i$ by an independent set of copies
$d_i^s$, $s\in\mathbb F_q$, and do the same for each $e_j$.
On either side, join all copies of two vertices if and only if
the original vertices were adjacent. Each copy retains the neighbors
of its original vertex in $C$. Thus the copies of a given vertex
are false twins within their own side.}

{Regard $d_i^s$ as the line $y=ix+s$ and $e_j^u$ as the point
$(j,u)$ (Figure~\ref{fig:biaffine}). Between the two sides put}
\[
 d_i^s\sim e_j^u\quad\Longleftrightarrow\quad u=s+ij.
\]
{The $e$-neighbors of $d_i^s$ are the vertices
$e_j^{s+ij}$, one for each $j$, and they induce a copy of $E\setminus C$.
Likewise the $d$-neighbors of $e_j^u$ are the vertices $d_i^{u-ij}$,
and they induce a copy of $D\setminus C$.}

{Two distinct $d$-vertices represent distinct lines and
hence have at most one common $e$-neighbor. A clique in $U$ therefore
contains at most one outside vertex from one of the sides. Deleting it,
if present, leaves a clique in the other enlarged side. Such a clique
projects injectively to a clique in $D$ or $E$, since each set of copies
is independent. It has size at most $k$, so $U$ is $K_{k+2}$-free.}
\end{proof}

{We now give two examples of the false-twin completion of
\mbox{Lemma~\ref{linked-completion}}.}

\begingroup

\newcommand{\legendline}[1]{\tikz[baseline=-.35ex]\draw[#1,line width=1.2pt] (0,0)--(.46,0);}
\tikzset{vertex/.style={circle,minimum size=6.6mm,inner sep=.65pt,font=\small,line width=.7pt},
 D/.style={vertex,draw=graphblue,text=graphblue,fill=graphblue!5},
 E/.style={vertex,draw=graphvermilion,text=graphvermilion,fill=graphvermilion!5},
 C/.style={vertex,draw=black!75,text=black,fill=white},
 sideD/.style={draw=graphblue,line width=1.1pt},
 sideE/.style={draw=graphvermilion,line width=1.1pt},
 link/.style={draw=black!65,line width=.78pt},
 common/.style={draw=black,line width=1.6pt},
 pane/.style={font=\small\bfseries,align=center}}
\newcommand{\dd}[4]{\node[D] (#1) at (#2,#3) {$d_{#4}$};}
\newcommand{\ee}[4]{\node[E] (#1) at (#2,#3) {$e_{#4}$};}
\newcommand{\cnode}[4]{\node[C] (#1) at (#2,#3) {$c_{#4}$};}
\newcommand{\copies}[2]{%
  \node[D] (a) at (#1{135}:#2) {$d_0^0$};
  \node[E] (x) at (#1{90}:#2) {$e_0^0$};
  \node[D] (b) at (#1{45}:#2) {$d_1^0$};
  \node[E] (y) at (#1{0}:#2) {$e_1^1$};
  \node[D] (A) at (#1{-45}:#2) {$d_0^1$};
  \node[E] (X) at (#1{-90}:#2) {$e_0^1$};
  \node[D] (B) at (#1{-135}:#2) {$d_1^1$};
  \node[E] (Y) at (#1{180}:#2) {$e_1^0$};}
\newcommand{\crosscycle}{\draw[link] (a)--(x)--(b)--(y)--(A)--(X)--(B)--(Y)--(a);}
\newcommand{\outsideedges}{%
 \draw[sideD] (a)--(b)--(A)--(B)--(a);
 \draw[sideE] (x)--(y)--(X)--(Y)--(x);
 \crosscycle}
\newcommand{\outsidehost}[1]{%
 \node[D] (a) at (-1.73,1.73) {$d_0^0$}; \node[D] (b) at (1.73,1.73) {$d_1^0$};
 \node[D] (A) at (1.73,-1.73) {$d_0^1$}; \node[D] (B) at (-1.73,-1.73) {$d_1^1$};
 \node[E] (x) at (0,1.13) {$e_{#1}^0$}; \node[E] (y) at (1.13,0) {$e_1^1$};
 \node[E] (X) at (0,-1.13) {$e_{#1}^1$}; \node[E] (Y) at (-1.13,0) {$e_1^0$};
 \outsideedges}

\begin{example}[\mbox{Two disjoint edges}]\label{ex:completion-disjoint}
{Let $D=d_0d_1$
and $E=e_0e_1$, with $C=\varnothing$. Take $k=q=2$. Replacing each
endpoint by two copies turns each edge into a square. The four
matchings between the squares form the eight-cycle in
\mbox{Figure~\ref{fig:completion-edges}}.}

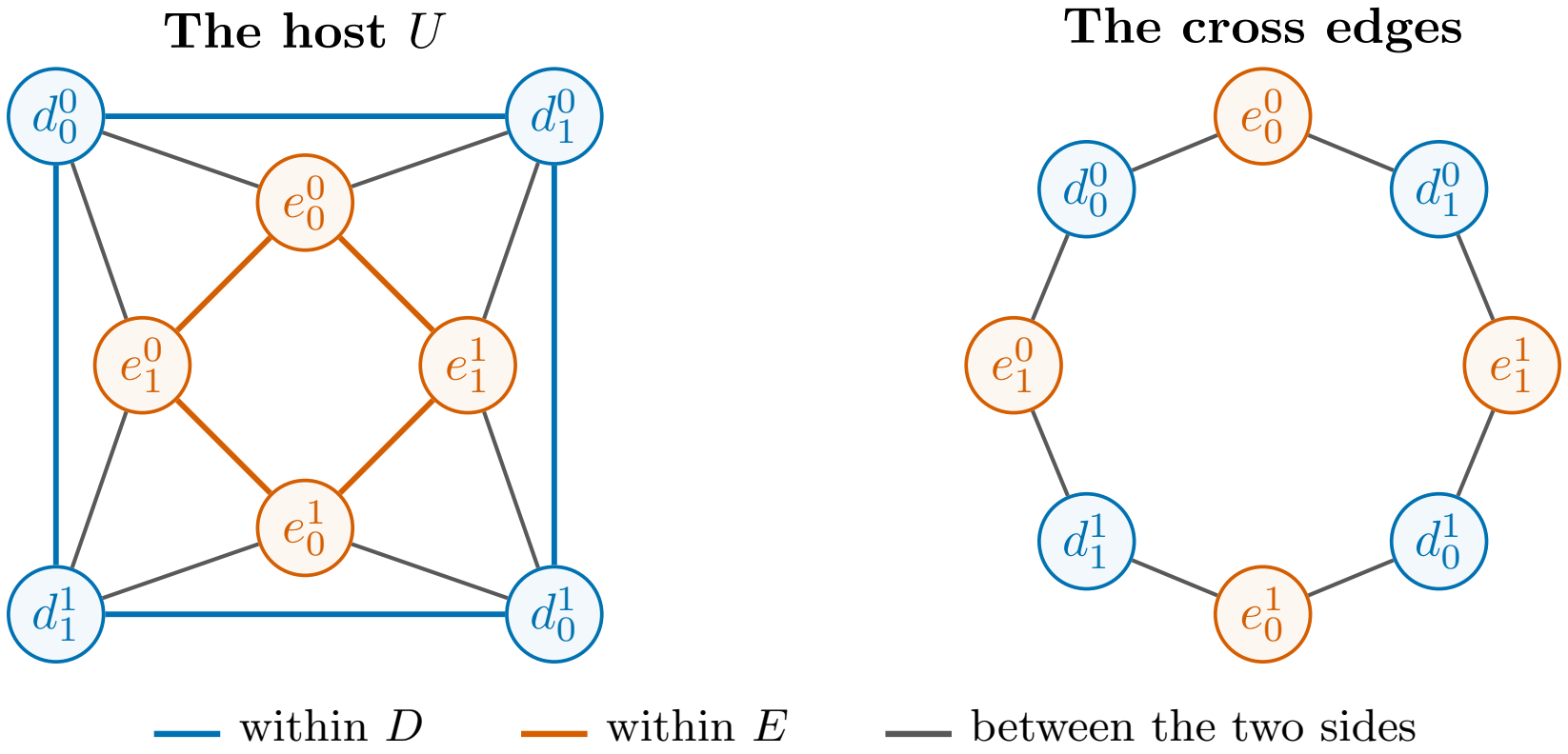
\begin{figure}[!htbp]
\centering
\begin{tikzpicture}
\begin{scope}
 \node[pane] at (0,2.33) {The host $U$};
 \outsidehost{0}
\end{scope}
\begin{scope}[xshift=6.65cm]
 \node[pane] at (0,2.33) {The cross edges};
 \copies{}{1.73}
 \crosscycle
\end{scope}
\end{tikzpicture}
\par\smallskip
{\footnotesize\legendline{graphblue}\ within $D$\qquad
\legendline{graphvermilion}\ within $E$\qquad\legendline{black!65}\ between the two sides}
\caption{{The two squares in $U$ and the eight-cycle of edges between them.}}
\label{fig:completion-edges}
\end{figure}

{For example, $d_0^0$ sees
the edge $e_0^0e_1^0$, and $e_0^0$ sees the edge $d_0^0d_1^0$.
A $K_4$ would have to use two vertices from each square, giving a
four-cycle of cross edges. Thus $\omega(U)=3$.}

\end{example}

\begin{example}[\mbox{Nontrivial intersection}]\label{ex:completion-intersection}
{Let $C=c_0c_1$. To form the diamond $D$, join $d_0$ to both endpoints
of $C$ and $d_1$ to $c_0$ and $d_0$. Let $E$ be the path
$c_0-c_1-e_1-e_2$, as in \mbox{Figure~\ref{fig:completion-diamond-path}}.
Both graphs are $K_4$-free, so we may take $k=3$.}

\begin{figure}[!htbp]
\centering
\begin{tikzpicture}
\cnode{c}{0}{.84}{0}\cnode{h}{0}{-.84}{1}
\dd{f}{-1.87}{.84}{1}\dd{d}{-1.87}{-.84}{0}
\ee{g}{1.6}{-.84}{1}\ee{t}{3.2}{-.84}{2}
\draw[common] (c)--(h);
\draw[sideD] (c)--(d)--(h) (c)--(f)--(d);
\draw[sideE] (h)--(g)--(t);
\end{tikzpicture}
\caption{{The diamond $D$ and the path $E$ meet in the edge $c_0c_1$.}}
\label{fig:completion-diamond-path}
\end{figure}
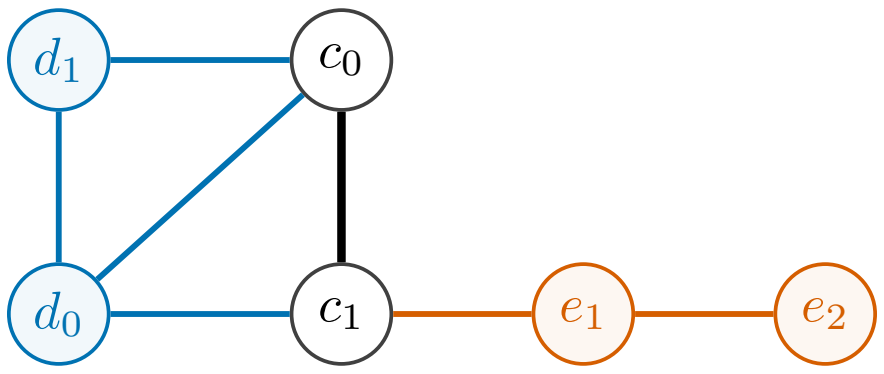

{The outside parts are again two edges. Take $q=2$,
using the field label $1$ for $e_1$ and $0$ for $e_2$. Thus $d_1^0$
sees the edge $e_1^1e_2^0$, and $e_2^0$ sees the edge $d_0^0d_1^0$.
The graph $U\setminus C$ is the host of \mbox{Example~\ref{ex:completion-disjoint}}. To recover
$U$, join each vertex of $C$ to both copies of each of its original
outside neighbors, as in \mbox{Figures~\ref{fig:completion-host-parts}}
and \mbox{\ref{fig:completion-host}}.}

\begin{figure}[!htbp]
\centering
\begin{tikzpicture}
\begin{scope}
 \node[pane] at (0,2.36) {The graph $U\setminus C$};
 \outsidehost{2}
\end{scope}
\begin{scope}[xshift=6.65cm]
 \node[pane] at (0,2.36) {The edges incident with $C$};
 \cnode{c}{0}{.8}{0}\cnode{h}{0}{-.8}{1}
 \node[D] (d0) at (-1.72,0) {$d_0^0$}; \node[D] (d0p) at (1.72,0) {$d_0^1$};
 \node[D] (d1) at (-1.72,1.68) {$d_1^0$}; \node[D] (d1p) at (1.72,1.68) {$d_1^1$};
 \node[E] (e1) at (-1.72,-1.68) {$e_1^0$}; \node[E] (e1p) at (1.72,-1.68) {$e_1^1$};
 \draw[common] (c)--(h);
 \foreach \v in {d0,d0p}{\draw[sideD] (c)--(\v)--(h);}
 \draw[sideD] (d1)--(c)--(d1p); \draw[sideE] (e1)--(h)--(e1p);
\end{scope}
\end{tikzpicture}
\caption{{The graph $U\setminus C$ and the edges incident with $C$. Both copies of $e_2$ have all their neighbors outside $C$.}}
\label{fig:completion-host-parts}
\end{figure}
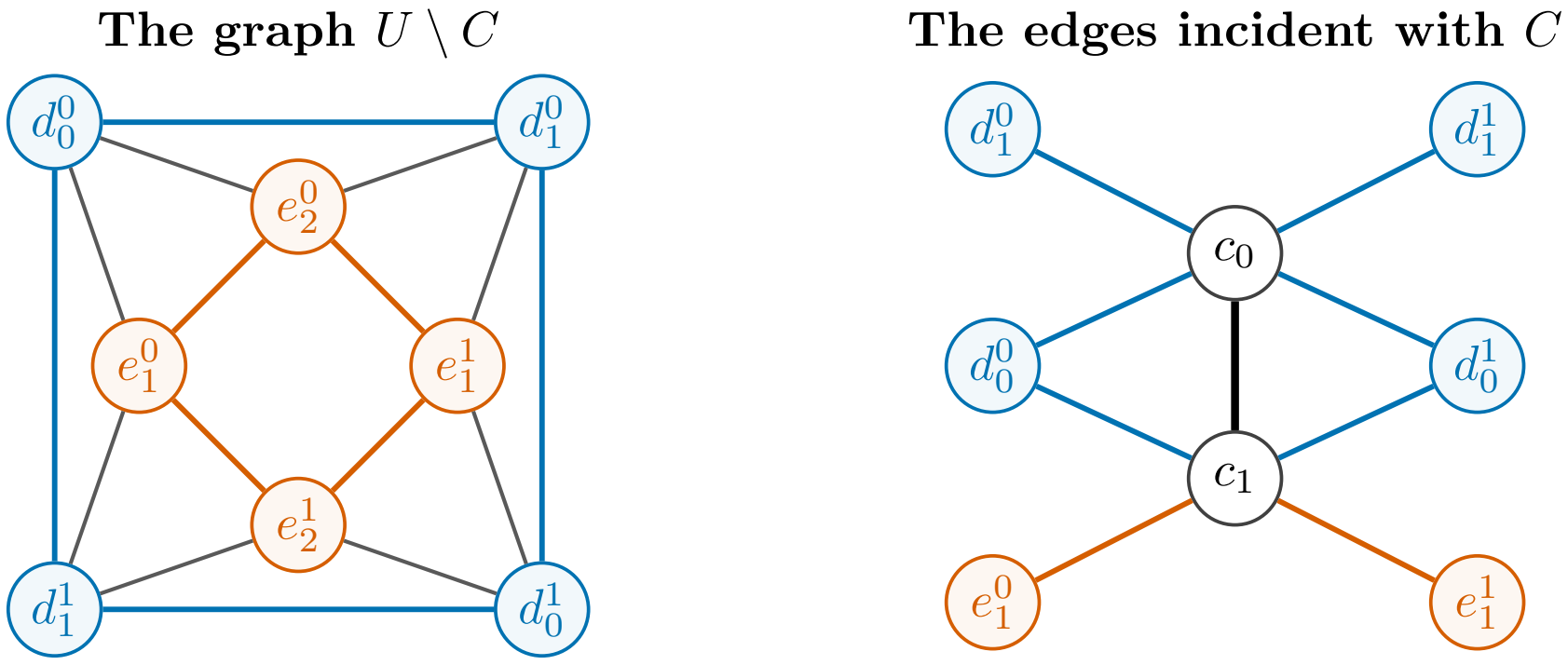

\begin{figure}[!htbp]
\centering
\begin{tikzpicture}[bridge/.style={preaction={draw=white,line width=3.2pt}}]
 \coordinate (a) at (-1.82,.05);  \coordinate (A) at (1.82,-.05);
 \coordinate (b) at (-.52,1.03);  \coordinate (B) at (.52,-1.03);
 \coordinate (x) at (-2.85,1.58); \coordinate (X) at (2.85,-1.58);
 \coordinate (y) at (2.85,1.58);  \coordinate (Y) at (-2.85,-1.58);
 \coordinate (c) at (0,.42);      \coordinate (h) at (0,-.30);
 \outsideedges
 \draw[sideD] (a)--(c)--(A) (b)--(c)--(B);
 \draw[sideD,bridge] (a)--(h)--(A);
 \draw[sideE,bridge] (Y)--(h)--(y);
 \draw[common] (c)--(h);
 \foreach \v in {a,b,A,B} \fill[graphblue] (\v) circle[radius=2.7pt];
 \foreach \v in {x,y,X,Y} \fill[graphvermilion] (\v) circle[radius=2.7pt];
 \foreach \v in {c,h}     \filldraw[draw=black,fill=white,line width=.8pt] (\v) circle[radius=2.6pt];
\end{tikzpicture}
\caption{{The host $U$ obtained by identifying equally labeled vertices in \mbox{Figure~\ref{fig:completion-host-parts}}. The two open vertices and the black edge form $C$.}}
\label{fig:completion-host}
\end{figure}
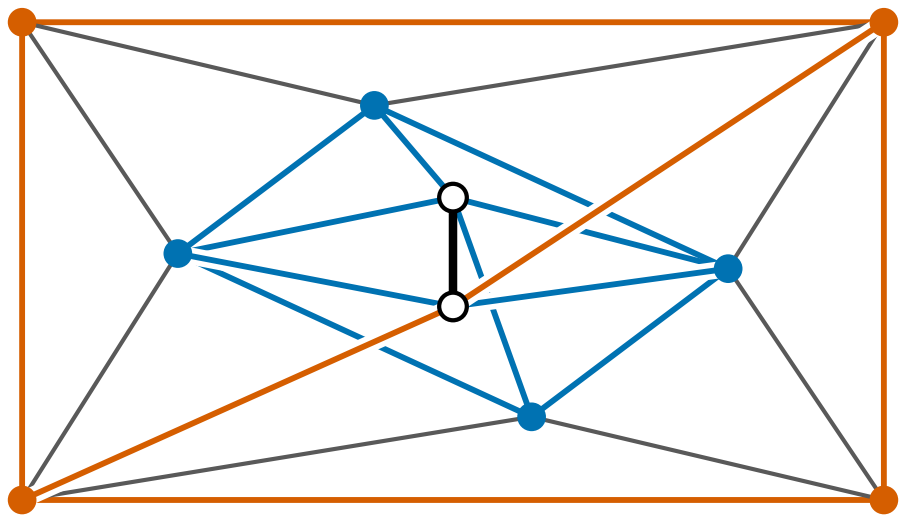

{In this example $U$ is already $K_4$-free. A clique
containing $c_0$ lies in the enlarged diamond. A clique containing
$c_1$ and omitting $c_0$ can use at most one copy of $d_0$ and one
copy of $e_1$ besides $c_1$. Every other clique lies in $U\setminus C$.
Since $c_0,c_1,d_0^0$ form a triangle, $\omega(U)=3$.}
\end{example}
\endgroup

\begingroup

\tikzset{edge/.style={line width=.85pt},
 diagramtitle/.style={font=\small,align=center},
 path base label/.style={class label,below=3pt,text height=1.4ex,text depth=.25ex},
 path extension label/.style={class label,above=5.5pt,text height=1ex,text depth=.25ex}}
\newcommand{\ipath}[3]{\begin{scope}[shift={(#1,#2)}]
  \draw[edge,black!45] (0,0)--(1.2,0);
  \foreach \i in {1,...,5}{\draw[fill=white,black!55] ({.30*(\i-1)},0) circle (1.6pt);}
  \foreach \i in {#3}{\fill[graphblue] ({.30*(\i-1)},0) circle (2.5pt);}
  \end{scope}}
\newcommand{\pathobject}[3]{%
 \begin{tikzpicture}[x=.45cm,y=.70cm]
 \ifnum#3=0 
   \tikzset{x=.40cm,y=.50cm,
     path base label/.append style={below=2pt},
     path extension label/.append style={above=2pt}}
 \fi
 \foreach \i in {1,...,5}{\coordinate (p\i) at ({\i-1},0);}
 \coordinate (x) at (2,1); \coordinate (y) at (4,1);
 \coordinate (u) at (5.55,1);
 \draw[class edge] (p1)--(p2)--(p3)--(p4)--(p5);
 \ifodd#2 \draw[class edge] (p2)--(x)--(p4);\fi
 \ifnum#2>1 \ifnum#1=1 \draw[class edge] (y)--(u);\fi\fi
 \ifnum#2=3 \draw[class edge] (x)--(y);\fi
 \ifnum#2=3 \ifnum#3=2
   \pic at (x) {false twin ring}; \pic at (p3) {false twin ring};
 \fi\fi
 \foreach \i in {1,...,5}{\node[graph vertex] at (p\i) {};
   \node[path base label] at (p\i) {$\i$};}
 \ifnum#1=1 \node[graph vertex] at (u) {};
   \node[path extension label] at (u) {$u$};\fi
 \ifodd#2
   \ifnum#3=1 \node[marked vertex] at (x) {};
   \else \node[graph vertex] at (x) {};\fi
   \node[path extension label] at (x) {$x$};
 \fi
 \ifnum#2>1
   \ifnum#3=2 \node[marked vertex] at (y) {};
   \else \node[graph vertex] at (y) {};\fi
   \node[path extension label] at (y) {$y$};
 \fi
 \end{tikzpicture}}
\newcommand{\pathclass}[3]{\OnePointPicture{\pathobject{#1}{#2}{#3}}}
\newcommand{\pathquadratic}[1]{%
 \pathclass{#1}{1}{1}\,\underbrace{\pathclass{#1}{3}{2}}_{=0}
 =\pathclass{#1}{2}{2}\,\pathclass{#1}{3}{1}=0}
\newsavebox{\baseobj}\newsavebox{\leftobj}
\newsavebox{\rightobj}\newsavebox{\topobj}
\newcommand{\pathAmalgamationDiagram}[1]{%
 \sbox{\baseobj}{\pathobject{#1}{0}{0}}%
 \sbox{\leftobj}{\pathobject{#1}{1}{0}}%
 \sbox{\rightobj}{\pathobject{#1}{2}{0}}%
 \sbox{\topobj}{\pathobject{#1}{3}{0}}%
 \begin{tikzcd}[row sep=.35em,column sep=-.22em,ampersand replacement=\&]
  \& {\usebox{\topobj}} \& \\
  {\usebox{\leftobj}}\arrow[ur] \& \& {\usebox{\rightobj}}\arrow[ul]\\
  \& {\usebox{\baseobj}}\arrow[ul]\arrow[ur] \&
 \end{tikzcd}}
\newcommand{\edgecone}{\begin{tikzpicture}
 \coordinate (a) at (0,0); \coordinate (b) at (1.0,0);
 \coordinate (m) at (.50,.70);
 \draw[class edge] (a)--(b)--(m)--cycle;
 \foreach \p/\lab in {a/1,b/2}{\node[graph vertex] at (\p) {};
 \node[path base label] at (\p) {$\lab$};}
 \node[marked vertex] at (m) {}; \node[path extension label] at (m) {$y$};
 \end{tikzpicture}}
\newcommand{\indepcone}{\begin{tikzpicture}
 \coordinate (m) at (.66,.70);
 \foreach \xx/\lab in {0/2,.66/4,1.32/y}{
 \draw[class edge] (m)--(\xx,0); \node[graph vertex] at (\xx,0) {};
 \node[path base label] at (\xx,0) {$\lab$};}
 \node[marked vertex] at (m) {}; \node[path extension label] at (m) {$x$};
 \end{tikzpicture}}

\subsection[Two quadratic relations for \texorpdfstring{$n=3$}{n=3}]{\texorpdfstring{{Two quadratic relations for $n=3$}}{Two quadratic relations for n=3}}
\label{sec:path-three}
{Write $P=1{-}2{-}3{-}4{-}5$ and put $A=\{2,4\}$, the
neighborhood of $3$. We obtain the two relations
$a_\varnothing a_\pt=0$ and $a_\pt^2=0$ for $n=3$ by applying twin splitting at $3$
to the bases $P$ and $P\sqcup\{u\}$. In each case join $x$ to $2$ and $4$,
and join $y$ to $x$. The neighborhood of $y$ in the base is empty in
the first case and $\{u\}$ in the second. Both full graphs are
triangle-free. In each bracket below the star marks the vertex added
in the one-point extension.}
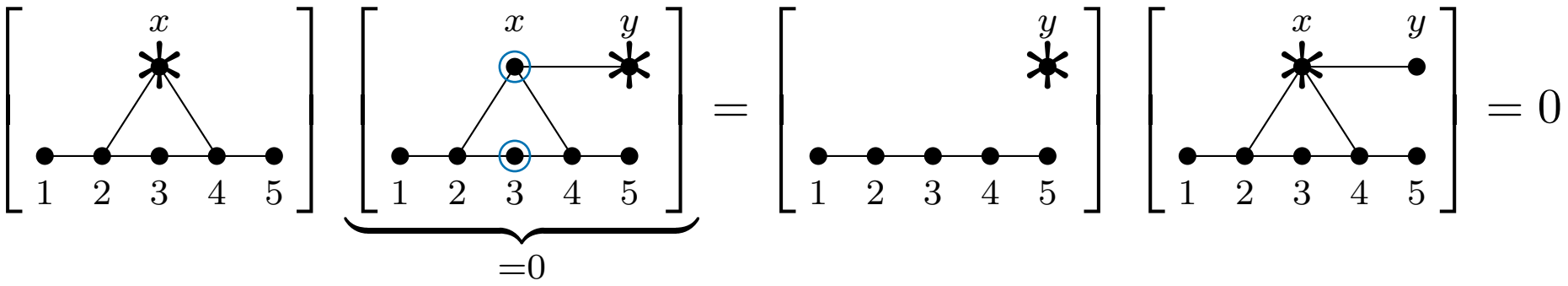
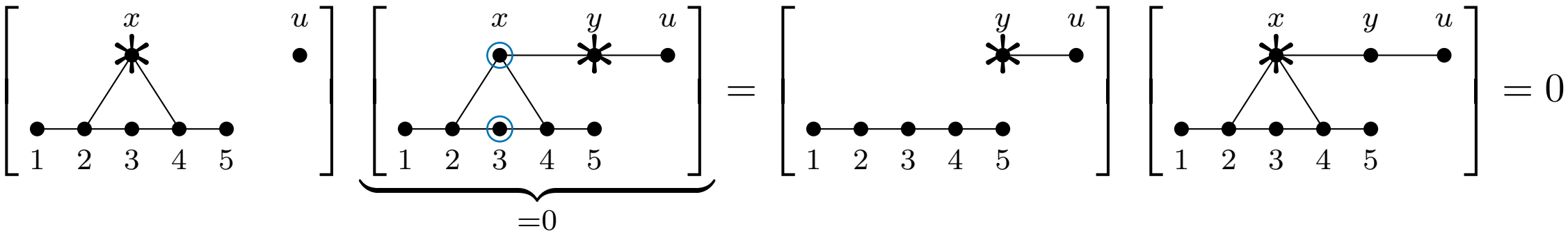
\begin{equation*}\tag{$Q_{\varnothing}$}\label{eq:path-q-empty}
 \pathquadratic{0}
\end{equation*}
\begin{equation*}\tag{$Q_u$}\label{eq:path-q-u}
 \pathquadratic{1}
\end{equation*}
{In each underbraced factor, deleting the marked vertex $y$ leaves
the blue-ringed vertices $x$ and $3$ nonadjacent, both with neighborhood $A$. Since $y$ is adjacent to $x$ and
nonadjacent to $3$, \mbox{Proposition~\ref{prop:01-false-twin-pairs}}
gives the indicated zero. The edge $uy$ in \mbox{\eqref{eq:path-q-u}}
does not change these neighborhoods. The two paths in each diagram in Figure~\ref{fig:path-base-comparison}
give the same composite embedding.}

\begin{figure}[H]
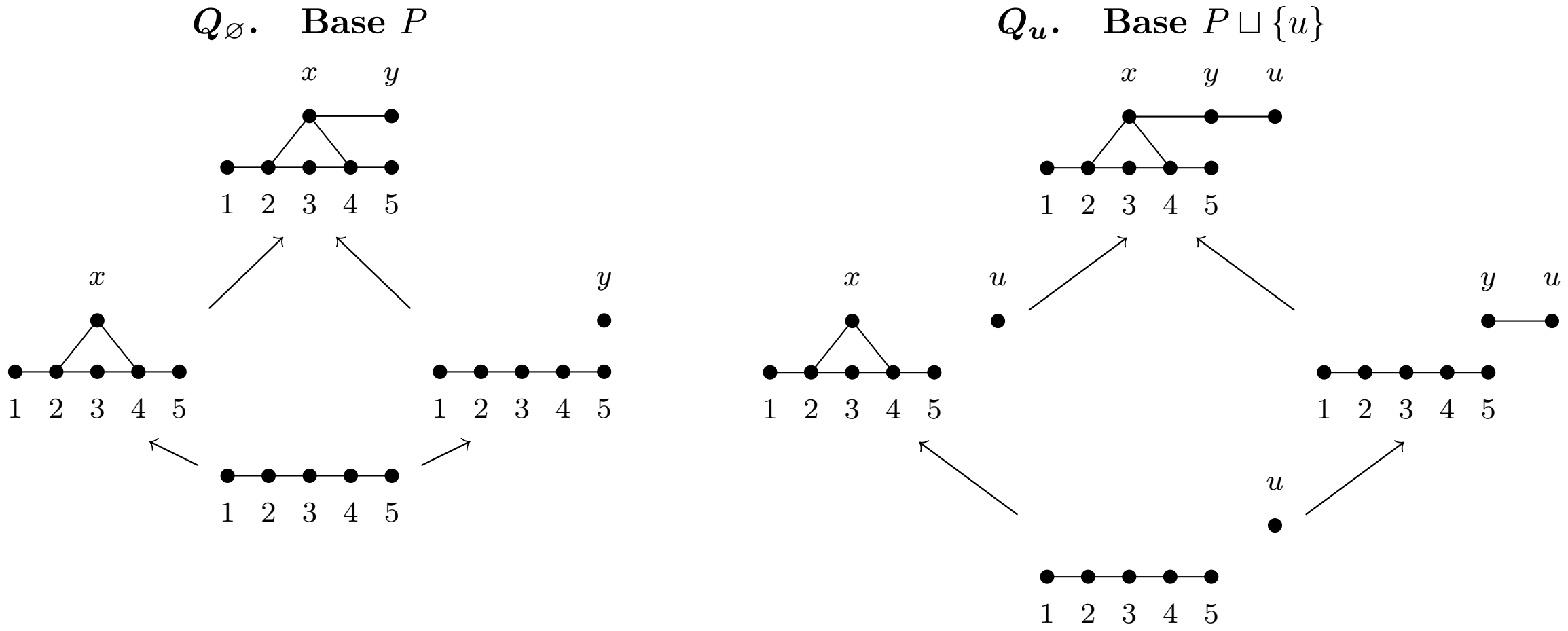

\centering
\begin{minipage}[t]{.445\linewidth}\centering
{\small\bfseries \(\boldsymbol{Q_{\varnothing}}\).\quad Base \(P\)}\par
\(\pathAmalgamationDiagram{0}\)
\end{minipage}\hfill
\begin{minipage}[t]{.55\linewidth}\centering
{\small\bfseries \(\boldsymbol{Q_u}\).\quad Base \(P\sqcup\{u\}\)}\par
\(\pathAmalgamationDiagram{1}\)
\end{minipage}
\caption{Amalgamation diagrams for $Q_{\varnothing}$ and $Q_u$ over the bases $P$ and $P\sqcup\{u\}$.}
\label{fig:path-base-comparison}
\end{figure}

{Put $A'=A\cup\{y\}$. By \mbox{Lemma~\ref{linked-twin-splitting}},
the product of the two signed sums in \mbox{\eqref{linked-splitting-equation}}
is zero in each case. For $n=3$, a conic base containing an edge
contributes zero, and every nonempty edgeless base reduces to $\pt$
by \mbox{Corollary~\ref{linked-twin-reduction}}.}

{In \mbox{\eqref{eq:path-q-empty}}, the empty subset of $P$
contributes $a_{\varnothing}$ to the first sum. The five independent
singletons, six independent pairs and one independent triple contribute
$(-5+6-1)a_{\pt}$. In the second sum each optional vertex $1,3,5$ is
adjacent to $2$ or $4$, so only $A'$ contributes. Hence}
\[
 \mbox{$\displaystyle
 0=\ell^{(3)}[P;\varnothing]\,\ell^{(3)}[P\sqcup\{y\};A']
  =\bigl(a_{\varnothing}+(-5+6-1)a_{\pt}\bigr)a_{\pt}
  =a_{\varnothing}a_{\pt}.$}
\]

{In \mbox{\eqref{eq:path-q-u}}, the first sum forces $u$,
so the empty subset of $P$ now contributes $a_{\pt}$. In the second
sum $u$ is adjacent to $y$, and again only $A'$ contributes. Writing
$uy$ for the edge on $u,y$, we obtain}
\[
 \mbox{$\displaystyle
 0=\ell^{(3)}[P\sqcup\{u\};\{u\}]\,\ell^{(3)}[P\sqcup uy;A']
  =(1-5+6-1)a_{\pt}^{2}=a_{\pt}^{2}.$}
\]
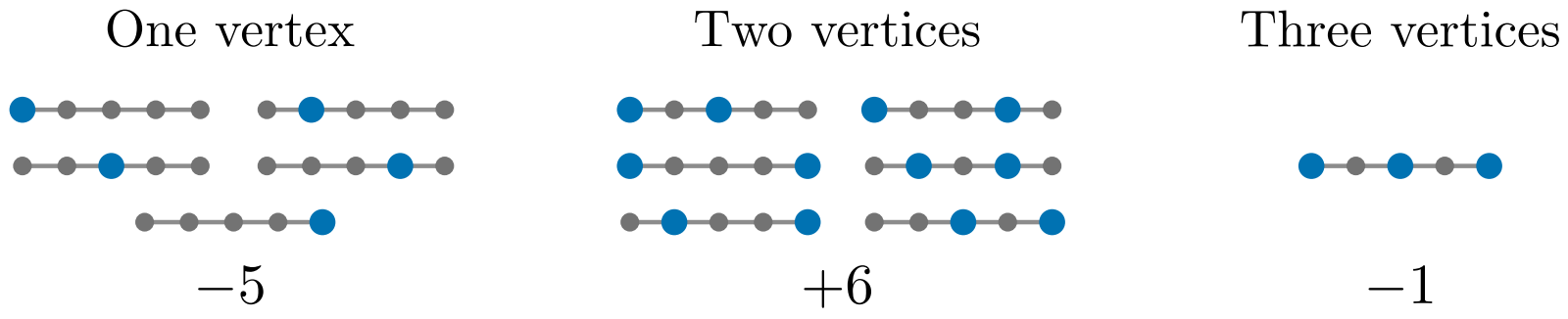
\begin{figure}[H]
\centering
\begin{tikzpicture}[x=1cm,y=1cm]
  \foreach \x/\lab in {1.4/{One vertex},5.5/{Two vertices},9.3/{Three vertices}}{
    \node[diagramtitle] at (\x,.55) {\lab};}
  \ipath{0}{0}{1}\ipath{1.65}{0}{2}
  \ipath{0}{-.38}{3}\ipath{1.65}{-.38}{4}\ipath{.825}{-.76}{5}
  \ipath{4.1}{0}{1,3}\ipath{5.75}{0}{1,4}
  \ipath{4.1}{-.38}{1,5}\ipath{5.75}{-.38}{2,4}
  \ipath{4.1}{-.76}{2,5}\ipath{5.75}{-.76}{3,5}
  \ipath{8.7}{-.38}{1,3,5}
  \foreach \x/\s in {1.4/{-5},5.5/{+6},9.3/{-1}}{\node at (\x,-1.2) {$\s$};}
\end{tikzpicture}
\caption{The nonempty independent sets of $P_5$, grouped by size. Each column gives its signed contribution.}\label{fig:path-independent}
\end{figure}

\subsection[The additional products for \texorpdfstring{$n=4$}{n=4}]{\texorpdfstring{{The additional products for $n=4$}}{The additional products for n=4}}
\label{sec:path-four}
In $\Theta(\graphs_4)$ a conic base may contain an edge, so the
same equation \mbox{\eqref{eq:path-q-empty}} has additional terms.
{The path $P$ has no isolated
vertex, and in $P\sqcup\{y\}$ no vertex is adjacent to $y\in A'$.
Thus both twin counts on the right of \mbox{\eqref{eq:path-q-empty}}
vanish, and each bracket equals its signed sum. A product in the
expansion has first base $H=P[T]$ for $T\subseteq V(P)$. Its second base $J$
consists of the isolated vertex $y$ and the graph induced on
$\{2,4\}\cup R$ in $P$, where $R\subseteq\{1,3,5\}$.}

\Needspace{8\baselineskip}
{For example, take $T=\{1,2\}$ and $R=\varnothing$. The
first base is an edge and the second consists of the three independent
vertices $2,4,y$. Their contribution has sign $(-1)^{2+0}$ and equals
$a_{K_2}a_{\pt}$ by \mbox{Corollary~\ref{linked-twin-reduction}}.}
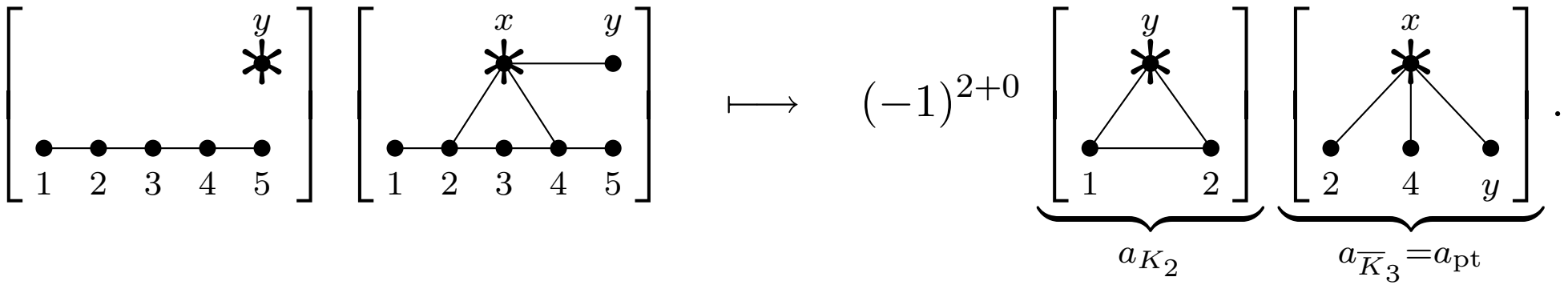
\[
 \pathclass{0}{2}{2}\,\pathclass{0}{3}{1}
 \quad\longmapsto\quad
 (-1)^{2+0}\,
 \underbrace{\OnePointPicture{\edgecone}}_{a_{K_2}}\,
 \underbrace{\OnePointPicture{\indepcone}}_{a_{\overline{K}_3}=a_{\pt}} .
\]

{Each additional product $a_Ha_J$ has an edge in $H$ or
in $J\setminus\{y\}$. Root $J$ at $y$. Its neighborhood is empty and
therefore embeds in $H$. By \mbox{\eqref{linked-height}}, the height
of this rooted pair is}
\[
 \mbox{$\displaystyle
 h(J,y;H)=\omega(H)+\omega(J\setminus\{y\})\geqslant2.$}
\]
{The original rooted point opposite $\varnothing$ has height
zero. Duplicating the point raises its height to one, the largest possible
for this product since every representative of $\pt$ is edgeless. Thus
every additional product has a witness of greater height. Once these
products have been eliminated, $R=\varnothing$ and $T$ is independent.
The nonempty choices of $T$ cancel as above, leaving
$a_{\varnothing}a_{\pt}=0$.}
\endgroup

\subsection[The height filtration and the upper triangular matrix]{\texorpdfstring{{The height filtration and the upper triangular matrix}}{The height filtration and the upper triangular matrix}}
\label{sec:height-matrix}
The calculation for $n=4$ suggests ordering the products by
height. {Regard each quadratic conic monomial $m=a_Fa_L$ as a
formal unknown, indexed by the unordered pair of its reduced conic
bases. Expanding \mbox{\eqref{linked-splitting-equation}} gives a row
of integer coefficients. We shall select one such row for each linked column.}

\par\begingroup
A column can have several witnesses. For a linked column $m$, put
\[
 H(m)=\max_{(F',v;L')}h(F',v;L'),
\]
where $F',L'$ range over representatives of its two bases in either
order, and the entire neighborhood of $v$ in $F'$ embeds in $L'$.
Here representatives may have repeated false twins. A linked column
has such a witness by the duplication described above. Conversely,
reducing a witness gives linked bases. Indeed, the reduced neighborhood
of $v$ is unchanged up to isomorphism on passing to the false-twin core, and its
image uses at most one vertex in each false-twin class of the opposite
base. The maximum exists since the possible heights are integers between
$0$ and $d=3k-1=3n-7$.

For reduced bases $F,L$, this maximum can be computed from the two graphs
themselves. Take both orders $(X,Y)$ of $(F,L)$ and, in each order, the
vertices $v\in V(X)$ for which $\lambda_X(v)$ embeds inducedly in $Y$. Then
\[
 H(a_Fa_L)=\max_{(X,Y),\,v}
 \Bigl(\omega(X[N_X(v)])+\omega(Y)
       +\max\{1,\omega(X\setminus N_X[v])\}\Bigr).
\]
Indeed, blowing up the two bases preserves the clique numbers of the root
neighborhood and the opposite base. Outside the root's own class, its
antineighborhood is a blowup of $X\setminus N_X[v]$. The other vertices in
the root's class are isolated in the antineighborhood, so duplicating the
root once attains the last summand. Duplicating vertices in the image of
$\lambda_X(v)$ in $Y$ then realizes an embedding of the full neighborhood.

Choose a witness attaining $H(m)$. Section~\ref{sec:path-general}
constructs its composition row
\[
 R_m=m+\sum_{H(m')>H(m)}c_{m,m'}m',\qquad c_{m,m'}\in\Z,
\]
where every $m'$ in the sum is linked. Choosing no optional vertices
gives $+m$. When no optional old vertex is chosen in the first factor,
the nonempty independent choices on the path cancel as in
Section~\ref{sec:path-three}. Each remaining admissible term has a
witness of strictly greater height.

Let $M_{\geqslant j}$ be the free abelian group on the linked columns
of height at least $j$. If $H(m)=j$, then
$R_m\equiv m\pmod{M_{\geqslant j+1}}$. Thus, ordering the selected
rows and linked columns by increasing height gives the following block
upper triangular matrix, with $I_j$ the identity at height $j$.
\[
 \begin{pmatrix}
  I_0 & * & \cdots & *\\
  0   & I_1 & \cdots & *\\
  \vdots & \ddots & \ddots & \vdots\\
  0 & \cdots & 0 & I_d
 \end{pmatrix}
\]
\par\endgroup

\par\begingroup
Each $R_m$ evaluates to zero in $\Theta(\graphs_n)$. Since
$M_{\geqslant d+1}=0$, descending induction gives $m=0$ over $\Z$ for
every linked column. Each row has finite support even when a block is infinite.

For $n=3$, two composition rows illustrate this filtration. Put
$s=a_{\varnothing}$ and $p=a_{\pt}$. In the adjacent
composition relation~\eqref{eq:quadratic-edge}, take $G=\pt$,
$A=\varnothing$ and $B=V(G)$. The two products are $(s-p-1)p$ and
$p(p-1)$, so their equality gives $sp-2p^2=0$. Together with
$p^2=0$ from \eqref{eq:path-q-u}, this gives
\[
 \begin{pmatrix}1&-2&0\\0&1&0\end{pmatrix}
 \begin{pmatrix}sp\\p^2\\s^2\end{pmatrix}=0.
\]
Here $H(sp)=1$ and $H(p^2)=2$, as one sees by duplicating the rooted
point. The unlinked column $s^2$ has coefficient zero in both rows.
\par\endgroup

\subsection[Proof in the general case]{\texorpdfstring{{Proof in the general case}}{Proof in the general case}}
\label{sec:path-general}
False-twin completion lets us apply the five-path calculation
to a linked pair. After the contributions from nonempty independent
subsets of the path cancel, every remaining product other than the
chosen one has greater height.

\begin{proof}[Proof of Theorem~\ref{linked-vanishing}]
{We proceed by descending induction on the height of a
linked column $m$. Put $h=H(m)$ and choose a witness $(F,v;L)$ of
height $h$, with $C,D,r,l,t$ as in \mbox{\eqref{linked-height}}.}

Identify $C$ with its image in $L$. Add false twins to $L$ so
that a full copy of $L$ remains outside the designated $C$, and
apply Lemma~\ref{linked-completion} to $D$ and this enlarged
graph. Rename the resulting sides $D,E$ and their common host
$U$. This preserves $a_{D\cup_C\{v\}}=a_F$, $a_E=a_L$, and $r,l,t$,
and ensures
\begin{equation}\label{linked-preparation}
 \begin{gathered}
 \omega(E\setminus C)=l,\qquad \omega(D\setminus C)=t,\\
 \text{each }d\in V(D)\setminus V(C)
   \text{ is adjacent to a }K_l\text{ in }E\setminus C,\\
 \text{each }e\in V(E)\setminus V(C)
   \text{ is adjacent to a }K_t\text{ in }D\setminus C.
 \end{gathered}
\end{equation}
Here and below, a named subgraph in a vertex-set expression
denotes its vertex set, and $K_0=\varnothing$.

Adjoin the path $p_0-p_1-z-p_3-p_4$ to $U$, with respective
neighborhoods $D,C,D,C,D$ in $U$, and call the result $G$.
Add $y$ adjacent exactly to $E$ in $G$. Applying
Lemma~\ref{linked-twin-splitting} at $z$ gives
\begin{equation}\label{linked-path-equation}
 0=\mathord{\ell^{(n)}}[G;E]\,
   \mathord{\ell^{(n)}}[G+y;D\cup\{p_1,p_3,y\}].
\end{equation}
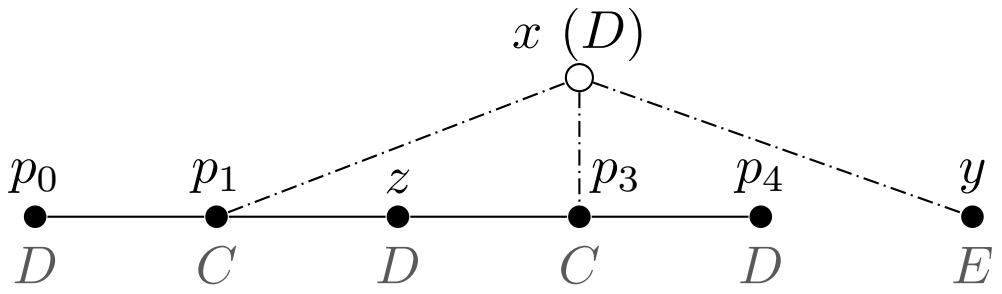
\begin{center}
\begin{tikzpicture}[
 x=1cm,y=.8cm,
 linked vertex/.style={circle,fill,inner sep=1.5pt},
 linked twin/.style={circle,draw,fill=white,inner sep=1.8pt},
 linked label/.style={font=\small,inner sep=2pt},
 linked profile/.style={font=\small,text=black!65}]
 \foreach \id/\at/\old in
 {p0/-3/D,p1/-1.8/C,z/-.6/D,p3/.6/C,p4/1.8/D,y/3.2/E}{
   \node[linked vertex] (\id) at (\at,0) {};
   \node[linked profile,below] at (\at,-.08) {$\old$};}
 \draw (p0)--(p1)--(z)--(p3)--(p4);
 \node[linked twin] (x) at (.6,1.15) {};
 \node[linked label,above] at (.6,1.19) {$x\ (D)$};
 \draw[primary graph line] (p1)--(x)--(p3);
 \draw[primary graph line] (x)--(y);
 \foreach \at/\name in
 {-3/p_0,-1.8/p_1,-.6/z,1.8/p_4,3.2/y}{
   \node[linked label,above] at (\at,.1) {$\name$};}
 \node[linked label,above right] at (.6,.1) {$p_3$};
\end{tikzpicture}

\small Labels below vertices specify their neighborhoods in $U$.
The auxiliary twin $x$ also has neighborhood $D$ in $U$;
its edges are densely dash-dotted.
\end{center}
The full host, including $x$, is admissible.
A clique contained entirely in $U$ has size at most $k+1$
by {\mbox{Lemma~\ref{linked-completion}}}. The new vertices induce a triangle-free graph,
each adjacent pair has common old neighborhood $C$, and each individual old neighborhood
has clique number at most $k$. A clique therefore has size at
most $\max\{k+1,r+2\}\leqslant k+1<n$.

In the expansion of~\eqref{linked-path-equation}, write the
optional subsets as follows:
\[
 \begin{array}{@{}l@{\qquad}c@{\qquad}c@{}}
 &\text{old vertices}&\text{path vertices}\\ \midrule
 \text{first factor}&S\subseteq D\setminus C
   &T\subseteq\{p_0,p_1,z,p_3,p_4\}\\
 \text{second factor}&R\subseteq E\setminus C
   &Q\subseteq\{p_0,z,p_4\}.
 \end{array}
\]
\noindent\begin{minipage}{\linewidth}
A product with an inadmissible factor is zero. For every other product,
take the first applicable row of Table~\ref{tab:linked-elimination}.
A witness of height at least $h+1$ puts the product in a column of
greater height, so it vanishes by induction.
\par\smallskip
{\small\centering
\setlength{\tabcolsep}{4pt}\renewcommand{\arraystretch}{1.15}
\begin{tabular}{@{}>{\raggedright\arraybackslash}p{.245\linewidth}
                   >{\raggedright\arraybackslash}p{.185\linewidth}
                   >{\raggedright\arraybackslash}p{.53\linewidth}@{}}
\toprule
First applicable case & Witness root & Contribution to the row \\
\midrule
$S\ne\varnothing$ & $y$ in the second base &
  A vertex of $S$ extends an $l$-clique in the opposite base. \\
\addlinespace[3pt]
$T$ contains an edge & An endpoint in the first base &
  Its link contains an $(r+1)$-clique. The other two clique bounds exchange roles. \\
\addlinespace[3pt]
$T$ is nonempty and independent & --- &
  All choices give the same reduced product, with total coefficient $-5+6-1=0$. \\
\addlinespace[3pt]
$Q\ne\varnothing$ & $y$ in the second base &
  A vertex of $Q$ extends a $t$-clique in the antineighborhood of $y$. \\
\addlinespace[3pt]
$R\ne\varnothing$ & $p_1$ in the second base &
  A vertex of $R$ extends a $t$-clique in the antineighborhood of $p_1$. \\
\addlinespace[3pt]
All four sets are empty & The original root &
  The false twins $p_1,p_3,y$ reduce to the original root, leaving $a_Fa_L$ with coefficient $+1$. \\
\bottomrule
\end{tabular}\par}
\captionof{table}{Elimination of terms in the five-path relation~\eqref{linked-path-equation}.}
\label{tab:linked-elimination}
\end{minipage}

\smallskip
\emph{First, $S\ne\varnothing$.}
In the second base, the entire neighborhood of $y$ is $C\cup R$,
which embeds through the forced $E$ in the first base. The
antineighborhood of $y$ contains $D\setminus C$. A chosen $d\in S$
extends a $K_l$ in the first base by~\eqref{linked-preparation}.
The new height is at least $r+(l+1)+t=h+1$.

\smallskip
\emph{Second, $S=\varnothing$ and $T$ contains an edge.}
An endpoint $w$ of that edge in the first base has full
neighborhood $C*\overline{K}_j$, the join of $C$ with the
independent set of its $j\in\{1,2\}$ selected path neighbors.
This embeds in the second base
using $C$ and one or both of the forced, nonadjacent vertices
$p_1,p_3$. The opposite base contains $D\setminus C$, of clique
number $t$, while the antineighborhood of $w$ contains
$E\setminus C$, of clique number $l$. Hence the new height is
at least $(r+1)+t+l=h+1$. This exchange of the last two bounds
is why the sum in~\eqref{linked-height} suffices.

For nonempty independent $T$, all selected path vertices are
false twins over $E$ with neighborhood $C$, so give the same
conic value. The path has five independent singletons, six
independent pairs, and one independent triple. Their total
coefficient is $-5+6-1=0$. Thus only $T=\varnothing$ remains,
and~\eqref{linked-path-equation} reduces to
\begin{equation}\label{linked-last-sum}
 0=a_E\,\mathord{\ell^{(n)}}[G+y;D\cup\{p_1,p_3,y\}].
\end{equation}

\smallskip
\emph{Third, $Q\ne\varnothing$.}
The neighborhood $C\cup R$ of $y$ embeds in $E$.
The antineighborhood of $y$ contains $D\setminus C$ and a chosen
vertex of $Q$ adjacent to all of $D\setminus C$. It therefore
contains $K_{t+1}$, giving height at least $r+l+(t+1)=h+1$.

\smallskip
\emph{Fourth, $Q=\varnothing$ and $R\ne\varnothing$.}
The entire neighborhood of $p_1$ is now exactly $C\subseteq E$.
The antineighborhood of $p_1$ contains a chosen $e\in R$ together with
its neighboring $K_t\subseteq D\setminus C$
from~\eqref{linked-preparation}. The height is again at least
$r+l+(t+1)=h+1$.

Only $R=Q=\varnothing$ survives in~\eqref{linked-last-sum}.
The forced vertices $p_1,p_3,y$ are then independent false twins
with neighborhood $C$, so the surviving term is $a_{D\cup_C\{v\}}=a_F$,
with coefficient $+1$. {The original row is consequently
$m$ modulo $M_{\geqslant h+1}$, as asserted in
\mbox{Section~\ref{sec:height-matrix}}.} Thus $a_Ea_F=0$.

At $h=3k-1$, a rooted pair of greater height cannot have both
conic bases admissible. Its product is therefore zero by the
zero convention, giving the initial case of the descending
induction. All sums are finite and no division is used.
When $t=0$, the chosen vertex itself
supplies the required $K_1$; the analogous convention handles
$l=0$. {This proves vanishing for every linked column.
For the pair in the theorem, duplicating the image of $\rho(C)$
gives a witness for its column, and
\mbox{Corollary~\ref{linked-twin-reduction}} identifies its value with
$a_Fa_L$.} Commutativity gives the stated linked-product
vanishing in either direction.
\end{proof}

\endgroup

\section{The universal measure}\label{sec:linked-survival}

The proof of Theorem~\ref{thm:main} is completed in this section with Step~3. In each quadratic summand of adjacent composition, the
neighborhood of the first new vertex in the second conic base embeds in
the first base. This links the two false-twin cores, so an unlinked
pair such as $K_5$ and the triangular prism $\Pri$ contributes no mixed term.
As a warm-up, Section~\ref{sec:clique-prism} uses this to construct, for
$n\geqslant7$, a measure in which the product $a_{K_5}a_{\Pri}$ survives
(Proposition~\ref{prop:clique-prism}). Section~\ref{sec:linked-examples}
shows why this technique fails for the linked pair $K_4,\Pri$. For
$n\geqslant6$, the mixed term occurs on just one
side of an adjacent composition relation~\eqref{eq:quadratic-edge}. For
$n\geqslant3$, Section~\ref{sec:universal-kn-measure} then constructs a
measure with one variable for every admissible reduced base, setting the
linked products equal to zero in the value ring $B_n$. Together with
Theorem~\ref{linked-vanishing}, this proves the asserted presentation
(Section~\ref{sec:completion}). {Thus every measure on $\graphs_n$ with values
in a commutative ring $R$ is obtained from this universal measure by a unique
homomorphism $B_n\to R$.}

\par\begingroup
\subsection[Warm-up: the product \texorpdfstring{$a_{K_5}a_{\Pri}$}{a(K5)a(Pri)} survives]{Warm-up: the product \texorpdfstring{$a_{K_5}a_{\Pri}$}{a(K5)a(Pri)} survives}
\label{sec:clique-prism}

We first construct a measure which detects a single unlinked product.
The general case, in which all unlinked products survive at once, is proved
in Section~\ref{sec:universal-kn-measure} (Proposition~\ref{prop:linked-survival}).
Let $n\geqslant7$ and let $\Pri$ be the triangular prism, formed by joining
two disjoint triangles by a perfect matching. Both $K_5$ and $\Pri$ are admissible
conic bases. A vertex of $K_5$ has reduced link $K_4$, while a vertex
of $\Pri$ has reduced link $K_2\sqcup K_1$ (Figure~\ref{fig:clique-prism-neighborhoods}). The prism contains no $K_4$,
and a clique contains no induced $K_2\sqcup K_1$. Thus $K_5$ and $\Pri$
are unlinked in the sense of Definition~\ref{intro:def-linked}.

Assign to a conic base $D$ the value $\alpha(D)=u$ if
$\rho(D)\cong K_5$, the value $v$ if $\rho(D)\cong \Pri$, and zero
otherwise. By~\eqref{eq:weak-measure-extension}, the corresponding
one-point values in $\Z[u,v]$ are
\[
  \nu(G,A)=\notationchange{c_{K_5}}(G,A)u+\notationchange{c_{\Pri}}(G,A)v-\notationop{\tw}(G;A).
\]
At $u=v=0$, these are the one-point values of the twin measure of
Theorem~\mbox{\ref{thm:twin-measure}} at $t=0$.
Imposing $u^2=v^2=0$ gives the two-generator case of the universal
measure. To see why $uv$
survives, we compute its coefficient before passing to the quotient.

\begin{proposition}\label{prop:clique-prism}
After substituting $\nu$ in the two-vertex composition polynomials
\eqref{eq:quadratic-nonedge} and~\eqref{eq:quadratic-edge}, the
coefficient of $uv$ in $\Z[u,v]$ is zero. For adjacent new vertices,
no mixed summand occurs on either side. For nonadjacent new vertices,
the mixed summands on the two sides agree in pairs.
The values of $\nu$ modulo $(u^2,v^2)$ define a measure for which
\[
  \Theta(\graphs_n)\longrightarrow \frac{\Z[u,v]}{(u^2,v^2)},
  \qquad a_{K_5}a_{\Pri}\longmapsto uv\ne0.
\]
\end{proposition}

\begin{proof}
Adjoin $x$ and then $y$ over $G$, with respective neighborhoods $A,B$ in
$G$. Expanding the two factors by~\eqref{eq:conic-expansion} gives
quadratic summands $\pm\alpha(F)\alpha(H)$, where $F=G[T]$ for
$T\supseteq A$ and the old vertices of $H$ form a set $S\supseteq B$.
If $x\in V(H)$, then $A\cap S\subseteq T$ gives an induced embedding
\begingroup
\tikzset{edge/.style={prism edge,draw=black!65},selected/.style={prism link},
  incident/.style={prism spoke},normal/.style={prism vertex=black},
  neighbor/.style={prism vertex=graphblue},rootmark/.style={prism root},
  lbl/.style={font=\footnotesize,inner sep=1.4pt,text=black}}
\newcommand{\edgeof}[3][edge]{\draw[#1] (#2)--(#3);}
\newcommand{\dotat}[2][normal]{\node[#1] at (#2) {};}
\newcommand{\tagat}[3]{\node[lbl,#2=3.1pt] at (#1) {$#3$};}
\newcommand{\pentacoords}{\foreach \i in {1,...,5}{\coordinate (p\i) at ({90+(\i-1)*72}:1.00);}}
\newcommand{\prismcoords}{\coordinate (a) at (0,1.12);\coordinate (b) at (-1.16,-.84);\coordinate (c) at (1.16,-.84);\coordinate (d) at (0,.44);\coordinate (e) at (-.44,-.30);\coordinate (f) at (.44,-.30);}
\newcommand{\prism}{\prismcoords\foreach \a/\b in {a/b,b/c,c/a,d/e,e/f,f/d,a/d,b/e,c/f}{\edgeof{\a}{\b}}\foreach \i in {e,f}{\dotat{\i}}}
\newcommand{\rootfive}{\pentacoords\foreach \a/\b in {2/3,2/4,2/5,3/4,3/5,4/5}{\edgeof[selected]{p\a}{p\b}}\foreach \i in {2,...,5}{\edgeof[incident]{p1}{p\i}}\foreach \i in {2,...,5}{\dotat[neighbor]{p\i}}\dotat[rootmark]{p1}\node[lbl,left=5pt] at (p1) {$x$};}
\newcommand{\rootprism}{\prism\edgeof[selected]{b}{c}\foreach \i in {b,c,d}{\edgeof[incident]{a}{\i}}\foreach \i in {b,c,d}{\dotat[neighbor]{\i}}\dotat[rootmark]{a}\node[lbl,left=5pt] at (a) {$y$};\tagat{b}{below}{a}\tagat{c}{below}{b}\node[lbl,below=4.5pt] at (d) {$c$};}
\newcommand{\kfour}{\coordinate (a) at (-.72,-.52);\coordinate (b) at (.72,-.52);\coordinate (c) at (0,.85);\coordinate (d) at (0,-.06);\foreach \i/\j in {a/b,a/c,a/d,b/c,b/d,c/d}{\edgeof[selected]{\i}{\j}}\foreach \i in {a,b,c,d}{\dotat[neighbor]{\i}}}
\newcommand{\edgeiso}{%
  \coordinate (aa) at (-.8,-.35); \coordinate (bb) at (.8,-.35);
  \coordinate (cc) at (0,.60);
  \edgeof[selected]{aa}{bb}
  \draw[prism nonedge] (aa)--(cc) (bb)--(cc);
  \foreach \i in {aa,bb,cc}{\dotat[neighbor]{\i}}
  \tagat{aa}{below}{a}\tagat{bb}{below}{b}\tagat{cc}{above}{c}}
\setlength{\belowdisplayskip}{3pt}
\setlength{\belowdisplayshortskip}{3pt}
\setlength{\abovecaptionskip}{4pt}
\[
\begin{gathered}
  H[N_H(x)]=G[A\cap S]\hookrightarrow F.\\[1pt]
  \begin{array}{@{}c@{\;}c@{\;}c@{\hspace{3em}}c@{\;}c@{\;}c@{}}
    \begin{tikzpicture}[scale=.69,baseline=0pt]\rootfive\end{tikzpicture}
    & \hookleftarrow &
    \begin{tikzpicture}[scale=.72,baseline=0pt]\kfour\end{tikzpicture}
    & \begin{tikzpicture}[scale=.67,baseline=0pt]\rootprism\end{tikzpicture}
    & \hookleftarrow &
    \begin{tikzpicture}[scale=.69,baseline=0pt]\edgeiso\end{tikzpicture}\\[2pt]
    K_5 & \supset & N(x) & \Pri & \supset & N(y)
  \end{array}
\end{gathered}
\]
\nopagebreak[4]

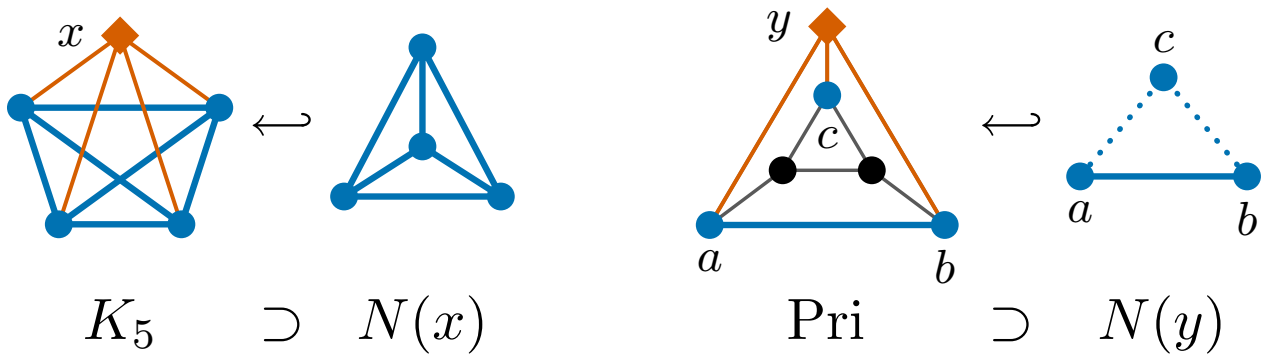
\captionof{figure}{Neighborhoods in $K_5$ and $\Pri$.}
\label{fig:clique-prism-neighborhoods}
\endgroup

Every graph is an independent blowup of its false-twin core: each vertex
of the core is replaced by its false-twin class, an independent set, which
we call a \emph{part}.
If $\alpha(H)=u$, choose one neighbor of $x$ from each of the other four
parts. They span a $K_4$ in $F$, whereas every independent blowup of $\Pri$
has clique number $3$. Thus $\alpha(F)\ne v$. If $\alpha(H)=v$, the two
triangle neighbors and the matching partner give three parts. One vertex
from each gives an edge $ab$ and an isolated vertex $c$ in $F$. In a
complete five-partite graph, $c$ would have to lie in both the part of
$a$ and the part of $b$. Thus $\alpha(F)\ne u$.

For adjacent $x,y$, the vertex $x$ is forced into $H$, and the same
argument applies in the reverse order. For nonadjacent $x,y$, a summand
omitting $x$ is
\[
 (-1)^{|T\setminus A|+|S\setminus B|}\alpha(G[T])\alpha(G[S]).
\]
In the reverse order, omit $y$ and take $(S,T)$ in place of $(T,S)$.
This pairs the summands on the two sides with the same sign.
The twin-count terms have degree at most one, which proves the
assertion about the coefficient of $uv$.

The values satisfy linear amalgamation by~\eqref{eq:weak-measure-extension}.
In adjacent composition, the constant and linear terms cancel, since
duplicating a false twin preserves $\alpha$. The proof of
Proposition~\ref{prop:linked-survival} below verifies this for every such
$\alpha$, in~\eqref{eq:linked-twin-cancellations}
and~\eqref{eq:linked-homogeneous-defect}. The remaining terms vanish modulo $(u^2,v^2)$.
By \mbox{Lemma~\ref{lm:basis-quadratic-n}}, these weights
extend to a measure sending $a_{K_5}$ to $u$ and $a_{\Pri}$ to $v$. The target has $\Z$-basis
$1,u,v,uv$, so $a_{K_5}a_{\Pri}$ has nonzero image.
\end{proof}
\par\endgroup

\subsection{Mixed terms for linked pairs}\label{sec:linked-examples}

However, the technique of Section~\ref{sec:clique-prism} does not work for
linked pairs: for them the two orders of composition can behave
asymmetrically. Let us demonstrate this for $a_{K_4}a_{\Pri}$, where $\Pri$ is the triangular prism.

Fix $n\geqslant6$. In~\eqref{eq:quadratic-edge}, expand
by~\eqref{eq:conic-expansion} and reduce by
Corollary~\ref{linked-twin-reduction}. In the resulting polynomials,
substitute $w,v$ for the two chosen generators and zero for the others.
The one-point classes then take the values $\nu$ of
Section~\ref{sec:clique-prism}, with the chosen pair in place of $K_5,\Pri$. The mixed term $wv$ occurs with coefficient $+1$ on one
side of the relation and is absent from the other, and the relation reads
$wv=0$. This agrees with Theorem~\ref{linked-vanishing}.

\begingroup

\tikzset{old/.style={prism edge,draw=black!80},topedge/.style={prism link},xedge/.style={draw=graphvermilion,secondary graph line,line width=.8pt},yedge/.style={draw=black!55,line width=.95pt,primary graph line},ov/.style={prism vertex=black},bv/.style={prism vertex=graphblue},xv/.style={rectangle,fill=graphvermilion,inner sep=0pt,minimum size=6.2pt},yv/.style={diamond,aspect=1,fill=black!70,inner sep=0pt,minimum size=8pt},route/.style={-{Stealth[length=5.6pt,width=4.8pt]},draw=black!83,line width=1pt}}
\newcommand{\coords}{\coordinate (a) at (-.90,.39);\coordinate (b) at (0,1.00);\coordinate (c) at (.90,.39);\coordinate (d) at (-.90,-.62);\coordinate (e) at (0,-.04);\coordinate (f) at (.90,-.62);\coordinate (x) at (1.63,1.09);\coordinate (y) at (-1.63,1.09);}
\newcommand{\graphdraw}[2]{\coords
\fill[graphblue!12] (a)--(b)--(c)--cycle;
\ifnum#1=1
  \foreach \i in {a,b,c,e,f}{\draw[xedge] (x)--(\i);}
  \draw[xedge] (x) .. controls (2.25,-.80) and (.50,-1.45) .. (d);
\fi
\ifnum#2=1\foreach \i in {a,b,c}{\draw[yedge] (y)--(\i);}\fi
\ifnum#1=1\ifnum#2=1\draw[yedge] (y) .. controls (-.93,1.98) and (.93,1.98) .. (x);\fi\fi
\draw[old] (d)--(e)--(f)--cycle;\foreach \i/\j in {a/d,b/e,c/f}{\draw[old] (\i)--(\j);}
\draw[topedge] (a)--(b)--(c)--cycle;\foreach \i in {d,e,f}{\node[ov] at (\i){};}\foreach \i in {a,b,c}{\node[bv] at (\i){};}
\ifnum#1=1\node[xv] at (x){};\node[right=2pt,text=graphvermilion,inner sep=1pt] at (x){$x$};\fi
\ifnum#2=1\node[yv] at (y){};\node[left=2pt,inner sep=1pt] at (y){$y$};\fi}
\newcommand{\witness}[1]{%
\begin{tikzpicture}[x=.97cm,y=.97cm]
\coords
\fill[graphblue!12] (a)--(b)--(c)--cycle;
\draw[topedge] (a)--(b)--(c)--cycle;
\ifnum#1=1
  \foreach \i in {a,b,c}{\draw[xedge] (x)--(\i);}
  \node[xv] at (x){};\node[right=2pt,font=\small,text=graphvermilion] at (x){$x$};
\else
  \foreach \i in {a,b,c}{\draw[yedge] (y)--(\i);}
  \node[yv] at (y){};\node[left=2pt,font=\small] at (y){$y$};
  \coordinate (d) at (-1.60,.02);\draw[old] (d)--(a);
  \node[ov] at (d){};\node[left=1pt,font=\scriptsize] at (d){$d$};
\fi
\foreach \i in {a,b,c}{\node[bv] at (\i){};}
\node[below=1pt,font=\scriptsize] at (a){$a$};
\node[above=1pt,font=\scriptsize] at (b){$b$};
\node[below=1pt,font=\scriptsize] at (c){$c$};
\end{tikzpicture}}
\newcommand{\factorvalue}[1]{\boldsymbol{#1}}
\newcommand{\linkedpair}{%
\centering
{\small\bfseries The linked pair}\par
\vspace{8pt}
\(\factorvalue{w}=a_{K_4}\)\par
\vspace{3pt}
\witness{1}\par
{\small \(N_{K_4}(x)=\textcolor{graphblue}{B}\)}\par
\vspace{7pt}
\(\factorvalue{v}=a_{\Pri}\)\par
\vspace{2pt}
\begin{tikzpicture}[x=1cm,y=1cm]
\graphdraw{0}{0}
\node[left=1pt,font=\scriptsize] at (a){$a$};
\node[above=1pt,font=\scriptsize] at (b){$b$};
\node[right=1pt,font=\scriptsize] at (c){$c$};
\end{tikzpicture}\par
{\small \(\Pri[\textcolor{graphblue}{B}]\cong K_3\)}\par
\vspace{7pt}
{\small On the left branch, \(\Pri\) gives \(\factorvalue{v}\). Then \(x\) and the blue triangle span \(K_4\), giving \(\factorvalue{w}\).}\par}

\newcommand{\linkedbranchproduct}[2]{%
  \underbrace{\vphantom{t^{(n)}[\Pri;B]\,a_{\Pri_y}}#1}_{\textstyle\mathstrut #2}}
\newcommand{\linkedcomparison}[3]{%
  \par\smallskip\noindent
  \begin{minipage}[c]{.236\linewidth}\small\centering #1\end{minipage}\hfill
  {\color{black!25}\vrule width .45pt height 3.55cm depth 3.55cm}\hfill
  \begin{minipage}[c]{.746\linewidth}\small
    \centering #2\par\smallskip
    $\displaystyle #3$
  \end{minipage}\par\smallskip}
\newcommand{\linkedbranch}[4]{%
  \begin{minipage}[t]{.48\linewidth}\vspace{0pt}\centering
    \begin{minipage}[c][50pt][c]{\linewidth}\centering #1\end{minipage}\par
    {\footnotesize #2\par}\smallskip
    \raggedright\setlength{\parskip}{3pt}%
    \textbf{{Add $#3$ first.}}\enspace #4
  \end{minipage}}
\setlength{\parskip}{3pt}
\setlength{\fboxsep}{1.2pt}

{Let $B=\{a,b,c\}$ be the highlighted triangle in $\Pri$.
Take $w$ for $a_{K_4}$ and $v$ for $a_{\Pri}$. The pair is linked because the neighborhood of
a vertex of $K_4$ embeds in $\Pri$ as $B$. Adjoin $x$ adjacent to all of $\Pri$ and $y$
adjacent to $B$, and join $x$ to $y$. Read the diagram in Figure~\ref{fig:linked-clique-prism-orders} upwards.}
The arrow labels give the one-point polynomials in $\Z[w,v]$
before the composition relation is imposed.
Under each side of the $Q$-relation we show the contribution
of its two factors, in order. The dots collect all terms containing a
discarded conic variable.

\par\noindent
\begin{minipage}{\linewidth}
\linkedcomparison{\linkedpair}{\begin{tikzpicture}[x=1.085cm,y=1.00cm]
\begin{scope}[shift={(0,-2.27)},scale=.96]\graphdraw{0}{0}\end{scope}
\node[font=\small] at (0,-3.16){$\Pri$};
\begin{scope}[shift={(-4.60,0)},scale=1.03]\graphdraw{1}{0}\end{scope}
\node[font=\small] at (-4.43,-1.30){$\Pri_x$};
\begin{scope}[shift={(4.60,0)},scale=1.03]\graphdraw{0}{1}\end{scope}
\node[font=\small] at (4.40,-.95){$\Pri_y$};
\begin{scope}[shift={(0,2.04)},scale=1.12]\graphdraw{1}{1}\end{scope}
\node[font=\small] at (0,4.35){$D$};
\draw[route] (-1.05,-2.21)-- node[midway,below left=0pt,fill=white,inner sep=1.6pt,font=\small]{add $x$\enspace $\factorvalue{v}$} (-3.30,-.98);
\draw[route] (1.05,-2.21)-- node[midway,below right=0pt,fill=white,inner sep=1.6pt,font=\small]{add $y$\enspace $\factorvalue{-v}$} (3.45,-.90);
\draw[route] (-3.66,1.20)-- node[midway,above left=0pt,fill=white,inner sep=1.6pt,font=\small]{add $y$\enspace $\factorvalue{w}$} (-1.36,2.05);
\draw[route] (3.66,1.20)-- node[midway,above right=0pt,fill=white,inner sep=1.6pt,font=\small]{add $x$\enspace $\factorvalue{0}$} (2.12,1.86);
\end{tikzpicture}}{%
  \displaystyle\text{$Q$-relation:}\quad
    \linkedbranchproduct{a_{\Pri}\,t^{(n)}[\Pri_x;B\cup\{x\}]}
      {\cdots+\factorvalue{v}\cdot\factorvalue{w}}
    \;=\;
    \linkedbranchproduct{t^{(n)}[\Pri;B]\,a_{\Pri_y}}
      {\cdots+(\factorvalue{-v})\cdot\factorvalue{0}}.}

\noindent
\linkedbranch{\witness{1}}{The forced set in $\Pri_x$ gives $\factorvalue{+w}$.}{x}{%
  {The cone over $\Pri$ gives $\factorvalue{v}$. Next the forced set
  $B\cup\{x\}$ spans a $K_4$, giving $\factorvalue{w}$.}\par
  {Each additional vertex $d$ misses two adjacent vertices of $B$. The
  enlarged set contains a $K_4$ and an induced $K_2\sqcup K_1$. The $K_4$ excludes
  a prism blowup, whose clique number is $3$. The triple excludes a $K_4$ blowup,
  which is complete multipartite.}}\hfill
\linkedbranch{\witness{2}}{The $K_4$ on $a,b,c,y$ and the single edge on $b,c,d$.}{y}{%
  {Among subsets of $\Pri$ containing $B$, none contains a $K_4$, and only
  the whole prism reduces to $\Pri$. Its three vertices outside $B$ give the sign
  $(-1)^3$, so the first factor is $\factorvalue{-v}$.}\par
  {The next step is a cone over $\Pri_y$. It contains the $K_4$ on
  $B\cup\{y\}$ and the induced $K_2\sqcup K_1$ already present in $\Pri$.
  Thus $a_{\Pri_y}$ is sent to $\factorvalue{0}$.}}\par
\setlength{\abovecaptionskip}{4pt}
\captionof{figure}{The two orders of adjoining $x$ and $y$ for the linked pair $K_4,\Pri$.}
\label{fig:linked-clique-prism-orders}
\end{minipage}
\par
{No vertex of $\Pri$ has neighborhood $B$, so both nonconic steps have zero twin
correction.} With $x$ first, the prism and the forced $K_4$ on
$B\cup\{x\}$ give $v\cdot w$. With $y$ first, the whole of $\Pri_y$ is forced
in the second step. Its $K_4$ rules out the prism core and its induced
$K_2\sqcup K_1$ rules out the clique core, giving $(-v)\cdot0$.

\endgroup

\subsection[The universal Kn-free measure]{The universal \texorpdfstring{$K_n$}{Kn}-free measure}\label{sec:universal-kn-measure}

The construction of Section~\ref{sec:clique-prism} extends to every
$n\geqslant3$, with one variable for every admissible reduced base. Since
linked mixed terms need not cancel (Section~\ref{sec:linked-examples}), the
linked products are set equal to zero in the value ring.

\begin{proposition}\label{prop:linked-survival}
Put
\[
  B_n:=\frac{\Z[z_F:F\in\mathscr F_n^-]}{I_n},
  \qquad I_n=\langle z_Fz_{H}:F,H\in\mathscr F_n^-,\ F\sim_-H\rangle.
\]
There is a surjective homomorphism
\[
  \Phi:\Theta(\graphs_n)\longrightarrow B_n,
  \qquad a_D\longmapsto z_{\rho(D)}
  \quad(D\in\graphs_{n-1}).
\]
\end{proposition}

\begin{proof}
For a graph $D\in\graphs_n$, set
\[
  \alpha(D):=
  \begin{cases}
    z_{\rho(D)},&D\in\graphs_{n-1},\\
    0,&D\notin\graphs_{n-1}.
  \end{cases}
\]
This assignment is unchanged by duplicating a vertex as a false twin.
Define values in $B_n$ by
\begin{equation}\label{eq:linked-measure-assignment}
\begin{split}
  \mathcal L(G,A)
    &:=\sum_{A\subseteq T\subseteq V(G)}
            (-1)^{|T\setminus A|}\alpha(G[T]),\\
  \mu(G,A)&:=\mathcal L(G,A)-\notationop{\tw}(G;A).
\end{split}
\end{equation}
These values are invariant under isomorphisms. For a conic class,
they give $\mu(G,V(G))=\alpha(G)$.
If the marked extension is inadmissible, $G[A]$ contains $K_{n-1}$,
so every summand of $\mathcal L(G,A)$ vanishes. Also
$\notationop{\tw}(G;A)=0$, since a vertex of $G$ with neighborhood $A$
would complete that clique to a $K_n$. Thus the zero convention holds.

The weight $-\tw(G;A)$ satisfies linear amalgamation by
Theorem~\mbox{\hyperlink{twin-measure-restated}{\ref*{thm:twin-measure}}} at $t=0$.
Writing $G_y=G\cup_B\{y\}$, the terms containing $y$ in
$\mathcal L(G_y,A)+\mathcal L(G_y,A\cup\{y\})$ cancel in pairs, leaving
$\mathcal L(G,A)$.

\emph{The constant and linear composition terms.}
Consider an adjacent-vertex composition relation over $G$, with
$G_x=G\cup_A\{x\}$ and $G_y=G\cup_B\{y\}$. Abbreviate
\[
\begin{array}{ll}
  L_U=\mathcal L(G,A),&
  L_P=\mathcal L(G_x,B\cup\{x\}),\\
  L_V=\mathcal L(G,B),&
  L_S=\mathcal L(G_y,A\cup\{y\}).
\end{array}
\]
Write
\[
  T_A:=\{w\in V(G):N_G(w)=A\},\qquad
  T_B:=\{w\in V(G):N_G(w)=B\},
\]
and put $m=|T_A|$, $k=|T_B|$, $p=|T_B\cap A|$, and
$q=|T_A\cap B|$. The four values whose products are compared are
\[
  \mu_U=L_U-m,\quad \mu_P=L_P-p,\quad
  \mu_V=L_V-k,\quad \mu_S=L_S-q.
\]
We claim that false-twin invariance of $\alpha$ implies
\begin{equation}\label{eq:linked-twin-cancellations}
  mL_P=qL_V,\qquad kL_S=pL_U,\qquad mp=kq.
\end{equation}
For the first identity there is nothing to prove if $m=0$.
If $T_A\subseteq B$, every subset contributing to $L_P$ already
contains a false twin of $x$. Removing $x$ therefore preserves its
$\alpha$-value and identifies the sum with $L_V$; here $q=m$.
Otherwise choose $w\in T_A\setminus B$. In the sum for $L_P$,
$x$ is forced and its false twin $w$ is optional, so toggling $w$
pairs equal $\alpha$-values with opposite signs. Hence $L_P=0$.
If $q>0$, the set $B$ also distinguishes two false twins in $G$,
and the same cancellation gives $L_V=0$. This proves the first
identity; the second follows by exchanging $A$ and $B$.
For the twin measure of Theorem~\mbox{\ref{thm:twin-measure}} at $t=0$,
composition gives $(-m)(-p)=(-k)(-q)$, hence $mp=kq$.

Expanding the difference between the two composition products and
using~\eqref{eq:linked-twin-cancellations} gives
\begin{equation}\label{eq:linked-homogeneous-defect}
\begin{split}
  \mu_U\mu_P-\mu_V\mu_S
    &=L_UL_P-L_VL_S\\
    &\quad-mL_P-pL_U+kL_S+qL_V+mp-kq\\
    &=L_UL_P-L_VL_S.
\end{split}
\end{equation}
Thus all constant and linear terms cancel before any linked-product
relation is used.

\emph{The quadratic terms.}
Consider a summand of $L_UL_P$ for which both conic bases are admissible.
Up to sign, it has the form
\[
  \alpha(G[T])\,
  \alpha\bigl(G_x[S\cup\{x\}]\bigr),
  \qquad A\subseteq T,\quad B\subseteq S\subseteq V(G).
\]
Let $F=\rho(G[T])$, let
$H=\rho(G_x[S\cup\{x\}])$, and let $v\in V(H)$ be the
vertex represented by $x$. Since a graph is an independent blowup
of its false-twin core,
\[
  \rho(H[N_{H}(v)])=\rho(G[A\cap S])
  \quad\text{up to isomorphism}.
\]
This reduced neighborhood embeds inducedly into $F$, because
$A\cap S\subseteq T$. More explicitly, choose one representative
from each false-twin class of $G[A\cap S]$. Two chosen representatives
cannot lie in the same false-twin class of $G[T]$, so projection
to $F$ is an induced embedding. Therefore $F\sim_- H$, and the
displayed product vanishes in $B_n$. The same argument applies to
every summand of $L_VL_S$. Equation~\eqref{eq:linked-homogeneous-defect}
proves the adjacent composition relations.

By \mbox{Lemma~\ref{lm:basis-quadratic-n}}, the linear
amalgamation and adjacent composition relations just verified give the
homomorphism $\Phi$. It is surjective because
every $z_F$ is the value of the conic class $a_F$.
\end{proof}

\subsection{Finishing the proof of the main theorem}\label{sec:completion}

\begin{proof}[Proof of Theorem~\ref{thm:main}]
By Theorem~\ref{linked-vanishing}, the assignment $z_F\mapsto a_F$
defines a homomorphism
\[
  \Psi:B_n\longrightarrow\Theta(\graphs_n),\qquad z_F\longmapsto a_F.
\]
It is surjective: conic classes generate, and
Corollary~\ref{linked-twin-reduction} identifies every admissible
$a_D$ with $a_{\rho(D)}$. Proposition~\ref{prop:linked-survival}
gives the reverse map $\Phi$, and $\Phi\Psi$ fixes every $z_F$.
Thus $\Psi$ and $\Phi$ are inverse isomorphisms, which proves part~(b).
Part~(a) is Corollary~\ref{linked-twin-reduction}. Substituting part~(a)
into the conic expansion~\eqref{eq:conic-expansion} gives part~(c).
\end{proof}

\begin{remark}\label{rem:linked-linear-completeness}
There are no further affine-linear relations among the reduced
conic classes, since $1$ and the $z_F$ are linearly independent over
$\Z$ in $B_n$, whose defining ideal is generated by quadratic
monomials. In the weak-measure group $\Theta^{\mathrm w}(\graphs_n)$,
Corollary~\ref{Lm:Linear_basis} gives a basis consisting of $e$ and
the conic classes indexed by \emph{all} admissible bases.
\end{remark}

\part{The conic coefficients as Euler characteristics}\label{part:complexes}

Fix a finite graph $G$. The one-point formula attaches a signed sum
to each reduced graph $F$. Its summands are indexed by the subsets of $V(G)$
whose false-twin core is $F$. These subsets also index the faces entering at
one stage of a simplicial filtration. We first recover the coefficient from
this filtration and then describe the topology of the complex of copies of $F$.

\tikzset{vtx/.style={circle,fill=black,inner sep=1.45pt,outer sep=0pt}}
\newcommand{\DefineGraphGlyph}[3]{%
  \expandafter\def\csname glyph@#1\endcsname{%
    \foreach \v/\xx/\yy in {#2}{\coordinate (gv\v) at (\xx,\yy);}
    \if\relax\detokenize{#3}\relax\else
      \foreach \s/\t in {#3}{\draw[line width=.52pt] (gv\s)--(gv\t);}
    \fi
    \foreach \v/\xx/\yy in {#2}{\fill (gv\v) circle[radius=1.10pt];}}}
\DefineGraphGlyph{pt}{0/0/0}{}
\DefineGraphGlyph{edge}{0/-.8/0,1/.8/0}{0/1}
\DefineGraphGlyph{edgept}{0/-.95/.1,1/0/.1,2/1/.1}{0/1}
\DefineGraphGlyph{triangle}{0/-.83/-.55,1/.83/-.55,2/0/.8}{0/1,0/2,1/2}
\DefineGraphGlyph{pathfour}{0/-1/-.55,1/-.36/.55,2/.36/-.55,3/1/.55}{0/1,1/2,2/3}
\DefineGraphGlyph{matching}{0/-.95/-.64,1/-.45/.64,2/.42/-.64,3/.95/.64}{0/1,2/3}
\DefineGraphGlyph{paw}{0/-1/-.55,1/.06/-.55,2/-.47/.65,3/1/.55}{0/1,0/2,1/2,1/3}
\DefineGraphGlyph{trianglept}{0/-1/-.58,1/0/-.58,2/-.5/.63,3/.94/.08}{0/1,0/2,1/2}
\DefineGraphGlyph{cliquefour}{0/-.74/-.68,1/.74/-.68,2/.74/.68,3/-.74/.68}{0/1,0/2,0/3,1/2,1/3,2/3}
\DefineGraphGlyph{pathpt}{0/-1/-.62,1/-.52/.55,2/.04/-.62,3/.57/.55,4/1/-.62}{0/1,1/2,2/3}
\DefineGraphGlyph{cyclefive}{0/0/.98,1/.94/.30,2/.59/-.80,3/-.59/-.80,4/-.94/.30}{0/1,1/2,2/3,3/4,4/0}
\DefineGraphGlyph{pathfive}{0/-1/-.58,1/-.52/.58,2/0/-.58,3/.52/.58,4/1/-.58}{0/1,1/2,2/3,3/4}
\DefineGraphGlyph{matchingpt}{0/-1/-.55,1/-.58/.64,2/.05/-.55,3/.47/.64,4/1/-.45}{0/1,2/3}
\DefineGraphGlyph{bull}{0/-.47/.03,1/.47/.03,2/0/-.9,3/-1/.81,4/1/.81}{0/1,0/2,1/2,0/3,1/4}
\DefineGraphGlyph{house}{0/-.76/-.88,1/.76/-.88,2/.76/.15,3/-.76/.15,4/0/.99}{0/1,1/2,2/3,3/0,2/4,3/4}
\DefineGraphGlyph{gem}{0/-1/.44,1/-.56/-.75,2/.56/-.75,3/1/.44,4/0/.91}{0/1,1/2,2/3,4/0,4/1,4/2,4/3}
\DefineGraphGlyph{bowtie}{0/0/0,1/-1/-.67,2/-1/.67,3/1/-.67,4/1/.67}{0/1,0/2,1/2,0/3,0/4,3/4}
\DefineGraphGlyph{longpaw}{0/-1/-.65,1/-.25/-.65,2/-.62/.61,3/.32/.45,4/.98/-.55}{0/1,1/2,0/2,1/3,3/4}
\DefineGraphGlyph{diamondleaf}{0/-.97/.14,1/-.20/.81,2/-.20/-.67,3/.51/.14,4/1/-.76}{0/1,0/2,1/2,1/3,2/3,3/4}
\DefineGraphGlyph{triangleedge}{0/-.98/-.63,1/-.14/-.63,2/-.56/.61,3/.62/-.63,4/.94/.61}{0/1,0/2,1/2,3/4}
\DefineGraphGlyph{pawpt}{0/-1/-.7,1/-.12/-.7,2/-.55/.48,3/.48/.67,4/1/-.57}{0/1,0/2,1/2,1/3}
\DefineGraphGlyph{twomissing}{0/-.92/-.72,1/.45/-.72,2/.45/.61,3/-.92/.61,4/1/.03}{0/1,0/2,0/3,1/2,1/3,2/3,1/4,2/4}
\DefineGraphGlyph{cliqueleaf}{0/-.92/-.68,1/.25/-.68,2/.25/.62,3/-.92/.62,4/1/.05}{0/1,0/2,0/3,1/2,1/3,2/3,2/4}
\DefineGraphGlyph{cliquept}{0/-.98/-.64,1/.22/-.64,2/.22/.63,3/-.98/.63,4/.99/.02}{0/1,0/2,0/3,1/2,1/3,2/3}
\DefineGraphGlyph{cliquefive}{0/0/.98,1/.94/.30,2/.59/-.80,3/-.59/-.80,4/-.94/.30}{0/1,0/2,0/3,0/4,1/2,1/3,1/4,2/3,2/4,3/4}
\colorlet{coverA}{graphblue}
\colorlet{coverB}{graphvermilion}
\colorlet{coverC}{graphgreen}
\colorlet{coverD}{black!65}
\colorlet{coverE}{black}
\colorlet{coverStrand}{black!55}
\tikzset{typecard/.style={draw=black!31,fill=white,rounded corners=2pt,
    outer sep=0pt,inner sep=0pt},
  cover/.style={draw=coverStrand,line width=.62pt},
  strand/.style={line width=.55pt,preaction={draw=white,line width=1.45pt}}}
\newcommand{\GraphAt}[3]{\begin{scope}[shift={#1},x=#2,y=#2]
  \csname glyph@#3\endcsname\end{scope}}
\newcommand{\LowerType}[4]{%
  \node[typecard,minimum width=#4,minimum height=1.02cm] (#1) at #2 {};
  \GraphAt{($(#1.center)+(0,.15)$)}{.28cm}{#1}
  \node[font=\footnotesize,inner sep=0pt] at ($(#1.center)+(0,-.31)$) {#3};}
\newcommand{\UpperType}[4][.85cm]{%
  \node[typecard,minimum width=#1,minimum height=1.02cm] (#2) at (#3,9.25) {};
  \GraphAt{($(#2.center)+(0,.13)$)}{.305cm}{#2}
  \node[font=\sffamily\scriptsize,inner sep=0pt] at ($(#2.center)+(0,-.33)$) {#4};}
\newcommand{\UpperCover}[4]{%
  \draw[strand,draw=#3] (#1.north) .. controls +(0,.73) and +(0,-.57) ..
    ($(#2.south)+(#4,0)$);}

\section{Induced subgraph complexes and the conic coefficients}\label{sec:induced-complexes}
For finite sets the universal measure interpolates counting. When the parameter is
specialized to an integer $N\geqslant m$, the measure of a one-point extension is
$N-m$, the number of choices remaining after $m$ points have been named
\cite[Example~6.6]{HarSnoOligomorphic}. For dense linear orders, signed counts
already occur. One of the four measures is the compactly supported Euler
characteristic, which assigns $-1$ to an open interval
\cite[Theorem~16.7 and Remark~16.8]{HarSnoOligomorphic}. A related formula
occurs in Snowden's treatment of Knop's construction. Given a degree function
on a finitely powered regular category, one weights its values on subobjects
by the M\"obius function of the subobject lattice. This gives a measure
\cite[Construction~6.7 and Proposition~6.9]{SnowdenKnop}.

For the Henson graphs we give an Euler characteristic interpretation of the
coefficients $\notationchange{c_F}(G,H)$ in the universal measure of
Theorem~\ref{thm:main}. For each nonempty false-twin-free graph $F$ we
construct the complex $\indcopies_F(G)$ of induced $F$-subgraphs of a finite
graph $G$. Its vertices are induced copies of $F$, and a family spans a simplex
if the graph on its union has false-twin core $F$. The following identity
is proved in Proposition~\ref{isc:prop:euler}.
\begin{equation}\label{isc:eq:unmarked}
 \notationchange{c_F}(G,\varnothing)=(-1)^{|V(F)|}\chi\bigl(\indcopies_F(G)\bigr).
\end{equation}
For an arbitrary $H\subseteq V(G)$ we use the simplex on $V(G)$, labeling
each face by its false-twin core. Let $X_{\leqslant F}(G)$ consist of the faces
whose labels embed in $F$, and $X_{<F}(G)$ of those whose labels embed properly.
Writing $X(G;H)$ for the link of $H$ in either stage, with the void link if $H$
is absent, we obtain
\[
 \notationchange{c_F}(G,H)=-\widetilde\chi\bigl(X_{\leqslant F}(G;H),X_{<F}(G;H)\bigr)
 \qquad\text{(Proposition~\ref{isc:prop:euler}).}
\]
Here $\chi$ is ordinary Euler characteristic and $\widetilde\chi$ is augmented.
The link formula includes the empty type, for which
$\notationchange{c_{\varnothing}}(G,H)=\delta(H=\varnothing)$. For the complements of the
Henson graphs the same formulas apply to $(\overline G,V(G)\setminus H)$
and the type $\overline F$.

\subsection{The simplex of induced subgraphs}
Write $\types$ for the isomorphism classes of finite false-twin-free
graphs, ordered by induced embedding. We use~\eqref{eq:minus-coefficient}
for every $F\in\types$, including types outside $\mathscr F_n^-$ for a
given $n$. The graphs in $\types$ are Sumner's point-determining
graphs \cite{Sumner}. On their isomorphism classes this is also the
full-homomorphism order \cite{BNP,FH,FHL}. Indeed, a map preserving edges and nonedges can identify only false twins.

For a finite graph $G$, give the simplex on $V(G)$ the face labeling
\begin{equation}\label{isc:eq:q}
 q_G\colon 2^{V(G)}\longrightarrow\types,\qquad
 S\longmapsto [\rho(G[S])].
\end{equation}
\begin{example}[The edge type in a three-vertex path]\label{isc:ex:path}
Let $P_3$ be the path $a,b,c$. Both edges $ab$ and $bc$ have false-twin
core $K_2$. The whole path has the same core, since $a$ and $c$ are
false twins. These are the only vertex sets contributing to~\eqref{eq:minus-coefficient},
so
\[
  \notationchange{c_{K_2}}(P_3,\varnothing)=2-1=1.
\]
This coefficient is independent of $n$. Since the cone over $K_2$ is $K_3$,
the generator $a_{K_2}$ first occurs in Theorem~\ref{thm:main} for $n=4$.
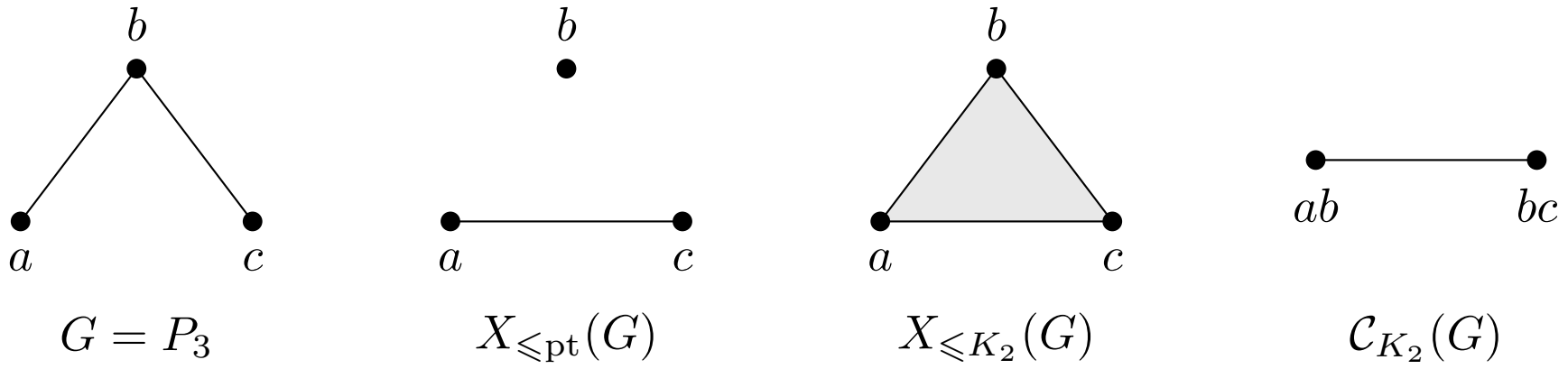
\begin{center}
\begin{tikzpicture}[font=\small,baseline]
  \foreach \u/\panel in {0/1,3.15/2,6.3/3}{
    \begin{scope}[xshift=\u cm]
      \coordinate (a) at (-.85,0);
      \coordinate (b) at (0,1.12);
      \coordinate (c) at (.85,0);
      \ifcase\panel\or
        \draw (a)--(b)--(c);
      \or
        \draw (a)--(c);
      \or
        \filldraw[fill=black!9,draw=black] (a)--(b)--(c)--cycle;
      \fi
      \node[vtx,label=below:$a$] at (a) {};
      \node[vtx,label=above:$b$] at (b) {};
      \node[vtx,label=below:$c$] at (c) {};
    \end{scope}
  }
  \draw (8.64,.45)--(10.26,.45);
  \node[vtx,label=below:$ab$] at (8.64,.45) {};
  \node[vtx,label=below:$bc$] at (10.26,.45) {};
  \node at (0,-.85) {$G=P_3$};
  \node at (3.15,-.85) {$X_{\leqslant\pt}(G)$};
  \node at (6.3,-.85) {$X_{\leqslant K_2}(G)$};
  \node at (9.45,-.85) {$\indcopies_{K_2}(G)$};
\end{tikzpicture}
\end{center}
The second panel shows the independent sets of $P_3$, which give the
segment $ac$ and the point $b$. Adding $ab$, $bc$ and $abc$ gives the
filled triangle in the third panel. In the last panel the two edges
$ab$ and $bc$ are themselves vertices. Their union has core $K_2$, so
they span a segment. Thus $\chi(\indcopies_{K_2}(P_3))=\notationchange{c_{K_2}}(P_3,\varnothing)=1$.
\end{example}

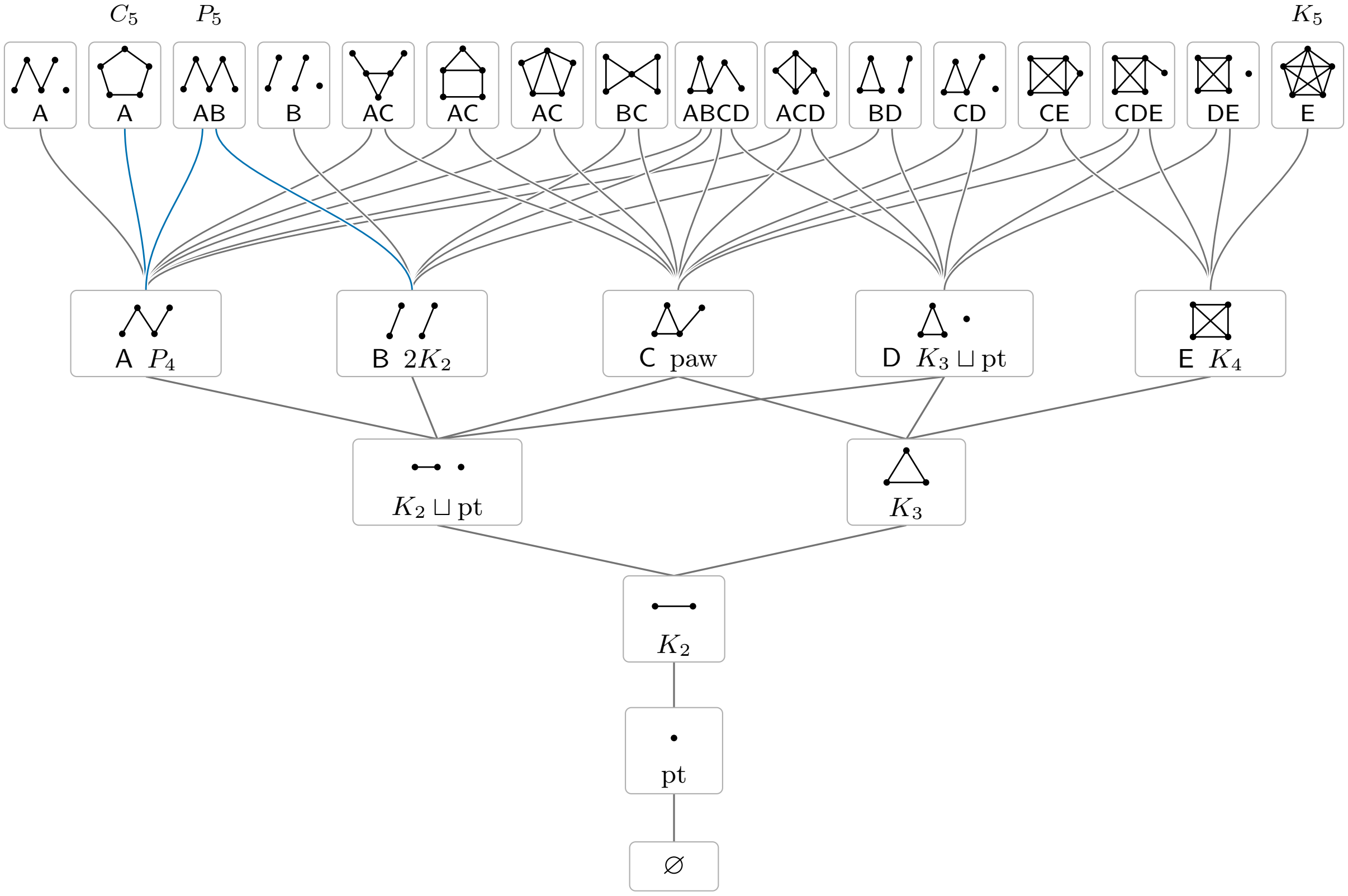
\begin{figure}[H]
\begingroup
\centering
\begin{tikzpicture}[font=\small]
  \node[typecard,minimum width=1.05cm,minimum height=.58cm] (empty) at (7.5,0) {$\varnothing$};
  \LowerType{pt}{(7.5,1.37)}{$\pt$}{1.15cm}
  \LowerType{edge}{(7.5,2.93)}{$K_2$}{1.20cm}
  \LowerType{edgept}{(4.7,4.55)}{$K_2\sqcup\pt$}{2cm}
  \LowerType{triangle}{(10.25,4.55)}{$K_3$}{1.4cm}
  \LowerType{pathfour}{(1.25,6.31)}{\textsf{A}\enspace$P_4$}{1.78cm}
  \LowerType{matching}{(4.4,6.31)}{\textsf{B}\enspace$2K_2$}{1.78cm}
  \LowerType{paw}{(7.55,6.31)}{\textsf{C}\enspace paw}{1.78cm}
  \LowerType{trianglept}{(10.7,6.31)}{\textsf{D}\enspace$K_3\sqcup\pt$}{2.10cm}
  \LowerType{cliquefour}{(13.85,6.31)}{\textsf{E}\enspace$K_4$}{1.78cm}
  \UpperType{pathpt}{0}{A}
  \UpperType{cyclefive}{1}{A}
  \UpperType{pathfive}{2}{AB}
  \UpperType{matchingpt}{3}{B}
  \UpperType{bull}{4}{AC}
  \UpperType{house}{5}{AC}
  \UpperType{gem}{6}{AC}
  \UpperType{bowtie}{7}{BC}
  \UpperType[.97cm]{longpaw}{8}{ABCD}
  \UpperType{diamondleaf}{9}{ACD}
  \UpperType{triangleedge}{10}{BD}
  \UpperType{pawpt}{11}{CD}
  \UpperType{twomissing}{12}{CE}
  \UpperType{cliqueleaf}{13}{CDE}
  \UpperType{cliquept}{14}{DE}
  \UpperType{cliquefive}{15}{E}
  \foreach \g/\lab in {cyclefive/C_5,pathfive/P_5,cliquefive/K_5}
    \node[above=2pt,font=\scriptsize] at (\g.north) {$\lab$};
  \begin{scope}[on background layer]
    \foreach \s/\t in {empty/pt,pt/edge,edge/edgept,edge/triangle,
       edgept/pathfour,edgept/matching,edgept/paw,edgept/trianglept,
       triangle/paw,triangle/trianglept,triangle/cliquefour}
      \draw[cover] (\s.north)--(\t.south);
    \foreach \g/\offset in {pathpt/0,cyclefive/0,pathfive/-.08,bull/-.08,
       house/-.08,gem/-.08,longpaw/-.18,diamondleaf/-.13}
      {\UpperCover{pathfour}{\g}{coverStrand}{\offset}}
    \foreach \g/\offset in {pathfive/.08,matchingpt/0,bowtie/-.08,
       longpaw/-.06,triangleedge/-.08}
      {\UpperCover{matching}{\g}{coverStrand}{\offset}}
    \foreach \g/\offset in {bull/.08,house/.08,gem/.08,bowtie/.08,longpaw/.06,
       diamondleaf/0,pawpt/-.08,twomissing/-.08,cliqueleaf/-.13}
      {\UpperCover{paw}{\g}{coverStrand}{\offset}}
    \foreach \g/\offset in {longpaw/.18,diamondleaf/.13,triangleedge/.08,
       pawpt/.08,cliqueleaf/0,cliquept/-.08}
      {\UpperCover{trianglept}{\g}{coverStrand}{\offset}}
    \foreach \g/\offset in {twomissing/.08,cliqueleaf/.13,cliquept/.08,cliquefive/0}
      {\UpperCover{cliquefour}{\g}{coverStrand}{\offset}}
    \UpperCover{pathfour}{cyclefive}{graphblue}{0}
    \UpperCover{pathfour}{pathfive}{graphblue}{-.08}
    \UpperCover{matching}{pathfive}{graphblue}{.08}
  \end{scope}
\end{tikzpicture}
\caption{The Hasse diagram of false-twin-free graphs through five vertices,
ordered by induced embedding. From the bottom
up the rows have $1,1,1,2,5,16$ graphs. Each line is a cover. The letters
under each five-vertex graph also list its immediate predecessors in the
four-vertex row. For instance, $C_5$ covers only $P_4$, while $P_5$ covers
both $P_4$ and $2K_2$; these three covers are drawn in blue.}\label{isc:fig:types}
\par\endgroup
\end{figure}

If $S\subseteq T$, representatives of distinct false-twin classes of $G[S]$
are distinguished by their neighborhoods already on $S$. They remain distinct
in the core of $G[T]$, with the same edges and nonedges. Thus $q_G$ is
order-preserving. Its image is the principal ideal below $q_G(V(G))$.
Indeed, every reduced graph embedding into $\rho(G)$ occurs as an induced
subgraph of $G$. Figure~\ref{isc:fig:types} shows the first six levels.

\begin{definition}[The complex of induced $F$-subgraphs]\label{isc:def:copies}
For nonempty $F\in\types$, the vertices of $\indcopies_F(G)$ are the subsets
$A\subseteq V(G)$ with $G[A]\cong F$. A nonempty family of these subsets
spans a simplex if its union $S$ has $q_G(S)=F$. The fiber poset
$P_F(G)=q_G^{-1}(F)$ is ordered by inclusion.
\end{definition}

\begin{proposition}\label{isc:prop:fiber}
The vertices of $\indcopies_F(G)$ are the minimal elements of $P_F(G)$.
A nonempty family spans a simplex if and only if it has an upper bound in
$P_F(G)$. Moreover, $|\indcopies_F(G)|\simeq|\Delta P_F(G)|$, where $\Delta$
denotes the order complex.
\end{proposition}
\begin{proof}
For $S\subseteq V(G)$ we call $S$ a \emph{support} of type $q_G(S)$, so that
$P_F(G)$ consists of the supports of type~$F$. The support of a family of
vertex sets, such as a face of $\indcopies_F(G)$, is their union.
A support of type $F$ is a blowup of $F$ by nonempty independent sets.
Its induced $F$-subgraphs are precisely the transversals of these sets. Thus the
transversals are the minimal supports of type $F$, and their union is the whole support.
If a family of induced $F$-subgraphs has upper bound $T$, its union $S$ satisfies
$F\leqslant q_G(S)\leqslant q_G(T)=F$.

Send a nonempty face of $\indcopies_F(G)$ to its union, and send a support of type $F$ to
the family of all its transversals. One composite is the identity on $P_F(G)$.
The other sends each face to a face containing it and is therefore
order-homotopic to the identity. Taking order complexes gives the assertion, since the order
complex of the nonempty faces is the barycentric subdivision.
\end{proof}

\begin{definition}[The type filtration]\label{isc:def:filtration}
For an order ideal $I\subseteq\types$, the \emph{stage indexed by $I$} is
the subcomplex of the simplex on $V(G)$ given by
\begin{equation}\label{isc:eq:ideal}
 X_I(G):=\{S\subseteq V(G):q_G(S)\in I\}.
\end{equation}
Write $X_{\leqslant F}(G)$ and $X_{<F}(G)$ for the principal and strict lower
sets of $F$, respectively. The \emph{type filtration} is the diagram
$F\mapsto X_{\leqslant F}(G)$ with inclusions for $E\leqslant F$.
This is a poset-indexed filtration in the sense of \cite{CKLO}.
\end{definition}

The faces entering at $F$ form $P_F(G)=X_{\leqslant F}(G)\setminus X_{<F}(G)$.
For nonempty $F$, their barycenters span the order complex $\Delta P_F(G)$ in the barycentric
subdivision of $X_{\leqslant F}(G)$. An induced embedding
$i\colon G\hookrightarrow G'$ preserves all labels, since $q_{G'}(iS)=q_G(S)$.
It therefore induces simplicial embeddings on both the stages and the
complexes $\indcopies_F$.
For $F=\pt$ the supports of type $F$ are the nonempty independent sets of $G$.
For $F=K_2$ they induce complete bipartite graphs with both shores nonempty.
For the path in Example~\ref{isc:ex:path}, the only strict inclusions
in $P_{K_2}(P_3)$ are $ab\subset abc\supset bc$. Its order complex
subdivides the segment in the last panel at the common union $abc$.

\subsection{Local Euler characteristics and one-point classes}
For $H\subseteq V(G)$ put
\[
 X_I(G;H):=\{T\subseteq V(G)\setminus H:q_G(H\cup T)\in I\}.
\]
This is the simplicial link of $H$ in $X_I(G)$ if $H$ is a face, and the
void complex otherwise. We use the augmented Euler characteristic
$\widetilde\chi(X)=\sum_{T\in X}(-1)^{|T|-1}$. Thus the complex
$\{\varnothing\}$ has $\widetilde\chi=-1$, while the void complex has
$\widetilde\chi=0$. For a pair we take the difference of these characteristics.

\begin{proposition}\label{isc:prop:euler}
For every $H\subseteq V(G)$, order ideal $I\subseteq\types$ and type
$F\in\types$,
\begin{align}
 \sum_{F\in I}\notationchange{c_F}(G,H)&=-\widetilde\chi\bigl(X_I(G;H)\bigr),
       \label{isc:eq:cumulative}\\
 \notationchange{c_F}(G,H)&=-\widetilde\chi\bigl(X_{\leqslant F}(G;H),X_{<F}(G;H)\bigr).
       \label{isc:eq:single}
\end{align}
For nonempty $F$, Theorem~\ref{isc:thm:shift} then gives
$\notationchange{c_F}(G,\varnothing)=(-1)^{|V(F)|}\chi\bigl(\indcopies_F(G)\bigr)$.
\end{proposition}
\begin{proof}
By \eqref{eq:minus-coefficient}, $\notationchange{c_F}(G,H)$ is the sum of $(-1)^{|S\setminus H|}$
over the supersets $S$ of $H$ with $q_G(S)=F$. Put $T=S\setminus H$.
Summing over $F\in I$ gives \eqref{isc:eq:cumulative}. Taking the difference of~\eqref{isc:eq:cumulative} for the two ideals
$\{E:E\leqslant F\}$ and $\{E:E<F\}$ gives~\eqref{isc:eq:single}.
For $H=\varnothing$ and $F\neq\varnothing$, Theorem~\ref{isc:thm:shift} below
shows that the pair in~\eqref{isc:eq:single} has Euler characteristic
$(-1)^{|V(F)|-1}\chi(\indcopies_F(G))$, which gives the last assertion.
\end{proof}

Taking $I=\types$ gives $\sum_F \notationchange{c_F}(G,H)=\delta(H=V(G))$.
For $n\geqslant3$, the admissible conic bases $\mathscr F_n^-$ form the
order ideal of reduced $K_{n-1}$-free graphs. Its stage $X_{\mathscr F_n^-}(G)$
consists of the subsets inducing a $K_{n-1}$-free graph, since passage to the core
preserves the clique number. For $n=3$ this is the independence complex $\Ind(G)$. If $H$ is
independent, its link is $\Ind(G\setminus N_G[H])$. Thus
\[
 \notationchange{c_{\varnothing}}(G,H)+\notationchange{c_{\pt}}(G,H)
 =-\widetilde\chi\bigl(\Ind(G\setminus N_G[H])\bigr)=I_{G\setminus N_G[H]}(-1),
\]
which gives the coefficients in Theorem~\ref{thm:n3}.
For the complementary classes, apply the same construction to
$(\overline G,V(G)\setminus H)$ and the type $\overline F$, as
in Lemma~\ref{lem:complementation}.

\begin{corollary}\label{isc:cor:equality}
Let $G,K\in\graphs_n$, $H\subseteq V(G)$, and $J\subseteq V(K)$, where
$n\geqslant3$. Then $t^{(n)}[G;H]=t^{(n)}[K;J]$ if and only if
$\notationop{\tw}(G;H)=\notationop{\tw}(K;J)$ and, for all $F\in\mathscr F_n^-$,
\[
 \widetilde\chi X_{\leqslant F}(G;H)
   =\widetilde\chi X_{\leqslant F}(K;J).
\]
\end{corollary}
\begin{proof}
By Theorem~\ref{thm:main}, the defining ideal is generated by
quadratic monomials, so $1$ and the $a_F$ are linearly independent.
By~\eqref{eq:tn-evaluation}, the two one-point classes are equal precisely
when their twin counts and their admissible coefficients agree.
By~\eqref{isc:eq:cumulative}, $-\widetilde\chi X_{\leqslant F}(G;H)$
is the sum of the coefficients indexed by $E\leqslant F$. Each principal ideal is finite, so
M\"obius inversion recovers every coefficient.
\end{proof}

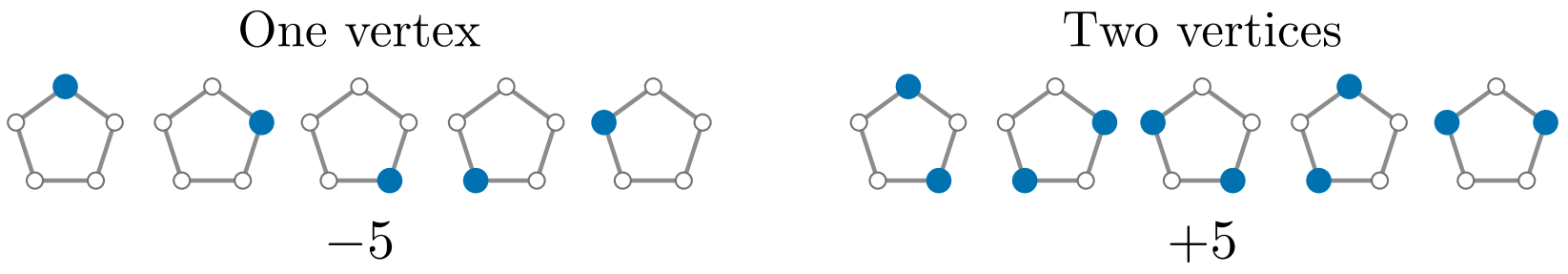
\begin{figure}[H]
\centering
\begin{tikzpicture}[
  pics/independent cycle/.style args={#1}{code={
    \foreach \i in {0,...,4}
      \coordinate (v\i) at ({90-72*\i}:.36cm);
    \draw[black!45,line width=.85pt] (v0)--(v1)--(v2)--(v3)--(v4)--cycle;
    \foreach \i in {0,...,4}
      \draw[black!55,fill=white] (v\i) circle[radius=1.6pt];
    \foreach \selected in {#1}
      \fill[graphblue] (v\selected) circle[radius=2.5pt];
  }}]
  \node[font=\small] at (0,.76) {One vertex};
  \node[font=\small] at (5.85,.76) {Two vertices};
  \foreach \i in {0,...,4}{
    \pgfmathtruncatemacro{\j}{mod(\i+2,5)}
    \pic at ({1.02*(\i-2)},0) {independent cycle={\i}};
    \pic at ({5.85+1.02*(\i-2)},0) {independent cycle={\i,\j}};
  }
  \node at (0,-.72) {$-5$};
  \node at (5.85,-.72) {$+5$};
\end{tikzpicture}
\caption{The nonempty independent sets of $C_5$, marked in blue.}
\label{fig:cycle-independent}
\end{figure}

\begin{example}\label{isc:ex:equal-path-cycle}
In $\graphs_3$, adjoining an isolated vertex to the five-vertex path $P_5$
or to the five-cycle $C_5$ gives the same one-point class. Indeed,
\[
 t^{(3)}[P_5;\varnothing]=t^{(3)}[C_5;\varnothing]=a_\varnothing.
\]
Both twin counts are zero, since neither base has an isolated vertex.
The only admissible types for $n=3$ are $\varnothing$ and $\pt$.
In both classes the coefficient of $a_\varnothing$ is $1$, contributed by
the empty set. For either base $G$, the coefficient of $a_\pt$ is
$-\chi(\Ind(G))$ by Proposition~\ref{isc:prop:euler}.
\Needspace{6\baselineskip}
\begin{itemize}
  \item For $P_5$, the five singletons, six independent pairs and one independent
    triple give $\chi(\Ind(P_5))=5-6+1=0$ (Figure~\ref{fig:path-independent}).
  \item For $C_5$, the only nonempty independent sets are the five singletons
    and the five diagonals, so $\chi(\Ind(C_5))=5-5=0$
    (Figure~\ref{fig:cycle-independent}).
\end{itemize}
Thus the coefficient of $a_\pt$ is
zero in both classes.
\end{example}

\begin{remark}\label{isc:rem:linked}
The face labels also detect the linked pairs of Definition~\ref{intro:def-linked}.
The reduced link at $v$ is $q_F(N_F(v))$. Since the image of $q_L$ is
the principal ideal below $q_L(V(L))$, we have
\[
 \lambda_F(v)\hookrightarrow L
 \ \Longleftrightarrow\
 q_F(N_F(v))\in\operatorname{im}(q_L)
 \ \Longleftrightarrow\ 
 q_F(N_F(v))\leqslant q_L(V(L)).
\]
Thus $F\sim_-L$ if this holds for some $v\in V(F)$ or with $F,L$
interchanged. The face labels themselves determine $N_F(v)$, since
$w\ne v$ belongs to it exactly when $q_F(\{v,w\})=K_2$. This occurrence
test also applies to the empty reduced link, and to fibers of Euler
characteristic zero.
\end{remark}

\begingroup
\subsection{The five-cycle and the relative homology}
\begin{example}[The five-cycle]\label{isc:ex:cycle}
Let $G=C_5$ on $V=\mathbb Z/5$ with edges $e_i=\{i,i+1\}$, and put
$D=K_2\sqcup\pt$. The five nonempty types form a chain in Figure~\ref{isc:fig:types}.
The middle column lists the supports of each type and the last column
shows $\indcopies_F(C_5)$.
\end{example}

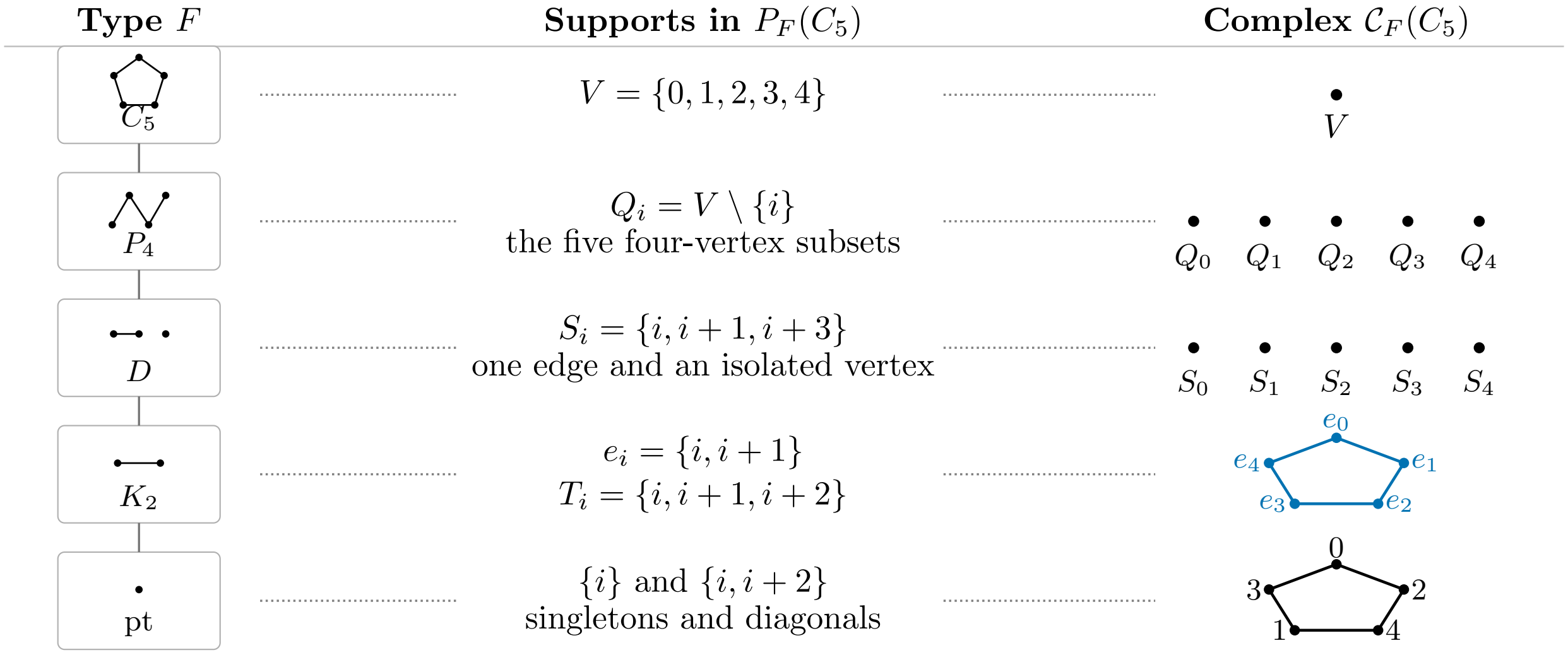
\begin{center}
\begin{tikzpicture}[x=.0625\linewidth,y=.78cm,font=\small,
    guide/.style={draw=black!50,densely dotted,line width=.65pt},
    head/.style={font=\small\bfseries,inner sep=0pt},
    supports/.style={align=center,inner sep=0pt}]
  \path[use as bounding box] (0,-.82) rectangle (16,7.95);
  \node[head] at (1.45,7.77) {Type $F$};
  \node[head] at (7.18,7.77) {Supports in $P_F(C_5)$};
  \node[head] at (13.61,7.77) {Complex $\indcopies_F(C_5)$};
  \draw[black!26,line width=.45pt] (.08,7.45)--(15.92,7.45);
  \foreach \y in {0,1.70,3.40,5.10,6.80}{
    \draw[guide] (2.68,\y)--(4.70,\y);
    \draw[guide] (9.62,\y)--(11.77,\y);
  }
  \LowerType{pt}{(1.45,0)}{$\pt$}{1.70cm}
  \LowerType{edge}{(1.45,1.70)}{$K_2$}{1.70cm}
  \LowerType{edgept}{(1.45,3.40)}{$D$}{1.70cm}
  \LowerType{pathfour}{(1.45,5.10)}{$P_4$}{1.70cm}
  \LowerType{cyclefive}{(1.45,6.80)}{$C_5$}{1.70cm}
  \foreach \s/\t in {pt/edge,edge/edgept,edgept/pathfour,pathfour/cyclefive}
    \draw[cover] (\s.north)--(\t.south);
  \node[supports] at (7.18,6.80) {$V=\{0,1,2,3,4\}$};
  \node[supports] at (7.18,5.10) {$Q_i=V\setminus\{i\}$\\[-1pt]the five four-vertex subsets};
  \node[supports] at (7.18,3.40) {$S_i=\{i,i+1,i+3\}$\\[-1pt]one edge and an isolated vertex};
  \node[supports] at (7.18,1.70) {$e_i=\{i,i+1\}$\\[1pt]$T_i=\{i,i+1,i+2\}$};
  \node[supports] at (7.18,0) {$\{i\}$ and $\{i,i+2\}$\\[-1pt]singletons and diagonals};
  \fill (13.61,6.80) circle[radius=1.7pt] node[below=2pt] {$V$};
  \foreach \y/\lab in {3.40/S,5.10/Q}{
    \foreach \i in {0,...,4}{
      \fill ({12.16+.725*\i},\y) circle[radius=1.65pt]
        node[below=3pt,font=\footnotesize] {$\lab_{\i}$};
    }
  }
  \foreach \y/\ink in {0/black,1.70/coverA}{
    \begin{scope}[shift={(13.61,\y)},draw=\ink,color=\ink]
      \foreach \i in {0,...,4}{
        \coordinate (p\i) at ({.72*cos(90-72*\i)},{.49*sin(90-72*\i)});
      }
      \draw[line width=.85pt] (p0)--(p1)--(p2)--(p3)--(p4)--cycle;
      \foreach \i/\singleton/\side in {0/0/above,1/2/right,2/4/right,3/1/left,4/3/left}{
        \fill (p\i) circle[radius=1.55pt];
        \ifdim\y pt=0pt
          \node[\side=1pt,inner sep=1pt,font=\footnotesize] at (p\i) {$\singleton$};
        \else
          \node[\side=1pt,inner sep=1pt,font=\footnotesize] at (p\i) {$e_{\i}$};
        \fi
      }
    \end{scope}
  }
\end{tikzpicture}
\end{center}

In the bottom row the vertices of $\indcopies_{\pt}(C_5)=\Ind(C_5)$
are the five singletons and its edges are the diagonals. In the row above,
$T_i$ has
exactly two minimal supports of type $K_2$ below it, namely $e_i,e_{i+1}$. Hence
$\indcopies_{K_2}(C_5)$ joins $e_i$ to $e_{i+1}$, and $\Delta P_{K_2}(C_5)$
subdivides each of its five sides by inserting $T_i$.
The five edges contribute $+5$ and the five induced three-vertex paths
contribute $-5$, giving $\notationchange{c_{K_2}}(C_5,\varnothing)=0$.

The $D$ stage adds the five remaining triangles, giving the full $2$-skeleton
of the simplex on five vertices. The $P_4$ stage adds its five tetrahedra,
giving the boundary of the $4$-simplex. The $C_5$ stage fills that simplex.

\begin{figure}[H]
\centering
\begin{minipage}[c]{.515\linewidth}\centering
\begin{tikzpicture}[x=1.14cm,y=2.07cm,font=\small]
  \foreach \i in {0,...,6}{
    \coordinate (v\i) at (\i,{mod(\i,2)});
  }
  \foreach \i [evaluate=\i as \j using int(\i+1),
               evaluate=\i as \k using int(\i+2)] in {0,...,4}{
    \fill[black!9] (v\i)--(v\j)--(v\k)--cycle;
    \draw[line width=.9pt] (v\i)--(v\k);
    \coordinate (t\i) at (barycentric cs:v\i=1,v\j=1,v\k=1);
  }
  \foreach \i [evaluate=\i as \j using int(\i+1)] in {0,...,5}{
    \draw[black!55,line width=.55pt] (v\i)--(v\j);
    \coordinate (m\i) at ($(v\i)!.5!(v\j)$);
  }
  \foreach \a/\b in {0/1,5/6}{
    \draw[coverB,line width=1.25pt,-{Stealth[length=5.4pt,width=5pt]}]
      ($(v\a)!.07!(v\b)$)--($(v\a)!.42!(v\b)$);
  }
  \foreach \i [evaluate=\i as \j using int(\i+1)] in {0,...,4}{
    \draw[coverA,line width=1pt] (m\i)--(t\i)--(m\j);
    \filldraw[draw=coverA,fill=white,line width=.8pt] (t\i) circle[radius=2pt];
  }
  \foreach \i in {0,...,5}{\fill[coverA] (m\i) circle[radius=2.15pt];}
  \foreach \i/\val/\side in {0/0/below,1/1/above,2/2/below,3/3/above,4/4/below,5/0/above,6/1/below}{
    \node[vtx,label=\side:$\val$] at (v\i) {};
  }
  \node[left=3pt,coverA] at (m0) {$e_0$};
  \node[right=3pt,coverA] at (m5) {$e_0$};
  \node[below=2pt,coverA,font=\footnotesize] at (t0) {$T_0$};
\end{tikzpicture}
\end{minipage}\hfill
\begin{minipage}[c]{.47\linewidth}
\small
\newcommand{\legendmark}[1]{\tikz[x=1cm,y=1cm,baseline=-.5ex]{%
  \path[use as bounding box] (-.24,-.09) rectangle (.24,.09);#1}}
\begin{tabular}{@{}c@{\hspace{5pt}}l@{}}
\legendmark{\fill (0,0) circle[radius=1.45pt];}
 & Vertex $i$ of $C_5$\\[3pt]
\legendmark{\fill[black!9] (-.19,-.085)--(.19,-.085)--(0,.13)--cycle;
  \draw[black!55,line width=.5pt] (-.19,-.085)--(.19,-.085)--(0,.13)--cycle;}
 & Triangle $T_i=\{i,i+1,i+2\}$\\[3pt]
\legendmark{\draw[line width=.9pt] (-.23,0)--(.23,0);}
 & Boundary diagonal $\{i,i+2\}$\\[3pt]
\legendmark{\draw[black!55,line width=.55pt] (-.20,-.09)--(.20,.09);}
 & Edge $e_i$ of the original $C_5$\\[3pt]
\legendmark{\draw[coverB,line width=1pt,-{Stealth[length=4pt,width=4pt]}] (-.22,0)--(.22,0);}
 & Glue $0$ to $0$ and $1$ to $1$\\[3pt]
\legendmark{\fill[coverA] (0,0) circle[radius=2.15pt];}
 & Midpoint of $e_i$\\[3pt]
\legendmark{\filldraw[draw=coverA,fill=white,line width=.8pt] (0,0) circle[radius=2pt];}
 & Barycenter of $T_i$\\[3pt]
\legendmark{\draw[coverA,line width=1pt] (-.23,0)--(.23,0);}
 & Edge of $\Delta P_{K_2}(C_5)$
\end{tabular}
\end{minipage}
\caption{The M\"obius band $X_{\leqslant K_2}(C_5)$ cut along $e_0$.}
\label{fig:five-cycle-mobius-band}
\end{figure}
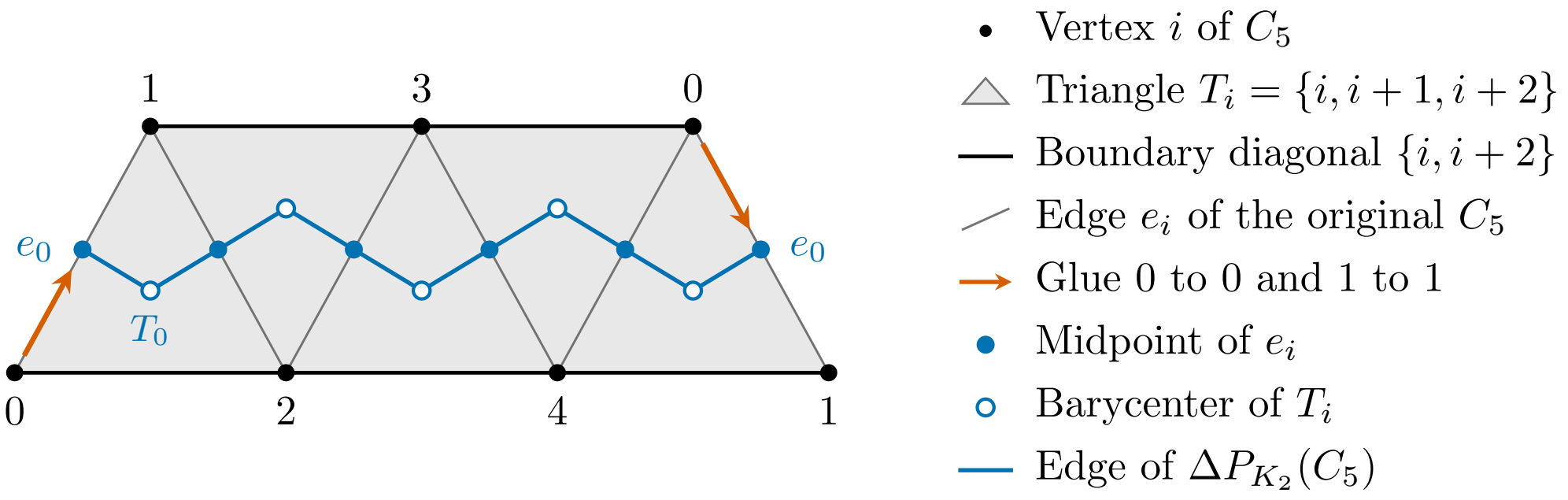

In the leftmost triangle of Figure~\ref{fig:five-cycle-mobius-band}, the blue path runs from the midpoint of $01$ through
the barycenter of $012$ to the midpoint of $12$, tracing $e_0\subset T_0\supset e_1$.
Each triangle contributes two such segments. Both arrows run from $0$ to $1$,
upwards on the left and downwards on the right. Gluing the two sides marked $e_0$
in this direction gives a M\"obius band. Its boundary is the diagonal cycle
$X_{<K_2}(C_5)$, and the blue path closes to give $\Delta P_{K_2}(C_5)$.

\Needspace{17\baselineskip}
The previous Example~\ref{isc:ex:cycle} shows that going once around the
core circle of the M\"obius band $M$ exchanges the two labels of $K_2$.
The twisted cellular boundary on the circle is therefore multiplication by
$2$ up to sign. Since $\partial M$ wraps twice around the core, the exact
sequence of the pair gives $H_1(M,\partial M;\Z)\cong\Z/2$ and
$H_2(M,\partial M;\Z)=0$. To capture this twisting, we introduce a local
system that records the signs of label permutations.

For a nonempty false-twin-free graph $F$, the \emph{sign local system}
$\mathcal L_F$ on $\indcopies_F(G)$ has fiber $\Z$. A labeling of an
induced copy $A$ is an isomorphism $e\colon F\to G[A]$. If lifting a
loop to the labeling cover carries $e$ to $e\circ\sigma$, the loop acts
on $\Z$ by the sign of the permutation $\sigma$ of $V(F)$. Modulo two,
every such sign acts as the identity.

\begin{theorem}\label{isc:thm:shift}
Let $F\ne\varnothing$ be false-twin-free and put $k=|V(F)|$.
For each $j$ there is an isomorphism
\begin{equation}\label{isc:eq:shift}
 H_j\bigl(X_{\leqslant F}(G),X_{<F}(G);\Z\bigr)
 \cong H_{j-k+1}\bigl(\indcopies_F(G);\mathcal L_F\bigr),
\end{equation}
natural under induced embeddings of $G$. In particular,
\[
 H_j\bigl(X_{\leqslant F}(G),X_{<F}(G);\Ftwo\bigr)
 \cong H_{j-k+1}\bigl(\indcopies_F(G);\Ftwo\bigr).
\]
\end{theorem}
\begin{proof}
For $S\in P_F(G)$, write $B_1,\ldots,B_k$ for the false-twin classes of
$G[S]$. Associate to $S$ the product of simplices
\[
 Q_S=\Delta(B_1)\times\cdots\times\Delta(B_k),\qquad
 \dim Q_S=|S|-k.
\]
Its nonempty faces are obtained by replacing each $B_i$ by a nonempty
subset. These are exactly the subsets of $S$ of type $F$. Retaining every
class retains a transversal, while omitting a class leaves at most $k-1$
classes in the core. For a face with support $T$, the sets $B_i\cap T$
are precisely the false-twin classes of $G[T]$. They identify the face with
$Q_T$. These identifications agree along chains of inclusions, and distinct
faces of $Q_S$ have distinct supports. This gives a regular cell complex
with face poset $P_F(G)$. Its barycentric subdivision is $\Delta P_F(G)$,
so it has the homotopy type of $\indcopies_F(G)$ by Proposition~\ref{isc:prop:fiber}.

The relative simplex on $S$ and the cell $Q_S$ have degrees $|S|-1$ and
$|S|-k$. In both boundaries a vertex deletion occurs precisely when its
block remains nonempty. Block labels restrict to faces and to transversals,
so the sign system on these cells agrees with $\mathcal L_F$ under the
equivalence above.

Order the blocks and their vertices, and put $b_i=|B_i|$. Orient the
simplex by concatenation and $Q_S$ by the product order. In these
orientations multiply the correspondence of
\mbox{generators by $(-1)^{\sum_i(i-1)(b_i-1)}$}. For deletion in $B_i$ the two incidence
signs differ by $(-1)^{i-1}$, exactly the change in this factor.
Reordering vertices within a block changes both orientations alike.
Exchanging adjacent blocks of sizes $a,b$ changes the simplex orientation,
the product orientation and the correction by $(-1)^{ab}$,
$(-1)^{(a-1)(b-1)}$ and $(-1)^{a+b}$, respectively. Their product is
$-1$, the sign prescribed by $\mathcal L_F$. This identifies the
boundaries with degree shift $k-1$, naturally under induced embeddings.
Modulo two the sign system is constant.\qedhere
\end{proof}

Now filter by the number of vertices in the core, setting
\[
 X_p(G):=\{S\subseteq V(G):|V(\rho(G[S]))|\leqslant p\}.
\]
Distinct types on $p$ vertices are incomparable. The relative chains thus
split by type, and Theorem~\ref{isc:thm:shift} gives, for $p\geqslant1$,
\[
 H_j(X_p(G),X_{p-1}(G);\Ftwo)
 \cong\bigoplus_{\substack{F\in\types\\ |V(F)|=p}}
 H_{j-p+1}(\indcopies_F(G);\Ftwo).
\]
These relative groups form the first page of the spectral sequence of a
filtration ending in the full simplex on $V(G)$. Taking Euler characteristics
gives, for every nonempty $G$,
\begin{equation}\label{isc:eq:sum}
 \sum_{\varnothing\ne F\in\types}(-1)^{|V(F)|-1}\chi(\indcopies_F(G))=1.
\end{equation}
Only finitely many summands are nonzero. In Example~\ref{isc:ex:path},
$\indcopies_{\pt}(P_3)$ has two contractible components and
$\indcopies_{K_2}(P_3)$ is a segment. Thus \eqref{isc:eq:sum} reads $2-1=1$.
The relative group in degree one accounts for the joining of the two
components when the $K_2$ stage is added.
For $C_5$, the five rows in Example~\ref{isc:ex:cycle} give
$0-0+5-5+1=1$.

\begin{remark}
In the species identity of Gessel and Li \cite[Theorem~2.2]{GL}, each
vertex of a point-determining graph is replaced by a nonempty independent
set. Taking the false-twin core reverses this operation. Formula~\eqref{isc:eq:q}
applies this decomposition to every
induced subgraph of a fixed $G$. For $k=|V(F)|>0$, a support $S$ of type
$F$ contributes a cell of dimension $|S|-k$. Thus its sign in the conic
coefficient is $(-1)^k$ times its cellular Euler sign. Summing over the
cells gives~\eqref{isc:eq:unmarked}.
\end{remark}
\par\endgroup

\subsection{False twins and the marked coefficients}
For $F=\pt$ we have $\indcopies_{\pt}(G)=\Ind(G)$. Engstr\"om's fold lemma
\cite[Lemma~3.2]{Eng} gives a collapse $\Ind(G)\searrow\Ind(G-w)$ whenever
$v\ne w$ and $N_G(v)\subseteq N_G(w)$. When $N_G(v)=N_G(w)$, deletion of $w$ preserves the homotopy type of
$\indcopies_F(G)$ for every nonempty reduced $F$.

\begin{proposition}\label{isc:prop:fold}
Let $v,w$ be distinct false twins of $G$. For every nonempty reduced $F$
and every ideal $I$, the realization
of $\indcopies_F(G)$ or $X_I(G)$ strongly deformation retracts onto the
corresponding subcomplex for $G-w$. The homotopy on the simplex on $V(G)$
preserves all the stages $X_I(G)$ simultaneously. In particular, each
$\indcopies_F(G)$ has the homotopy type of $\indcopies_F(\rho(G))$.
\end{proposition}
\begin{proof}
Let $\pi$ replace $w$ by $v$ and fix all other vertices. For every $S$,
the three sets $S,\pi S,S\cup\pi S$ have the same type. Indeed, replacing
$w$ by $v$ either relabels a vertex or removes a repeated member of a
false-twin class. Thus the identity and $\pi$ are contiguous on each
$X_I(G)$. Linear interpolation fixes the smaller simplex pointwise.
If $G[A]\cong F$, then $A$ contains at most one of $v,w$ since $F$ is
reduced. Thus $G[\pi A]\cong F$. For a face of $\indcopies_F(G)$ with union
$S$, its vertices and their images together have union $S\cup\pi S$, of
type $F$. The same interpolation on $\indcopies_F(G)$ gives the asserted retraction. Iterate
within each false-twin class.
\end{proof}

Strict inclusion of neighborhoods does not suffice here. In the path
$1,2,3,4$ one has $N(1)\subsetneq N(3)$, but deleting $3$ destroys the
unique induced $P_4$-subgraph.

On the level of coefficients, false twins are handled by
Lemma~\ref{isc:cor:marked} in Section~\ref{sec:first-consequences}, and
Corollary~\ref{cor:separated-twins} gives
the effect on one-point classes.

\subsection{The Rado and Henson graphs}
Let $U=R$ or $R_n$ for $n\geqslant3$, the Rado or Henson graph
\cite{RadoUniversal,HensonGraphs}. On finite subsets of $U$, the labeling $q_U$ is invariant under
$\Aut(U)$. Every finite labeled simplex \eqref{isc:eq:q} from its age is a
restriction of $q_U$, and any two embeddings of a fixed $G$ are conjugate.

For a graph $G$ and a nonempty reduced $F$, the \emph{complex of induced
embeddings} $\embcomplex_F(G)$ has as vertices the embeddings
$e\colon F\hookrightarrow G$. A nonempty finite family $\sigma$ spans a
simplex if the sets $B_i=\{e(i):e\in\sigma\}$ are pairwise disjoint and
independent, with all edges between $B_i$ and $B_j$ present when $ij\in E(F)$
and none when $i\ne j$ and $ij\notin E(F)$.
For $G=U$, both complexes are the unions of the corresponding complexes on
finite induced subgraphs of $U$. We give their realizations the CW topology.

\begin{theorem}\label{isc:thm:limit}
For every nonempty false-twin-free $F$ in the age of $U$,
$|\indcopies_F(U)|\simeq B\Aut(F)$.
\end{theorem}
\begin{proof}
The group $\Aut(F)$ acts by precomposition. For any host $G$, the blocks
on a simplex of $\indcopies_F(G)$ are intrinsic since $F$ is reduced.
A labeling of a vertex $A$ extends uniquely over each simplex containing
$A$ by labeling its blocks. The open star of $A$ therefore lifts to
$|\Aut(F)|$ disjoint copies, one for each labeling of $A$. Thus the image
map is a covering on realizations and identifies
$\embcomplex_F(G)/\Aut(F)$ with $\indcopies_F(G)$.

We show that $|\embcomplex_F(U)|$ is contractible. The images of the
embeddings in a finite subcomplex lie in a finite induced graph $A\subset U$.
Extend $A$ by forming three disjoint layers
\[
 V(A),\qquad V(A)\times V(F),\qquad V(F).
\]
Keep the given graphs on the outer layers, with no edges between them. In
the middle layer join $(a,i)$ to $(b,j)$ if $a\sim_A b$ and $i\sim_F j$.
Join $a$ to $(b,j)$ if $a\sim_A b$, and $(a,i)$ to $j$ if $i\sim_F j$.
Every clique lies in the first two or the last two layers and projects
injectively to a clique in $A$ or $F$, respectively. Hence in the Henson
case this extension is still $K_n$-free. In both cases it embeds into $U$
over $A$ by universality and homogeneity.

Consider the three maps on the finite subcomplex sending a vertex $e$
to the embeddings $i\mapsto e(i)$, $i\mapsto(e(i),i)$ and $i\mapsto i$,
respectively.
By the definition of the edges between layers, the images of any simplex
under two consecutive maps together span a simplex. Thus consecutive
maps are contiguous, and the third map is constant at the embedding of
the outer layer $F$. Every finite subcomplex is thus null-homotopic in $\embcomplex_F(U)$.
Every map from a sphere into its CW realization has image in a finite
subcomplex. Thus $|\embcomplex_F(U)|$ is weakly contractible and hence
contractible. Its quotient is a classifying space for $\Aut(F)$.
\end{proof}

\begin{corollary}\label{isc:cor:finitehosts}
For each $d\geqslant1$ there is a finite triangle-free graph $G$ with
$H_d(\indcopies_{K_2}(G);\Ftwo)\ne0$.
\end{corollary}
\begin{proof}
The point type gives $|\indcopies_{\pt}(U)|\simeq *$, whereas the edge type gives
$|\indcopies_{K_2}(U)|\simeq B(\mathbb Z/2)\simeq\mathbb{RP}^{\infty}$.
Take $U=R_3$. A nonzero mod-two class in degree $d$ is represented by a
finite simplicial cycle. The edges in its support use finitely many vertices of
$R_3$. In the induced graph on those vertices the cycle is still nonzero
in homology, since any bounding chain would also bound it in $R_3$.
\end{proof}

\begin{remark}
Farber, Mead and Strauss \cite{FMS} cone off finite subcomplexes of the
Rado simplicial complex. Barmak \cite{Bar} studies connectivity under
such coning hypotheses. The two opposite labelings of a single edge in $\embcomplex_{K_2}(U)$
have no common cone vertex, since its first coordinate would have to be
both adjacent and nonadjacent to the same endpoint. The middle layer gives
the null-homotopy in two steps. 
\end{remark}

\section{Homomorphism complexes and finite examples}\label{sec:hom-complexes}
\subsection{The full Hom-complex}
For nonempty reduced $F$, the \emph{full Hom-complex} $Y(F,G)$ is the following subcomplex of
the polyhedral homomorphism complex $\Hom(F,G)$ of Babson and Kozlov
\cite{BK}. Its cells are indexed by families $(B_i)_{i\in V(F)}$ of
pairwise disjoint nonempty independent sets in $G$. For $i\ne j$,
all edges between $B_i$ and $B_j$ are present if $ij\in E(F)$, and none
are present otherwise. The cell is $\prod_i\Delta(B_i)$.
For the relations of adjacency, nonadjacency (including the diagonal), and
inequality, the multihomomorphisms of \cite[Definitions~2.7--2.8]{FK} are
precisely these families, ordered by coordinatewise inclusion. Their order
complex, the relational Hom-complex, is the barycentric subdivision of $Y(F,G)$.

\begin{proposition}\label{isc:prop:hom}
The quotient $Y(F,G)/\Aut(F)$ is the product-cell model with cells $Q_S$
of Theorem~\ref{isc:thm:shift}. There is a natural homotopy equivalence
\[
 |\indcopies_F(G)|\simeq Y(F,G)/\Aut(F).
\]
For $m\geqslant2$ and $G$ $K_{m+1}$-free, $Y(K_m,G)=\Hom(K_m,G)$.
\end{proposition}
\begin{proof}
A cell of $Y(F,G)$ specifies a surjective full homomorphism $G[S]\to F$,
where $S=\bigcup_i B_i$ and each $B_i$ is the fiber over $i$. Here
\emph{full} means preserving both adjacency and nonadjacency. Since $F$ is
reduced, these fibers are precisely the false-twin classes of $G[S]$.
For fixed $S$, their labelings differ by a unique automorphism of $F$.
Passing to a face retains a nonempty subset of each block. The cell orbits
and their face identifications are therefore exactly the $Q_S$. Their face
poset is $P_F(G)$, giving the equivalence by Proposition~\ref{isc:prop:fiber}.
Finally, in a cell of $\Hom(K_m,G)$ the blocks are disjoint and completely
joined in pairs. An edge in one block, together with one vertex from each
other block, would give a $K_{m+1}$.
\end{proof}

The complex of induced embeddings $\embcomplex_F(G)$ has a simplex
for every compatible family of labeled transversals. Passing from a family
to its coordinate sets gives a product cell. Taking all transversals of the
cell enlarges the family. As in Proposition~\ref{isc:prop:fiber}, these maps
of face posets give an $\Aut(F)$-equivariant homotopy equivalence
$|\embcomplex_F(G)|\simeq Y(F,G)$.
For example, the four edges of $K_{2,2}$, oriented from one shore to the
other, span a $3$-simplex in $\embcomplex_{K_2}(K_{2,2})$. The corresponding product cell in
$\Hom(K_2,K_{2,2})$ is a square.

\subsection{Bipartite graphs}
For any finite graph $G$ the facets of $\indcopies_{K_2}(G)$ are the edge
sets of its maximal induced complete bipartite subgraphs. Thus the facet
hypergraph is the edge-biclique hypergraph of Groshaus, Hell and Stacho
\cite{GHS}.
Let $G$ be bipartite with a chosen partition $X\sqcup Z$, and let
$R\subseteq X\times Z$ be adjacency. A nonempty set of edges $E'$ is a
face of $\indcopies_{K_2}(G)$ precisely when
$\operatorname{pr}_X(E')\times\operatorname{pr}_Z(E')\subseteq R$, since
its support must induce a complete bipartite graph, whose shores are then
determined up to exchange. This identifies $\indcopies_{K_2}(G)$ simplicially
with the rectangle complex of Brun and Salbu \cite[Theorem~4.3]{BrunSalbu}. Projection onto either shore gives a homotopy equivalence to its Dowker complex. The nonempty faces of the Dowker complex on $X$ are the subsets with a
common neighbor in $Z$, and likewise with $X$ and $Z$ interchanged. The
realization of Lov\'asz's neighborhood complex is the disjoint union of
these two realizations.

\begin{corollary}\label{isc:cor:bip}
Let $m\geqslant2$ and let $L$ be a finite simplicial complex with a vertex.
There is a finite $K_{m+1}$-free graph $G$ such that
\[
 |\indcopies_{K_m}(G)|\simeq |L|,\qquad
 \notationchange{c_{K_m}}(G,\varnothing)=(-1)^m\chi(L).
\]
For $m=2$ one can take $G$ bipartite.
\end{corollary}
\begin{proof}
Let $G_L$ be the bipartite incidence graph of the vertices and facets of $L$.
A nonempty set of vertices has a common neighbor precisely when it is a
face of $L$. Thus the Dowker complex on this shore is $L$.

Take $G$ to be the graph join of $G_L$ with a clique $Q$ on $m-2$ vertices,
allowing $Q=\varnothing$. Since $G_L$ has clique number two, every
$m$-clique of $G$ consists of $Q$ and one edge of $G_L$, and $G$ is
$K_{m+1}$-free. For a family of such edges with union $S$, each vertex of
$Q$ remains a singleton false-twin class in $G[Q\cup S]$. The other
classes are exactly those of $G_L[S]$. Hence $Q\cup S$ has type $K_m$
precisely when $S$ has type $K_2$. Adjoining $Q$ to each edge gives a
simplicial isomorphism $\indcopies_{K_2}(G_L)\cong\indcopies_{K_m}(G)$.
The coefficient follows from \eqref{isc:eq:unmarked}.
\end{proof}

In particular, for $n\geqslant4$ and $2\leqslant m\leqslant n-2$, the
coefficient of $a_{K_m}$ in $t^{(n)}[G;\varnothing]$ takes every integer value.
Indeed $K_m$ is an admissible base. To obtain $\chi(L)=r$, use $r$ isolated
points for $r>0$ and a bouquet of $1-r$ triangulated circles for $r\leqslant0$.

\subsection{The labeling cover on finite graphs}
For any embedding $G\hookrightarrow U$ with $F$ in the age of $U$, the
induced map $|\indcopies_F(G)|\to|\indcopies_F(U)|\simeq B\Aut(F)$ classifies
the labeling cover $|\embcomplex_F(G)|\to|\indcopies_F(G)|$. Indeed, its pullback from
Theorem~\ref{isc:thm:limit} has exactly the labelings of the induced $F$-subgraphs in $G$,
with the same lifts on each simplex. For $F=K_2$, write $w_1$ for the first
Stiefel--Whitney class of this double cover. On a bipartite graph a choice
of shores orients all edges consistently, so $w_1=0$. The following examples
detect powers of the universal class on finite triangle-free graphs.

\begin{corollary}\label{isc:cor:explicit}
Let $M$ be the ordinary Mycielski construction. For every $d\geqslant0$,
\[
  |\indcopies_{K_2}(M^d(K_2))|\simeq\mathbb {RP}^d .
\]
For $d\geqslant1$ let $G=KG(3d+2,d+1)$ be the Kneser graph on the $(d+1)$-subsets of a $(3d+2)$-set, with disjoint sets adjacent. Then $G$ is triangle-free and
$w_1^d\ne0$ in $H^d(\indcopies_{K_2}(G);\Ftwo)$. Both families give
examples in Corollary~\ref{isc:cor:finitehosts} for $d\geqslant1$.
\end{corollary}
\begin{proof}
The Mycielski construction preserves triangle-freeness. The new apex has
an independent neighborhood, and a triangle avoiding it would project to
one in the old graph by sending each duplicate to its original.
Csorba \cite[Theorem~3.1]{Cso} gives an equivariant homotopy equivalence
$\Hom(K_2,M(G))\simeq\Sigma\Hom(K_2,G)$, with the involution acting
on the equator and interchanging the suspension points.
The two orientations of $K_2$ form the antipodal $S^0$. After $d$
suspensions the action on $S^d$ is antipodal.
Apply Proposition~\ref{isc:prop:hom} and pass to the quotient. Thus the cycle of Example~\ref{isc:ex:cycle}, the
Gr\"otzsch graph and its Mycielskian give respectively
$\mathbb {RP}^1,\mathbb {RP}^2,\mathbb {RP}^3$ up to homotopy.

In the Kneser graph three pairwise disjoint $(d+1)$-sets would require
$3d+3$ elements. The sphere-map form of the Kneser bound
\cite[\S3.2, Proposition~8]{ST} gives an equivariant map
$S^d\to\Hom(K_2,G)$, since $(3d+2)-2(d+1)=d$.
On quotients the labeling cover pulls back to the antipodal cover of
$\mathbb {RP}^d$. Its degree-one class has nonzero $d$-th power, so the
same holds on $\indcopies_{K_2}(G)$. Over $\Ftwo$ this also implies nonzero
homology in degree $d$.
\end{proof}

\subsection{Restriction to cographs}
A cograph is a graph with no induced $P_4$. On cographs the stages $X_I$ are
vertex-monotone complexes in the sense of Mamun, Nalikka and Ramos
\cite[\S2.3, Corollary~4.7]{MNR}. A face is a vertex subset satisfying
the hereditary property $q_G(S)\in I$. For complexes whose vertices are
induced subgraphs isomorphic to a fixed $F$, the following version applies.
Some restriction on the graphs is needed: on all finite graphs the
homology functors $G\mapsto H_j(\indcopies_F(G);\Z)$ need not be finitely
generated (Remark~\ref{isc:rem:cycles}).

\begin{proposition}
Fix a nonempty reduced $F$ and $j\geqslant0$. On cographs and induced
embeddings the functor $G\mapsto H_j(\indcopies_F(G);\mathbb Z)$ is finitely
generated. For all such $G$, its torsion subgroup has exponent bounded by a constant depending only
on $F$ and $j$.
\end{proposition}
\begin{proof}
An oriented $j$-simplex uses at most $(j+1)|V(F)|$ vertices of $G$.
It is the image of a simplex on that induced cograph. There are finitely
many such graphs and simplices up to isomorphism, so their images generate
the integral chain functor in degree $j$. By the local Noetherianity theorem
of Knudsen and Ramos \cite[Theorem~7.2]{KR}, its homology subquotient and
the torsion subfunctor of that subquotient are finitely generated.
The required Noetherianity also follows from the finite-colouring criterion of
Ai and Shi \cite[Theorem~1.7]{AiShi}, since cographs are well-quasi-ordered
under labelled induced embeddings \cite{AtminasLozin}. The least
common multiple of the orders of finitely many torsion generators annihilates
the torsion in every host.
\end{proof}

\begin{remark}\label{isc:rem:cycles}
The restriction to cographs cannot be dropped: on all finite graphs and
induced embeddings, the functor $G\mapsto H_1(\indcopies_{K_2}(G);\Z)$ is not
finitely generated. Let $m\geqslant5$. Any four consecutive vertices of the
cycle $C_m$ induce a $P_4$, so $C_m$ is not a cograph. As for $C_5$ in
Example~\ref{isc:ex:cycle}, the complex $\indcopies_{K_2}(C_m)$ is an
$m$-cycle: its vertices are the $m$ edges of $C_m$, two of them span a segment
exactly when they share a vertex, and no three span a triangle. Hence
$H_1(\indcopies_{K_2}(C_m);\Z)\cong\Z$. Every proper induced subgraph of $C_m$
is a disjoint union of paths, and for such a graph $\indcopies_{K_2}$ is a
disjoint union of paths, with zero first homology. An embedding into $C_m$
that is not an isomorphism factors through a proper induced subgraph, so the
classes coming from other graphs vanish in $H_1(\indcopies_{K_2}(C_m);\Z)$.
Thus every generating family contains an element of
$H_1(\indcopies_{K_2}(C_m);\Z)$ for each $m\geqslant5$, and so is infinite.
\end{remark}

\bookmarksetup{startatroot}

\end{document}